\documentclass[11pt,a4paper,reqno]{amsart}
\usepackage[T1]{fontenc}
\usepackage{lmodern,amsmath,amssymb,amsthm,mathtools}
\usepackage[expansion=false]{microtype}
\usepackage[margin=26mm]{geometry}
\usepackage[hidelinks,bookmarksnumbered=true]{hyperref}
\hypersetup{pdftitle={Boundedness of Calabi-Yau threefolds II. Geometrically irreducible cup cubics}}
\newtheorem{theorem}{Theorem}[section]
\newtheorem{proposition}[theorem]{Proposition}
\newtheorem{lemma}[theorem]{Lemma}
\newtheorem{corollary}[theorem]{Corollary}
\theoremstyle{definition}
\newtheorem{example}[theorem]{Example}
\theoremstyle{remark}
\newtheorem{remark}[theorem]{Remark}
\DeclareMathOperator{\vol}{vol}

\newcommand{\R}{\mathbb R}
\newcommand{\Z}{\mathbb Z}
\newcommand{\C}{\mathbb C}

\numberwithin{equation}{section}
\allowdisplaybreaks[1]
\title[Boundedness of Calabi--Yau threefolds II]{Boundedness of Calabi--Yau threefolds II:
Geometrically irreducible cup cubics}
\author{Mu-Lin Li}
\address{School of Mathematics, Hunan University, Changsha, China}
\email{mulin@hnu.edu.cn}
\date{}

\begin{document}
\begin{abstract}
This is the second in a series of three papers on the boundedness of
Calabi--Yau threefolds with a fixed underlying manifold. Let \(M\) be a closed oriented simply connected smooth six-manifold
with \(b_2(M)\ge3\). We prove that
if the cup cubic of \(M\) is geometrically irreducible, then \(M\)
supports only finitely many unpolarized deformation types of
Calabi--Yau threefolds. More generally, we prove projective
boundedness for fixed integral cup cubic and second Chern
functional.
\end{abstract}
\maketitle

\section{Introduction}\label{sec:intro}

How many deformation types of Calabi--Yau threefolds can a fixed
smooth six-manifold support? For a closed oriented simply connected
six-manifold \(M\), the cup product defines an integral cubic
\[
     F_M(x)=\langle x^3,[M]\rangle,\qquad x\in H^2(M,\Z).
\]
For a polarization \(H\) the integer \(F_M(H)\) is its degree.
The cubic stays fixed as the complex structure varies, but the
ample cone can move. To prove boundedness it suffices to find a
very ample class of bounded degree on each threefold, allowing the
class itself to vary.

Wilson asked whether fixing the cubic and the second Chern functional
suffices to put simply connected Calabi--Yau threefolds in a bounded
family. He proved this in Picard number two
\cite[Theorem~0.3]{Wilson} and studied smooth plane cubics in Picard
number three \cite{WilsonThree}. In the first paper of this series
\cite[Theorem~1.2]{LiI}, we proved finiteness of deformation types
for geometrically reducible cup cubics in every rank at least three.
Here we treat the complementary case of a \emph{geometrically
irreducible} cup cubic, that is, a nonzero cubic irreducible over
\(\C\). A cubic irreducible over \(\mathbb Q\) that splits over
\(\C\) belongs to the first paper.

In Part~I the factorization \(F=\ell Q\) singled out the
hyperplane \(\ker\ell\) and the quadratic form \(Q|_{\ker\ell}\).
For an irreducible cubic we instead consider the points where all
first derivatives vanish. The reason comes from the ample cone.
If the least very ample degree tends to infinity along a
sequence of threefolds, a \emph{smooth} point of the cubic
can be a limiting ample direction only if it
lies on a line joining two distinct real singular points. This
observation gives a common starting point for the smooth and
singular cases.

\subsection{Threefolds and deformation types}
We use the convention of \cite[Definition~1.1]{LiI}. A strict
Calabi--Yau threefold is a smooth connected projective complex
threefold \(X\) with \(K_X\simeq\mathcal O_X\) and
\(H^1(X,\mathcal O_X)=H^2(X,\mathcal O_X)=0\).
Throughout this paper we also require \(X\) to be simply connected.
We write \(\mathcal C(M)\) for the set of deformation types of such
threefolds admitting an orientation-preserving diffeomorphism from
\(M\), with \(X\) given its complex orientation. The equivalence
relation is generated by biholomorphisms and by occurrence as fibers
of a proper holomorphic submersion over a connected complex manifold
with strict Calabi--Yau fibers. Simple connectivity is preserved in
such families. We forget both the diffeomorphism and the polarization.

\subsection{The boundedness and finiteness theorems}
Let \(\Lambda\) be a free abelian group of rank \(r\), let \(F\)
be the diagonal of a symmetric integral trilinear form on \(\Lambda\),
and let \(c\in\Lambda^\vee\). We use the standard identifications
\(\operatorname{Pic}(X)\simeq H^2(X,\Z)\simeq N^1(X)_{\Z}\)
for our threefolds, where \(N^1(X)_{\Z}\) denotes the lattice of
Cartier divisors modulo numerical equivalence. A marking
\(\phi:H^2(X,\Z)\xrightarrow{\sim}\Lambda\) realizes the data
\((\Lambda,F,c)\) if, for every \(x\in H^2(X,\Z)\),
\[
       F(\phi x)=\int_X x^3,\qquad
       c(\phi x)=\int_X c_2(T_X)\smile x .
\]
We say that a collection is \emph{projectively bounded} if its
members occur, up to isomorphism, in finitely many projective
families of finite type with relatively very ample line bundles.

Write \(V=\Lambda\otimes\R\) and denote the trilinear form by
\(xyz\). We regard \(xy\) as the covector \(z\mapsto xyz\).
For \(a\in V\) put \(q_a(x,y)=axy\) and \(R_a=\ker q_a\).
The projective hypersurface \(Z_F=\{F=0\}\subset\mathbb P(V_\C)\)
has complex and real singular loci
\[
  \Sigma_{\C}=\{[a]\in\mathbb P(V_\C):a^2=0\},
  \qquad \Sigma_{\R}=\Sigma_{\C}\cap\mathbb P(V),
\]
since \(dF_a=3a^2\) and \(F(a)=a^2(a)\). Here \(a^2=0\)
means that \(aay=0\) for every \(y\), a stronger condition than
\(a^3=0\). Smoothness of the cubic will always mean smoothness
of \(Z_F\) over \(\C\).

\begin{theorem}\label{thm:bounded}
Fix \((\Lambda,F,c)\) with \(r\ge3\) and \(F\) geometrically
irreducible. The simply connected strict Calabi--Yau threefolds
realizing these data form a projectively bounded collection
after forgetting the marking.
\end{theorem}

\begin{corollary}\label{cor:generalM}
Let \(M\) be a closed oriented simply connected smooth six-manifold
with \(b_2(M)\ge3\). If \(F_M\) is geometrically irreducible,
then \(\mathcal C(M)\) is finite.
\end{corollary}
\begin{proof}
For each representative \(X\), choose an orientation-preserving
diffeomorphism \(M\to X\). Pullback identifies the divisor lattice
of \(X\) with \(H^2(M,\Z)\). The orientation fixes \(F_M\),
and \(p_1(T_M)=c_1(T_X)^2-2c_2(T_X)\) fixes the functional
\[
            c_M(x)=-\tfrac12\langle p_1(T_M)\smile x,[M]\rangle .
\]
Theorem~\ref{thm:bounded} and the stratification argument of
\cite[\S2.3]{LiI} now give finiteness. On each smooth connected
stratum the oriented differentiable type is constant by Ehresmann's
theorem, and \(c_1\) is locally constant in integral cohomology.
Thus on any such stratum meeting our collection all fibers are
simply connected with \(c_1=0\), hence are strict Calabi--Yau
threefolds.
\end{proof}

Together with \cite[Theorem~1.2]{LiI}, this proves finiteness
of \(\mathcal C(M)\) for every closed oriented simply connected
smooth six-manifold with \(b_2(M)\ge3\).
Indeed, if \(\mathcal C(M)\ne\varnothing\), then an ample class
has positive cube, so \(F_M\) is nonzero.

\subsection{Why the singular locus governs the proof}
Put
\[
       d(X)=\min\{H^3:H\text{ very ample on }X\}.
\]
A uniform bound on \(d(X)\) gives projective boundedness by
\cite[Theorem~1.5]{Birkar} with zero boundary. Conversely, a
relative very ample class takes only finitely many degrees after
stratification by Hilbert polynomial. Thus failure of boundedness
gives a sequence with \(d(X_i)\to\infty\), which we call an
\emph{escaping sequence}. Choose markings realizing the fixed data
and a Euclidean norm on \(V\). On each \(X_i\) take an ample class
\(H_i\) of norm one. After extraction \(H_i\to A\) with \(A\ne0\).

There are two ways for the singularities to affect this limit.
A singular point itself is a direction with square zero. Two
distinct real singular points \([a],[b]\) also determine a
whole line on \(Z_F\), since
\[
       (sa+tb)^3=0,\qquad (sa+tb)^2=2st\,ab .
\]
Indeed \(ab\ne0\). For any ample \(h\), the Hodge index theorem
endows \(q_h\) with signature \((1,r-1)\), so the independent null
vectors \(a,b\) cannot be orthogonal. Hence every point of this
line other than its endpoints is smooth. Write
\[
   S_{\R}=\bigcup_{\substack{p,q\in\Sigma_{\R}\\p\ne q}}
                  \langle p,q\rangle_{\R}
\]
for the union of these lines, without taking its closure.

The first part of the paper proves that these are the only
possibilities. Proposition~\ref{prop:ac-bounded} and
Theorem~\ref{thm:dsreg} give
\begin{equation}\label{eq:intro-secant}
     d(X_i)\longrightarrow\infty,\qquad H_i\longrightarrow A
          \quad\Longrightarrow\quad [A]\in\Sigma_{\R}\cup S_{\R}.
\end{equation}
The mechanism behind \eqref{eq:intro-secant} explains why the
smooth case can be treated together with the singular case.
At a limit with \(A^2\ne0\), comparison of volumes across flops
gives a common open cone of big classes and determines the
supporting covectors at \(A\) (Theorem~\ref{thm:av-tangent}).
The projection argument that follows needs only the implication
\[
 \xi\in(\R A\oplus R_A)_\C,\qquad
 \xi^2=0\text{ in }V_\C^*
               \quad\Longrightarrow\quad \xi=0 .
\]
For a smooth cubic this holds on all of \(V_\C\).
Lemma~\ref{lem:localsquare} proves it on the indicated subspace
whenever \([A]\notin S_{\R}\). On a secant it fails already
over \(\R\). Indeed, writing \(A=a+b\) after rescaling the two
endpoints, one has \(a-b\in R_A\) and
\((a-b)^2=-A^2\), so this subspace contains both \(a\) and \(b\).

\subsection{The cases of the proof}\label{sec:intro-cases}
We first distinguish smooth and singular projective cubics. In
the singular case it is the set of \emph{real} singular points
that occurs in \eqref{eq:intro-secant}, because the ample classes
are real. This leads to the following four disjoint cases.

\smallskip\noindent
\textit{I. The cubic is smooth.}
Then \(\Sigma_{\C}=\varnothing\). In particular the right hand
side of \eqref{eq:intro-secant} is empty. This contradiction
proves boundedness. Sections~\ref{sec:av-volume}--\ref{sec:fx-sum}
prove the common limit theorem, and
Section~\ref{sec:smooth-case} concludes the smooth case.

\smallskip\noindent
\textit{II. The cubic is singular but has no real singular point.}
Here \(\Sigma_{\C}\ne\varnothing\) and
\(\Sigma_{\R}=\varnothing\). There are nonzero complex vectors of
square zero, but the local implication above still holds
at every possible limit. Corollary~\ref{cor:dsnoreal} therefore
settles this case as well. Neither case uses nef nonvanishing.

\smallskip\noindent
\textit{III. The real singular locus is infinite.}
An infinite semialgebraic set has positive dimension and
therefore contains a nonconstant real analytic arc. Varying
a local lift \(a\) along this arc gives \(a\dot a=0\) by differentiating
\(a^2=0\). These extra relations make it possible to study the
fixed and nef parts of an entire family of square-zero classes.
Theorem~\ref{thm:arcfinish} proves boundedness in this case.

\smallskip\noindent
\textit{IV. The real singular locus is finite and nonempty.}
Each point is algebraic, and its field of definition matters.
On an escaping sequence, after discarding the fibered locus
and passing to a subsequence, Corollary~\ref{cor:allbig} gives a
big representative on each real singular line. There is
now a distinction between one point and several. A single point
determines the only possible limiting direction. With several
points one must also exclude regular limits on their secants.

\smallskip
For Cases III and IV we use the nef nonvanishing statement
\textup{(NA)} in the stronger form of semiampleness
\cite[Proposition~2.6]{XLi}, as recalled in
Lemma~\ref{lem:nonvanishing}.
A nonzero rational nef class of cube zero gives a fibration
and the fibered threefolds form
a bounded collection \cite[Corollary~8.3]{EFGMS}. This leaves
the problem of irrational nef rays, since rational approximation
need not preserve nefness and cube zero simultaneously.
Sections~\ref{sec:sgnef}--\ref{sec:bigreduction} carry out this
reduction.

\subsection{Isolated real singular points}
In Case IV the geometry of the singularities determines the
possible limits. The integral lattice determines which of these
directions can be used to construct linear systems.

\smallskip\noindent
\textit{One real singular point.}
If \(\Sigma_{\R}=\{[a]\}\), then \(S_{\R}=\varnothing\)
and \eqref{eq:intro-secant} forces \([A]=[a]\).
For a rational point Theorem~\ref{thm:lg-final} gives
boundedness. This includes every singular geometrically
irreducible plane cubic. Indeed, the line joining two distinct
complex singular points would lie on the cubic and would be a
component. The unique geometric singular point is rational by
Galois invariance. In higher dimension a unique \emph{real}
singular point can have nonreal conjugates. In that event no
secant argument is needed, but one cannot scale \(a\) to be
integral. Section~\ref{sec:general-end} shows that its polar at
a putative limit has rank at least three.

\smallskip\noindent
\textit{Several real singular points.}
The expansion
\[
                  F(a+x)=3q_a(x,x)+F(x)
\]
identifies the rank of the quadratic term at \([a]\) with that
of \(q_a\), since \(a\in R_a\). Every other real singular point
\([b]\) satisfies \(q_a(b,b)=0\) and \(ab\ne0\). It therefore
projects to a nonzero null vector in the nondegenerate space
\(V/R_a\). This rules out rank one. In rank two there are
exactly two null lines in this quotient, a restriction on the
\emph{projections} of all the other points. This is the
rank-two case of Theorem~\ref{thm:rs-real}. If all the polars
have rank at least three, we choose the \(H_i\) on rational
rays and use Theorem~\ref{thm:lat-generalpencil} to exclude
regular limits on secants and control projections at a singular
limit.

\smallskip\noindent
\textit{The field of definition.}
For a big representative \(a\) of a singular line, the images
of the primes \(E\) with \(aE=0\) form a basis of \(R_a/\R a\)
(Proposition~\ref{prop:dsbigres}). The image of \(R_a\cap\Lambda\)
in this quotient is a full lattice. For a rational ray this is
the usual quotient by a primitive generator. For an irrational ray
the integral classes span a rational complement to \(\R a\).
Thus Theorem~\ref{thm:lg-finite} treats both cases. The distinction
returns when we lift the prime classes to \(V\)
(Lemma~\ref{lem:fixedres}).

In the remaining cases, if the limiting point is quadratic
over \(\mathbb Q\), it has
a second real conjugate and Lemma~\ref{lem:lat-quadratic}
treats the resulting pair. In higher degree there is either a
nonreal conjugate pair or a choice of at least two other real
conjugates. Proposition~\ref{lem:lat-orb-big} provides a common
integral system, and Theorem~\ref{thm:liftbound} uses these
conjugates to lift a bound from the quotient to the original
lattice. Section~\ref{sec:general-end} assembles these results
to prove Theorem~\ref{thm:bounded}.

\subsection{Conventions}
Geometric irreducibility in Theorem~\ref{thm:bounded} refers to the
original cup cubic. We impose no such condition on the cubics of
flopped models or on restrictions to subspaces.
A nonzero vector \(x\) is called square-zero if \(x^2=0\).
A direction \([x]\) is regular if \(x^2\ne0\). Unless a bilinear
form is specified, a null vector means a nonzero vector of cube
zero. We write \(\operatorname{ind}_+q\) for the number of
positive eigenvalues of a real symmetric form \(q\), counted
with multiplicity. Its kernel is its radical. The inequality
\(q\le q'\) means that \(q'-q\) is positive semidefinite.
A form of positive index one becomes Lorentzian on the quotient
by its radical, allowing a one-dimensional positive space.
For \(q(b,b)>0\) we have \(q(x,x)\le q(x,b)^2/q(b,b)\), with
equality precisely when \(x\) is proportional to \(b\) modulo
the radical. More generally, if \(q|_K\le0\) and \(x\in K\)
has zero square, \(q(x,-)\) annihilates \(K\).
For subspaces \(L_1,L_2\) the notation \(L_1L_2=0\) means
\(xy=0\) as a covector for every \(x\in L_1,\ y\in L_2\).

\clearpage
\begingroup
\small\linespread{0.94}\selectfont
\tableofcontents
\endgroup
\clearpage

\section{Numerical changes and boundedness from one system}
\label{sec:ac-bound}

\subsection{Flops and prime divisors}
We call an integral numerical class movable and birational if
the complete linear system of its line bundle has these properties.

We use the cone, contraction and termination theorems and
log abundance for projective klt threefolds in characteristic
zero \cite{KM,Abund}. Applied with a sufficiently small positive
multiple of an effective divisor as boundary, all small steps
on our threefolds are flops. These preserve smoothness
\cite{Kol}, the canonical bundle and the two
cohomology vanishings. Indeed the log flip is
\(\mathbb Q\)-factorial, with canonical divisor zero by
strict transform of the volume form. The two models have
the same exceptional valuations and the same discrepancies
on a common resolution, so the target is terminal and the
smoothness result applies. The two smooth models are isomorphic
off closed subsets of complex codimension at least two. Deleting
such a subset preserves the fundamental group, by transversality
of loops and bounding discs to a stratification. In particular,
simple connectivity is preserved. Strict transform identifies
line bundles, sections and prime divisors by extension over codimension two.
For an elementary flop from \(Y\) to \(Y^+\) use the formulas
of \cite[Proposition 2.1, formulas (2.1.1) and (2.1.2)]{WF}
\begin{equation}\label{eq:ac-W}
 F_{Y^+}=F_Y-\sum_{\beta}\beta^3,\qquad
 c_{Y^+}=c_Y+2\sum_{\beta}\beta .
\end{equation}
The sum uses the actual integral curve classes, with multiplicities,
positive on the departing ample cone. Thus a class \(n\beta\)
contributes \(n^3\beta^3\) to the cubic jump and \(2n\beta\)
to the change of the Chern functional. The list is nonempty
for an elementary flop by \cite[\S1, formula~(1) and the
preceding discussion]{Wilson}. We use
this convention whenever we compare both invariants.
If \(G\) is prime, the program directed by \(G\) either reaches
a nef transform or contracts \(G\) after flops. Indeed
pseudoeffectivity excludes a Mori fibre space, and any
divisorial step has exceptional divisor \(G\) by negativity.
The pushed-forward volume form has divisor zero on the
normal target of this step. Hence the map is crepant and
the target is Gorenstein canonical.
On the smooth model immediately before contraction the cube
is at most nine for a point center and at most eight for a
curve center \cite[\S9, proof of Lemma 3.3 and Lemma 9.1]{ASXu}.
For the non-hypersurface point case see also
\cite[Theorem 5.2]{Gross}. The curve estimate allows singular
centers and nonnormal surfaces. If a prime has negative degree on a
specified elementary flopping ray we may take this flop first,
since it is a log flip for the chosen small boundary.

We use \(c_Y(P)\ge0\) for closed movable classes, in particular
for nef classes \cite[Remark~1.2]{Wilson}.
We say that a system is movable when it has no
fixed prime. All transforms of a movable system remain
movable, so its directed program has no divisorial step.

\subsection{A boundedness criterion}
The following formulation is useful when the marking changes
and only the cubic is preserved.

\begin{proposition}\label{prop:ac-bounded}
Let \(P\) be integral with \(|P|\) movable and birational.
The Calabi--Yau threefolds admitting such a \(P\) are projectively
bounded under either of the following bounds, for fixed \(C>0\).
\begin{enumerate}
\item \(P^3\le C\) and \(c_X(P)\le C\).
\item \(P^3\ge-C\) and \(\vol(P)\le C\).
\end{enumerate}
\end{proposition}
\begin{proof}
Write \(v=\vol(P)\). By \cite[\S2.4, (3)]{LiI},
\[
       c_X(P)\ge0,\qquad 0\le v-P^3\le (c_X(P)/2)^3 .
\]
In (1) this gives \(P^3\ge-(C/2)^3\). In (2) we have
\(P^3\le v\le C\), and \cite[Lemma~2.4]{LiI}, with any ample
test class, gives
\[
       c_X(P)\le 10v+36+2(v-P^3)\le14C+36.
\]
In either case the integral pair \((P^3,c_X(P))\) ranges over a
finite set. Apply \cite[Proposition~1.1]{Wilson} to each pair.
\end{proof}

\subsection{Two notions of divergence}
Write \(\mu(X)\) for the least norm of an integral class giving
a movable birational system in the chosen marking. Call a sequence
\emph{unbounded in the marked lattice} if \(\mu(X_i)\to\infty\).
By Proposition~\ref{prop:ac-bounded}(1) this holds on every escaping
sequence with fixed \((\Lambda,F,c)\). In the regular-limit argument
we assume only that \((\Lambda,F)\) is fixed and \(\mu(X_i)\to\infty\).
Thus a change of markings preserving just the cubic is permitted
once the divergence of \(\mu\) has been checked separately.
Choose unit ample classes \(H_i\to A\) after passing to a
subsequence. All norms come from a fixed lattice basis. In
particular nonzero integral covectors have norm at least one.
For estimates \(a_i\ll b_i\) means \(a_i=O(b_i)\) for
nonnegative quantities, and \(a_i\asymp b_i\) means that
both inequalities hold. In the sequel we may pass to
subsequences at each of finitely many stages.

\section{The tangent half-space of the big cones}
\label{sec:av-volume}

Sections~\ref{sec:av-volume}--\ref{sec:fx-sum} prove the limit
criterion \eqref{eq:intro-secant} in all four cases. We begin
by comparing volumes on the marked divisor space. We use no sign condition
on the Chern degrees of prime divisors. In this section write
\(v_i=\operatorname{vol}_{X_i}\), continued by zero off the big cone.
Use a Euclidean norm from a lattice basis and the induced dual norm.

\begin{theorem}\label{thm:av-tangent}
Suppose the marked threefolds admit no bounded sequence of
integral classes defining movable birational systems, even
after passage to an infinite subsequence.
Take unit ample classes \(H_i\to A\) with \(A^2\ne0\).
Then
\[
 A^3=0,\quad A^2H_i>0,\quad AH_i^2>0,\quad
 q_{H_i}|_{\ker q_A}<0
\]
on a tail. After extraction there is an open cone \(\mathcal C\)
such that every compact subset of it eventually consists of big
classes of volumes tending uniformly to infinity. For each \(x\)
with \(A^2x>0\), some \(x+tA\), \(t\ge0\), lies in \(\mathcal C\).
Consequently there is a common integral big class. Any fixed
covector nonnegative on the effective cones on the tail and
vanishing at \(A\) is a nonnegative multiple of \(A^2\).
\end{theorem}

\subsection{Local geometric formulas}
On the big cone \(v_i\) is continuously differentiable and
\(v_i^{1/3}\) is concave \cite{BFJ}. For any pseudo-effective
real class we use the divisorial Zariski decomposition
\[
                    D=P_\sigma(D)+N_\sigma(D)=P+N
\]
of \cite{Boucksom,Nakayama}. Here \(P\) lies in the closed movable
cone \(\overline{\mathrm{Mov}}(X_i)\), the closure of the cone
generated by integral movable systems, and \(N\) is a finite
effective real divisor. The asymptotic orders are subadditive
and vanish on the closed movable cone. Hence \(N\le N'\)
coefficientwise whenever \(D=P'+N'\) with \(P'\) closed movable
and \(N'\) effective.

For big \(D\) and \(0\le Z\le N\), \cite[Theorem~A]{FKL} gives
\(v_i(D-Z)=v_i(D)\). In particular \(P\) is big. Differentiating
\(v_i(P+x)\le v_i(D+x)\) at equality for \(x=0\) yields
\(dv_i|_P=dv_i|_D\).

On the big movable cone let \(Q_i(P)\) be the polar at \(P\)
on a marked model on which \(P\) is nef.
We use the locally finite decomposition into marked nef chambers
inside the big cone \cite[Lemma 1.5 and Theorems 1.9, 2.3 and 2.6]{Kaw},
smoothness under threefold flops \cite{Kol}, and
Wilson's numerical flop formula \cite[Proposition 2.1]{WF}.
An interior facet is flopping, as its contraction is birational
and a divisorial contraction places the facet on the boundary of
the movable cone. The change of cubic across such a facet is a
sum of \(-\beta^3\). We distinguish the following wall convention
from the actual curve list in \eqref{eq:ac-W}. In the volume
argument take \(\beta\) primitive integral
and positive on the departing chamber. Each simple curve in the local deformation of class
\(n\beta\) is counted \(n^3\) times, so that the total positive
integer multiplicity is uniquely determined by the cubic jump.
The lattice is unchanged under the strict transform in a flop
between smooth models. Thus \(Q_i\) is continuous
and piecewise linear. At a boundary point connect nearby interior
points by a general short segment. By local finiteness only
chambers whose closures contain the boundary point need be used,
and their polars agree there. More explicitly, a wall jump
in the polar evaluated at \(P\) is
\(-\beta(P)\beta^{\otimes2}\), zero on the wall. Here and
below a big movable class means a point of the closed movable
cone lying in the open big cone. It is covered by the cited
chamber theorem since every big real class belongs to the
real effective cone.

Suppress indices. For a general segment from an ample \(H\) to
a big movable \(P\), the crossed walls have \(\beta(H)>0\) and
\(a=-\beta(P)>0\) by linearity. For arbitrary endpoints, approximate
by general segments with initial point in the original ample cone
and final point in the movable interior. Local finiteness gives a
fixed ordered list after extraction, since a transverse line crosses
each hyperplane at most once. Discard terms with \(\beta(P)=0\)
in the limit, which contribute nothing to the polar at \(P\).
The remaining terms have \(\beta(H)\ge0\) and \(a>0\). Write \(f=v(P)\) and
\(g=dv_P/3\). Hodge index on the nef model and the change
of cubic give
\begin{align}
  q_P\le Q(P)=q_P+\sum a\beta^{\otimes2}
             &\le g^{\otimes2}/f,\qquad
  g=Q(P)P=P^2-\sum a^2\beta ,\label{eq:av-flop}\\
  f=P^3+\sum a^3,\qquad
  0<\sqrt{fH^2P}&\le g(H)\le HP^2 .\label{eq:av-ht}
\end{align}
Indeed \(Q(P)(H,H)\ge H^2P>0\), as a nonzero
pseudo-effective class has positive degree against an ample
square. The sign of \(g(H)\) follows by monotonicity, and the
derivative on the nef boundary follows by continuity from
ample classes. These facts apply also to real big movable
classes by approximation. More precisely, the graded spaces
of sections agree on the two models in all divisible degrees
for rational arguments, so their volumes agree everywhere
by continuity. Differentiability on the open big cone gives
the identity of gradients under this identification.
On a fixed model the degree against an ample square controls
the norm on the pseudo-effective cone. Indeed, test against
\(H(H\pm\epsilon e)\) for unit \(e\) and fixed sufficiently small
\(\epsilon>0\), and use nondegeneracy of \(q_H\).

\begin{lemma}\label{lem:vr-taylor}
At every big \(D=P+N\) as above, put \(f=v(D)\) and
\(g=dv_D/3\). The following lower Taylor estimate holds
for a fixed direction \(X\) and a fixed model.
\begin{equation}\label{eq:av-taylor}
 v(D+tX)\ge f+3t g(X)+3t^2 Q(P)(X,X)+O(|t|^3).
\end{equation}
\end{lemma}
\begin{proof}
By monotonicity it suffices to treat \(P\). Write
\(P+tX=M_t+N_t\) for the divisorial Zariski decomposition.
Choose \(\delta>0\) with \(P\pm\delta X\) big. Convexity of
the asymptotic orders and \(N_\sigma(P)=0\) give
\[
 0\le N_t\le (|t|/\delta)N_\sigma(P\pm\delta X)
 \qquad(0<\pm t<\delta).
\]
Thus \(N_t=O(|t|)\) on a fixed finite support and \(M_t\to P\).
By local finiteness, for small \(t\) we can choose from finitely
many marked models a model \(Y\) on which both \(M_t\) and \(P\)
are nef. Indeed we need only the closed chambers containing \(P\).

Volume is constant on \([M_t,M_t+N_t]\). Differentiating at
\(M_t\) on \(Y\) gives \((M_t^2N_t)_Y=0\), whence
\((M_tN_t^2)_Y\le0\) by Hodge index for the big nef class \(M_t\).
Consequently
\[
 (P+tX)^3_Y=v(P+tX)+3(M_tN_t^2)_Y+(N_t^3)_Y
             \le v(P+tX)+O(|t|^3).
\]
The error is uniform over this finite list of models. Expanding
the left side gives the assertion since \(P_Y^3=f\),
\((P^2)_Y=g\) and \(q_{P,Y}=Q(P)\).
\end{proof}

\begin{lemma}\label{lem:sgbig}
Let \(H\) be ample, \(H^2D>0\), and \(D^2P\ge0\) for all
closed movable \(P\). Then \(D\) is pseudo-effective and
\(\vol(H+sD)\ge H^3+3sH^2D\) for \(s\ge0\).
If \(D^2P>0\) for every nonzero such \(P\), then \(D\) is big.
If the strict conditions hold on a common neighbourhood of \(D\)
on a sequence of models with ample classes \(H_i\), a single
integral class gives birational systems on all those models.
\end{lemma}
\begin{proof}
On the big interval of \(H+sD\) containing \(s=0\), put
\(f(s)=\vol(H+sD)\). The quadratic coefficient in the lower
estimate of Lemma~\ref{lem:vr-taylor} is at least \(3P_sD^2\ge0\)
by \eqref{eq:av-flop}, where \(P_s=P_\sigma(H+sD)\).
For \(\epsilon>0\), \(f(s)+\epsilon s^2\) cannot have a
positive interior maximum above a chord, by the strict quadratic
lower bound at a point of tangency. Letting \(\epsilon\downarrow0\)
gives convexity. The tangent at zero gives the stated bound and
excludes a finite right endpoint. Dividing \(H+sD\) by \(s\)
and taking the limit gives pseudo-effectivity.

Strict signs persist near \(D\) by compactness of the unit slice
of the closed movable cone. Thus a neighbourhood is pseudo-effective
and \(D\) is big. In a common neighbourhood choose a rational
point, clear denominators and apply \cite[Corollary~1.4]{Birkar}.
\end{proof}

\section{Uniform estimates and the volume maximum}
\label{sec:ac-maximum}
\subsection{The limiting polar and the integral lattice}
Put \(R=\ker q_A\). If \(A^3>0\) then \(A^2H_i>0\)
eventually. Otherwise \(A^3=0,\ A^2\ne0\).
Take \(B\) with \(A^2 B=1\) and write \(s=A^2H,\ k=AH^2\).
The polar \(q_A\) has positive index one by taking limits
and by the nonsingularity of its restriction to \(\langle A,B\rangle\),
and projection to \(\langle A,B\rangle\) gives
\(k\le 2s\,AHB-s^2 AB^2=(2+o(1))s\).
Projection for \(q_H\) to the same plane gives
\[
 0<H^3\le
 \frac{2(AHB)k(H^2B)-(HB^2)k^2-s(H^2B)^2}
      {(AHB)^2-s(HB^2)}
 =(2+o(1))k-(1+o(1))s .
\]
The coefficient of \(k\) is positive on a tail. Substitution
of the upper bound on \(k\) gives
\(0<H^3\le(3+o(1))s\). Hence \(s>0\) and the same display
before substitution gives \(k\ge(1/2+o(1))s>0\). Since \(HAR=0\), either case
gives \(q_H|_R<0\) on a tail.

We use the following consequence of the discreteness of the
original lattice. If \(P_i/t_i\to w\), \(t_i>0\),
\(\|g_i\|/t_i^2\to0\), and
\(\sum_\nu(a_\nu/t_i)\|\beta_\nu\|^2\le C\), then
\begin{equation}\label{eq:av-cone}
                        H_i w^2\ge0\quad\text{eventually}.
\end{equation}
Indeed the tail in the gradient formula divided by \(t_i^2\)
at \(\|\beta\|>N\) is bounded in absolute norm sum by
\[
 \sup_{\|\beta_\nu\|>N}\frac{a_\nu/t_i}{\|\beta_\nu\|}
       \sum_\nu(a_\nu/t_i)\|\beta_\nu\|^2\le C^2/N^3 .
\]
Group equal covectors and take diagonal limits. Thus
\(w^2=\sum b_\beta\beta\) absolutely, \(b_\beta\ge0\).
Every positive coefficient belongs to a covector nonnegative
on \(H_i\) eventually along the extraction. Choose a finite
basis from that support. The tail beyond a sufficiently
large finite set containing the basis has coordinates in
this basis smaller in absolute value than the retained
positive basis coefficients. Absorb the tail, obtaining
an exact finite nonnegative combination. Empty support
poses no problem. The same proof applied to any subsequence
of strict violations proves \eqref{eq:av-cone}.
This last argument uses only integrality, the gradient formula
and the indicated estimates. In particular the signs in
\eqref{eq:av-cone} hold for arbitrary choices of the ample \(H_i\).

\subsection{A mixed bound and collapse of movable volumes}

\begin{lemma}\label{thm:coeffquant}
Let \(B_i\) be bounded with \(H_i^2B_i,H_iB_i^2\gg1\).
If \(P_i\) is big movable, \(v_i(P_i)\ge\epsilon>0\),
and both \(H_i^2P_i\) and \(H_iB_iP_i\) stay bounded, then
\(P_i\) and \(dv_i|_{P_i}\) stay bounded.
\end{lemma}
\begin{proof}
Suppress indices and put \(s=H^2P,\ u=HBP,\ b=H^2B,\ d=HB^2\).
Both \(B,P\) lie in the positive component of \(q_H\)
containing \(H\), by \eqref{eq:av-ht} and the hypotheses.
For every unit \(x\), projection off \(B\) gives
\[
 |HPx|\le (u/d)|HBx|+
 \sqrt{u^2/d-HP^2}\,\sqrt{(HBx)^2/d-Hx^2}.
\]
This bounds \(\|HP\|\) uniformly since \(HP^2>0\), \(d\gg1\)
and \(H,B,u\) are bounded. The negative eigenvalues of \(q_H\) may tend to zero.
If \(A^3>0\), \(HP^2\le s^2/H^3\le Cs\).
Otherwise projection to \(\langle H,B\rangle\) gives
\[
      HP^2\le \frac{2bsu-ds^2-H^3u^2}{b^2-H^3d}\le Cs,
       \qquad b=H^2B,\quad d=HB^2 .
\]
Combining \(\sqrt{\epsilon s}\le g(H)\le HP^2\le Cs\)
with \(s>0\) gives \(s\ge\epsilon/C^2\) and \(g(H)=O(1)\).
With \(t=\|P\|,\ G=\|g\|\) and \(g(e)=G,\ \|e\|=1\),
test \eqref{eq:av-flop} on \(H-g(H)e/G\). This vector lies
in \(\ker g\), so its \(q_P\)-square is nonpositive.
The mixed term is \(O(1/G)\) by the bound for \(\|HP\|\),
and the last term is \(O(t/G^2)\). Hence
\(0\ge s-C/G-Ct/G^2\), giving \(G^2=O(1+t)\).
Taking traces gives \(\sum a_\nu\|\beta_\nu\|^2=O(1+t)\).
If \(t_i\to\infty\) then a unit limit \(w\) of \(P_i/t_i\)
belongs to \(R\) by boundedness of \(H_iP_i\), contradicting
\eqref{eq:av-cone}, since \(q_{H_i}\) is strictly negative on
\(R\) on a tail. This proves the result.
\end{proof}

\begin{proposition}\label{prop:vr-collapse}
Under the hypotheses of Theorem~\ref{thm:av-tangent},
\[
          \sup_{\|P\|=1,\ P\ {\rm big\ movable}} H_i^2P\longrightarrow0 .
\]
\end{proposition}
\begin{proof}
Otherwise take unit big movable \(p_i\) with \(H_i^2p_i\gg1\),
and use \(B_i=p_i+H_i\). Then \(H_i B_i^2,H_i^2B_i\gg1\)
by \eqref{eq:av-ht}, and \(H_i B_i E\ge0\) for every
prime \(E\) by proper intersection. Consider any bounded
\(D=P+N\) with \(P\) big movable, \(N\) pseudo-effective,
\(f=v(P)\ge\epsilon>0\), without requiring equality of
volumes.
Then \(0<H^2P\le H^2D\) and \(0<HBP\le HBD\), since
\(H^2N,HBN\ge0\) by approximation. Lemma~\ref{thm:coeffquant}
bounds \(P\) and \(dv_P\) uniformly. For the divisorial
Zariski decomposition this also bounds \(dv_D\).

Now \(D_i=p_i+bH_i\) is big movable, with volume at least
its cube, uniformly positive for fixed large \(b\) by
\(H_i^2p_i\gg1\) and \(H_ip_i^2>0\).
Take an accumulation point. The gradient bounds just proved,
applied to the divisorial Zariski decompositions above a small
positive volume threshold on a bounded neighborhood, give a
common ball of big classes by integration up to a first drop
to the threshold. Explicitly, if \(v_i(D_i)\ge 2\delta\)
and \(\|dv_i\|\le C\) where \(v_i\ge\delta\) in the unit
ball about \(D_i\), the ball of radius
\(\min(1/2,\delta/(2C+2))\) about \(D_i\) has volume function
at least \(\delta\). A smaller fixed ball around the limit
works on the tail. Choose a common integral big class by scaling
a rational point. A fixed multiple defines birational systems
\cite[Corollary 1.4]{Birkar}. Their integral movable parts
still define birational systems and have volume at least
one on their smooth nef models. The difference from the fixed
multiple is effective. Thus the
same bound on \(P\) applies, contradicting the hypothesis.
\end{proof}

\subsection{Comparison of the two volume maxima}

In particular \(H_i^3\to0\) by taking \(p_i=H_i\), so \(A^3=0\).
Let \(m_i,M_i\) be the maxima of volume on the unit sphere
restricted to the closed movable cone and on the whole unit
sphere respectively. For any unit big movable \(P\) repeat
the plane estimate with fixed \(B\) satisfying \(A^2B,AB^2>0\).
Here \(u=H_iBP\) stays bounded by the unit normalization,
and \(B\) can be chosen by adding a large positive multiple
of \(A\) to any vector of positive \(A^2\)-degree.
In detail, the plane estimate gives \(H_iP^2\le C H_i^2P\)
without using a lower bound on \(f\). By \eqref{eq:av-ht},
\(fH_i^2P\le(H_iP^2)^2\), hence \(f\le C^2 H_i^2P\).
Proposition~\ref{prop:vr-collapse} gives \(m_i\to0\).
Uniformly on big classes \(D=P+N\) with asymptotic parts,
\begin{equation}\label{eq:av-trace}
                       \|P\|\le C\|g\|^2/f .
\end{equation}
Otherwise normalize to \(\|P_i\|=1\), \(P_i\to w\),
\(\|g_i\|^2/f_i\to0\). Since \(f_i\le m_i\to0\), we have \(g_i\to0\), \(q_w\le0\)
and \(A^2w=0\), so \(Aw=0\) by semidefiniteness of \(q_w\). The trace of
\eqref{eq:av-flop} gives \(\sum a_\nu\|\beta_\nu\|^2=O(1)\),
again contradicting \eqref{eq:av-cone}.
At a maximizing unit vector \(y_i\) for \(M_i\), \(g=M_i y_i^\flat\)
by differentiability and homogeneity, where \(\flat\) denotes
Euclidean duality. Thus \((M_i/m_i)^{1/3}\le\|P_i\|\le CM_i\).
Hence \(1\le C^3 M_i^2 m_i\), so \(M_i\to\infty\).

\section{Changing chambers on a segment}
\label{sec:ac-chambers}

The comparison needed in Section~\ref{sec:ac-propagate} concerns
the square of a \emph{difference} calculated on the original
model. The sign in the conclusion is required at the varying
ample classes \(H_i\), even when the limiting intersection with
\(A\) is zero.

\begin{proposition}\label{prop:ac-crossing}
Let \(z_{i,0},z_{i,1}\) be big movable classes converging to
\(z_0^*,z_1^*\), respectively. Assume that \(Q_i(z_{i,j})\)
are bounded in operator norm and that
\[
       Q_i(z_{i,j})z_{i,k}\longrightarrow 0
                   \quad\text{in }V^*,\qquad j,k\in\{0,1\}.
\]
Then
\begin{equation}\label{eq:av-cross}
         H_i(z_1^*-z_0^*)^2\ge0\qquad\text{for all large }i .
\end{equation}
\end{proposition}

We first establish an estimate on the wall contributions
which requires only boundedness of the endpoints and their
polars. We suppress \(i\) in the calculation. For a big movable
class \(z\), put
\[
       \mathcal S(z)=Q(z)-q_z .
\]
This is a continuous, positively homogeneous, piecewise linear
function with values in the positive semidefinite forms by
\eqref{eq:av-flop}. It is convex in the order of symmetric
forms. In fact, along a general oriented segment with tangent
\(e\), orient an integral primitive wall normal \(\gamma\)
to be positive in the departing chamber. At a transverse
crossing \(\gamma(e)<0\), and the jump of the derivative
of \(\mathcal S\) is
\[
       -m\gamma(e)\gamma^{\otimes2}
          =m|\gamma(e)|\gamma^{\otimes2},
\]
where \(m\) is the positive integral coefficient of the cubic
jump. Reversing the crossing replaces \(\gamma\) by
\(-\gamma\) and leaves \(m\) unchanged. Convexity follows by
testing on each vector and then by continuity on arbitrary
segments. In particular, since \(\mathcal S(H)=0\),
\[
       0\le \mathcal S(z+uH)\le\mathcal S(z),\qquad u\ge0 ,
\]
by subadditivity.

\subsection{The two families of lines}
Set \(d=z_1-z_0,\ z(t)=z_0+td\) and consider
\[
               x(t,u)=z(t)+uH,\qquad
                  0\le t\le 1,\quad u\ge0 .
\]
Positive rescaling places this strip in the compact triangle
with vertices \(H,z_0,z_1\). The triangle is contained in the
open big cone. A small compact convex neighbourhood there
meets only finitely many chambers and faces by the local
finiteness and local polyhedrality in Section~\ref{sec:av-volume}.
Indeed its positive hull is a closed cone lying, away from
the origin, in the big cone. The list may depend on the model. We first choose this
neighbourhood and then perform all perturbations inside it,
so that the same finite list applies for that index.

We may move \(z_0,z_1\) separately into the interior of the
movable cone, keeping \(H\) fixed. By continuity the changes
in the two classes and in their polars can all be taken
smaller than \(1/i\). Impose the following open dense conditions
for the finite list just described. Choose \(d\) transverse to
every wall hyperplane. For every linear span \(L\) of a face
of codimension at least two, or intersection of two distinct
wall hyperplanes, work in \(V/L\). If \(H\notin L\), choose the
images of \(d,H\) linearly independent, so that \(x(t,u)\in L\)
has at most one solution. If \(H\in L\), choose the images of
\(z_0,z_1\) linearly independent, so that there is no solution.
These conditions refer only to nonzero minors in spaces of
dimension at least two. They also apply in low ranks, with
empty lists allowed. A wall hyperplane containing \(H\)
can meet the radial path \(u\mapsto x(t,u)\) for at most one
value of \(t\), since its normal is nonzero on \(d\).
Thus, outside a finite set of parameters in each family,
all crossings are transverse and take place in the relative
interiors of facets. The segment \(u=0\) can also be chosen
to avoid all faces of codimension at least two by choosing
the images of \(z_0,z_1\) independent modulo every such \(L\).

For a general \(t\) trace the radial path from \(u=+\infty\)
to \(u=0\). It starts in the original chamber since
\(x(t,u)/u\to H\). Each crossing is oriented by a primitive
covector \(\beta\) satisfying \(\beta(H)>0\), and occurs at
\[
             u_\beta(t)=-\frac{\beta(z(t))}{\beta(H)}>0 .
\]
Denote by \(n_\beta(t)\) the sum of the cubic multiplicities
of these crossings with this orientation, taking it to be
zero at exceptional \(t\). Then for almost every \(t\)
\[
 \mathcal S(z(t))=
   \sum_{\beta} n_\beta(t)(-\beta(z(t)))\,\beta^{\otimes2}.
\]
A crossing contributes only on the part of its line that
lies in the actual facet. The sum is piecewise given by
finitely many such pieces for each \(i\).

\subsection{An integral bound independent of the number of chambers}
Write \(I=[1/3,2/3]\). For every dyadic \(N\ge1\) we claim
\begin{equation}\label{eq:av-shell}
 \int_I \sum_{N\le\|\beta\|<2N}
     n_\beta(t)|\beta(d)|^2\|\beta\|\,dt
     \le \frac{C(1+\log N)}{N^3},
\end{equation}
with \(C\) independent of \(i,N\). All traces are calculated
in the fixed Euclidean metric. By convexity, subadditivity
and the bounds at the two endpoints,
\[
  0\le \phi_u(t):=\operatorname{tr}\mathcal S(x(t,u))
       \le \operatorname{tr}\mathcal S(z(t))\le C_0 .
\]
For fixed general \(u\) the function \(\phi_u\) is convex.
Its left derivative at \(1/3\) is at least \(-3C_0\) by the
secant from \(0\), and its right derivative at \(2/3\) is
at most \(3C_0\) by the secant to \(1\). Hence the sum of
the slope jumps on \(I\) is at most \(6C_0\). A crossing
of multiplicity \(m\) contributes exactly
\(m|\beta(d)|\|\beta\|^2\), regardless of the sign of
\(\beta(d)\) in the radial orientation. In particular a
horizontal crossing whose wall hyperplane contains \(H\)
contributes a nonnegative jump here. Such a wall is absent
from the radial sum for almost every \(t\), which can only
decrease the sum being bounded.

In a fixed shell split the radial contributions according to
\(b\le\beta(H)<2b\), \(b\) ranging over all integral powers
of two. At every contributing point the radial trace formula
and \(m\ge1\) give
\[
       u_\beta(t)\, bN^2\le
       m(-\beta(z(t)))\|\beta\|^2\le C_0 .
\]
On each crossing piece use \(u=u_\beta(t)\) as variable.
The change of variables transforms the integrand to
\[
 m|\beta(d)|^2\|\beta\|\ |dt|
    = \frac{\beta(H)}{\|\beta\|}
        \,m|\beta(d)|\|\beta\|^2\,|du| .
\]
The factor \(m|\beta(d)|\|\beta\|^2\) is the contribution
to a horizontal slope jump, with the same \(m\) because
both lines cross the same facet. The parametrization is
one-to-one on each crossing piece because \(\beta(d)\ne0\).
Different pieces giving the same jump at a common point
would meet a lower-dimensional face, already excluded for
almost every height. For almost every \(u\)
the pieces counted at that height thus contribute a subset
of the horizontal jumps, each counted once. Integrating
the horizontal bound shows that this entire group contributes
at most
\[
       \frac{2b}{N}\int_0^{C_0/(bN^2)}6C_0\,du
                       =\frac{12 C_0^2}{N^3}.
\]

The proof does not require a lower bound for positive \(\beta(H)\).
To count the nonempty groups, order the finite set of integral
covectors of norm \(<2N\) and positive \(H\)-value by increasing
value, with ties resolved arbitrarily. Mark a covector whenever
it increases the span of its predecessors. There are at most
\(r=\dim V\) marks. If \(\eta_1,\ldots,\eta_k\) are the first
\(k\) marked covectors, every covector in the block beginning
at the \(k\)-th mark and ending immediately before the next
mark or at the end of the list is a linear combination of
these \(k\) with coefficients of absolute value at most
\(C_rN^k\). This follows by selecting a nonzero integral
\(k\times k\) minor and using Cramer's rule. The \(H\)-values
in this block lie between \(\eta_k(H)\) and
\(kC_r N^k\eta_k(H)\). Each block therefore meets at most
\(O_r(1+\log N)\) dyadic intervals. This proves
\eqref{eq:av-shell}.

\begin{proof}[Proof of Proposition~\ref{prop:ac-crossing}]
Use the perturbations above, which preserve every hypothesis
and both limiting vectors. The form
\[
        L_t=(1-t)Q(z_0)+tQ(z_1)-Q(z(t))
\]
is positive semidefinite and uniformly bounded since
\(Q(z(t))\ge q_{z(t)}\). On a nef model of \(z(t)\), the
two \(z_j\) remain movable, as strict transform identifies
the movable cones. Consequently \(Q(z(t))(z_j,z_j)\ge0\).
Indeed two general members of a movable linear system have
proper intersection, and one passes to the closed movable
cone by approximation, using sums of movable systems.
It follows that
\[
     0\le L_t(z_j,z_j)\le
     (1-t)Q(z_0)(z_j,z_j)+tQ(z_1)(z_j,z_j)=o(1)
\]
uniformly in \(t\). The inequality
\(\|L_tz_j\|^2\le\|L_t\|L_t(z_j,z_j)\) now gives
\(Q(z(t))z_j=o(1)\), hence \(Q(z(t))d=o(1)\), uniformly.

On each open chamber interval, \(Q(z(t))d\) has derivative
equal to the square of \(d\) for that chamber's cubic.
Transport that cubic along the radial path just considered.
With \(d^2\) taken on the original model, the derivative is
\[
                 d^2-\sum_\beta n_\beta(t)\beta(d)^2\beta
\]
for almost every \(t\). Continuity across the finitely many
break points permits integration on \(I\) without any boundary
terms there. Thus, reinstating \(i\), we obtain
\[
 |I|d_i^2-\sum_\beta a_{i,\beta}\beta=o(1),\qquad
 a_{i,\beta}=\int_I n_{i,\beta}(t)\beta(d_i)^2\,dt\ge0.
\]

Suppose the desired sign fails on an infinite subsequence.
Restrict to it and take further diagonal limits of the
coefficients, indexed by the fixed dual lattice and extended
by zero. This is possible since \eqref{eq:av-shell} bounds
every coefficient. Moreover
\[
 \sup_i\sum_{\|\beta\|\ge2^l}a_{i,\beta}\|\beta\|
        \le C'\sum_{k\ge l}(1+k)2^{-3k}\longrightarrow0 .
\]
It follows that \(|I|(z_1^*-z_0^*)^2\) is the absolutely
convergent sum of the limiting nonnegative multiples of
\(\beta\). Every \(\beta\) with positive limiting coefficient
has \(\beta(H_i)>0\) eventually on this subsequence. As in
\eqref{eq:av-cone}, retain a finite basis of the span from
this support and absorb the tail in its strictly positive
basis coefficients. This gives an exact finite nonnegative
combination, including the zero sum if the support is empty.
Its value on \(H_i\) is eventually nonnegative, contradicting
the choice of subsequence.
\end{proof}

\section{Propagation of the normalized volume}
\label{sec:ac-propagate}
Put \(U_i=v_i/M_i\). Thus \(0\le U_i(D)\le\|D\|^3\) on \(V\).
On the big cone write \(G_i=dU_i\) and \(k_i=G_i/3\). Our aim is
to pass from a positive lower bound for \(U_i\) at one sequence
of points to such bounds on compact subsets of an open cone.
The cone will depend on the limiting movable parts. We first
prove their uniqueness up to scale, then establish the
differential estimates needed to move the base point.

\subsection{Comparison of movable parts}
Consider a bounded sequence of big classes \(D_i\) for which
\begin{equation}\label{eq:six-bounds}
          U_i(D_i)\ge\eta>0,\qquad \|G_i(D_i)\|\le K .
\end{equation}
Write \(D_i=P_i+N_i\) for their divisorial Zariski decompositions. Set
\[
   p_i=\frac{P_i}{M_i},\qquad L_i=\frac{Q_i(P_i)}{M_i},
   \qquad u_i=U_i(D_i),\qquad k_i^D=k_i(D_i).
\]
By homogeneity, \eqref{eq:av-trace} and \eqref{eq:av-flop} give
\begin{equation}\label{eq:six-normal}
 \|p_i\|\le C\,\frac{\|k_i^D\|^2}{u_i},\qquad
 q_{p_i}\le L_i\le\frac{(k_i^D)^{\otimes2}}{u_i},\qquad
 L_i p_i=\frac{k_i^D}{M_i}.
\end{equation}
In particular all four sequences are bounded. Passing to a
subsequence, write their limits as \(p,L,u,k\), respectively.
Then \(u>0\) and
\begin{equation}\label{eq:six-limit}
       q_p\le L\le k^{\otimes2}/u,\qquad Lp=0 .
\end{equation}

\begin{lemma}\label{lem:six-rays}
If \(p\ne0\), then \(p=\alpha A+v\) with \(\alpha>0,\ v\in R\),
and \(k(A)>0\). Any two nonzero limits obtained on
the same subsequence have the same \(p/\alpha\).
\end{lemma}
\begin{proof}
The inequalities \(0<H_i^2P_i\le H_i^2D_i=O(1)\) and
\(H_iP_i^2>0\) imply \(A^2p=0\) and \(Ap^2\ge0\).
In the Lorentzian quotient by \(R=\ker q_A\), the orthogonal
complement of the null vector \(A\) is nonpositive with
radical \(\R A\). Hence \(p=\alpha A+v\), \(v\in R\).
Choose \(B\) with \(A^2B,AB^2>0\). Both \(P_i\) and \(B\)
lie in the positive component of \(q_{H_i}\) containing \(H_i\)
for large \(i\), so \(H_iP_iB>0\). Dividing by \(M_i\)
gives \(\alpha A^2B\ge0\). To rule out \(\alpha=0\), observe
that the trace of \(L_i-q_{p_i}\) is bounded. Thus in
\eqref{eq:av-cone} one can use \(t_i=M_i\), since also
\(g_i/M_i^2=k_i^D/M_i\to0\), where \(g_i=dv_i|_{P_i}/3\).
This gives \(H_ip^2\ge0\) eventually, impossible for nonzero
\(p\in R\).

By monotonicity \(k_i^D(H_i)\ge0\), so \(k(A)\ge0\).
If equality held, the positive semidefinite form
\(k^{\otimes2}/u-q_p\) would vanish at \((A,A)\) and hence
kill \(A\), whereas \(pA=\alpha A^2\ne0\).

For the uniqueness assertion use subscripts \(j=0,1\) for
the two choices and put \(z_{i,j}=P_{i,j}/(M_i\alpha_j)\).
Both \(z_{i,j}\) and \(Q_i(z_{i,j})=L_{i,j}/\alpha_j\)
are bounded. For \(j,l\in\{0,1\}\) the differential of volume
is nonnegative on the pseudo-effective cone, so
\[
 0\le k_{i,j}^D(P_{i,l})\le k_{i,j}^D(D_{i,l})=O(1).
\]
Thus \(k_{i,j}^D(z_{i,l})\to0\). On the nef model of \(z_{i,j}\)
the transform of \(z_{i,l}\) is movable, giving
\(Q_i(z_{i,j})(z_{i,l},z_{i,l})\ge0\) by proper intersection
and approximation. Consequently the bounded positive
semidefinite form
\[
  \frac{(k_{i,j}^D)^{\otimes2}}{\alpha_j u_{i,j}}-Q_i(z_{i,j})
\]
has value \(o(1)\) on \((z_{i,l},z_{i,l})\). By
Cauchy--Schwarz it sends \(z_{i,l}\) to a covector of norm
\(o(1)\). The first term has the same property, proving
\(Q_i(z_{i,j})z_{i,l}\to0\).
Now \(p_1/\alpha_1-p_0/\alpha_0\in R\), so
\eqref{eq:av-cross} and strict negativity of \(q_{H_i}|_R\)
give the assertion.
\end{proof}

\subsection{The cone of directions}
Extract once more, choosing points \(D_i^0\) as follows.
In both cases they satisfy \eqref{eq:six-bounds} for some
fixed \(\eta,K\).

\smallskip
\noindent\emph{Alternative A.} Suppose no bounded sequence satisfying
\eqref{eq:six-bounds} for any fixed positive thresholds has a
nonzero limit \(p\), even on a subsequence. Take \(D_i^0=y_i\)
at the unit maximum, with \(y_i\to y\). Then \(U_i(y_i)=1\),
\(G_i(y_i)=3y_i^\flat\). Put
\(\mathcal C=\{B:y^\flat(B)>0\}\).
In this case \(p=0\) and \(L\ge0\) for every limit as above.

\smallskip
\noindent\emph{Alternative B.} Otherwise choose \(D_i^0\) realizing
a nonzero limit \(p_0=\alpha_0 w\), with the other limits in
\eqref{eq:six-limit} denoted by \(L_0,u_0,k_0\). By
Lemma~\ref{lem:six-rays}, every limit on a further subsequence
has \(p=\alpha w\), \(\alpha\ge0\), for any fixed thresholds.
Here \(Aw=A^2\) and \(wA^2=0\). Set
\[
 Q_*=q_w,\qquad\mathcal C=\{B:Q_*(B,B)>0,\ A^2B>0\}.
\]
For every limit, \eqref{eq:six-limit} gives
\begin{equation}\label{eq:six-Q}
               \alpha Q_*\le L\le k^{\otimes2}/u .
\end{equation}
At the chosen limit \(\alpha_0>0\), so \(Q_*\) has positive
index at most one. Since \(Q_* A=A^2\ne0\) and
\(Q_*(A,A)=0\), it has positive index one. The indicated
component is nonempty by adding a large multiple of \(A\)
to any vector of positive \(A^2\)-degree.

In either case, for each nonempty compact set
\(\mathcal V\subset\mathcal C\) there is \(\gamma>0\)
such that, on a tail,
\begin{equation}\label{eq:six-positive}
       G_i(D_i^0)[B]\ge \gamma\qquad (B\in\mathcal V).
\end{equation}
This follows directly in Alternative A. In Alternative B,
\(k_0(B)^2\ge u_0\alpha_0Q_*(B,B)>0\). The ray
\(B+tA\), \(t\ge0\), remains in \(\mathcal C\), and
\(k_0(A)>0\), forcing \(k_0(B)>0\). Compactness and
convergence of the initial covectors give uniformity.

\subsection{Uniform estimates on the gradient}
Fix \(\mathcal V\) as in \eqref{eq:six-positive}, a radius
\(b>0\), and a volume threshold \(\eta>0\). For each fixed
\(K>0\) consider the open set
\[
  \Omega_i(K)=\{D:\|D\|< b,\ U_i(D)>\eta,\ \|G_i(D)\|<K\}.
\]
All its points are big. Where \(D\) is allowed to vary,
write \(p_i(D), L_i(D)\) for the normalized objects of
\eqref{eq:six-normal} for this decomposition.
For every fixed \(K\) there are \(e_i(K)\ge0\) tending to
zero with
\begin{equation}\label{eq:six-lower}
 L_i(D)(B,B)\ge-e_i(K)
 \qquad(D\in\Omega_i(K),\ B\in\mathcal V).
\end{equation}
Otherwise simultaneous limits of violating points, their
normalized data and velocities would contradict \(L\ge0\)
in Alternative A or \eqref{eq:six-Q} in Alternative B. Compactness follows
from \eqref{eq:six-normal}. In Alternative B we keep the reference
sequence on all further subsequences.

\begin{lemma}\label{lem:six-gradient}
There is a constant \(C_2\) independent of \(K\) and there
are nonnegative numbers \(\delta_i(K)\to0\) for each fixed
\(K\) with the following property. Let \(B\in\mathcal V\)
and suppose \(D(s)=D+sB\) lies in \(\Omega_i(K)\) for
\(s_1\le s\le s_2\). Write \(G(s)=G_i(D(s))\) and
\(\phi(s)=G(s)[B]\). Then
\begin{align}
 \phi(s_2)&\ge\phi(s_1)-6e_i(K)(s_2-s_1),
       \label{eq:six-phi}\\
 \|G(s_2)-G(s_1)\|
 &\le\int_{s_1}^{s_2}
       \big(C_2|\phi(s)|\,\|G(s)\|+\delta_i(K)\big)\,ds .
       \label{eq:six-grad}
\end{align}
\end{lemma}
\begin{proof}
Fix \(i,K\). At a point \(D\in\Omega_i(K)\) abbreviate
\(U=U_i(D)\) and \(G=G_i(D)\).
For any \(X\), \eqref{eq:av-taylor} and the supporting
tangent plane to \(U_i^{1/3}\) give
\[
\begin{split}
 3L_i(D)(X,X)t^2-O(|t|^3)
 &\le U_i(D+tX)-U-tG[X]\\
 &\le \frac{G[X]^2}{3U}t^2+O(|t|^3).
\end{split}
\]
The upper inequality follows by cubing the positive tangent
value for small \(t\). The error constants can depend on
\(i,D,X\). Only the quadratic coefficients need bounds
uniform in \(D\) and unit \(X\) for this fixed \(i,K\).
These follow from \eqref{eq:six-normal}.

Here are the regularity details. On a ball in \(\Omega_i(K)\)
choose \(a\) strictly larger than a bound for the absolute
values of those quadratic coefficients. The functions
\(a\|D\|^2\pm U_i(D)\) are convex there. Otherwise one of
their restrictions to a unit-speed chord, minus its affine
interpolant, has a positive interior maximum. At the maximum
the derivative vanishes and the strict lower quadratic
expansion is impossible. Thus the distributional Hessian
\(J_i=D^2U_i\) is between \(-2aI\) and \(2aI\), with \(I\)
the Euclidean form. Convolution on smaller balls gives the
same bounds on the smooth Hessians. Since \(G_i\) is
continuous, their gradients converge locally uniformly to
\(G_i\). Hence \(G_i\) is locally Lipschitz and the distribution
\(J_i\) is its almost everywhere derivative. At each point of
differentiability of \(G_i\), integration along a line gives
the ordinary second-order expansion of \(U_i\). Comparing
coefficients yields
\[
         6L_i(D)\le J_i(D)\le \frac{2}{3U}G^{\otimes2}
                        \quad\text{almost everywhere}.
\]
Set \(e=e_i(K)\), \(\phi=G[B]\), and take the difference
between the upper form and the Hessian,
\[
 T=\frac{2}{3U}G^{\otimes2}-J_i\ge0 .
\]
By \eqref{eq:six-normal} and \(U\ge\eta\),
\(\|T\|\le C_\eta\|G\|^2\). By \eqref{eq:six-lower},
\(J_i(B,B)\ge-6e\), so \(T(B,B)\le2\phi^2/(3U)+6e\).
Cauchy--Schwarz for \(T\) yields
\[
 \|J_i B\|\le \frac{2|\phi|\|G\|}{3U}
      +\sqrt{\|T\|T(B,B)}
 \le C_2\|G\|\,|\phi|+C_3K\sqrt e ,
\]
with constants independent of \(K\). In fact the proof also
works if the norm bound on \(T\) has an additive error
\(o_K(1)\) uniform for fixed \(K\), by increasing the final
error by \(o_K(1)\).

A compact segment in the open set admits small parallel
translates there. By Fubini and local Lipschitz continuity
of \(G_i\), both estimates integrate along almost every
translate. Take translates tending to the original segment.
Continuity gives the two asserted inequalities on that
segment, with \(\delta_i(K)=C_3K\sqrt{e_i(K)}\).
\end{proof}

\subsection{Continuation along segments}
\begin{proposition}\label{prop:six-travel}
For every compact subset of \(\mathcal C\), on a tail
\(U_i\) has a common positive lower bound and \(G_i\) is
uniformly bounded there. The \(G_i\) are locally equi-Lipschitz
in \(\mathcal C\).
\end{proposition}
\begin{proof}
Fix the compact set \(\mathcal V\) of velocities and a time
\(T>0\). Choose \(b\) strictly larger than the norms of all
points \(D_i^0+sB\) with \(B\in\mathcal V,\ 0\le s\le T\).
Choose \(\eta>0\) and \(K_0<\infty\) so that on a tail
\(U_i(D_i^0)\ge4\eta\) and \(\|G_i(D_i^0)\|\le K_0\).
With these choices, first fix
\[
                      K>(K_0+1)\exp(C_2 b^3).
\]
The independence of \(C_2\) from the gradient threshold
in Lemma~\ref{lem:six-gradient} makes this possible. Now
take \(i\) so large that \eqref{eq:six-positive} holds and
\[
       6T e_i(2K)<\gamma/2,\qquad T\delta_i(2K)<1 .
\]
Stop at the first point where \(U_i=2\eta\) or
\(\|G_i\|=K\), or at time \(T\) if neither occurs.
Continuity of volume, including its zero extension, precludes
leaving the big cone before reaching \(2\eta\). The segment
through the stopping point lies in \(\Omega_i(2K)\), so the
two integrated estimates apply on every subinterval.

By \eqref{eq:six-phi}, \(\phi\ge\gamma/2\) until the stop.
Thus volume does not reach \(2\eta\), and
\[
     \int_0^s|\phi(t)|\,dt
         =U_i(D_i^0+sB)-U_i(D_i^0)\le b^3 .
\]
By \eqref{eq:six-grad} and the integral Gronwall inequality,
\[
              \|G_i(D_i^0+sB)\|
              \le(K_0+T\delta_i(2K))\exp(C_2 b^3)<K .
\]
This rules out a gradient stop as well. The estimates hold
to time \(T\) uniformly in \(B\in\mathcal V\).

Now let \(\mathcal K\) be a compact set of target points
in \(\mathcal C\). Choose a compact neighbourhood
\(\mathcal V\subset\mathcal C\) of \(\mathcal K\).
Since the centers are bounded, one fixed large \(T\) ensures
\(B=X-D_i^0/T\in\mathcal V\) for \(X\in\mathcal K\).
The endpoint is \(TX\). Homogeneity gives
\(U_i(X)\ge4\eta/T^3\) and \(\|G_i(X)\|\le K/T^2\).
Apply the same argument on a slightly larger compact
neighbourhood. The matrix bounds in the proof of
Lemma~\ref{lem:six-gradient}, or directly
\eqref{eq:six-normal} and the quadratic bounds there,
give uniform Lipschitz bounds for \(G_i\) on smaller balls.
\end{proof}

\begin{proof}[Completion of the proof of Theorem~\ref{thm:av-tangent}]
The volume assertion follows from Proposition~\ref{prop:six-travel}
and \(M_i\to\infty\). In Alternative A every \(X\in\mathcal C\)
has \(H_i^2 X>0\) eventually, so \(A^2 X\ge0\). It follows
that \(y^\flat=A^2/\|A^2\|\). In Alternative B,
\(Q_*(x+tA,x+tA)=Q_*(x,x)+2t A^2x\). Thus in both cases,
if \(A^2 x>0\), then \(x+tA\in\mathcal C\) for sufficiently
large fixed \(t\). Multiplying a rational point of the
nonempty open cone by a positive integer gives the common
big class. If a fixed covector \(\zeta\) is nonnegative on
every late effective cone and \(\zeta(A)=0\), then
\(\zeta(x)=\zeta(x+tA)\ge0\) for each \(x\) with \(A^2x>0\).
By continuity it kills \(\ker A^2\), proving the assertion.
\end{proof}

\section{The obstruction at a regular limit}\label{sec:dsreg}

\begin{theorem}[Regular limits]\label{thm:dsreg}
Fix the lattice and the cup cubic in rank \(r\ge3\).
Let \(H_i\to A\) be unit ample classes on marked Calabi--Yau
threefolds. If \(\mu(X_i)\to\infty\), then
\[
                         [A]\in\Sigma_{\R}\cup S_{\R}.
\]
Equivalently, if \(A^2\ne0\) and no real secant passes through
\([A]\), the numbers \(\mu(X_i)\) are bounded.
\end{theorem}

The two formulations are equivalent because an unbounded
sequence of least norms has a subsequence tending to infinity,
with the same ample limit. Suppose therefore that
\(\mu(X_i)\to\infty\).
Only the lattice and \(F\) are fixed in this argument. In particular
the Chern functionals may vary with the markings.

Assume \(A^2\ne0\) and \([A]\notin S_{\R}\). We will obtain a
contradiction in Section~\ref{sec:fx-sum}. By
Theorem~\ref{thm:av-tangent}, with
\[
               R=\ker q_A,\qquad \mathcal T=\R A\oplus R ,
\]
we have \(A^3=0\), \(H_i A^2>0\) and \(q_{H_i}|_R<0\)
on a tail. The form \(q_A\) is Lorentzian modulo \(R\)
and vanishes on \(\mathcal T\times \mathcal T\). The index
theorem gives
\begin{equation}\label{eq:dsT}
        A^2x=Ax^2=0,\quad x\in V
                       \quad\Longrightarrow\quad x\in \mathcal T .
\end{equation}
Indeed the image of \(A\) is a nonzero null vector in the
quotient. In its orthogonal hyperplane every null vector
is proportional to it.

The implication \eqref{eq:dsT} holds also on a secant. We
now use the absence of secants to obtain a stronger conclusion.

\begin{lemma}[Local square test]\label{lem:localsquare}
If \([A]\notin S_{\R}\), then
\begin{equation}\label{eq:dssquare}
          \xi\in \mathcal T_{\C},\qquad \xi^2=0\text{ in }V_{\C}^*
                           \quad\Longrightarrow\quad \xi=0 .
\end{equation}
\end{lemma}
\begin{proof}
Here the square is tested against the entire divisor space.
First, if \(0\ne v\in R\) and \(v^2\in\R A^2\), testing
on \(H_i\) gives \(v^2=-c A^2\) with \(c>0\).
Then \(v+\sqrt c\,A\) and \(v-\sqrt c\,A\) are independent
real square-zero vectors whose difference is \(2\sqrt c\,A\).
This contradicts the secant hypothesis.
In particular \(\mathcal T\) contains no nonzero real square-zero
vector, since \((aA+v)^2=a^2 A^2+v^2\) for \(v\in R\).

Suppose now \(0\ne\xi=x+\sqrt{-1}\,y\) is a counterexample
to \eqref{eq:dssquare}. The real vectors \(x,y\in \mathcal T\) are
independent by the real case, and
\[
                    xy=0,\qquad x^2=y^2=\theta\ne0 .
\]
For every prime \(E\) on every marked model the matrix of
\(q_E\) on \(x,y\) is \(\theta(E)I_2\). Surface index on a
resolution gives positive index at most one. Hence
\(-\theta\) is nonnegative on every effective cone.
Moreover \(\theta(A)=0\) because \(q_A|_{\mathcal T}=0\).
The supporting covector conclusion of
Theorem~\ref{thm:av-tangent} gives \(-\theta=c A^2\), \(c>0\).
The plane of \(x,y\) meets the hyperplane \(R\) of \(\mathcal T\)
in a nonzero vector \(v=ax+by\). Its square
\((a^2+b^2)\theta\) contradicts the first step.
\end{proof}

\subsection{How the square test enters the proof}
Theorem~\ref{thm:av-tangent} gives a fixed integral big class.
After taking a uniform multiple, the resulting birational systems
have movable parts of unbounded norm. Their fixed parts must cancel
this divergence in the marked vector space. Normalizing by the largest norm alone can hide terms
that grow at a smaller rate.

To retain this information we first split off direct summands
(Section~\ref{sec:as-surface}). Sections~\ref{sec:fx-cover}
and~\ref{sec:fx-nullsurface} construct a supporting covector
in the case of an opposite pair involving a fixed prime.
On the remaining summand we project along fixed prime classes
and rank-two null directions. We choose these two lists with
maximal total dimension, keeping the original integral system
and a finite expression for its class. In this quotient the sum
of the weighted norms still diverges (Lemma~\ref{lem:fx-diverge}).
Its normalization gives a positive relation. Either a fixed
prime enlarges the first list, or the equality cases in this
relation give a new rank-two direction with both signs. The square test rules out a fixed member of an opposite pair.
In either case the lists could be enlarged, contradicting maximality.

\section{Covering curves, directed flops and direct summands}
\label{sec:as-surface}
On \(N^1(X)_{\Z}\) write \(q_E(x,y)=Exy\). The estimates below
also apply on a fixed rational summand endowed with the induced lattice.
All norms then refer to that summand and its dual.

\subsection{A covering curve on a resolution}
Let \(u:S\to E\to X\) be the composite of the minimal resolution of the normalization
of a prime divisor with its map to the threefold. There is an effective divisor \(\Delta\) on \(S\) with
\begin{equation}\label{eq:as-conductor}
                     u^*E\sim K_S+\Delta .
\end{equation}
Adjunction and finite duality give the formula on the normalization
with effective conductor \cite[Proposition~2.3]{ASReid}. For its
strict transform \(B\), the difference \(u^*E-K_S-B\) is represented
by an exceptional divisor. It is anti-nef over the normalization,
since \(K_SC\ge0\) by minimality and adjunction and \(BC\ge0\)
for every exceptional curve \(C\). The negativity lemma gives
effectivity, proving \eqref{eq:as-conductor}.

\begin{lemma}\label{lem:as-bend}
On a smooth projective surface let \(h\) be a nef real class with
\(s=h^2>0\) and \(-K_Sh\ge m>0\). There is a covering family
of integral rational curves of general numerical class \(\Gamma\) with
\[
       \Gamma^2\ge0,\qquad 0<h\Gamma\le 8s/m,\qquad
       |\Gamma x|\le \frac{8}{m}
       \bigl(|hx|+\sqrt{(hx)^2-sx^2}\bigr)
\]
for every real divisor class \(x\) on the surface.
\end{lemma}
\begin{proof}
Choose a rational ample class \(b\) arbitrarily close to \(h\)
with \(b-h\) ample, \(b^2\le4s/3\), and \(-K_Sb\ge2m/3\).
Take a general smooth integral curve in a sufficiently large
divisible multiple of \(b\) through a general point. Quantitative
bend and break \cite[Theorem 5]{ASMM} gives a rational curve
through that point of \(b\)-degree at most \(4b^2/(-K_Sb)\le8s/m\).
Maps from \(\mathbb P^1\) of bounded degree for a fixed very
ample multiple of \(b\) form a scheme of finite type. One
component dominates \(S\) under evaluation. Its general reduced
images have constant numerical class \(\Gamma\), since the
mapping degree is generically constant.
Two distinct general images show that \(\Gamma^2\ge0\).
Thus \(h\Gamma>0\) by the index theorem, and \(h\Gamma\le b\Gamma\).
On \(h^\perp\) the negative intersection form is positive definite.
Projecting \(x,\Gamma\) orthogonally and using Cauchy--Schwarz gives
\[
 |\Gamma x|\le \frac{h\Gamma}{s}
 \left(|hx|+\sqrt{(hx)^2-sx^2}\right),
\]
as required.
\end{proof}

For a nef \(H\) with \(s=H^2E>0\) apply this with \(h=u^*H\)
and \(m=-HE^2\) if the latter is positive, using
\eqref{eq:as-conductor}. On a fixed rational subspace \(W\)
containing \(H\), the functional \(u_*\Gamma|_W\) is integral
on the induced lattice and nonzero by \(h\Gamma>0\). Its norm
therefore has a fixed positive lower bound. If \(E_W\in W\)
represents the restricted polar, so that
\(Exy=E_Wxy\) for \(x,y\in W\), we conclude
\begin{equation}\label{eq:as-bend}
 (-HE_W^2)_+\le C\bigl(\|HE_W\|+\sqrt{s\,\|E_W\|}\bigr)
\end{equation}
provided \(HE^2=HE_W^2\), as holds for the direct summands below.
Here \(C\) depends only on the fixed lattice, cubic and norm.
For bounded \(H\) this is \(O(\|E_W\|)\).
If \(E_Wb^2\ge c\|E_W\|\) for some fixed \(b\in W,\ c>0\),
surface index gives \(sE_Wb^2\le (HE_Wb)^2\), improving the bound
to \(O(\|HE_W\|)\).

We also record the limiting case on a fixed model. If \(H\) is
nef, \(H^2E=0\) and \(m=-HE^2>0\), there is an integral curve
covector \(\gamma\) such that
\begin{equation}\label{eq:as-null-curve}
          \gamma=c\,HE,\qquad c>0,\qquad 1\le-\gamma(E)=cm\le16 .
\end{equation}
Indeed fix an ample \(J\) and apply Lemma~\ref{lem:as-bend}
on the resolved prime to \(H_\epsilon=H+\epsilon J\), with
\(m_\epsilon=-H_\epsilon E^2\to m\), using \eqref{eq:as-conductor}.
The pushforward curve covectors are bounded on an integral basis,
so one nonzero covector occurs along a sequence \(\epsilon\downarrow0\).
As \(H_\epsilon^2E\to0\), the estimate in that lemma gives zero
on \(\ker(HE)\) and absolute value at most \(16\) on \(E\) in the limit.
Testing on \(J\) gives the positive sign, and integrality gives
the lower bound.

\subsection{An upper bound along directed flops}
\begin{lemma}\label{lem:as-transport}
For distinct primes \(E,G_1,\dots,G_t\) put \(Z=E+\sum a_jG_j\)
with real \(a_j>2\), allowing \(t=0\).
If \(HEZ<0\) for a nef \(H\), then \(EZ^2\le9\).
\end{lemma}
\begin{proof}
Perturb \(H\) to an ample class preserving the strict inequality.
Suppose \(EZ^2>0\). Proper intersection gives \(HE^2<0\).
Any member of \(|nE|\) must contain \(E\) by the same inequality,
and induction gives \(|nE|=\{nE\}\) for all \(n\ge1\).

By Section~\ref{sec:ac-bound} an \(E\)-directed sequence of flops
ends in an elementary contraction of \(E\). Indeed the flops
preserve all sections and log abundance for the effective boundary
\(\epsilon E\) at a nef endpoint would contradict rigidity.

At each flop Wilson's formula \cite[Proposition 2.1]{WF}
changes \(q_E\) by a sum of positive multiples of squares of the
flopping curve covectors. Thus \(EZ^2\) remains positive and cannot
decrease. The pullback of an ample class from the small contraction
has positive square on the resolved prime on both sides, since the
prime maps onto a surface. Its mixed product with \(E,Z\) is unchanged
by the formula. On the resolution, a positive-square vector \(u^*Z\)
cannot be orthogonal to a positive-square vector. Consequently the
sign of its product with the ample restriction persists up to this
wall and then throughout the next ample cone. The inequality
\(HEZ<0\) therefore holds for every ample \(H\) on the last model.

On the last model \(-E\) is relatively ample and the degree
bounds of Section~\ref{sec:ac-bound} apply. On the resolution
\(S\) of the last prime write
\(z=u^*Z\) and \(B=\sum a_j u^*G_j\ge0\).
For a point center \(P=-u^*E\) is nef with \(P^2>0\), so
\(-P^2\le Pz<0\) by effectivity and the positive cone sign.
Hence \(z^2\le(Pz)^2/P^2\le P^2\le9\).

For a curve center use the Stein factorization of the morphism
from \(S\) to that curve. A general fibre \(F\) of its connected
part is smooth, nef, nonzero and has square zero. The resolution is birational over the generic point of
the divisor. In particular the general fibre maps onto a curve
on the last smooth model, hence \(u^*E\cdot F<0\). By adjunction and
\eqref{eq:as-conductor},
\[
              -2\le K_SF\le u^*E\cdot F<0 .
\]
As \(z^2>0\) and \(z\) pairs negatively with an ample restriction,
\(zF<0\). The numbers \(u^*G_j\cdot F\) are nonnegative integers.
Since every \(a_j>2\), they all vanish. Thus \(B\) is vertical,
\(B^2\le0\) by the index theorem and \(u^*E\cdot B\le0\) by
relative anti-ampleness. This yields \(z^2\le E^3\le8\).
\end{proof}

\subsection{Successive direct projections}
A surviving label in a subspace \(W\) means the direct projection
of an original prime. Distinctness always refers to the original
primes. Assume inductively that all previous summands have zero
mixed products with \(W\), that the current \(H\in W\) is nef on
\(X\), and that \(H^2E>0\) on every surviving prime.
Suppose fixed independent labels \(f_k\) span \(L\) and
\[
  W=L\oplus W',\qquad W'=\bigcap_k\ker(q_{f_k}|_W),\qquad
  (Hf_jf_k)_{jk}<0
\]
where the last inequality means negative definiteness.
Then \(LW'=0\) as an identity of covectors on the full space.
An earlier discarded summand also annihilates \(W'\).
All these spaces and direct projections are rational.

We use the following criteria of Fiedler and Pt\'ak
\cite[Theorem~4.3]{FP}. For a real square matrix \(M\) with nonpositive
off-diagonal entries, inverse nonnegativity, positivity of all
principal minors and the existence of \(a>0\) with \(Ma>0\)
are equivalent. Here \(M=(-Hf_jf_k)\) is positive definite and
has the required signs by proper intersection, so \(M^{-1}\ge0\)
entrywise. Projection of \(T=H\) or of any
other surviving label to \(W'\) adds \(\sum c_k f_k\), where
\(Mc=(Hf_jT)_j\ge0\). Thus \(c\ge0\).

The new \(H'\) is numerically trivial on every discarded prime.
On a newly discarded prime its square and its product with the
previous big nef restriction vanish by mixed vanishing. The index
theorem on the resolution gives the assertion, since every curve
on the prime is dominated by a curve on the resolution. For earlier
discarded primes the same argument uses the positive restriction
at their own removal. Each label before removal lifts to its
original prime plus a nonnegative combination of earlier discarded
primes. Hence \(H'\) is the original ample class plus an effective
combination of discarded primes, and is positive on every curve
outside them. This proves nefness. Bigness follows from the
same expression as an ample class plus an effective class.
For a survivor \(E\),
proper intersection on the original model gives
\[
     (H')^2 E\ \ge\ H'H E\ \ge\ H^2E>0 ,
\]
by expanding \(H'-H\) one factor at a time. Restricted polars and
mixed products against \(H'\) agree with those of the original
primes on \(W'\). Consequently the index and proper intersection
inequalities, as well as \eqref{eq:as-bend}, hold after each step.

Write \(H^{\rm orig}\) for the ample class and \(H\) for its
current direct projection. On the residual summand \(W\) the form
\(q_H\) is precisely \(q_{H^{\rm orig}}|_W\). It is nondegenerate
Lorentzian since \(H\in W\) and \(H^3>0\).
In the regular-limit argument we remove only labels annihilated
by \(A\), so \(A\in W\) throughout.
Every discarded summand annihilates \(W\). Thus
\(R_W=\ker(q_A|_W)=R\cap W\), and on
\(\mathcal T_W=\R A\oplus R_W\) the same square test holds.
Indeed for \(\xi\in W_{\C}\), the covector \(\xi^2\)
annihilates the discarded summands. If it vanishes on \(W_{\C}\)
it vanishes on \(V_{\C}\). We will write \(R\) for \(R_W\)
when working on this summand. For any
surviving prime, write \(E\) for its current projection. The
polar \(q_E|_W\) is the restriction of the original surface
form. Its positive index is one since \(H^2E>0\). If
\(E_i/r_i\to e\), with \(r_i>0\), and \(HE/\|HE\|\to h\),
then \(q_e\le0\) on \(\ker h\). Indeed any point of this
kernel is a limit of points in the moving kernels.

\begin{lemma}\label{lem:as-projected}
After any fixed finite sequence of these projections, there is
no sequence of expressions \(Z=E+\sum a_jG_j\) in surviving
labels represented by pairwise distinct original primes,
with \(a_j>2,\ HEZ<0\) and \(EZ^2\to+\infty\).
\end{lemma}
\begin{proof}
The initial assertion is Lemma~\ref{lem:as-transport}.
For one step use primes on symbols to denote direct projection.
Given a violating sequence \(Z'=E'+\sum a_jG'_j\), suppress the
sequence index and write \(T=T'-C_T\) for each preceding label,
where \(C_T\) is a nonnegative combination of the \(f_k\). Put
\[
              C=C_E+\sum a_j C_{G_j}=\sum c_k f_k .
\]
On \(L\), \(q_{C_T}=-q_T\ge0\), since the preceding polar has
positive index one, has a positive direction \(H'\) in \(W'\),
and \(L\) is orthogonal to \(W'\). Thus \(q_C\ge q_{C_E}\ge0\)
on \(L\).

After extraction take \(I\) to be the indices where
\(c_k\to+\infty\), with all other \(c_k\) bounded. Write
\(C_b=\sum_{k\notin I}c_k f_k\). Choose a single late index and
its preceding \(H_*\). Add to \(C_b\) a bounded linear combination
of the \(f_k\), \(k\in I\), to obtain \(B\) satisfying
\(H_*f_kB=0\) for \(k\in I\). This uses the invertible fixed
principal block of \((H_*f_jf_k)\). The fixed forms \(q_{f_k}\)
satisfy \(f_k B^2\le0\) for \(k\in I\) by index at that one model.
It follows that
\[
                0\le C_E B^2\le CB^2\le C_bB^2=O(1).
\]
Now \(Z=Z'-B=E+\sum a_j G_j+(C-B)\) has additional coefficients
tending to infinity on \(I\) and zero elsewhere. Mixed vanishing
gives
\[
       EZ^2=E'(Z')^2-C_EB^2\longrightarrow+\infty,\qquad
       H'EZ=H'E'Z'<0 .
\]
On the resolution of the original prime, \(H,H'\) have positive
squares and positive mutual product. Since \(EZ^2>0\) eventually,
the sign gives \(HEZ<0\) as well, contradicting the preceding
assertion. Here the pullbacks of \(Z\) and the two test classes to the
resolved prime compute the preceding intersection numbers,
since all previously removed summands annihilate the current
space. The proof preserves the stated sequential conclusion
without requiring a numerical bound of nine in the quotient.
\end{proof}

\section{A supporting covector from fixed prime divisors}
\label{sec:fx-rr}\label{sec:fx-cover}
Write \(W\) for the final direct summand and \(H\) for the projected
nef class, with \(H\to A\), \(A\in W\), \(A^3=0\) and \(HA^2>0\).
In particular \(q_H\) is negative definite on \(R=W\cap\ker q_A\),
since \(R\) is orthogonal to \(A\) for \(q_H\).
The following configuration of fixed projected classes will
arise in Section~\ref{sec:fx-sum}. The original primes
representing them may vary.
The fixed projected labels \(f_0,\dots,f_m\) are independent,
with positive combination \(v=f_0+\sum_{j=1}^m a_jf_j\).
Put \(a_0=1\), \(D=\langle f_0,\dots,f_m\rangle\),
\(K=\bigcap_{j=0}^m\ker(q_{f_j}|_W)\) and
\(\ell_j=\lim Hf_j/\|Hf_j\|\) on \(W\). The required properties are
\begin{gather*}
 D\subset\ker q_A,\qquad D\oplus K=\ker(v^2|_W),\qquad
 q_v|_{\ker(v^2|_W)}\ge0,\qquad \ell_j(v)=0,\\
 (\ell_j(f_k))_{1\le j,k\le m}\ \text{has all principal blocks
 invertible}.
\end{gather*}
The empty block is allowed. Then \(v^3=0\) and \(Hv^2<0\).
For the next two sections we need the square test only on \(D\),
in the form
\begin{equation}\label{eq:support-test}
 x\in D_\C,\quad x^2|_{W_\C}=0\quad\Longrightarrow\quad x=0 .
\end{equation}
Here this follows from \eqref{eq:dssquare} and the direct
splitting. We will also use the argument at a big limit, where
we verify \eqref{eq:support-test} separately.

The only
real critical line on \(D\) is \(\R v\). Indeed a critical
vector \(x\in D\) satisfies \(x^2\in\R v^2\) by \(DK=0\).
As \(vx^2=0\), semidefiniteness implies \(vx\in\R v^2\).
If \(x,v\) were independent, on their complex span the square
map would be a scalar binary quadratic times a single covector,
which has a projective zero over \(\C\). This contradicts
\eqref{eq:support-test}.

\begin{lemma}\label{cor:fx-rational-v}
In every rank we have \(vf_j=\mu_j\ell_j\) for real \(\mu_j\).
If \(\operatorname{rank}q_v\ge3\), then
\(\ell_j(f_j)<0\) and \(\mu_j<0\) at each active index,
meaning one with \(\mu_j\ne0\).
\end{lemma}
\begin{proof}
Surface index gives \(q_{f_j}\le0\) on \(\ker\ell_j\) by
passing to the limit of the corresponding orthogonal spaces.
As \(f_jv^2=0\) and \(\ell_j(v)=0\), this gives the proportionality.
The \(\ell_j\) are independent. Indeed the last \(m\) rows are
independent and their span omits \(v^2\) by invertibility on
\(f_1,\dots,f_m\), whereas \(v^2=\sum a_j\mu_j\ell_j\).
The off-diagonal evaluations are nonnegative by proper intersection,
so \(\ell_j(v)=0\) gives \(\ell_j(f_j)\le0\).
Equality at an active index would imply \(\ell_j|_D=0\), hence
\(\ell_j\parallel v^2\) since \(\ell_j|_K=0\).
Independence leaves only this one active index. Then
\(q_v|_D=0\), so \(q_v\) vanishes on the hyperplane \(D\oplus K\)
and has rank at most two. In rank at least three the strict sign
follows, and \(0\le vf_j^2=\mu_j\ell_j(f_j)\) gives \(\mu_j<0\).
\end{proof}

\begin{lemma}\label{lem:fx-cover}
For a fixed projected label \(f\) with limit \(\ell\), assume
\(\ell(f)<0\) and \(fu=\ell,\ fu^2=0\) for some \(u\in W\).
After extraction, on every late model \(\ell\) is a positive
multiple of the restriction to \(W\) of a curve covering the
original prime \(G_i\) over \(f\). Consequently \(\ell\) is
nonnegative on the projection of every other prime.
\end{lemma}
\begin{proof}
Write \(T=\|Hf\|\), \(s=H^2G_i=H^2f>0\),
\(m=-HG_i^2=-Hf^2\). Then \(m/T\to-\ell(f)>0\) and
\(s/T^2\to0\), since \(H/T\to u\) modulo \(\ker(q_f|_W)\)
by the induced isomorphism onto the image of \(q_f\).
By \eqref{eq:as-conductor} and Lemma~\ref{lem:as-bend}, a covering
curve on the resolved prime gives a pushforward functional
\(\gamma_i\) with \(\gamma_i(H)>0\) and
\[
 |\gamma_i(x)|\le\frac{8}{m}
       \left(|Hfx|+\sqrt{(Hfx)^2-sfx^2}\right)\qquad (x\in W).
\]
This is bounded on a fixed basis and tends to zero for every
\(x\in\ker\ell\). The restrictions are integral on the fixed
induced lattice. Extract a fixed nonzero restriction \(\gamma\),
necessarily proportional to \(\ell\). In the Lorentzian quotient
by \(\ker(q_f|_W)\), the nonzero null vector \(u\) is in the
closure of the positive component containing the late \(H\).
Thus \(\ell(H)>0\), giving the positive sign. A different prime
projects either to zero or to itself plus a nonnegative combination
of removed primes, all distinct from \(G_i\). A covering curve
pairs nonnegatively with each of them.
\end{proof}

\begin{lemma}\label{thm:fx-exclude}
Under the preceding support conditions, if \(\operatorname{rank}q_v\ge3\),
then after extraction the covector \(-v^2\) is nonnegative on the
effective cone of every sufficiently late original model.
\end{lemma}
\begin{proof}
For every active \(j\), use \(u=v/\mu_j\) in
Lemma~\ref{lem:fx-cover}, extracting simultaneously for this finite
list. On \(W\) we have
\[
             -v^2=\sum_{j\ {\rm active}}a_j(-\mu_j)\ell_j .
\]
This is nonnegative on the projection of every prime outside
the support, and zero on the support by \(v^2|_D=0\).
The original covector annihilates discarded factors as well.
Thus \(-v^2\) is nonnegative on the entire effective cone on
every late model.
\end{proof}

\section{A null class on the resolved support}
\label{sec:fx-nullsurface}

\begin{lemma}\label{lem:fx-nullsurface}
Fix a positive integer \(d\). On smooth projective surfaces
\(S_i\), let \(P_i\) be rational numerical divisor classes
with \(dP_i\) integral, let \(u_i\) be big and nef, and suppose
\[
 P_i^2=0,\quad P_i u_i=1,\quad u_i^2\longrightarrow\infty,
 \qquad -K_{S_i}=P_i+\Delta_i,\quad \Delta_i\ge0
\]
in numerical equivalence. Then \(P_i\) is nef for all
sufficiently large \(i\).
\end{lemma}

\begin{proof}
Pass to a sequence of non-nef examples and suppress indices.
Blow down successively any \((-1)\)-curve \(E\) with \(PE=0\).
This terminates since the Picard number decreases. At each step
\(P\) is the pullback of its pushforward, so
non-nefness and the denominator bound persist. The pushforward
of \(u\) is nef by the projection formula on a surface, its
square does not decrease, and the intersection with the new
\(P\) is still one. The canonical relation persists by
pushforward. Work on the resulting surface with the same
notation, and put \(s=u^2\).

For every divisor class \(C\), projection to the hyperbolic
plane spanned by \(u,P\) gives
\begin{equation}\label{eq:fx-plane-surface}
             C^2\le 2(uC)(PC)-s(PC)^2 .
\end{equation}
By the cone and contraction theorems for smooth projective
surfaces (see \cite[Chapter 1]{KM}), each \(K_S\)-negative extremal ray is generated by
a \((-1)\)-curve or the fiber of a ruling, apart from
\(\mathbb P^2\), which is impossible since \(P\) is a nonzero
null class. For a \((-1)\)-curve \(E\), \(PE\ne0\) and a
negative value would give \(-1\le-s/d^2\), impossible for
large \(s\). Hence
\[
                  uE\ge \tfrac12(s/d-d)\ge s/(4d).
\]
For a ruling fiber \(F\), the null classes \(P,F\) lie in the
same closed positive cone. Thus \(PF>0\), since equality would
make \(P\) a positive multiple of the nef class \(F\).
Hence \(uF\ge s/(2d)\). Since \(-K_SE=1\) and \(-K_SF=2\), it
follows that \(u+\lambda K_S\) is nef for \(\lambda=s/(4d)\).
Indeed the remaining part of the cone has \(K_S\ge0\).

Put \(a=-K_Su\). By the canonical relation and nefness,
\(1\le a\le s/\lambda=4d\). Taking the square of the nef
class and applying Hodge index gives
\[
              -s/\lambda^2\le K_S^2\le a^2/s .
\]
Integrality forces \(K_S^2=0\) for large \(s\).
The two null vectors in the closure of the same positive component \(P,-K_S\) then satisfy
\(0\le P(-K_S)\le 2a/s\) by \eqref{eq:fx-plane-surface}.
The denominator bound gives zero, so \(-K_S=aP\) numerically.
Finally, an irreducible curve \(C\) with \(PC=-m<0\)
would have by adjunction and \eqref{eq:fx-plane-surface}
\[
                -2-4dm\le -2-am\le C^2\le -sm^2 ,
                      \qquad m\ge1/d.
\]
This is impossible for \(s>16d^2\). This same threshold
suffices throughout the argument, since
\(s/\lambda^2=16d^2/s\), \(a^2/s\le16d^2/s\) and
\(2a/s<1/d\) in that range. The final inequality would
require \(s\le 2/m^2+4d/m\le6d^2\).
\end{proof}

\begin{lemma}\label{thm:fx-fixed-null}
Under the support conditions of Section~\ref{sec:fx-cover}, if
\(\operatorname{rank}q_v=2\), then after extraction \(-v^2\) is
nonnegative on the effective cone of every sufficiently late
original model.
\end{lemma}
\begin{proof}
Use \(v=f_0+\sum_{j=1}^m a_j f_j\), after rescaling,
and \(D,K,W\) as in Lemma~\ref{cor:fx-rational-v}.
Rank two gives \(q_v|_{\ker v^2}=0\). In particular
the rational linear space of \(x\in D\) with \(q_x|_D=0\)
contains \(v\). Every such \(x\) is critical on \(D\).
By uniqueness of the real projective critical point the
space is just \(\R v\). Thus the chosen \(v\) is rational
by independence of the rational support classes.
For \(j\ge1\) the covector \(vf_j\) both belongs to
\(\R v^2\) and is proportional to \(\ell_j\).
Since \(\ell_j(f_j)<0\) by the invertible principal
blocks, whereas \(v^2 f_j=0\), we get
\[
             vf_j=0\quad(j\ge1),\qquad vf_0=v^2.
\]
The relation \(vf_0=\mu_0\ell_0\) gives
\(\ell_0\parallel v^2\), hence \(\ell_0(f_0)=0\).
These assertions also cover the empty list \(m=0\).

Write \(G_i\) for the original prime over \(f_0\).
Use the final directly projected nef class \(H\) on the
original model. Let \(S_i\) be
the minimal resolution of the normalization of \(G_i\),
with morphism \(\nu_i:S_i\to X_i\). Put \(h=\nu_i^*H\),
\(P=-\nu_i^*v\), and
\[
 s=h^2=H^2 f_0>0,\quad
 \tau=hP=-Hv^2>0,\quad M=-H f_0^2,\quad T=\|H f_0\|.
\]
Here \(v\in R\) gives the sign for \(\tau\). We have
\(P^2=f_0v^2=0\), and the denominator \(d\) of \(P\) can
be fixed independently of \(i\). Furthermore
\[
 -K_{S_i}=P+\Delta_i,\quad \Delta_i\ge0,\qquad
                 -K_{S_i}h\ge M\ge\tau .
\]
Indeed \(v\) is \(G_i\) plus a nonnegative combination
of other original primes by direct lifting. Restrict those
primes to the resolved surface and use
\eqref{eq:as-conductor} for \(G_i\). Finally
\[
               M-\tau=\sum_{j=1}^m a_j H f_0 f_j\ge0 .
\]

We claim \(P\) is nef eventually. All restrictions of fixed
rational lattice classes in this argument have denominators
dividing a single integer, because the projection is fixed and
integral divisor classes on every smooth model are Cartier. If nefness fails on a subsequence, then
\(P\) is big by the first argument in
Lemma~\ref{lem:fx-nullsurface}. Apply the same surface
bend-and-break estimate as in Lemma~\ref{lem:fx-cover}
using \(-K_{S_i}h\) in the denominator. A covering
integral curve \(\Gamma\) satisfies
\[
  1/d\le P\Gamma
  \le \frac{8}{-K_{S_i}h}
       \left(hP+\sqrt{(hP)^2-h^2P^2}\right)
  =\frac{16\tau}{-K_{S_i}h},
\]
where the strict positivity follows by bigness and mobility.
Therefore \(M=O(\tau)\). In particular each \(Hf_0 f_j\)
is \(O(\tau)\), and \(\tau/T\to0\) since
\(Hf_0/T\to\ell_0\) and \(\ell_0(v)=0\).

We verify that \(s/\tau^2\to\infty\), including in the
presence of the earlier support primes. Choose \(b'\in W\)
with \(v^2 b'=1\) and write \(H=k+x-\tau b'\),
\(k\in K,\ x\in D\). Then \(f_0 x|_D=O(\tau)\).
If \(z\in D\) has \(f_0 z|_D=0\), one has
\(f_0z^2=0\) and \(f_0vz=0\). Since \(v\) is a nonradical
null vector for \(q_{f_0}\), surface Hodge index gives
\(f_0z\in\R f_0v\). Choosing a fixed complement to that
linear kernel on \(D\), this proves
\[
       H=-t v+\tau B_i \pmod{\ker(q_{f_0}|_W)}
\]
for bounded \(B_i\in W\) and \(|t|\asymp T\). In this
identity \(f_0vB_i=-1\) by the definition of \(\tau\).
Hence \(s=2t\tau+O(\tau^2)>0\), so \(t>0\) eventually
and \(s/\tau^2\to\infty\) as claimed.
Apply Lemma~\ref{lem:fx-nullsurface} to \(u=h/\tau\).
Its conclusion contradicts non-nefness.

For any original prime \(G\ne G_i\) its restriction pulls
back to an effective divisor. Thus
\[
               -v^2G=-vf_0G=-vG_iG=P\,\nu_i^*G\ge0 ,
\]
using the direct splitting. The omitted prime has pairing
zero with \(v^2\). This proves the assertion.
\end{proof}

\section{An integral system and simultaneous projection}
\label{sec:fx-iterate}
Choose an integral point in the open cone of
Theorem~\ref{thm:av-tangent} for the sequence of
Section~\ref{sec:dsreg}. By \cite[Corollary 1.4]{Birkar}
a single multiple \(D_0\) has birational complete system on
every sufficiently late model. We first select finitely many primes,
then make two different kinds of projection. Only the direct
projections change the nef test class. Later orthogonal lifts
are used for estimates on a fixed residual space.

\subsection{Keeping all projected norms under finite reduction}
Take a general member of the common birational system of
fixed class \(D_0\). Its movable part \(\mathcal M_i\) is big integral
with volume at least one and can be taken prime by Bertini
on a resolution. Its other prime components are distinct
from that representative. Their multiplicities are positive
integers. By the choice of the sequence, \(\|\mathcal M_i\|\to\infty\).
For any bounded tests \(b_i\) with \(A^2 b_i,Ab_i^2\)
bounded below by positive constants, we have
\begin{equation}\label{eq:fx-unboundedtest}
                      H_i b_i \mathcal M_i\longrightarrow+\infty .
\end{equation}
Otherwise take a subsequence on which this product is bounded
above. We have \(0<H_i^2\mathcal M_i\le H_i^2D_0=O(1)\).
Since \(H_i\to A\) and \(b_i\) is bounded, \(H_i^2b_i\)
and \(H_ib_i^2\) are bounded below away from zero.
Lemma~\ref{thm:coeffquant} would bound \(\|\mathcal M_i\|\).

Here \(H_i b_i \mathcal M_i>0\) on a tail because \(b_i,\mathcal M_i\)
lie in the positive component of \(q_{H_i}\) containing
\(H_i\). This calculation always uses the original threefold
and the original ample \(H_i\).

We can preserve the movable representative and use a bounded
number of the other primes with new positive real coefficients,
so that for \emph{every} linear map \(\pi\) to a normed space
the original sum of multiplicity times \(\|\pi G\|\) is
at most a dimensional constant times the new sum.
Put \(v_j=n_jG_j\) for the other terms and \(D'=\sum v_j\).
In their span of dimension \(k>0\) choose
a basis \(a_1,\ldots,a_k\) in the compact set
\(\{\sum s_jv_j:0\le s_j\le1\}\) with maximal absolute
determinant. Every element of this set has coordinates of
absolute value at most one in that basis. Writing
\(v_j=\sum_l c_{lj}a_l\), and taking separately the subset
sums for positive and negative entries of a row, gives
\(\sum_j |c_{lj}|\le2\). Hence
\(\sum_j\|\pi v_j\|\le2\sum_l\|\pi a_l\|\).
Express both \(a_l\) and \(D'-a_l\) by at most \(k\) of the
original rays with nonnegative coefficients and average the
\(k\) decompositions of \(D'\). The new sum is at least
\(k^{-1}\sum_l\|\pi a_l\|\), as required. Merge repeated
labels and omit zero coefficients. For \(k=0\) no reduction
is needed. We retain the original integral expression as
well for the estimates below.

There are at most \(2k^2+1\) labels in the new expression.
For \(k>0\) the comparison factor is \(2k\). We retain the inequalities \(n_j\ge1\)
only for the original expression. The new coefficients are
positive real numbers and can approach zero.
\subsection{The two lists}
After extraction fix the number of labels in the reduced
expression. Each label is a sequence of original primes,
distinct at every index from all the other labels. A fixed
label means that its current projected lattice class is
constant. After each direct projection extract again so that
each such class is fixed or tends to infinity in norm.
Use the direct removals of Section~\ref{sec:as-surface}
as long as some nonempty subset of fixed labels in \(R\)
has span complementary to its common polar kernel.
Independence follows by the argument in
Lemma~\ref{lem:stop} below. Each removal lowers dimension
and preserves \(A\), since \(Af=0\) for a removed label.
All products are now in the remaining space, and \(R\)
denotes its intersection with the original radical.
The remaining rational space is \(W\), \(H\)
is the projected nef class, and the current prime labels
\(E\) are projections of original primes. All products
in \(W\) can be evaluated in the original lattice.
For an unbounded \(E\) whose unit limit has a
positive polar direction, use \((-HE^2)_+\le C\|HE\|\).
For an expression \(D'=E+\sum a_j f_j\)
with other prime labels and all added coefficients tending
to infinity, \(E(D')^2\to+\infty\) rules out \(HED'<0\).
The empty added list is allowed. These facts are \eqref{eq:as-bend} and
Lemma~\ref{lem:as-projected}. Nonnegative mixed
intersections of distinct prime labels persist.

\begin{lemma}\label{lem:stop}
At every step the fixed surviving labels in \(R\) are
independent. In the final space \(W\), the polar of every
nonzero nonnegative combination of these labels has a negative
direction.
\end{lemma}
\begin{proof}
At one late index the form \(q_H\) is negative definite on
\(R\). A dependence with both signs gives equal nonzero
nonnegative combinations on disjoint supports. These have
nonnegative mutual pairing against \(H\), a contradiction.
A nonzero nonnegative combination has strictly positive
\(H^2\)-degree, which also excludes a one-sided relation.

For a nonempty set \(I\) of these labels in the final space put
\[
 L_I=\langle f_j:j\in I\rangle,\quad
 K_I=\bigcap_{j\in I}\ker q_{f_j},\quad
 D_I=\bigcap_{j\in I}\ker(H_* f_j),
\]
where \(H_*\) denotes the projected nef vector at one fixed
sufficiently late index. The same fixed classes occur together
at this index. Negative definiteness gives \(W=D_I\oplus L_I\).
On \(D_I\) every \(q_{f_j}\) with \(j\in I\) is nonpositive,
and
\begin{equation}\label{eq:vr-equal}
             k\in D_I,\quad f_j k^2=0\quad\Longrightarrow\quad
             f_j k=0 \ \text{on }W .
\end{equation}
Indeed \(H_*^2 f_j>0\), so we can apply surface index on the
quotient by the radical. If a combination with support \(I\)
had nonnegative polar on \(W\), every summand would vanish
on \(D_I\). This gives \(D_I=K_I\) by \eqref{eq:vr-equal},
contrary to the stopping rule. In particular \(K_I\) is
always a proper subspace of \(D_I\).
\end{proof}

We now fix the reduced expression, its indexing, the direct
projection \(\operatorname{pr}_W\), and \(H=\operatorname{pr}_W H_i\).
All further subsequences use these same data. In particular,
\emph{fixed} and \emph{unbounded} refer to classes in \(W\) throughout.
For every fixed surviving label \(f\) and every unbounded
surviving label \(G\), take a single subsequence on which
\[
 \ell_f=\lim\frac{Hf}{\|Hf\|},\qquad
 e_G=\lim\frac{G}{\|G\|},\qquad h_G=\lim\frac{HG}{\|HG\|}
\]
exist simultaneously. There are only finitely many reduced
labels and \(H^2E>0\) on each survivor. All covectors here
are on \(W\). Approximating \(k\in\ker\ell_f\) by
\(k_i\in\ker(Hf)\) gives \(fk^2\le0\) by surface index.

Let \(\mathcal P\) consist of the unbounded surviving labels
\(G\) of the reduced expression for which \(q_{e_G}\) has a positive direction. Put
\[
             Z_*=\bigcap_{G\in\mathcal P}\ker h_G
\]
with the empty intersection equal to \(W\). We have \(A\in Z_*\).
Indeed, for \(G\in\mathcal P\), the original integral
expression contains its prime with multiplicity at least one. Thus
\(0<H^2G\le H^2\operatorname{pr}_W D_0=O(1)\).
Choose \(b\) with \(e_G b^2>0\). Surface index gives
\[
  H^2G\,\|G\|\ll H^2G\,Gb^2\le (HGb)^2\ll\|HG\|^2,\qquad
  \frac{H^2G}{\|HG\|}\ll\sqrt{\frac{H^2G}{\|G\|}}\longrightarrow0 .
\]
Since \(H\to A\), this proves \(h_G(A)=0\).
Neither \(\mathcal P\) nor \(Z_*\) depends on either list.

Consider a list of fixed surviving labels \(f_j\in R\)
from the reduced expression, with span \(L\). Write
\[
 \ell_j=\ell_{f_j},\quad M=(-\ell_j(f_k))_{jk},\qquad
 C_i=\bigcap_j\ker(Hf_j),\quad C=\bigcap_j\ker\ell_j .
\]
Require every principal block of \(M\) to be invertible.
The empty list is allowed.

\begin{lemma}\label{lem:lift}
For each sublist \(I\) of the fixed list the \(q_H\)-orthogonal
projection along \(L_I\) converges to the projection along
\(L_I\) onto \(\bigcap_{j\in I}\ker\ell_j\). It adds a
nonnegative combination of the sublist to any other surviving
prime. In testing an enlargement by a fixed label in \(R\),
it suffices to show that the enlarged limiting matrix is
invertible.
\end{lemma}
\begin{proof}
For a nonempty sublist \(I\) the matrix
\(Q_i=(-Hf_jf_k)_{j,k\in I}\) is positive definite by
Lemma~\ref{lem:stop} and negativity on \(R\). Its off-diagonal
entries are nonpositive. Thus \(Q_i^{-1}\ge0\) entrywise by
Section~\ref{sec:as-surface}. Put
\(\Delta_i=\operatorname{diag}(\|Hf_j\|)_{j\in I}\).
The correction to \(v\) has coefficients \(p\) given by
\[
 (\Delta_i^{-1}Q_i)p
       =\bigl(Hf_jv/\|Hf_j\|\bigr)_{j\in I}.
\]
The inverse \(Q_i^{-1}\Delta_i\) is entrywise nonnegative,
as is the right side for any other prime. The normalized matrices
tend to the principal block on \(I\), so the projections
converge in operator norm. For an enlargement
with invertible limiting matrix \(M\) the same finite-index
argument gives \(M^{-1}\ge0\) entrywise. Since \(M\) retains
the nonpositive off-diagonal signs, \cite[Theorem~4.3]{FP}
gives positive principal minors. Thus every principal block is
invertible and \(\ell_j(f_j)<0\)
for every listed label.
\end{proof}

Denote the limiting projection for a sublist \(I\) by
\(\Pi_I\), with \(\Pi_\varnothing=1\). Write \(\pi_i\)
for the moving projection along the entire list \(L\), so
\(W=C_i\oplus L=C\oplus L\). We will use one consequence of
Lemma~\ref{lem:stop}. For \(I\ne\varnothing\) and
\(0\ne\psi\in W^*\) with \(\psi(L_I)=0\),
\begin{equation}\label{eq:vr-split}
 D_I\cap\ker\psi\subset K_I
 \ \Longrightarrow\
 K_I=D_I\cap\ker\psi,\quad K_I\oplus L_I=\ker\psi,\quad
 C\cap\ker\psi\subset K_I .
\end{equation}
Indeed \(\psi|_{D_I}\ne0\), and \(K_I\subsetneq D_I\).
For the last inclusion, every \(\ell_j\), \(j\in I\),
kills \(K_I\), so the \(L_I\)-component vanishes by
invertibility of the principal block. We put
\(D_\varnothing=K_\varnothing=W,\ L_\varnothing=0\).

The second list consists of pairwise annihilating null vectors
\(u_a\) of polar rank two with \(u_a^2\ne0\). Include \(A\) if
and only if \(q_A\) has rank two. All other entries must belong
to \(R\). Put
\[
 U=\langle u_a\rangle,\quad B=\bigcap_a\ker q_{u_a},
 \quad \theta_a=u_a^2,\quad
 q_{u_a}=\lambda_a\otimes\theta_a+\theta_a\otimes\lambda_a .
\]
Indeed \(\ker\theta_a=\R u_a+\ker q_{u_a}\), since the
rank is two and \(u_a^3=0,\ u_a^2\ne0\). Thus \(q_{u_a}\)
vanishes on \(\ker\theta_a\times\ker\theta_a\).
For any \(d\) with \(\theta_a(d)=1\) we can take
\[
       \lambda_a=q_{u_a}(d,-)-\tfrac12 q_{u_a}(d,d)\theta_a .
\]
Evaluation gives \(\theta_a(u_b)=0\) and
\(\lambda_a(u_b)=\delta_{ab}\). Consequently the entries
are independent and \(U\cap B=0\). We require \(L\subset B\),
equivalently \(LU=0\). Then \(\lambda_a,\theta_a\) vanish
on \(L\), and \(U\subset C_i\cap C\) since \(Hf_ju_a=0\)
at every index.

\subsection{A maximal choice of the two lists}\label{sec:maxlists}
A pair on an infinite subsequence consists of the actual
lists with spans \(L,U\). It is \emph{admissible} precisely
under the following four conditions.
\begin{enumerate}
\item[\textup{(i)}] The first list consists of distinct fixed
surviving labels in \(R\) from the reduced expression.
Every principal block of \(M\) is invertible.
\item[\textup{(ii)}] Each second-list entry satisfies
\(u_a^3=0,\ u_a^2\ne0,\ \operatorname{rank}q_{u_a}=2\).
Distinct entries annihilate one another, and \(LU=0\).
Include \(A\) exactly when \(\operatorname{rank}q_A=2\).
All other entries lie in \(R\).
\item[\textup{(iii)}] For each \(u_a\ne A\) two distinct
unbounded surviving labels \(G^+,G^-\) of the reduced
expression and positive scalars \(s_i^\pm\) satisfy
\begin{equation}\label{eq:signed-lifts}
        s_i^\pm\,\pi_i G_i^\pm\longrightarrow\pm u_a .
\end{equation}
The labels are fixed by index along the subsequence. Their
eventual weights are unrestricted.
\item[\textup{(iv)}] The span of both lists satisfies
\begin{equation}\label{eq:fx-invar}
 L+U\subset Z_*,\qquad\text{equivalently}\qquad
 h_G(L+U)=0\quad(G\in\mathcal P).
\end{equation}
This includes all labels in \(\mathcal P\) of zero limiting weight.
\end{enumerate}

Start with both lists empty, adding \(A\) to the second list
exactly when its polar has rank two. This pair is admissible
since \(A\in Z_*\). Let \(\epsilon=1\) in the rank-two case
and \(0\) otherwise. As \(L\subset B\), we
have \(L\cap U=0\). Also \(A\notin R\). Hence
\begin{equation}\label{eq:list-bound}
     m(L,U)=\dim(L+U)-\epsilon
            =\dim\big((L+U)\cap R\big)\le \dim R .
\end{equation}
Take the maximum over all admissible pairs on all infinite
subsequences of the sequence fixed above. The set of attained
integers is nonempty and finite. Fix a subsequence and a pair
attaining its largest element. A further subsequence leaves
(i)--(iv) valid, with the same witnesses restricted to that
subsequence. Any larger pair constructed there would already
compete in the original maximum.

The quantities defined next depend on the chosen pair.
On changing a list one may change the quotient norms, the
normalized weights, the retained labels and the resulting
positive relation. To contradict maximality it suffices to
check (i)--(iv) and a strict increase in \eqref{eq:list-bound}.
Lemma~\ref{lem:stop} already applies to every subset of
the fixed labels in \(R\). No direct projection is repeated.
The square and arithmetic tests below follow for any admissible
pair from the ambient hypotheses.

For each surviving label outside the fixed list write
\[
\begin{gathered} E=\sum_a T_a u_a+Y-P,\quad
 P=\sum_j p_j f_j,\quad p_j\ge0,\qquad\\ Y\in C_i,\quad
 \lambda_a(Y)=0,\quad N=\|E\bmod (L+U)\|.\end{gathered}
\]
In these sections \(P\) is a correction, distinct from the
movable part \(\mathcal M_i\). The orthogonal lift
\(\widehat E=\pi_i E=E+P\) modulo \(L\) is effective and
\(H^2\widehat E\ge H^2 E>0\) by Lemma~\ref{lem:lift}.
Since \(\pi_i\) fixes \(U\) and \(\lambda_a(L)=0\),
we have \(T_a=\lambda_a(\pi_i E)=\lambda_a(E)\) and
\[
 Y=\left(1-\sum_a u_a\lambda_a\right)\pi_i E,\qquad
                  N\le\|Y\|\le C_2 N .
\]
This operator is bounded, kills \(L+U\), and preserves
the class of its input modulo \(L+U\). All quotient norms
are induced by the fixed ambient norm. The lift and norm
estimates apply to every original prime outside the direct
removals and the fixed list, by proper intersection and
Lemma~\ref{lem:lift}. For each reduced label pass to a subsequence
on which \(N=0\) identically or \(N>0\) throughout. In the second
case fix \(y=\lim Y/N\). As \(Y\) and \(E\) have the same
class modulo \(L+U\), continuity of the quotient norm gives
\[
                    \|y\bmod(L+U)\|=1 .
\]
We take extended limits of \(N\), of the ratios \(T_a/N,\ p_j/N\)
where defined and of the other finitely many ratios as needed.
We allow \(N>0\) to tend to zero.

\subsection{Tests on one or two listed directions}\label{sec:pair-tests}
The square test \eqref{eq:dssquare} implies that any two
distinct \(\theta_a,\theta_b\) are linearly independent. Indeed
a proportionality gives a complex square-zero vector by taking
a square root, since \(u_a u_b=0\). The same argument gives
\(A^2\notin\R\theta_a\) for \(u_a\ne A\).

For a single entry choose \(d_a\) with \(\theta_a(d_a)=1\).
For a pair choose \(d_a,d_b\) dual to \(\theta_a,\theta_b\)
on this pair. In either case we can arrange that every
\(\lambda_c\) kills the chosen vectors by subtracting multiples
of \(u_c\). Projection to \(C_i\) along \(L\) preserves all
these values because \(UL=0\). We use the same symbols for the
bounded projected vectors.

On \(C_i\), \(q_E\ge q_{\widehat E}\) by surface index on the
correction primes. In the basis \(u_a,d_a,u_b,d_b\) the latter
form restricts to
\[
 \begin{pmatrix}0&T_a\\ T_a&0\end{pmatrix}
 \oplus\begin{pmatrix}0&T_b\\ T_b&0\end{pmatrix}+O(N).
\]
All other listed forms vanish on this four-plane since their
\(\lambda_c\)'s vanish there. If both absolute coefficients
exceeded a sufficiently large multiple of \(N\), the two
positive lines would give a positive plane for \(q_E\).
Thus for a fixed \(C_3\) at most one
\(|T_a|\) exceeds \(C_3N\). For \(N=0\)
exactly one is nonzero since \(H^2\widehat E>0\).

For \(u=\pm u_a\) with \(u_a\ne A\) put \(B_u=\ker q_u\).
Then \(A\in B_u\) and \(A^2|_{B_u}\ne0\). Otherwise
\(A^2\in\langle\lambda_a,\theta_a\rangle\), and evaluation
at \(u_a\) gives \(A^2\in\R\theta_a\). Choose \(b\in B_u\)
with \(A^2b>0\), then add a large multiple of \(A\) to get
\(Ab^2>0\). Its bounded projections \(b_i=\pi_i b\) remain
in \(B_u\) and preserve both products, since \(AL=uL=0\).

\subsection{The arithmetic of the listed lines}

\begin{lemma}[Square lines of rank-two polars]\label{lem:squareimage}
On a rational direct summand \(W\) the projective squares
\([u^2]\) of complex vectors with \(u^3=0\), \(u^2\ne0\)
and \(\operatorname{rank}(q_u|_W)=2\) form a finite
algebraic set. If the real line \([u]\) lies in
\(\mathbb P(\mathcal T_W)\), then \(u\) belongs to a linear space
\(P_\theta\subset\mathcal T_W\) defined over the real algebraic
numbers and determined by \([\theta]=[u^2]\).
Under \eqref{eq:dssquare}, \(P_\theta=\R u\).
\end{lemma}
\begin{proof}
On the locally closed complex locus
\[
 \mathcal Z=\{[u]\in\mathbb P(W_{\C}):
      u^3=0,\ u^2\ne0,\ \operatorname{rank}(q_u|_W)=2\}
\]
consider the morphism \(g([u])=[u^2]\), taking squares here
in \(W_{\C}^*\). Its image is finite. Indeed on the smooth
locus of each reduced irreducible component, any tangent
vector lifted to \(\dot u\) satisfies \(u^2\dot u=0\).
Since \(u\) is nonradical null for this rank-two form,
\(\ker u^2=\C u+\ker(q_u|_W)\). Thus \(u\dot u\in\C u^2\),
and the differential of \(g\) vanishes. In characteristic
zero this gives constancy on each component, for instance
by restricting to an analytic coordinate neighbourhood in
its smooth locus and then using Zariski density.
The finite image is defined over \(\mathbb Q\) as a set,
since both the locus and the map are. Its points are
algebraic, equivalently by taking irreducible components
over \(\overline{\mathbb Q}\) before extension to \(\C\).

For a real \([u]\in\mathcal Z\cap\mathbb P(\mathcal T_W)\), take a
real algebraic representative \(\theta\) of \(g([u])\).
Put \(J=\ker\theta\subset W\) and
\[
      P_\theta=\{x\in J: q_x|_{J\times J}=0\}.
\]
This is a real linear space defined over the real algebraic
numbers. It contains \(u\) by the rank-two description of
\(\ker u^2\). Since \(Au^2=0\), we have \(A\in J\), so every \(x\in P_\theta\)
satisfies \(A^2x=Ax^2=0\). Thus \(P_\theta\subset \mathcal T_W\)
by \eqref{eq:dsT}. Also \(x^2\in\R\theta\) for all such
\(x\), as \(x\in J\). This proves the first two assertions
without any complex square test. Now assume \eqref{eq:dssquare}.
If \(\dim P_\theta\ge2\), on any
complex two-plane in its complexification the square
would be a scalar binary quadratic times \(\theta\).
Such a quadratic vanishes at a projective point, contradicting
\eqref{eq:dssquare}.
Hence \(P_\theta=\R u\), proving the assertion.
\end{proof}

All listed lines are therefore algebraic even when
\(\mathcal T_W\) is not defined over the algebraic numbers.
Their images in \(W/L\) are nonzero since \(L\subset B\) and
\(B\cap U=0\). The quotient by \(L\) is rational, so these
images are again algebraic. The lattice estimates below take
place in this rational quotient.

\begin{lemma}[Approximation to an algebraic line]\label{lem:line-arith}
Let \(\R u\) be an algebraic line in a real space with a fixed
lattice. Let \(\ell\) be an algebraic linear form with
\(\ell(u)=0\). Suppose lattice points satisfy
\(x_i=t_i u+O(1)\), \(|t_i|\to\infty\).
If \(\ell(x_i)=O(|t_i|^{-2})\), then \(\ell(x_i)=0\) eventually.
\end{lemma}
\begin{proof}
Otherwise choose a rational subspace of smallest dimension
containing infinitely many exceptions. It contains \(u\) by
taking limits, and the restricted \(\ell\) is nonzero.
Complete \(\ell\) to an algebraic basis of the annihilator of
\(u\) there, then add an algebraic form nonzero on \(u\).
The product of the absolute values at \(x_i\) is
\(O(|t_i|^{-1})\), since only the last factor can grow.
In a basis of the induced lattice, \(\|x_i\|\asymp|t_i|\).
Schmidt's subspace theorem \cite{Schmidt}, with exponent
\(1/2\), puts the exceptions in a finite union of proper
rational subspaces, contradicting minimality.
\end{proof}

Apply the lemma in \(W/L\) with its projected lattice.
If a coefficient has absolute value \(T\) with \(T/N\to\infty\)
and \(N>0\), then \(T\to\infty\). Otherwise the projected
points belong to a finite set along a subsequence while their
positive distances \(N\) to the listed span tend to zero.
Moreover \(T^2N\to\infty\). If this product were bounded on a
subsequence, the two-block estimate would put the lattice
points within \(O(T^{-2})\) of the dominant algebraic line.
Apply the lemma to a basis of its annihilator. The points
eventually lie on the line, contradicting \(N>0\).
If \(A\) is listed, the same lemma with \(\ell=A^2\) excludes
\[
 Z=-T[A]+O(1),\qquad 0<A^2Z=O(T^{-2}),\qquad T\to\infty .
\]
Here \(A^2\) annihilates \(L\) and \(A\), and we can use
algebraic representatives up to constant factors.

\subsection{Transport in a dominant direction}
If one coefficient dominates, change its sign and that
of its vector together to write \(E=Tu+V_0-P\), with
\(T>0\), \(u=\pm u_a\), \(V_0\in C_i\),
\(\|V_0\|=O(N)=o(T)\), and \(\lambda(V_0)=0\).
Here \(\theta=u^2\) is independent of sign and
\(\lambda=\lambda_u\) changes sign with \(u\).
The dual vector for a negative sign still has
\(\theta(d)=1,\ \lambda(d)=0\).

Let \(I_0=\{j:p_j\to\infty\}\) after extraction.
Project \(\sum_{j\notin I_0}p_jf_j\) orthogonally along
\(L_{I_0}\) by Lemma~\ref{lem:lift}, obtaining a bounded
\(P_b\in L\). Put \(D'=Tu+V_0-P_b\). Then \(D'-E=P-P_b\)
has coefficients tending to infinity on \(I_0\) and vanishing
elsewhere. Since \(uL=0,\ uV_0^2=0\), writing
\(m=\theta(E)\) gives
\begin{equation}\label{eq:vr-transport}
\begin{aligned}
 E(D')^2&=3T^2m+(V_0-P)(V_0-P_b)^2\\
         &\ge 3T^2m-O((1+N)^3),\qquad EuD'=2Tm .
\end{aligned}
\end{equation}
Indeed \(H f_j(V_0-P_b)=0\) for \(j\in I_0\), so
\(-p_j f_j(V_0-P_b)^2\ge0\). The bounded coefficients
cause only the stated error. For \(N>0\) and \(T/N\to\infty\)
we have \((1+N)^3=o(T^2N)\) by the arithmetic estimate
when \(N\) is small, and by \(N/T\to0\) otherwise.

\begin{lemma}\label{lem:fx-negativeA}
Suppose \(A\) is listed. For each fixed \(C_0\) there is a
uniform \(C_1\) on all sufficiently late models such that,
for every prime outside the removed lists with \(N\le C_0\),
\[
                        (-T_A)_+\le C_1 N .
\]
Further, if \(T_A=-T\), \(T/N\to\infty\), \(N>0\), then
\(m=A^2 E\) is positive and \(m=o(N)\).
\end{lemma}
\begin{proof}
Rescale \(H\) by a factor tending to one so
\(\lambda_A(H)=1\), and put \(s=A^2H>0\). Write
\[
      E=-TA+V_0-P,\qquad V_0\in C_i,\quad
      \lambda_A(V_0)=0,\quad \|V_0\|=O(N)=o(T).
\]
The other coefficients are absorbed in \(V_0\). If \(N=0\)
and \(T>0\), the two-block estimate gives \(V_0=0\) and then
\(H^2E=-2sT-H^2P<0\), impossible. Thus in the remaining
argument it suffices to consider \(N>0\) and \(T/N\to\infty\).
Use \(b_i\) the bounded lift of \(d_A\) to \(C_i\).
Then \(A^2b_i=1\), \(Ab_i^2=0\), and
\[
 EAb_i=-T,\quad HEb_i=-T+o(T),\quad
 Eb_i^2\ge-O(N),\quad HEA=m-sT .
\]
Here \(HP b_i=0\) and \(-P b_i^2\ge0\) are essential.
Set \(\alpha=HEb_i/(EAb_i)=1+o(1)\) and \(w=H-\alpha A\).
Then \(Ewb_i=0\), \(EwA=(1-\alpha)m-sT\), and
\(E(A-b_i)^2\ge 2T-O(N)\). Surface index off \(A-b_i\)
gives
\[
 Ew^2\le O((o(|m|)+sT)^2/T)=o(|m|+sT).
\]
Consequently
\[
 0<H^2E=Ew^2+2\alpha HEA-\alpha^2m
       \le m-2sT+o(|m|+sT).
\]
In particular \(m>0\) and \(sT\le(1/2+o(1))m\), whence
\(HEA>0\).

We claim \(T^2m=O((1+N)^3)\). Otherwise pass to a
subsequence on which the ratio tends to infinity.
Use \eqref{eq:vr-transport} with \(u=-A\) to obtain
\[
 E(D')^2\ge 3T^2m-O((1+N)^3)\to+\infty,\qquad
                   EAD'=-2Tm<0 .
\]
For \(q_E\) the positive vectors \(A,H\) have the same
orientation. Thus \(HED'<0\), contrary to transport.
For \(N>0\), \(T^2N\to\infty\) and \(N=o(T)\)
give \(m=o(N)\). When \(N\) is bounded the second
arithmetic observation applied to \(E\bmod L\) contradicts
\(0<m=O(T^{-2})\). This also proves the uniform assertion
by taking a contrary sequence of original prime labels.
\end{proof}

\begin{lemma}\label{lem:fx-diverge}
Write \(t_{ia}>0\) for the coefficients of the reduced
expression and \(N_{ia}\) for its quotient norms, with
zero assigned to removed labels. Then
\(J_i=\sum_a t_{ia}N_{ia}\to\infty\).
\end{lemma}
\begin{proof}
Otherwise the sum for the original integral expression
is bounded as well by the finite reduction. In particular
all its individual \(N\)'s are bounded. If \(A\) is listed,
Lemma~\ref{lem:fx-negativeA} bounds the sum of negative
\(T_A\)'s in absolute value with multiplicities. Their
signed total is \(\lambda_A(\operatorname{pr}_W D_0)\), since
\(\lambda_A\pi_i=\lambda_A\) on \(W\) by \(AL=0\).
Here we sum over the original integral expression, extending the
coefficient by zero on the removed labels and the fixed list.
Thus the positive sum is bounded as well.

For the movable prime the two-block estimate leaves at most
one unbounded coefficient. If it exists, its direction \(u\)
is different from \(A\). Use the test \(b_i\in B_u\cap C_i\)
of Section~\ref{sec:pair-tests} for that single direction.
If all coefficients are bounded, use any \(b\) with
\(A^2b,Ab^2>0\) and take \(b_i=\pi_i b\). In the original
product \(H_i b_i\mathcal M_i\), the discarded summands
annihilate \(W\), \(Hb_i L=0\), and \(b_i u=0\) whenever
the unbounded coefficient occurs. The remaining terms are
bounded, contrary to \eqref{eq:fx-unboundedtest}.
\end{proof}

Divide by \(J_i\) and pass to a subsequence on which all
the normalized weights and all needed directions converge.
Retain the labels for which \(t_{ia}N_{ia}/J_i\to b_a>0\).
The labels with zero limiting weight are omitted only in
this relation. The limits of retained labels satisfy
\(\sum b_a y_a=0\), by linearity
and boundedness of the lift to \(Y\).
In detail, denote labels by \(j\) temporarily, use the direct
projection to \(W\), and write \(\pi_i\) for orthogonal
projection along \(L\). Let \(T_i=(1-\sum_a u_a\lambda_a)\pi_i\).
Then
\[
 \sum_{N_{ij}>0}\frac{t_{ij}N_{ij}}{J_i}\,
          \frac{Y_{ij}}{N_{ij}}
   =\frac{T_i(\operatorname{pr}_W D_0)}{J_i}\longrightarrow0 .
\]
The vectors \(Y_{ij}/N_{ij}\) are bounded and have norm at
least one, and \(\sum b_j=1\). For each retained label
\[
 0<\frac{H^2\widehat E_{ij}}{N_{ij}}
 \le\frac{H^2\pi_i(\operatorname{pr}_W D_0)}
           {t_{ij}N_{ij}}=O(J_i^{-1}),
\]
since all lifted degrees are nonnegative and the numerator
is bounded. In particular \(H^2\widehat E=o(N)\).

\section{Limits after simultaneous projection}
\label{sec:limits}
The following argument uses two kinds of normalization.
The movable directions were normalized by volume in
Section~\ref{sec:ac-propagate}. Here the divisor of the
birational system has a fixed total class, and we divide
individual prime classes by quotient norms. The weights in
the resulting relation record these norms. In particular
the terms retained in a relation depend on the current
pair of subspaces \(L,U\).

Call a retained term ordinary if all \(T_a/N\) are bounded,
and divergent otherwise. In the second case a unique coefficient
dominates. For that term alone write the leading contribution
as \(Tu\), with \(T>0\) and \(u=\pm u_a\), keeping the listed
directions fixed.

\begin{lemma}\label{lem:fx-transverse}
Every retained limit \(y\) lies in \(B\cap C\).
For an ordinary term \(A^2y=0\).
\end{lemma}
\begin{proof}
We first show \(\theta_a(y)\le0\) for every listed index.
For an ordinary term, \(H^2\widehat E/N\to0\) implies
\(A^2y=0\) because \(A^2\) kills \(U\).

Consider an ordinary term and an entry \(u_a\ne A\).
If \(m=Eu_a^2\ge\epsilon N\) along a subsequence, we
have \(Ew^2\ge-O(N)\) and \(Eu_aw=O(N)\) for unit
\(w\in C_i\), since \(q_P|_{C_i}\le0\) and \(Pu_a=0\).
Surface index off \(u_a\) gives
\[
 |HEw|\le \frac{|HEu_a|}{m}
 \left(|Eu_aw|+\sqrt{(Eu_aw)^2-m Ew^2}\right).
\]
The bracket is \(O(N)\) and \(HEu_a\ne0\).
Eventually neither of the two signed approximating
lifts comes from \(E\), since their quotient norms divided by
the norms of their lifts tend to zero, whereas this ratio
is bounded below for the present term. Hence both lifts have
nonnegative pairing with \(HE\) by proper intersection.
Applying the estimate to their errors after positive rescaling
gives \(0\le\pm HEu_a+o(|HEu_a|)\) for both signs, impossible.

For a divergent ratio at \(u\), including \(u=\pm A\),
write \(\theta=u^2\), \(\lambda=\lambda_u\),
\(E=Tu+V_0-P\) with \(V_0=O(N)\). Projection off
\(u+d\), with \(d\) the lifted dual vector, gives
\(Eu_b^2\le O(N^2/T)\) for all other indices \(b\).

Indeed \(E(u+d)^2\ge2T-O(N)\) and \(Eu_b(u+d)=O(N)\).
For a dominant \(u=\pm A\), if its coefficient in the
original sign is negative, use Lemma~\ref{lem:fx-negativeA}.
For a positive coefficient \(T\), the identity
\(H^2\widehat E/N=o(1)\) gives
\(2(A^2H)T/N+\theta_A(Y)/N=o(1)\) after normalizing
\(\lambda_A(H)=1\). This gives the desired sign.

It remains to treat a dominant \(u\) different from
\(\pm A\). Take \(b_i\in B_u\cap C_i\) from
Section~\ref{sec:pair-tests}.
Suppose \(m=\theta(E)\ge\epsilon N\) at the divergent index.
Apply \eqref{eq:vr-transport} with this sign of \(u\).
Since \((1+N)^3=o(T^2N)\), it gives
\[
 E(D')^2\ge 3T^2m-O((1+N)^3)\to+\infty,\quad
 EuD'=2Tm>0 .
\]
Transport gives \(HED'\ge0\) eventually. For empty \(I_0\)
this uses the same transport estimate with \(D'=E\).
Consequently \(HEu>0\) by surface index.

Write \(t=-H u^2>0\), \(\tau=\lambda(H)\),
\(a=T/m\), \(q=HEu/m=\tau-ta>0\).
With this bounded test set
\[
 z'=V_0/m-\frac{HV_0 b_i}{m H b_i^2} b_i .
\]
Then \(\theta(z')=1,\ \lambda(z')=0,\ Hz'b_i=0\).
Since \(z'\in C_i\), \(HPz'=0\) and
\(E(z')^2\ge-O(N)\). Both \(u,z'\) lie in the negative
definite \(q_H\)-orthogonal complement of \(b_i\). They are
independent by their \(\theta\)-values and \(Huz'=\tau\).
The Gram determinant gives \(H(z')^2<-\tau^2/t\).
Directly from the definition,
\(HEz'/m=a\tau+H(z')^2,\ Euz'=T\).
In particular \(Eu(z'-au)=0\) and
\[
 -HE(z'-au)/m=-H(z')^2-ta^2
        >(\tau-ta)(\tau/t+a).
\]
Apply Cauchy--Schwarz in the negative semidefinite complement
of \(u\) for \(q_E\) to \(H-qu\) and \(z'-au\).
Indeed \(-E(H-qu)^2=q^2m-EH^2\le q^2m\).
Combining gives
\[
 q(\tau/t+a)<-HE(z'-au)/m
 \le q\sqrt{a^2-E(z')^2/m}\le q\sqrt{a^2+O(1)} ,
\]
impossible since \(\tau/t>a\to\infty\).
This proves the signs, and equality follows in the relation.

More explicitly \(\theta_a(Y)=\theta_a(E)\), every
\(\theta_a(y)\le0\), and \(\sum b_j\theta_a(y_j)=0\)
with strictly positive weights. Thus \(\theta_a(y)=0\)
for every retained term and every \(a\). Since
\(\lambda_a(y)=0\) by definition and the normalized rows
give \(y\in C\), we have \(y\in B\cap C\).
\end{proof}

\subsection{Removing all large corrections at once}

We now compare the corrections with the size of the transverse
part. There is no required comparison among the different
large coefficients. Use \(L_I,K_I,D_I\) of Lemma~\ref{lem:stop}
for any sublist \(I\), with a single fixed late \(H_*\).
For each retained term put
\[
 I=\{j:p_j/N\to\infty\},\qquad
 x=-\sum_{j\notin I}(\lim p_j/N)f_j .
\]
Take extended limits of all these ratios, and also of
\(p_j/N'\) below for every surviving reduced label outside
the fixed list. Write \(h_i=HE/\|HE\|\). For an unbounded
label abbreviate \(e=e_E,\ h=h_E\).

\begin{lemma}\label{lem:single}
For any reduced surviving label outside the fixed list put
\(N'=\|E\bmod L\|\). Then \(N'\gg1\) and \(HE^2\ge-O(N')\).
Let \(I'=\{j:p_j/N'\to\infty\}\). If \(I'\ne\varnothing\),
then \(E\in\mathcal P\), so \(h(L+U)=0\) by \eqref{eq:fx-invar}.
Writing \(Z_i=(E+\sum_{j\in I'}p_jf_j)/N'\to Z\), one has
\[
 K_{I'}\oplus L_{I'}=\ker h,\quad
 C\cap\ker h\subset K_{I'},\quad q_Z|_{K_{I'}}\le0.
\]
Under the same nonemptiness assumption on \(I'\), if
\(N'\) is bounded then \(\liminf h_i(\widehat E)\ge0\),
where \(h_i=HE/\|HE\|\).
\end{lemma}
\begin{proof}
The projection of the lattice modulo the rational subspace
\(L\) is discrete, and \(\widehat E\ne0\). Thus \(N'\gg1\)
and \(N'\le\|\widehat E\|\le C_1 N'\).
If \(I'=\varnothing\), use \(\|E\|=O(N')\) and the linear
bend estimate. Otherwise independence of the \(f_j\) gives
\(\|P\|\gg\max p_j\), so the unit limit \(e\) of \(E\)
is a nonzero nonpositive combination of these labels.
Lemma~\ref{lem:stop} gives a positive direction for \(q_e\).
Hence \(E\in\mathcal P\) and \(h(L+U)=0\).

For the linear bound put \(r=-HP^2\ge0\). For every unit \(w\),
\[
 |HPw|=|HP(w-\pi_i w)|
 \le\sqrt r\sqrt{-H(w-\pi_i w)^2}=O(\sqrt r)
\]
by negative definiteness on \(L\) and boundedness of the lifts.
As \(HE^2=H\widehat E^2-r\), the sharpened bend estimate
gives
\[
 r\le O((N')^2)+O(\|HE\|)
     \le O((N')^2)+O(N'+\sqrt r).
\]
Thus \(\sqrt r=O(N')\), and using the sharpened estimate once
more gives the assertion.

The \(Z_i\) are bounded. For \(k\in D_{I'}\cap\ker h\)
choose \(k_i\in D_{I'}\cap\ker h_i\) tending to \(k\).
In fact \(h\ne0\) kills \(L_{I'}\), so choose \(b\in D_{I'}\)
with \(h(b)\ne0\) and put \(k_i=k-h_i(k)b/h_i(b)\).
Surface index with the moving class \(H\) gives
\[
 0\ge\frac{Ek_i^2}{N'}=Z_i k_i^2+
      \sum_{j\in I'}\frac{p_j}{N'}(-f_j k_i^2).
\]
Each summand in the sum is nonnegative by the choice of the
\emph{fixed} space \(D_{I'}\). They are individually bounded,
so \(f_j k^2=0\) for every \(j\in I'\) and \(Zk^2\le0\).
Equations~\eqref{eq:vr-equal} and~\eqref{eq:vr-split} prove
all three assertions about the subspaces.

Finally keep \(I'\ne\varnothing\), suppose \(N'\) is bounded,
and assume that a subsequence has
a strictly negative limit for \(h_i(\widehat E)\).
After extraction write \(Z_i'=N'Z_i\to Z'\).
Here \(Z_i'-\widehat E=-\sum_{j\notin I'}p_j f_j\) lies
in \(L\) and is bounded since \(p_j=O(N')\) for these indices.
Thus \(h_i(Z_i'-\widehat E)\to0\) by \(h(L)=0\) and
\(h_i\to h\). Consequently \(h(Z')<0\).
Choose \(b\) with \(eb^2>0\).
By approximating vectors in \(\ker h\) by vectors in
\(\ker h_i\) we get \(q_e|_{\ker h}\le0\), so \(h(b)\ne0\).
By the splitting there is \(l\in L_{I'}\) with
\(Z'+l-h(Z')b/h(b)\in K_{I'}\).
As \(e\in L_{I'}\), the form \(q_e\) kills \(K_{I'}\).
Consequently \(E(Z_i'+l)^2/\|E\|\) has a positive limit
and \(HE(Z_i'+l)<0\) eventually. All coefficients added
to \(E\) on \(I'\) tend to infinity, contradicting
Lemma~\ref{lem:as-projected}.
\end{proof}

\begin{lemma}\label{lem:dominant-h}
Suppose a reduced unbounded label has
\(\widehat E=Tu+o(T)\) with \(T>0\) and \(u=\pm u_a\).
This includes \(N=0\) with exactly one nonzero coefficient.
Then \(E\in\mathcal P\) and \(h=h_E\parallel u^2\).
\end{lemma}
\begin{proof}
After extraction we may assume that \(\|P\|/T\) has an
extended limit. If it is infinite, the unit limit of \(E\) is
a nonzero nonpositive combination of the \(f_j\), by their
independence. Apply Lemma~\ref{lem:stop}. Otherwise take
\(P/T\to l\in L\). Since \(u\in U\) and \(U\cap L=0\), the
unit limit of \(E\) is a positive multiple of \(u-l\). For this polar
\(u\) is a nonradical null vector, since \(uL=0,\ u^2\ne0\).
In both cases the limiting polar has a positive direction.
Thus \(h(L+U)=0\), in particular \(h|_C\ne0\).
For \(k\in C\cap\ker h\), choose \(k_i\in C_i\cap\ker h_i\)
tending to it. Indeed, project \(k\) by \(\pi_i\) and correct
along \(\pi_i b\) for any \(b\in C\) with \(h(b)\ne0\).
On these vectors \(\widehat E k_i^2\le Ek_i^2\le0\).
Dividing by \(T>0\) and using \(\widehat E/T\to u\) gives
\(q_u|_{C\cap\ker h}\le0\). This argument requires no growth of \(T\).
The vector \(u\) belongs to this subspace and is null,
so \(u^2\) kills it. Both \(u^2\) and \(h\) vanish on
\(L\), giving the conclusion.
\end{proof}

\begin{lemma}\label{lem:fx-deep}
For a divergent retained term with dominant direction \(u\),
let \(\theta=u^2\), and take \(K=K_I\) if \(I\ne\varnothing\)
and \(K=\ker\theta\) otherwise. Then
\[
 K\oplus L_I=\ker\theta,\qquad C\cap\ker\theta\subset K,
 \qquad q_{y+x}|_K\le0 .
\]
Moreover \(Ay=0\) for each divergent term.
\end{lemma}
\begin{proof}
Write \(E=Tu+V_0-P\), with signed \(\lambda=\lambda_u\)
and \(\lambda(V_0)=0\). Set
\[
 Z_i=\frac{V_0-\sum_{j\notin I}p_j f_j}{N}
       \longrightarrow Z=y+x+\sum_{b\ne a}t_bu_b .
\]
On \(D_I\cap\ker\lambda\) the quadratic form \(q_u\)
vanishes identically. Moreover \(\theta\) is nonzero on
this space. Indeed it is nonzero on \(D_I\) since it kills
\(L_I\), and we can subtract a multiple of \(u\in D_I\)
to make \(\lambda\) vanish without altering \(\theta\).
By Lemma~\ref{lem:dominant-h} we can therefore approximate
any \(k\in D_I\cap\ker\lambda\cap\ker\theta\) by
\(k_i\in D_I\cap\ker\lambda\cap\ker h_i\). Now
\[
 0\ge Ek_i^2/N=Z_i k_i^2+
              \sum_{j\in I}(p_j/N)(-f_j k_i^2).
\]
The same sign argument as before gives \(k\in K_I\)
and \(Z k^2\le0\). Since \(u\in K_I\), subtracting
\(\lambda(k)u\) first gives
\(D_I\cap\ker\theta\subset K_I\).
For nonempty \(I\) apply \eqref{eq:vr-split}.
Thus in either case the asserted splitting holds and
\(q_Z|_{K\cap\ker\lambda}\le0\).

For \(b\ne a\), \(u_b\in K\cap\ker\lambda\) and
\(Zu_b=t_b\theta_b\) because \(y+x\in B\). This vector
\(u_b\) is null for \(q_Z\), so \(t_b\theta_b\) kills that
subspace. Take the dual vector \(d_b\) for the pair \(a,b\)
in Section~\ref{sec:pair-tests}. It lies in \(\ker\theta\).
Subtract its \(L_I\)-component to place it in \(K\), preserving
all \(\lambda\)- and \(\theta\)-values. Testing gives \(t_b=0\).
Now \(Z=y+x\) kills \(u\), and
\(K=(K\cap\ker\lambda)\oplus\R u\), proving the sign on \(K\).

If \(A\) is listed, \(y\in B\) already gives \(Ay=0\).
Otherwise \(A\in B\cap C\subset K\), since \(AU=AL=0\)
and \(\theta(B)=0\). Thus \(A^2y=A^2(y+x)\le0\) for each
divergent term. It is zero for the ordinary terms, so the
positive relation forces equality for every term. Hence
\(Ay=A(y+x)\) kills \(K\) by semidefiniteness and also kills
\(L_I\). Thus \(Ay\in\R\theta\), giving \(Ay^2=0\) since
\(y\in B\). By \eqref{eq:dsT}, \(Ay\in\R A^2\). These two
lines are distinct by Section~\ref{sec:pair-tests}, so \(Ay=0\).
\end{proof}

\section{Summing before taking the limit}
\label{sec:fx-sum}

Start with an admissible pair as in Section~\ref{sec:maxlists}.
The construction through the first enlargement works for every
such pair. We invoke maximality only after proving
Lemma~\ref{lem:ct-pivot}. Index the retained terms by \(\nu\)
and denote the limits of \(Y/N\) and the normalized weights by
\(y_\nu\) and \(b_\nu>0\), respectively. We have
\[
  \sum_\nu b_\nu y_\nu=0,\qquad
  y_\nu\in B\cap C,\quad \|y_\nu\bmod(L+U)\|=1,\quad A^2y_\nu=0 .
\]
For an ordinary term put
\[
 z=\lim\widehat E/N=y+\sum_a t_a u_a,\qquad
 t_a=\lim T_a/N .
\]
For a divergent term set \(z=y\) solely as notation for the
polar in Lemma~\ref{lem:fx-deep}. Let \(T_0\) be the span of
the \(y_\nu\) of the ordinary terms only. An empty span is zero.
The first step is to prove \(T_0\subset Z_*\). This will verify
condition (iv) for either enlargement, since both new spans
will be contained in \(L+U+T_0\).

\subsection{Testing all labels before passage to the limit}

\begin{lemma}\label{lem:fx-total}
For the current pair \(L+U+T_0\subset Z_*\). In particular
\(h_G(T_0)=0\) for every \(G\in\mathcal P\), even if \(G\)
has zero limiting weight.
\end{lemma}
\begin{proof}
Fix \(G\in\mathcal P\), write \(h=h_G\), and put
\(h_i=HG/\|HG\|\). For each different surviving label \(E\)
outside the fixed list, \(h_i(\widehat E)\ge0\). Indeed
\(\widehat E\) is \(E\) plus a nonnegative combination of fixed
labels, all distinct from \(G\) on the original model.
For the actual weights \(t_{i\nu}\) of the reduced expression
we have
\begin{equation}\label{eq:ct-actual}
 \sum_\nu t_{i\nu}h_i(\widehat E_{i\nu})
     =h_i\bigl(\pi_i(\operatorname{pr}_W D_0)\bigr)=O(1).
\end{equation}
Only the directly removed primes and the fixed list have
been omitted, since \(\pi_i\operatorname{pr}_W\) kills them.
In particular a surviving label outside that list with \(N=0\)
still occurs, as its lift has positive \(H^2\)-degree.
The coefficients in \eqref{eq:ct-actual} are the actual ones.
The limit \(t_{i\nu}N_{i\nu}/J_i\to0\) by itself would give
no control of a product with an unbounded \(T_a/N_{i\nu}\).

First suppose \(N(G)>0\) and all \(T_a(G)/N(G)\) are bounded.
Then \(N'=\|G\bmod L\|\asymp N(G)\), since
\(N(G)\le N'\le\|\widehat G\|=O(N(G))\). Rationality of \(L\)
and \(\widehat G\ne0\) give \(N'\gg1\), so \(N(G)\gg1\). We claim
\[
               \liminf_i h_i(\widehat G)/N(G)\ge0 .
\]
When \(N'\to\infty\), use \(h_i(\widehat G)\ge h_i(G)\ge-C\)
by proper intersection and the sharpened bend estimate.
For bounded \(N'\) the lift is bounded whereas \(G\) is
unbounded. Hence \(\|P\|\to\infty\) and some \(p_j/N'\)
tends to infinity after extraction. The last assertion of
Lemma~\ref{lem:single} gives the claim in this case too.

Divide \eqref{eq:ct-actual} by \(J_i\to\infty\). The negative
part of the summand for \(G\) is bounded by
\(o(1)t_{iG}N(G)/J_i\le o(1)\). All other summands are
nonnegative, so every summand tends to zero. For each ordinary
retained term we obtain
\[
  0=\lim_i\frac{t_{i\nu}N_{i\nu}}{J_i}
       h_i\!\left(\frac{\widehat E_{i\nu}}{N_{i\nu}}\right)
   =b_\nu h(z_\nu)=b_\nu h(y_\nu)
\]
by \(h(U)=0\). This gives \(h(T_0)=0\).

Otherwise, if \(N(G)>0\), the two-block estimate gives one
coefficient with \(T=|T_a(G)|\) and \(T/N(G)\to\infty\).
All the others and \(Y\) are \(O(N(G))\).
If \(N(G)=0\), then \(Y=0\) and exactly one coefficient
is nonzero since \(H^2\widehat G>0\). Take its absolute
value for \(T\). In both cases fix the index and sign by
extraction. We have \(\widehat G=Tu+o(T)\) for \(u=\pm u_a\),
with zero error in the second case. Lemma~\ref{lem:dominant-h}
now gives \(h\parallel u^2\), which kills \(B\supset T_0\).
Thus no assumption on the weight of \(G\) was needed.
\end{proof}

\subsection{The first possible enlargement}

\begin{lemma}\label{lem:ct-pivot}
If a fixed retained label \(E\) satisfies \(Ay=0\) and
\(\ell_E(y)<0\), adjoining \(E\) to the first list gives an
admissible pair \((L^+,U)\) with \(m(L^+,U)=m(L,U)+1\).
If there is no such label, then for every fixed retained
label with \(Ay=0\) we have
\[
                 \ell_E(T_0+U)=0 .
\]
\end{lemma}
\begin{proof}
A fixed retained label \(E\) has constant \(N>0\).
It is ordinary since \(\pi_i E\) is bounded. Write
\(P_\infty=\lim(\pi_i E-E)\in L\), so \(Nz=E+P_\infty\).
Since \(\theta_a\) and \(A^2\) vanish on \(L+U\), we have
\(\theta_a(E)=N\theta_a(y)=0\) and \(A^2E=NA^2y=0\).

We first check \(\ell_E(U)=0\). If \(A\) is listed and
\(AE\ne0\), then \(\ell_E=AE/\|AE\|\) and \(A^2E=0\).
If \(AE=0\), already \(HEA=0\). For any other \(u_a\)
both labels in \eqref{eq:signed-lifts} are unbounded and
distinct from \(E\). Their lifts add only primes in the fixed
list, also distinct from \(E\). Hence
\[
 0\le \frac{HE}{\|HE\|}(s_i^\pm\pi_i G_i^\pm)
                      \longrightarrow \pm\ell_E(u_a).
\]
This proves the required vanishing. Now \(q_E\) is nonpositive
on \(\ker\ell_E\), and \(u_a\) is null there. Thus
\[
          Eu_a=\lambda_a(E)\theta_a\in\R\ell_E .
\]
If any \(\lambda_a(E)\ne0\), then \(\ell_E\) kills \(B\),
in particular \(T_0\). Otherwise \(E\in B\) and every
\(T_a=\lambda_a(E)=0\). In this case \(E+P_\infty=Ny\).

Suppose \(Ay=0\) and \(\ell_E(y)<0\). Since \(y\in B\),
only the latter case is possible. In particular
\[
          E=Ny-P_\infty\in B\cap R\cap(T_0+L).
\]
Here \(AE=0\) follows from \(AL=0\). We verify the four
conditions of Section~\ref{sec:maxlists} for \(L^+=L+\R E\).

\smallskip\noindent
\emph{The fixed list and its projections.}
The positive norm \(N\) gives \(E\notin L+U\). Thus \(E\)
is a new fixed label in \(R\), and \(L^+\) is rational. Write
\(P_\infty=\sum_j p_j^\infty f_j\). In the enlarged limiting
matrix add \(p_j^\infty\) times column \(j\) to its last column
for every old \(j\). Since \(E+P_\infty=Ny\) and \(y\in C\),
this gives
\[
 \begin{pmatrix}
     M & (-\ell_j(E))_j\\
     (-\ell_E(f_k))_k & -\ell_E(E)
 \end{pmatrix}
 \ \longmapsto\
 \begin{pmatrix}
     M & 0\\
     (-\ell_E(f_k))_k & -N\ell_E(y)
 \end{pmatrix}.
\]
The last diagonal entry is positive, including when the old
list is empty. The full matrix is invertible. Lemma~\ref{lem:lift}
therefore proves (i) for \emph{all} principal blocks, including
those using \(E\) and only some old labels. The enlarged
projections \(\pi_i^+\) are uniformly bounded and still add
nonnegative corrections to every prime outside the new list.

\smallskip\noindent
\emph{The second list and its two signs.}
Since \(E\in B\), \(L^+U=0\). The vectors and their ranks
are unchanged, proving (ii). The image of \(\pi_i^+\) is
\(C_i^+=C_i\cap\ker(HE)\), which contains \(U\). Moreover
\(v-\pi_i v\in L\subset L^+\) for every \(v\). Hence
\(\pi_i^+\pi_i=\pi_i^+\) and \(\pi_i^+|_U=1\).
For the very same labels and scalars as in \eqref{eq:signed-lifts},
\[
 s_i^\pm\pi_i^+G_i^\pm\mp u_a
      =\pi_i^+\bigl(s_i^\pm\pi_i G_i^\pm\mp u_a\bigr)\longrightarrow0 .
\]
The labels remain unbounded in \(W\), so neither is the
new fixed label. This proves (iii) without a bound on the scalars.

\smallskip\noindent
\emph{All limiting covectors.}
We have \(L^++U\subset L+U+T_0\subset Z_*\) by
Lemma~\ref{lem:fx-total}. Thus (iv) holds for the same family
\(\mathcal P\). Since \(E\in R\setminus(L+U)\), the integer
in \eqref{eq:list-bound} increases by one. The new quotient
norm of \(E\) is zero. Its former positive weight was needed
only to construct the enlargement.

Suppose now that no such enlargement is possible and \(Ay=0\).
If \(E\notin B\), the assertion has already been proved.
Otherwise \(HEU=0\) identically, so for every other retained
term \(G\), including a divergent one, we have
\(HE Y_G=HE\widehat G\ge0\). Dividing by \(\|HE\|N(G)\)
gives \(\ell_E(y_G)\ge0\). For \(E\) itself this sign
follows from the absence of a negative value as in the first
alternative. Evaluating the positive relation on \(\ell_E\)
forces equality on every summand, as claimed.
\end{proof}

Now take the pair maximizing \(m(L,U)\) in
Section~\ref{sec:maxlists}. Maximality rules out the first
alternative of Lemma~\ref{lem:ct-pivot}. We use the vanishing
in its second alternative.

\subsection{The subspaces on which the polar inequalities hold}

For a retained term use \(I,x\) as in Lemma~\ref{lem:fx-deep}
and write
\[
  x=-\sum_{j\in J} c_jf_j,\qquad
  J=\{j:0<c_j=\lim p_j/N<\infty\}.
\]
Thus \(I\) accounts for the larger scales and \(J\) only for
the finite positive shifts. The sets and coefficients depend
on the term. Set \(r=z+x\).

\begin{lemma}\label{lem:ct-space}
For each term there are a covector \(\psi\), possibly zero,
and a subspace \(K\) with
\begin{equation}\label{eq:ct-sub}
 K\oplus L_I=\ker\psi,\qquad
 K\subset K_I,\qquad C\cap\ker\psi\subset K,\qquad
 U\subset K,\qquad q_r|_K\le0.
\end{equation}
For each divergent term \(\psi=\theta\) at its dominant
index. For each ordinary term with \(Ay\ne0\) we can take
\(\psi=Ay\), and \(z=y\). For each ordinary term with
\(Ay=0\), one has \(\psi(T_0)=0\), and we can take
for a fixed label. For an unbounded label take \(\psi=h\) if
\(E\in\mathcal P\), and \(\psi=0\) otherwise. The latter case
occurs only when \(I=\varnothing\) and the limiting polar is
nonpositive on \(W\).
\end{lemma}

\begin{proof}
The divergent case is Lemma~\ref{lem:fx-deep}, since
\(UL=0\) and every \(\theta\) kills \(U\). For ordinary
terms \(N\asymp\|E\bmod L\|\gg1\). Thus \(I=I'\) in Lemma~\ref{lem:single} for these terms.
When \(I\ne\varnothing\) the largest group of corrections gives a positive direction
for the polar at the unit limit of \(E\) by Lemma~\ref{lem:stop}.
Thus \(E\in\mathcal P\) and \(h(L+U)=0\). Lemma~\ref{lem:single}
gives \eqref{eq:ct-sub} with \(\psi=h,\ K=K_I\), since
\[
        \frac{E+\sum_{j\in I}p_jf_j}{N}\longrightarrow r .
\]
Here \(U\subset K_I\) follows from \(UL=0\).
For \(I=\varnothing\), \(E/N\to r\ne0\).
The polar at \(r\) has positive index at most one.
For \(Ay=0\) take the covectors in the statement and
\(K=\ker\psi\). Surface index on the moving orthogonal
spaces gives the required sign, and the vanishing of
\(\psi\) on \(T_0+U\) follows from
Lemmas~\ref{lem:fx-total} and~\ref{lem:ct-pivot}
and \eqref{eq:fx-invar}. These same vanishings hold for
\(Ay=0\) when \(I\ne\varnothing\).

Suppose \(Ay\ne0\). Then \(A\) is unlisted, so \(U\subset R\),
\(A\in B\cap C\).
We have \(rA=Ay\ne0,\ rA^2=0\). If \(I=\varnothing\),
the orthogonal space of this nonradical null vector for
\(q_r\) is \(\ker(Ay)\) and is nonpositive. Thus we take
\(K=\ker(Ay)\). If \(I\ne\varnothing\), then \(A\in K_I\).
Nonpositivity on \(K_I\) implies that \(Ay\) kills \(K_I\),
and \(Ay\) also kills \(L_I\), giving
\(K_I\oplus L_I=\ker(Ay)\) by dimension.
In both cases \(u_a\in K\) is null for \(q_r\), with
\(ru_a=t_a\theta_a\). Hence \(t_a\theta_a\) vanishes on
\(K\) and \(L_I\), so lies in \(\R Ay\).
If \(t_a\ne0\), then \(Ay\parallel\theta_a\), whence \(Ay^2=0\)
because \(y\in B\). By \eqref{eq:dsT}, \(y\in\R A+R\), forcing
\(\theta_a\parallel A^2\). This contradicts \eqref{eq:dssquare}
on the span of \(u_a\) and \(A\). Thus all \(t_a\) vanish.
\end{proof}

One consequence of \eqref{eq:ct-sub} will also be used for
several terms at once. For any sublist \(D\supset I\cup J\)
with \(\psi(L_D)=0\), the limiting projection in
Lemma~\ref{lem:lift} satisfies
\begin{equation}\label{eq:ct-shift}
 w\in\ker\psi,\quad w'=\Pi_D w
       \quad\Longrightarrow\quad w'\in K,\qquad z(w')^2\le0 .
\end{equation}
Indeed \(w'\in\ker\psi=K\oplus L_I\). The rows on \(I\)
kill both \(w'\) and \(K\subset K_I\), so the \(L_I\)-component
vanishes by invertibility. The rows on \(J\) also kill \(w'\).
Thus \(z(w')^2=r(w')^2+\sum_{j\in J}c_jf_j(w')^2\le0\).

Set \(S=(T_0+\R A)\cap R\). We claim
\begin{equation}\label{eq:ct-S}
                       S\subset B\cap C\cap K
             \quad\text{for every retained term.}
\end{equation}
If \(A\) is listed then \(B\subset R\) and \(S=T_0\).
Otherwise \(A\in B\cap C\), so again \(S\subset B\cap C\).
It suffices by \eqref{eq:ct-sub} to verify \(\psi(S)=0\).
This holds for a divergent term because \(\theta(B)=0\), and
for \(Ay\ne0\) because \(Ay\) kills \(R\). In the remaining
case \(\psi(T_0)=0\), so only the value at an unlisted \(A\)
needs checking. Then \(U\subset R\), hence \(Ar=0\).
For fixed \(E=Nr\) we have \(AE=0\), so \(\ell_E(A)=0\).
For an unbounded label with \(\psi=h\) we have
\(h(A)=0\) since \(A\in Z_*\), whether or not \(A\) is listed.
This proves \eqref{eq:ct-S}.

For \(d\in B\cap C\cap K\) there is a decomposition into
nonpositive summands
\begin{equation}\label{eq:ct-eq}
               yd^2=rd^2+\sum_{j\in J}c_j f_jd^2\le0.
\end{equation}
Indeed \(dU=0\), \(q_r|_K\le0\), and
\(q_{f_j}|_{\ker\ell_j}\le0\). For \(d\in S\) the positive
relation gives \(\sum_\nu b_\nu y_\nu d^2=0\). Thus for
every such \(d\) and each term \emph{all} the summands in
\eqref{eq:ct-eq} are zero.

\begin{lemma}\label{lem:ct-equality}
Fix a term. As \(d\) ranges over the vectors of
\(B\cap C\cap K\) with \(yd^2=0\), the covectors \(yd\)
lie in a fixed space of dimension at most one.
If \(\psi(f_j)=0\) for each \(j\in J\), then
\[
                  yd\in\R\psi,\qquad
                  df_j=0\quad(j\in I\cup J).
\]
\end{lemma}
\begin{proof}
A vector with zero square for a semidefinite form on a
subspace pairs to zero with that whole subspace. Apply this
to the summands of \eqref{eq:ct-eq}, on \(K\) and
\(\ker\ell_j\), respectively. Since \(d\in K_I\), the
covector \(rd\) kills \(L_I\) as well as \(K\). Thus
\[
          rd=\rho\psi,\qquad
          f_jd=\eta_j\ell_j\quad(j\in J).
\]
If \(\psi=0\), take \(\rho=0\). As \(Ud=0\), we get
\[
      yd=\rho\psi+\sum_{j\in J}c_j\eta_j\ell_j .
\]
For \(k\in J\), \(ydf_k=\eta_k\ell_k(y)=0\). Thus \(yd\)
annihilates \(L_J\). Composing with the limiting projection
of Lemma~\ref{lem:lift} removes every correction simultaneously and gives
\begin{equation}\label{eq:ct-projection}
           yd=(yd)\circ\Pi_J=\rho\,\psi\circ\Pi_J .
\end{equation}
This proves the dimension bound. If \(\psi(L_J)=0\), then
\(yd=\rho\psi\). The rows \(\ell_j\) for \(j\in J\) are
independent and \(c_j>0\), so all \(\eta_j=0\). For \(j\in I\)
we already have \(df_j=0\) from \(d\in K_I\).
\end{proof}

\subsection{Eliminating the divergent and nonradical terms}

We need the following consequence of \eqref{eq:dssquare}
on the summand.
\begin{equation}\label{eq:listedtest}
 d\in B\cap\mathcal T_W,\quad d^2=\sum_a e_a u_a^2
                         \quad\Longrightarrow\quad d=0 .
\end{equation}
Indeed \(d+\sum_a\sqrt{-e_a}\,u_a\) lies in \((\mathcal T_W)_{\C}\)
and has square zero by \(dU=0\) and pairwise annihilation.
It vanishes, and \(B\cap U=0\).

\begin{lemma}[A sign test after projection]\label{lem:null-sign}
In a fixed cubic space let \(H_i\to D\), \(DL=0\), and let
\(\pi_i\) be bounded \(q_{H_i}\)-orthogonal projections along
\(L\). Suppose \(E_i\) is fixed modulo \(L\),
\(D^2E_i=0\), \(DE_i\ne0\), \(H_i^2E_i>0\) and
\(q_{E_i}\) has positive index at most one. If
\(q_{\pi_i E_i}\le q_{E_i}\) on the image of \(\pi_i\),
then \(H_iDE_i>0\) eventually.
\end{lemma}
\begin{proof}
Omit \(i\) and set \(Z=\pi E\). Since \(DE\) is fixed, choose
a fixed \(x\) with \(DEx=1\) and put \(w=\pi x\).
Both \(Z,w\) are bounded, \(DEw=1\), and
\[
 HEw=HZw=1+o(1),\qquad Ew^2\ge Zw^2\ge-C .
\]
Write \(t=HDE\to0\). The vector \(H-tw\) is orthogonal to
the nonradical null vector \(D\) for \(q_E\). Hence
\[
 0<H^2E\le2tHEw-t^2Ew^2\le2t(1+o(1))+Ct^2,
\]
excluding \(t\le0\) for all sufficiently large indices.
\end{proof}

\begin{lemma}\label{lem:outside}
For an ordinary retained term with bounded \(N\) and \(Ay\ne0\),
one has \(AHy>0\) at every sufficiently late index.
\end{lemma}
\begin{proof}
Lemma~\ref{lem:ct-space} gives \(z=y\). The lift is bounded,
so discreteness allows us to fix \(E\bmod L\) after extraction.
Then \(N>0\) is constant, \(AE=NAy\ne0\) and \(A^2E=0\).
On \(C_i\) the added primes have nonpositive polar by
surface index. Lemma~\ref{lem:null-sign} with \(D=A\)
gives the assertion. The argument applies on every subsequence.
\end{proof}
\begin{lemma}\label{lem:ct-elimination}
For the maximal pair all retained terms are ordinary,
\(T_0\subset R\), and every \(z=y\).
\end{lemma}
\begin{proof}
Form the vector
\[
 D=\sum_{\nu\ {\rm divergent}} b_\nu y_\nu
       =-\sum_{\nu\ {\rm ordinary}} b_\nu y_\nu .
\]
The two expressions put \(D\) in \(R\) and \(T_0\),
respectively, by Lemma~\ref{lem:fx-deep} and the relation.
For every
divergent term, apply Lemma~\ref{lem:ct-equality} at
\(d=D\in S\) with \(\psi=\theta\). Since \(\theta(L)=0\),
we get \(yD\in\R\theta\). Summing these conclusions yields
\(D^2\in\langle\theta_a\rangle\). Since \(D\in B\cap R_W\),
\eqref{eq:listedtest} gives \(D=0\).
If there are divergent terms they therefore form their own
positive relation. For each of them \(B\cap C\subset K\) by
\eqref{eq:ct-sub}. Thus \eqref{eq:ct-eq} holds on \(B\cap C\)
and equality there follows from this new relation. Applying
Lemma~\ref{lem:ct-equality} to each divergent term at its own
\(d=y\in B\cap R_W\) gives \(y^2\in\R\theta\),
forcing \(y=0\) by \eqref{eq:listedtest}, a
contradiction.

We next show that each term with \(Ay\ne0\) satisfies
\(AHy>0\) for all sufficiently late indices. For such a
term \(z=y\) and \(\psi=Ay\) by Lemma~\ref{lem:ct-space}.
When \(N\) stays bounded, apply Lemma~\ref{lem:outside}.
Otherwise pass to \(N\to\infty\). Then
\(\|E\bmod L\|\asymp N\) and Lemma~\ref{lem:single} gives
\(HE^2\ge-O(N)\). By \(H\widehat E P=0\),
\[
             H\widehat E^2=HE^2-HP^2\ge-O(N).
\]
Divide by \(N^2\) to get \(Ay^2\ge0\).
Since \(A^2y=0\), the Lorentzian quotient of \(q_A\)
gives \(y=\alpha A+p\) with \(p\in R,\ \alpha\ne0\).
Now \(p\in S\) and \(\psi=\alpha A^2\) kills \(L\).
At \(d=p\), Lemma~\ref{lem:ct-equality} yields
\(p^2=yp=c A^2\) for some \(c\in\R\), and therefore
\((p+\sqrt{-c}\,A)^2=0\). Apply \eqref{eq:dssquare} on
\(\mathcal T_W\) to obtain \(p=0\).

As \(A\) is unlisted, \(q_A\) has rank at least three.
Choose \(w\in\ker A^2\) with \(Aw^2<0\), using the
Lorentzian quotient. Adding an element of \(L\subset R\)
places \(w\) in \(C\) without changing these conditions.
Then \(w\in K\) because \(\psi=\alpha A^2\).
The identity
\[
   \alpha Aw^2=yw^2=rw^2+\sum_{j\in J}c_j f_jw^2\le0
\]
uses \(z=y\) and only \(w\in C\cap K\). Thus
\(\alpha>0\) and \(AHy=\alpha HA^2>0\).
Pairing the positive relation with \(AH\) at one sufficiently
late index excludes all terms with \(Ay\ne0\).
Consequently \(T_0\subset R\) and \(S=T_0\).

If any \(t_a\ne0\), then \(u_a\in K\) is null for \(q_r\)
with \(ru_a=t_a\theta_a\). This covector kills \(K\)
by semidefiniteness and kills \(L_I\) since \(UL=0\).
Hence \(\psi\ne0\) and \(\psi\) is proportional to
\(\theta_a\). In particular \(\psi(L)=0\), so applying
Lemma~\ref{lem:ct-equality} at \(d=y\in S\) gives
\(y^2\in\R\theta_a\), impossible by \eqref{eq:listedtest}
since now \(y\in B\cap R_W\). This proves \(z=y\)
for every retained term.
\end{proof}

\subsection{Opposite rays and the second enlargement}

\begin{lemma}\label{lem:ct-pairs}
Every retained term has a retained term on the opposite ray.
For every unbounded retained label,
\[
 y^2\parallel h,\qquad y^3=0,\qquad
 y^2(L)=0,\qquad q_y|_{\ker y^2}\le0 .
\]
\end{lemma}
\begin{proof}
Since \(T_0=S\), Lemma~\ref{lem:ct-equality} yields
\(yT_0\subset\R y^2\) for every term, using \(y^2\ne0\).
This includes the fixed labels, since \eqref{eq:ct-projection}
does not require \(\psi(L_J)=0\). If two independent
terms \(y,y'\) had \(yy'\ne0\), all three products
\(y^2,yy',(y')^2\) would be proportional. The square
map on their complex span would then be one scalar binary
quadratic times a fixed covector. Its nontrivial zero
contradicts \eqref{eq:dssquare} on \((R_W)_{\C}\).
Thus \(yy'=0\) for
independent terms. Multiplying the positive relation by \(y\)
now gives
\(\sum_{\nu:y_\nu\in\R y} b_\nu s_\nu=0\)
where \(y_\nu=s_\nu y\) in this sum. Since
\(\|y_\nu\bmod(L+U)\|=\|y\bmod(L+U)\|=1\), all
\(s_\nu=\pm1\). As \(y\) itself occurs, so does \(-y\).

For an unbounded retained label \(\psi=0\) is impossible,
since Lemma~\ref{lem:ct-equality} at \(d=y\) would give
\(y^2=0\). Thus \(\psi=h\), and \(h(L+T_0)=0\) by the
invariant and Lemma~\ref{lem:fx-total}. The same equality
lemma gives \(y^2\parallel h\) and \(yf_j=0\) for
\(j\in I\cup J\). This proves \(y^3=0\) and \(y^2(L)=0\).

For \(w\in\ker y^2=\ker h\) take \(w'=\Pi_{I\cup J}w\).
The difference \(w'-w\) is killed by \(y\), so \eqref{eq:ct-shift}
gives \(yw^2=y(w')^2=z(w')^2\le0\).
\end{proof}

\begin{lemma}\label{lem:ct-fixed}
An opposite pair cannot contain a fixed label.
\end{lemma}
\begin{proof}
For a fixed label \(E\) the limiting lift
\(Ny=E+\lim P\) is a nonzero positive combination of
fixed projected labels, retaining only the positive
coefficients. These all pair strictly positively with
\(H_*^2\) at one common sufficiently late index. Thus
two fixed labels cannot be opposite.

Suppose one label \(f_0\) is fixed with an unbounded opposite.
Write its limiting lift as \(v=f_0+\sum_{j=1}^m a_jf_j\),
\(a_j>0\), renumbering just the positive shifts.
All these labels lie in \(R\), since \(v\in T_0\subset R\)
and all the shifts lie in \(L\). They are independent
by Lemma~\ref{lem:stop}. The opposite label gives, by
Lemma~\ref{lem:ct-pairs},
\[
 v^3=0,\qquad v^2(L)=0,\qquad q_v|_{\ker v^2}\ge0.
\]
The sign reverses because \(v\) is a negative multiple
of that label's limit. We have \(\ell_0(v)=0\) by
Lemma~\ref{lem:ct-pivot} and \(\ell_j(v)=0\) for \(j>0\)
since \(v\in C\). The principal block condition persists
on any sublist of shifts.

Put \(D=\langle f_0,\ldots,f_m\rangle\) and
\(K'=\bigcap_{j=0}^m\ker q_{f_j}\) on \(W\).
The equations \(v^3=0\), \(v^2(L)=0\) imply
\(v^2f_0=0\). Thus \(D+K'\subset\ker v^2\).
The sum is direct by negative definiteness of \(q_{H_*}\)
on \(D\subset R\). Inside \(\ker v^2\), impose the
\(m+1\) equations \(H_*f_jw=0\) for all these labels.
Their solutions have \(f_jw^2\le0\) by surface index.
Since \(vw^2\ge0\) and all coefficients are positive,
every \(f_jw^2=0\). On the orthogonal space of \(H_*\)
for \(q_{f_j}\), equality forces membership in
\(\ker q_{f_j}\), since \(H_*^2 f_j>0\).
Thus the entire solution space lies in \(K'\), proving
\[
        \dim K'\ge\dim\ker v^2-(m+1),\qquad
        D\oplus K'=\ker v^2 .
\]
These are all the support conditions of
Section~\ref{sec:fx-cover}. The polar \(q_v\) has rank
at least two since \(v\) is null and \(v^2\ne0\).
By Lemmas~\ref{thm:fx-exclude} and~\ref{thm:fx-fixed-null},
\(-v^2\) is nonnegative on the effective cones on a tail.
It vanishes at \(A\), since \(Av=0\). Thus
Theorem~\ref{thm:av-tangent} gives \(-v^2=\lambda A^2\), with
\(\lambda>0\) since \(Hv^2<0<HA^2\). But then
\(v+\sqrt{\lambda}\,A\) is a nonzero vector of square zero
in \(\mathcal T\), contradicting \eqref{eq:dssquare}.
\end{proof}

\begin{lemma}[Enlarging the second list]\label{lem:ct-adjoin}
For an admissible pair suppose two unbounded ordinary retained
labels \(G^+,G^-\) satisfy
\[
 z_+=y_+=u,\qquad z_-=y_-=-u,\qquad
 u\in B\cap C\cap R,\quad u^3=0,\quad u^2\ne0,\quad u^2(L)=0 .
\]
Assume \(q_{y_\pm}|_{\ker y_\pm^2}\le0\) for both signs and
\(T_0\subset Z_*\). Then adjoining \(u\) gives an admissible
pair \((L,U^+)\) with \(m(L,U^+)=m(L,U)+1\).
\end{lemma}
\begin{proof}
The two signs give opposite inequalities on the same
hyperplane \(J_u=\ker u^2\). By polarization \(q_u\) vanishes
on \(J_u\times J_u\). In a basis of \(J_u\) starting with \(u\),
extended by \(d\) with \(u^2d=1\), only the last row and
column can be nonzero. The minor on \(u,d\) has determinant
\(-1\), so the rank is exactly two.

We need \(uL=0\) as an identity of covectors. For each
\(f_j\) we have \(f_j\in J_u\), giving \(uf_j\in\R u^2\).
Also \(u\in C\subset\ker\ell_j\) and \(f_ju^2=0\). Since
\(q_{f_j}\) is nonpositive on \(\ker\ell_j\), it follows
that \(uf_j\in\R\ell_j\). These lines are distinct by
\(\ell_j(f_j)<0=u^2f_j\). Hence \(uf_j=0\) for every \(j\).
We have \(uU=0\) by \(u\in B\), and
\(\|u\bmod(L+U)\|=1\) by the normalization of \(y_+\).

Set \(U^+=U\oplus\R u\). For (i) the fixed list, \(M\),
\(C_i\) and \(\pi_i\) are unchanged. For (ii) the new
common kernel is \(B^+=B\cap\ker q_u\), which contains
\(L\) by the preceding calculation. The new entry belongs to
\(R\) and so cannot be \(A\). All ranks are computed on the
same \(W\). The formula of Section~\ref{sec:maxlists} for
the transverse lift applies with one more term, since the
rank-two decomposition gives \(\lambda_u(u)=1\) and
\(\lambda_u(L+U)=0\), while every old \(\lambda_a\) kills \(u\).

For (iii) all old signed limits persist with the same
projections. Write \(N_{i,\pm}>0\) for the two old quotient
norms. By ordinariness and the hypotheses on \(z_\pm\),
\[
          \frac{\pi_i G_i^+}{N_{i,+}}\longrightarrow u,\qquad
          \frac{\pi_i G_i^-}{N_{i,-}}\longrightarrow -u .
\]
These are positive rescalings. The labels are distinct.
Neither can serve an old direction, since two nonzero limits
of positive rescalings of the same sequence lie on the same
ray and \(u\notin L+U\).

Finally \(u=y_+\in T_0\subset Z_*\). Together with
\(L+U\subset Z_*\) this proves (iv) for \(L+U^+\). Since \(u\in R\setminus(L+U)\), the integer
\eqref{eq:list-bound} increases by one. For the new quotient
norms we have
\[
 \frac{\|G_i^\pm\bmod(L+U^+)\|}{N_{i,\pm}}
   =\left\|\frac{\pi_i G_i^\pm}{N_{i,\pm}}\bmod(L+U^+)\right\|
   \longrightarrow0 .
\]
The vanishing of these ratios is compatible with (iii),
which refers to lifts along \(L\) and imposes no lower bound
on the new quotient norms.
\end{proof}

\begin{proof}[Completion of the proof of Theorem~\ref{thm:dsreg}]
For the maximal pair, Lemma~\ref{lem:fx-diverge} and normalization
give a nonempty positive relation. Lemma~\ref{lem:fx-total}
gives \(T_0\subset Z_*\). Maximality excludes the first
alternative of Lemma~\ref{lem:ct-pivot}. By
Lemma~\ref{lem:ct-elimination} all terms are ordinary,
\(T_0\subset R\) and \(z=y\). Lemmas~\ref{lem:ct-pairs}
and~\ref{lem:ct-fixed} give two unbounded labels with limits
\(u,-u\) and the stated polar signs. Here \(u^2\ne0\) by
\eqref{eq:dssquare}. Lemma~\ref{lem:ct-adjoin} now contradicts
maximality. Both enlargements were tested on the original
reduced expression, without passing a positive relation from
one pair to another.
\end{proof}

\section{Smooth cubics and the absence of real singular points}
\label{sec:smooth-case}

\begin{corollary}[The smooth case]\label{cor:dsnoreal}
Fix the data \((\Lambda,F,c)\) of Theorem~\ref{thm:bounded}.
If \(Z_F\) is smooth over \(\C\), the threefolds realizing these
data form a projectively bounded collection. The same conclusion
holds if \(Z_F\) is singular over \(\C\) but has no real singular
point.
\end{corollary}
\begin{proof}
In both cases \(\Sigma_{\R}=\varnothing\), hence also
\(S_{\R}=\varnothing\). If boundedness failed, unit ample classes
on an escaping sequence would have a convergent subsequence.
Its limit would contradict \eqref{eq:intro-secant}, proved by
Proposition~\ref{prop:ac-bounded}(1) and Theorem~\ref{thm:dsreg}.
\end{proof}

The proof uses only the regular-limit argument. In particular,
the deformation conclusion of Corollary~\ref{cor:generalM}
in Cases I and II is independent of nef semiampleness.

\begin{example}\label{ex:threeplanes}
Let \(X\) be the intersection of three general divisors of
multidegree \((1,1,1)\) in \((\mathbb P^2)^3\), and let \(M\)
be its underlying oriented manifold. Bertini and adjunction give
a smooth threefold with trivial canonical bundle. Successive
applications of the Lefschetz hyperplane theorem give
\(\pi_1(X)=0\) and an integral basis \(A,B,C\) of \(H^2(X,\Z)\)
formed by the restricted hyperplane classes.
With the same letters for the ambient classes, we have
\([X]=(A+B+C)^3\). The normal sequence gives
\(c_2(T_X)=3(AB+BC+CA)\).
For \(D=xA+yB+zC\), the intersection ring gives
\[
 \begin{aligned}
     F_M(D)&=9\bigl((x+y+z)(xy+yz+zx)+xyz\bigr),\\
     c_M(D)&=36(x+y+z).
 \end{aligned}
\]
Put \(g=F_M/9\). At a critical point,
\(0=g_x-g_y=(y-x)(x+y+2z)\), and similarly for the other
two pairs. If the coordinates were pairwise distinct, the three
linear factors would vanish, forcing \(x=y=z\). After permuting the coordinates we may
therefore set \(x=y=t,\ z=u\). But \(g(t,t,u)=2t(t^2+3tu+u^2)\) is a
square-free binary cubic, so its two partial derivatives have no
common projective zero. Thus the plane cubic is smooth and hence
geometrically irreducible. Corollary~\ref{cor:dsnoreal} applies
to \((H^2(M,\Z),F_M,c_M)\). Thus \(\mathcal C(M)\) is finite.
The conclusion applies to every strict Calabi--Yau structure
on \(M\), whether or not a complete intersection presentation
is given.
\end{example}

\section{Square-zero classes, fixed divisors and nefness}
\label{sec:sgnef}

It remains to consider cubics with real singular points.
Here we first need the semiampleness theorem for nef divisors.

\subsection{Nef divisors and fibrations}
By a fibration we mean a surjective projective morphism with
connected fibers onto a normal variety of intermediate dimension.

We use the following known form of nef semiampleness
\cite[Proposition~2.6]{XLi}. It also follows from
\cite[Corollary~1.2]{NA} since numerical and linear equivalence
coincide on \(X\).

\begin{lemma}[Nef semiampleness]\label{lem:nonvanishing}
Every nef Cartier divisor on a simply connected strict
Calabi--Yau threefold \(X\) is semiample. In particular
\begin{equation*}
  D\ \text{nef Cartier},\quad D^3=c_2(X)D=0
  \quad\Longrightarrow\quad H^0(X,\mathcal O_X(mD))\ne0
  \ \text{for some }m>0 . \tag{NA}
\end{equation*}
For a nonzero rational nef class \(D\) with \(D^3=0\), the Stein
factorization of a free multiple gives a fibration onto a curve
if \(D^2=0\) and onto a surface otherwise. Thus every nonzero
rational nef class on a nonfibered \(X\) is big.
\end{lemma}

By \cite[Definitions~2.1 and~2.10, Corollary~8.3]{EFGMS} the
fibered threefolds form a bounded collection. Thus on an escaping
sequence we may discard finitely many terms and assume that
every threefold is nonfibered.

\subsection{The negative part at the boundary}

We use the decomposition of Section~\ref{sec:av-volume} also at
the pseudo-effective boundary. For \(H\) ample, subadditivity and
the definition of the asymptotic orders give
\[
 0\le N_\sigma(D+tH)\le N_\sigma(D),\qquad
 N_\sigma(D+tH)\longrightarrow N_\sigma(D)\quad(t\downarrow0).
\]
Thus convergence is coefficientwise on a fixed finite support.

\begin{lemma}[A volume test for a nonzero positive part]\label{lem:zero-positive}
Let \(D=P+N\) be the divisorial Zariski decomposition of a
pseudo-effective real class. For \(0\le Z\le N\) one has
\(N_\sigma(P+Z)=Z\). The components of \(N\) are numerically
independent. If \(P=0\), then \(\vol(H+sD)\) stays bounded for
\(s\ge0\) and any fixed ample \(H\).
\end{lemma}
\begin{proof}
Minimality gives \(N_\sigma(P+Z)\le Z\), and adding back
\(N-Z\) gives the reverse inequality. The components of \(N\)
form an exceptional family \cite[arXiv version, Definition~3.12,
Proposition~3.13 and Theorem~3.14]{Boucksom}. Thus they are
independent and their cone meets the closed movable cone only at zero.

If \(P=0\), write \(P_\sigma(H+sD)=H+B_s\), where
\(B_s=sN-N_\sigma(H+sD)\) belongs to that finitely generated
cone. An unbounded sequence of \(B_s\), divided by its norms,
would yield a common unit vector of the two cones. Hence
\(H+B_s\) is bounded. Its volume equals \(\vol(H+sD)\),
which proves the assertion by continuity.
\end{proof}

\begin{lemma}\label{lem:sgnef}
Let \(Y=P+Z\) be the divisorial Zariski decomposition of a
nonbig pseudo-effective class with \(Y^3=0\). If \(YF=0\) as
a covector for every component \(F\) of \(Z\), then \(Y\) is nef
and \(Z=0\). In particular every nonbig closed movable class
of cube zero is nef.
\end{lemma}
\begin{proof}
For \(Z=0\) this is \cite[Lemma~2.1]{LiI}, since
\(\vol(Y)=Y^3=0\). Suppose \(Z\ne0\). On a resolution of each
component of \(Z\), the restriction of \(Y\) is numerically zero
by surface index. If \(YC<0\) for a curve \(C\), choose a big
rational class \(B\) with \(B-Y\) ample and \(BC<0\). Apply the
cone and contraction theorems to a small klt multiple of an
effective rational representative of \(B\). A \(B\)-negative
extremal ray is \(Y\)-negative. It cannot sweep a divisor or
\(X\), since curves in the support of \(Z\) have zero \(Y\)-degree
and a general curve sweeping any other divisor or \(X\) has
nonnegative degree against both \(P\) and \(Z\). Thus the
contraction is small and its log flip is a smooth flop by
Section~\ref{sec:ac-bound}. Each contribution \(\beta\) is a
positive multiple of the ray, whose curves are not contained
in the support of \(Z\). Hence
\[
            \beta(P)=\beta(Y)-\beta(Z)\le\beta(Y)<0.
\]

Perform this flop \(X\dashrightarrow X^+\). Fix an ample \(H\) and write
\(Y+tH=P_t+Z_t\) for \(t>0\), \(f_t=\vol(Y+tH)\) and
\(g_t=d\vol_{Y+tH}/3\). Then \(P_t\to P\),
\(0\le g_t(Y)\le f_t\to0\) by monotonicity and homogeneity,
and \(g_t=d\vol_{P_t}/3\). The transform \(P_t^+\) is big movable,
with the same volume and differential. On \(X^+\),
\eqref{eq:av-flop} gives
\[
      (P_t^+)(Y^+)^2\le g_t(Y)^2/f_t\le f_t .
\]
But by \eqref{eq:ac-W} the left side tends to
\(PY^2-\sum_\beta\beta(P)\beta(Y)^2>0\), since
\(PY^2=Y^3-Y^2Z=0\) and the list is nonempty. This contradiction
proves nefness, and a nef class has zero negative part.
\end{proof}

\begin{theorem}\label{thm:sgpseudo}
Let \(D\ne0\) be real with \(D^2=0\). Orient it by \(H^2D>0\)
for one ample class \(H\). Then \(D\) is pseudo-effective.
The chosen sign is independent of the ample class.
Moreover
\[
 D\ \text{is nef}
 \quad\Longleftrightarrow\quad
 HDE\ge0\ \text{for every prime divisor }E .
\]
If nefness fails, every prime with \(HDE<0\) belongs to
\(\operatorname{Supp}N_\sigma(D)\) and has \(HE^2<0\).
\end{theorem}
\begin{proof}
For each ample \(H'\), \(D\) is a nonzero null vector
for \(q_{H'}\) and \(H'\) is timelike. Hence \((H')^2D\ne0\),
and the sign is constant by connectedness of the ample cone.
Since \(D^2=0\), Lemma~\ref{lem:sgbig} gives pseudo-effectivity
and \(\vol(H+sD)\ge H^3+3sH^2D\) for \(s\ge0\).

If \(HDE\ge0\) for all primes, the nonzero functional \(HD\)
supports the pseudo-effective cone at \(D\). Thus \(D=P+N\)
is nonbig and \(HDE=0\) for each component \(E\) of \(N\).
On a resolution of \(E\), the equalities \(D^2E=HDE=0\) and
\(H^2E>0\) give \(DE=0\) by surface index. Apply
Lemma~\ref{lem:sgnef}. The converse follows by approximation.
Finally \(HPE\ge0\) for every
prime, and distinct primes intersect properly, so \(HDE<0\)
requires a positive coefficient of \(E\) in \(N\) and \(HE^2<0\).
\end{proof}

\subsection{A singular point with polar of rank one}

\begin{proposition}\label{prop:sgrankone}
Suppose \(D^2=0,\ D\ne0,\ \operatorname{rank} q_D=1\).
Then \([D]\) is rational and is the unique real projective
singular point. Orient as above and write \(q_D=\lambda^2\)
with \(\lambda(H)>0\). The cubic descends from \(\ker\lambda\)
to \(Z=\ker\lambda/\R D\). If \(Z\ne0\) and no polar of this
quotient cubic is definite, then \(D\) is nef and the threefolds
in this case are bounded.
\end{proposition}
\begin{proof}
For any real square-zero \(B\), \(DB^2=0\) gives
\(\lambda(B)=0\), hence \(DB=0\). Since \(q_H\) admits no
totally isotropic plane, \(B\in\R D\). In fact any complex
square-zero line of polar rank one is real. If \(x\) generates
it, \(q_x\) is a square of a complex functional. The equality
\(x\bar x^2=0\) implies \(x\bar x=0\). The real and imaginary
parts then span a totally isotropic subspace for \(q_H\).
This proves reality. Thus the rank-one square-zero locus is
a singleton over \(\C\) defined by rational conditions, giving
rationality of its point.

The restriction descends since \(D\ker\lambda=0\). For a
prime \(E\) with \(\lambda(E)<0\), \(D\) is nonradical null
for \(q_E\), with orthogonal hyperplane \(\ker\lambda\).
Consequently \(q_E\) is nonpositive there, whereas \(q_H\)
is negative definite modulo \(D\). With
\(z=E-(\lambda(E)/\lambda(H))H\in\ker\lambda\), the induced
polar of \(z\) on \(Z\) is negative definite if \(Z\ne0\),
a contradiction. Thus \(HDE=\lambda(H)\lambda(E)\ge0\)
for every prime. Apply Theorem~\ref{thm:sgpseudo} and then
Lemma~\ref{lem:nonvanishing} to the rational ray.
\end{proof}

\section{Tangent covectors along a real family of singular points}
\label{sec:sgarc}

We now consider a positive-dimensional singular
locus. In particular the singular points themselves need not
be rational. Let \(d:I\to V\setminus\{0\}\) be a real analytic
map on a connected open interval, with
\[
             d(s)^2=0,\qquad d(s),d'(s)
                         \text{ linearly independent}.
\]
Write \(W=\operatorname{span}_{\R}d(I)\). Fix one threefold
and choose the common sign for which \(H^2d(s)>0\).
For \(e\in V\) put \(T_e:W\to V^*,\ w\mapsto ew\).
Define the following subset using only the marked cubic:
\[
 \mathcal B_W=\{e\in V_{\mathbb Q}\setminus\{0\}:
      eWW=0,\ \operatorname{rank}T_e\le1,\
                  \operatorname{ind}_+(q_e)\le1\}.
\]
Here \(eWW=0\) means that \(eww'=0\) for every \(w,w'\in W\).
The definition includes rank zero.

\begin{theorem}\label{thm:sgarc}
For every \(s\), the class \(d(s)\) is pseudo-effective and
nonbig. The nonzero covector
\(\ell_s=-d'(s)^2\) is nonnegative on the pseudo-effective cone
and vanishes at \(d(s)\). Outside a countable subset of \(I\),
all components of \(N_\sigma(d(s))\) have class in
\(\mathcal B_W\). For \emph{every} \(s\), a prime \(E\)
with \(Hd(s)E<0\) has class in \(\mathcal B_W\) with
\(\operatorname{rank}T_E=1\).
\end{theorem}
\begin{proof}
Pseudo-effectivity follows from Theorem~\ref{thm:sgpseudo}.
Differentiate twice, with \(d=d(s)\), to get identities of
covectors
\[
                   dd'=0,\qquad dd''=-(d')^2 .
\]
Index for \(q_H\) gives \(H(d')^2<0\), since \(d'\) is
orthogonal to \(d\) and independent of it. For a prime \(E\)
the form \(q_E\) has positive index at most one. If \(Ed\ne0\),
the vector \(d\) is nonradical null for this form, hence
\(E(d')^2\le0\) by orthogonality. If \(Ed=0\), the second
identity gives \(E(d')^2=0\). Thus \(\ell_s(H)>0\) and
\(\ell_s(E)\ge0\) for all primes. It kills \(d\) by the
first identity. This proves the supporting assertion.

For each lattice class \(e\), the analytic function
\(s\mapsto\ell_s(e)\) either vanishes identically or has a
discrete zero set. Discard the countable union of these
discrete sets. Only numerical classes enter this union,
so no countability assertion about the prime divisors themselves
is required. Each component of the negative part has
\(\ell_s(E)=0\) by the supporting assertion and hence
\(\ell_t(E)=0\) for every \(t\in I\).
If \(Ed(t)\) is not identically zero, choose an interval
where it never vanishes. Equality on the orthogonal
hyperplane of a nonradical null vector gives
\(Ed'(t)\in\R Ed(t)\) there. On this interval, divide by
one nonzero coordinate to see that the direction of \(Ed(t)\)
is constant. Analytic continuation places the entire image
in a single line. Thus \(\operatorname{rank}T_E\le1\).
On the interval \(Ed(t)=b(t)\theta\) with \(b(t)\ne0\).
Since \(Ed(t)^2=0\), \(\theta\) vanishes on \(d(t)\)
and hence on \(W\). This gives \(EWW=0\), also immediate
when \(T_E=0\). Finally \(Hd(s)E<0\) persists on an open
interval, so choose a point outside the discarded set and
apply Theorem~\ref{thm:sgpseudo}. Rank zero is impossible
for such a prime.
\end{proof}

\section{A boundary estimate across all flopping chambers}
\label{sec:dswall}

Fix one model, orient the arc and take independent vectors
\(d_j=d(s_j)\) spanning \(W\), all outside the exceptional
set of Theorem~\ref{thm:sgarc}. Let \(w=\sum a_jd_j\)
with every \(a_j>0\). An integral ample class \(H\) is fixed.
The estimate below controls the sum of the changes of the
polar on the whole of \(W\), even when the number of walls
is unbounded.

\begin{lemma}\label{lem:dsmix}
For any two oriented members \(d,d'\) of the arc (here the
prime denotes another member), \(dd'\) is nonnegative on
the pseudo-effective cone. Moreover \(Hw^2>0\) and
\[
 \operatorname{vol}(H+sw)\ge H^3+3sH^2w+3s^2Hw^2+s^3 w^3
                         \qquad(s\ge0).
\]
Here \(w^3\ge0\), and \(w\) is big if the restriction of
the cubic to \(W\) is nonzero.
\end{lemma}
\begin{proof}
For a prime \(E\) with class outside \(\mathcal B_W\),
Theorem~\ref{thm:sgarc}
implies \(HEd\ge0\) for every oriented member. Thus in the
Lorentzian quotient of \(q_E\), the images of the members
are future null or zero. Their mutual products are nonnegative.
Classes in \(\mathcal B_W\) give zero by \(EWW=0\). Use the same argument
for \(q_H\) to get strict positivity of \(Hw^2\), as the
basis contains independent null rays. All triple products
of the basis vectors are nonnegative by pseudo-effectivity.
If they are all zero the cubic vanishes on \(W\).

By minimality of the divisorial negative part,
\(N_\sigma(H+sw)\le s\sum a_jN_\sigma(d_j)\). Its components
have classes in \(\mathcal B_W\), so they annihilate all products
of two vectors in \(W\). Consequently the positive part \(P_s\)
satisfies \(P_sw^2=(H+sw)w^2\). Apply Lemma~\ref{lem:vr-taylor} and \eqref{eq:av-flop}.
The difference of the volume function and the displayed
cubic has nonnegative lower second-order coefficient at every
point. The chord argument of Lemma~\ref{lem:sgbig}
gives convexity. Its initial value and derivative vanish.
There is no finite right endpoint to consider, since \(w\)
is pseudo-effective and \(H+sw\) is big for every \(s\ge0\).
The last assertion follows by division by \(s^3\).
\end{proof}

\begin{theorem}\label{thm:dswall}
Assume \(W^3=0\), meaning that the trilinear form vanishes on
\(W^3\). Put
\[
 w=P+N,\qquad w+tH=P_t+N_t\quad(t>0)
\]
for the divisorial Zariski decompositions. Take the directed
segment of Section~\ref{sec:av-volume} from \(H\) to \(P_t\),
with curve covectors \(\beta\) counted with their cubic weights
and \(a_\beta=-\beta(P_t)>0\). Then as \(t\downarrow0\),
\begin{align}
     &\operatorname{vol}(w+tH)\asymp t,\qquad
                      HP^2\ge Hw^2>0,                         \label{eq:dsvol}\\
     &\sum_\beta a_\beta\|\beta|_W\|^2=O(t),                 \label{eq:dswalls}\\
     &P^2W=0,\qquad PWE=0\quad
                         (E\subset\operatorname{Supp}N).      \label{eq:dsortho}
\end{align}
The constants are for this fixed model and fixed \(w,H\).
No lower bound on an individual nonzero wall weight is assumed.
\end{theorem}

\begin{proof}
By the supporting functional in Theorem~\ref{thm:sgarc},
every pseudo-effective member of \(W\) is nonbig. Thus
\(f_t=\operatorname{vol}(w+tH)=O(t)\) by local Lipschitz
continuity of volume, and \(f_t\ge3tHw^2\) by
Lemma~\ref{lem:dsmix}. For the upper bound one can also
use \eqref{eq:av-ht} on the fixed model. Indeed \(0\le N_t\le N\)
and \(N_t\to N\) coefficientwise by the definition of the
asymptotic orders. Thus \(P_t\to P\), and, writing
\(g_t=d\operatorname{vol}_{w+tH}/3\), we have
\[
                  0\le f'_t=3g_t(H)\le3HP_t^2 .
\]
Integrate from zero and compare with the lower bound to get
\(HP^2\ge Hw^2\). The same upper estimate applies to any fixed
pseudo-effective nonbig class in place of \(w\).

The rest of the proof uses only the following properties.
The nonbig class \(w\) is a strictly positive combination
of a pseudo-effective basis \(d_j\) of \(W\). We have \(wWW=0\),
and \(EWW=0\) for every component \(E\) of \(N\). The latter follows
here from \(N\le\sum a_jN_\sigma(d_j)\) and
Theorem~\ref{thm:sgarc}. By monotonicity and Euler's identity,
\[
 0\le a_jg_t(d_j)\le g_t(w)\le f_t .
\]
Thus \(\|g_t|_W\|=O(f_t)\) without using a lower bound on \(f_t\).
As \(N_t\le N\), we have \(q_{P_t}|_W=tq_H|_W\).
By \eqref{eq:av-flop},
\begin{equation}\label{eq:polar-error}
 0\le\sum_\beta a_\beta\beta^{\otimes2}
 \le T_t:=g_t^{\otimes2}/f_t-q_{P_t}.
\end{equation}
The restriction \(T_t|_W\) is \(O(f_t+t)=O(t)\).
Taking the trace on \(W\) proves \eqref{eq:dswalls} with all
multiplicities.

For every component \(E\) of \(N\), the coefficient in
\(N_t\) is positive for small \(t\). Subtracting up to that
coefficient preserves volume by monotonicity and equality
with \(\vol(P_t)\), so \(g_t(E)=0\). Thus
\(T_t(E,E)=-P_t E^2=O(1)\). For \(z\in W\), Cauchy--Schwarz
gives
\[
 |P_tEz|^2=|T_t(E,z)|^2\le T_t(E,E)T_t(z,z)=O(t)\|z\|^2 .
\]
Hence \(PEW=0\). Since \(PwW=0\) by the restrictions on
\(W,N\), we get \(P^2W=P(w-N)W=0\) as well.
\end{proof}

\begin{remark}
For \(E,F\) in the support of \(N\), one also obtains
\(q_P\le0\) on their span by using \(g_t(E)=g_t(F)=0\).
This assertion concerns the entire restricted quadratic form.
The individual mixed entries need not have either prescribed
sign. The order of summation in \eqref{eq:dswalls} is essential
when the individual curve classes and the number of chambers
both vary.
\end{remark}

\section{Eliminating the fixed part of a nonbig square-zero class}
\label{sec:dssingle}

For the projections below we use the preceding boundary estimate
on a single ray. No analytic arc is needed.

\begin{lemma}\label{lem:dsone}
Let \(D=P+N\) be a nonbig pseudo-effective class with its
divisorial Zariski decomposition. Suppose \(D^3=0\) and
\(D^2E=0\) for each component \(E\) of \(N\).
For an ample \(H\) put \(D+tH=P_t+N_t\) and
\(f_t=\operatorname{vol}(D+tH)\). Then
\[
        P^2D=0,\qquad PDE=0\quad(E\subset\operatorname{Supp}N).
\]
On the directed segment from \(H\) to \(P_t\) one has
\begin{equation}\label{eq:dsone}
       0\le\sum_\beta a_\beta\beta(D)^2
                        \le f_t-tHD^2=O(t).
\end{equation}
\end{lemma}
\begin{proof}
If \(D=0\) the assertions follow from \(f_t=t^3H^3\).
Otherwise take \(w=D\),
\(W=\R D\) in the last part of the proof of
Theorem~\ref{thm:dswall}. The two vanishing hypotheses there are
exactly \(D^3=D^2E=0\), and \(f_t=O(t)\) follows as before by
integrating \(f'_t\le3HP_t^2\). Thus \eqref{eq:dsortho} gives
the two assertions, while \(0\le g_t(D)\le f_t\) gives the sharper bound
\[
       T_t(D,D)=g_t(D)^2/f_t-tHD^2\le f_t-tHD^2
\]
in \eqref{eq:polar-error}.
\end{proof}

\begin{theorem}\label{thm:dssingle}
Let \(D\ne0\), \(D^2=0\), \(H^2D>0\) for an ample \(H\)
on a Calabi--Yau threefold. Assume that \(D\) is
nonbig. In its divisorial Zariski decomposition \(D=P+N\)
one has
\begin{equation}\label{eq:dsmain}
 P\ne0,\qquad P\text{ nef},\qquad
 PE=0\text{ in }V^*\quad(E\subset\operatorname{Supp}N).
\end{equation}
If \(N\ne0\), then \(HP^2>0,\ P^3=0,\ P^2=-N^2\) and the
matrix \((HE_iE_j)\) of the distinct prime components of
\(N\) is negative definite. For rational \(D\), \(P\)
is rational. Hence a nonzero rational nonbig square-zero class
gives a fibration, possibly after removing fixed components.
\end{theorem}

\begin{proof}
Pseudo-effectivity and the lower bound
\(\operatorname{vol}(H+sD)\ge H^3+3sH^2D\) follow from
Theorem~\ref{thm:sgpseudo}. We take \(H\) integral for convenience.
Lemma~\ref{lem:zero-positive} gives \(P\ne0\), independence
of the components of \(N\), and \(N_\sigma(P+Z)=Z\)
whenever \(0\le Z\le N\). In particular no nonzero effective
combination of those components is closed movable.
If \(N=0\), Lemma~\ref{lem:sgnef} suffices.
Assume henceforth \(N\ne0\). We have \(HP^2\ge0\) and
\(H^2P>0\). If \(HDP=0\), Lorentzian index for \(q_H\)
would give \(P=cD\) with \(0<c<1\), making the nonzero
negative part closed movable. Consequently \(HDP>0\).

\smallskip\noindent
\emph{First projection.}
Partition the components into \(F_j\) with \(DF_j=0\)
and \(E_i\) with \(DE_i\ne0\). Write
\(N=N_F+\sum_i n_iE_i\). Put \(L=\langle F_j\rangle\).
The matrix \((HF_jF_k)\) is negative definite.
Indeed \(L\subset D^{\perp_{q_H}}\), which is nonpositive
with radical \(\R D\). If the matrix is singular,
replace a nonzero kernel vector by its componentwise
absolute values. The off-diagonal entries are nonnegative,
so the new vector still has square zero. It gives a nonzero
effective combination proportional to \(D\), with positive
factor by degree. Such a combination has zero movable part,
contradicting \(P\ne0\).

Let \(\pi\) be projection along \(L\) to \(L^{\perp_{q_H}}\).
Since \((-HF_jF_k)\) is positive definite with nonpositive
off-diagonal entries, its inverse is nonnegative. Thus
\(\pi P=P+Z_P\) and
\(\pi E_i=E_i+Z_i\), with nonnegative corrections supported
on the \(F_j\). Here \(HPF_j\ge0\) follows from movability,
and the remaining signs follow from proper intersection.
Since \(\pi D=D\), independence gives the coefficientwise
identity
\begin{equation}\label{eq:dsalloc}
                     Z_P+\sum_i n_iZ_i=N_F .
\end{equation}
Empty lists mean zero corrections.

Define the linear space
\[
 C=L^{\perp_{q_H}}\cap\ker(DP)\cap\bigcap_i\ker(DE_i).
\]
Both \(D\) and \(Y=\pi P\) lie in \(C\). For \(Y\) this
uses \(DP^2=DPE_i=0\) from Lemma~\ref{lem:dsone} and
\(DF_j=0\). On \(C\), each of \(q_P,q_{E_i}\) is
nonpositive, since \(D\) is a nonradical null vector for
each of these polars of positive index at most one. The
bound on the index of \(q_P\) follows by approximation and
\eqref{eq:av-flop}. Each \(q_{F_j}\) is nonpositive on
\(C\) by surface index off \(H\).
For \(k=Y\) one has \(Dk^2=0\), as \(DF_j=0\) and
\(DP^2=0\). In the identity
\[
              Dk^2=Pk^2+\sum_i n_i E_i k^2+N_F k^2
\]
every summand on the right is therefore zero. In particular
\(F_jY=0\) as a full covector, by equality on the orthogonal
complement of the positive vector \(H\) for \(q_{F_j}\).
Also \(Y^3=0\) since \(Y=P+Z_P\). By \eqref{eq:dsalloc},
\(Z_P=N_\sigma(Y)\), and \(Y\) is nonbig as \(D-Y\) is
effective. Apply Lemma~\ref{lem:sgnef}. We get \(Z_P=0\)
and \(P\) nef, with \(PF_j=0\) for all \(j\).

\smallskip\noindent
\emph{Second projection and the equality case.}
Every \(E_i\) satisfies \(P^2E_i=0\). Indeed
\(P^2D=0\) is a sum of nonnegative terms by nefness.
Split the \(E_i\) into \(I_+\) with \(HPE_i>0\) and \(I_0\)
with \(HPE_i=0\). For \(i\in I_0\), \(PE_i=0\) as a
covector by surface index. For \(i\in I_+\), on a resolution
of \(E_i\) the two restrictions of \(D,P\) have zero squares
and zero mutual pairing by Lemma~\ref{lem:dsone}.
Both are nonzero and hence proportional. In particular
\[
             DE_iE_j=0\qquad(i\in I_+,\ j\in I_0).
\]
Suppose \(I_+\ne\varnothing\). Set
\[
         N_+=\sum_{i\in I_+}n_i E_i,\qquad
         U=\pi N_+=N_++\sum_{i\in I_+}n_i Z_i .
\]
Then \(0<U\le N\) coefficientwise by \eqref{eq:dsalloc}.
We verify \(U\in C\). We have \(DPU=0\) term by term.
For \(j\in I_0\) the cross pairing just proved gives
\(DE_jU=0\). For \(j\in I_+\) use
\(DE_jN=D^2E_j-DPE_j=0\), subtracting
the terms from \(I_0\) and the \(F_j\). Thus \(DE_jU=0\)
for every index. Since \(U\) is a combination of components
of \(N\), we obtain \(DU^2=0\). Apply again the equality
of nonpositive summands on \(C\), now at \(k=U\).
It gives \(UF_j=0\) for every \(j\) and \(U^2E_i=0\)
for every \(i\).

On each \(E_i\) with \(i\in I_+\), \(U\) restricts to a
multiple of \(D\), hence of \(P\), by surface index using
\(U^2E_i=DE_iU=0\). On the \(F_j\) the restriction of \(U\)
is numerically trivial. Therefore \(P+\epsilon U\) is nef
for small positive \(\epsilon\). This follows on the finitely
many components of \(U\) by the restriction statements and
on every other curve by effectivity and nefness of \(P\).
The decomposition
\(D=(P+\epsilon U)+(N-\epsilon U)\) contradicts minimality.
Thus \(I_+=\varnothing\), proving \eqref{eq:dsmain}.

Finally \(PN=0\) as a covector. Thus \(HP^2=HDP>0\),
\(P^3=DP^2=0\) and \(P^2+N^2=D^2=0\).
All support classes lie in the negative definite orthogonal
complement of \(P\) for \(q_H\). They are independent, as
shown above. Hence \(P\) is the orthogonal projection of
\(D\) off a rational subspace for the rational form \(q_H\).
This proves rationality when \(D\) is rational, and the
fibration conclusion follows by applying Lemma~\ref{lem:nonvanishing}
to \(P\).
\end{proof}

\begin{corollary}\label{cor:dssupport}
Let \(D\ne0\) be a real class with \(D^3=0\), \(D^2\ne0\)
and \(D^2\) nonnegative on all prime divisors. Give \(D\)
the sign with \(H^2D>0\). Then \(D\) is pseudo-effective
and nonbig. Its positive part is nef, satisfies \(HP^2>0\),
and is orthogonal as a cup product to every component of
the negative part. If \(D\) is rational so is \(P\).
\end{corollary}
\begin{proof}
Here \(HD^2>0\) by openness of the ample cone, so the
orientation is possible. Lemma~\ref{lem:sgbig} gives
pseudo-effectivity and the same linear lower bound, since \(D^2\)
is nonnegative on the pseudo-effective cone. It supports at \(D\),
so \(D\) is nonbig and \(D^2P=D^2E=0\) on its decomposition.
Thus Lemma~\ref{lem:dsone} applies. We specify the changes in
Theorem~\ref{thm:dssingle}. Nonvanishing of \(P\) follows from
the same linear lower bound, \(HDP>0\) since \(D\) is timelike
for \(q_H\), and the inactive block is negative definite since
it is contained in \(D^{\perp_{q_H}}\). In the two projections
the null equalities used are precisely \(D^2P=D^2E=0\)
and \(DP^2=DPE=0\). They hold here, so the single-flop argument
and removal of the positive-degree group give \(PE=0\)
unchanged. In particular \(HP^2=HDP>0\) and
\(P^3=DP^2=0\). The last projection proves rationality
as before. Here the final square identity is
\(P^2+N^2=D^2\). If \(N=0\), apply
Lemma~\ref{lem:sgnef} directly.
\end{proof}

\section{Consequences for nonordinary singular loci}
\label{sec:dsarc}

\begin{theorem}\label{thm:dsarc}
Fix marked data as in Section~1. Suppose the real projective
singular locus contains a nonconstant real analytic arc,
with immersed lift \(d\) as in Section~\ref{sec:sgarc} and
real linear span \(W\).
\begin{enumerate}
\item If \(F|_W\not\equiv0\), the entire oriented arc is nef
on every model, and the threefolds are projectively bounded
after forgetting the marking, irrespective of the rationality of \(W\).
\item If \(F|_W=0\) and \(W\) is rational, each model admits
a rational nef class of numerical dimension two, so the collection
is again bounded.
\end{enumerate}
\end{theorem}

\begin{proof}
Work first on one model. By Theorem~\ref{thm:sgarc}, each
\(d(s)\) is pseudo-effective and nonbig. Write
\(d(s)=P_s+N_s\). We may choose a nonempty subinterval on
which the support of \(N_s\) is constant. Indeed the number
of components has a maximum by the independence in
Theorem~\ref{thm:dssingle}. At a point attaining this maximum
the positive coefficients stay positive on a neighbourhood
by lower semicontinuity of the asymptotic orders. To see
this directly, for each fixed prime the boundary order is
the supremum of the continuous functions obtained by adding
a positive multiple of \(H\). On the chosen subinterval
the maximality then precludes any new component. Every
nonempty open subinterval still spans \(W\) by analyticity.

Denote this fixed support by \(E_1,\ldots,E_k\), possibly
empty. Write \(L\) for its span. By Theorem~\ref{thm:dssingle},
\(P_s E_j=0\) for all \(j\), and \(P_s\) is obtained by the
same rational orthogonal projection \(\pi\) along \(L\)
for all \(s\) in the subinterval, using an integral ample
class. Since \(d(s)^2=0\) we obtain
\[
             P_s^2=-N_s^2,\qquad P_s^2 d(t)=0
\]
for all \(s,t\) in the subinterval. For the second identity,
\(P_s^2N_t=0\) and \(N_s^2P_t=0\) by the mixed vanishings.
Thus the nonnegative functional \(P_s^2\) kills \(W\).

If \(F|_W\ne0\), choose a basis from this subinterval
avoiding the countable exceptional set of Theorem~\ref{thm:sgarc}.
This is possible by openness of linear independence.
Lemma~\ref{lem:dsmix} supplies a big positive combination
of this basis. A nonzero
nonnegative functional cannot vanish on a big class.
Hence \(P_s^2=0\), forcing \(N_s=0\) by
Theorem~\ref{thm:dssingle}. The maximum number of components
is therefore zero, so the full oriented arc is nef.
Choose a fixed basis of \(W\) in the arc before orienting and
let \(w\) be their sum. Its nef sign has strictly positive
cube, so we may give \(w\) this same sign on all models. Indeed all
triple products in any such oriented basis are nonnegative
by nefness, and at least one is nonzero because the cubic
does not vanish on \(W\). If the collection were unbounded, choose a
sequence unbounded in the marked lattice and unit ample
classes tending to \(w/\|w\|\), possible since \(w\) is
nef on every model. Theorem~\ref{thm:av-tangent} forces the
cube of that limit to vanish. This proves the first part.

Suppose \(F|_W=0\). Choose a basis of the oriented arc
inside the fixed-support subinterval and a rational vector \(w\)
in the open cone of strictly positive real combinations of
that basis. Then
\(P=\pi w\) is rational, nef and nonzero since it is the
same strictly positive combination of the nonzero nef
classes \(P_s\). Also \(w-P\) is effective. The tangent
functional of Section~\ref{sec:sgarc} vanishes on \(W\),
so \(w\) is nonbig and thus \(P^3=0\). For \(k>0\), each
\(P_s\) has \(HP_s^2>0\), so \(HP^2>0\) by nefness.
For \(k=0\), \(P=w\) and \(Hw^2>0\) by the Lorentzian
index theorem. This proves the second assertion.
\end{proof}

\begin{corollary}\label{cor:dsrational}
Calabi--Yau threefolds admitting a rational
nonzero square-zero class whose pseudo-effective sign is
nonbig are bounded, with no
restriction on the marked data or number of possible classes.
In particular a rational point on any real analytic arc
of singular points suffices, regardless of the rationality
of the span. The same applies if a rational singular point
is an endpoint of such an arc.
\end{corollary}
\begin{proof}
Theorem~\ref{thm:dssingle} gives a fibration, so boundedness
follows from \cite[Corollary~8.3]{EFGMS}.
At an endpoint normalize the oriented vectors to a compact
unit sphere and use continuity of volume and closedness of
the pseudo-effective cone. The orientation is fixed near the
endpoint since \(H^2D\ne0\) on a nonzero square-zero vector.
\end{proof}

\subsection{A quadric in the singular locus}\label{sec:irarc}
The second case of Theorem~\ref{thm:dsarc} has an additional
constraint even when the span is irrational.

\begin{lemma}\label{lem:irunique}
Suppose that \(P\) is nef, \(P^3=0\) and \(P^2\ne0\).
Every covector nonnegative on the pseudo-effective cone and
annihilating \(P\) is a nonnegative multiple of \(P^2\).
\end{lemma}
\begin{proof}
For nef \(L,B\) the algebraic Morse inequality gives
\(\vol(L-B)\ge L^3-3L^2B\) \cite[Proposition~3.3]{BFJ}.

If \(P^2x>0\), write \(x=A-B\) with \(A,B\) ample. Then
\[
 \vol(P+tx)\ \ge\ (P+tA)^3-3t(P+tA)^2B
                 =3tP^2x+O(t^2)>0
\]
for small \(t>0\). The covector in question is therefore
nonnegative on the open half-space \(P^2x>0\). Indeed
its value at \(P+tx\) is \(t\) times its value at \(x\).
By continuity it vanishes on \(\ker P^2\), since both
signs of every vector there lie in the closed half-space.
This proves the claim.
\end{proof}

\begin{proposition}\label{prop:irblock}
Let \(W\) be the real span of an arc as in
Section~\ref{sec:sgarc} and suppose \(F|_W=0\).
For a fixed integral ample \(H\) put \(Q=q_H|_W\).
Then \(m=\dim W\ge3\), \(Q\) has signature \((1,m-1)\), and
there is a covector \(\lambda\), with \(\lambda(H)=1\), such that
\begin{equation}\label{eq:irblock}
             uv=Q(u,v)\lambda\quad(u,v\in W),
             \qquad \lambda|_W=0 .
\end{equation}
The covector is nonnegative on the pseudo-effective cone.
In particular the whole smooth quadric \(Q=0\) in
\(\mathbb P(W_{\C})\) lies in the singular locus.
\end{proposition}
\begin{proof}
Orient the arc as before. A sum of two independent members
is timelike for \(q_H\), giving the asserted signature.
A nondegenerate binary quadratic has only two projective
null directions, so \(m\ge3\).
Choose a basis from the arc and let \(w\) be its sum.
By Lemma~\ref{lem:dsmix} every pairwise product of basis
vectors is nonnegative on all pseudo-effective classes.
Thus \(w^2\) has this property, \(Hw^2>0\) and \(w^3=0\).
Corollary~\ref{cor:dssupport} gives \(w=P+N\) with \(P\)
nef, \(P^3=0\), and \(HP^2>0\). Every pairwise product
kills \(w\), hence kills \(P\) by nonnegativity on
both \(P\) and \(N\). By Lemma~\ref{lem:irunique}
they all belong to the ray of \(P^2\). Take
\(\lambda=P^2/(HP^2)\). Evaluating a pairwise product at
\(H\) gives its coefficient relative to this normalization.
Bilinearity now gives \eqref{eq:irblock} on all of \(W\),
with \(\lambda|_W=0\) since \(W^3=0\) and \(Q\ne0\).
\end{proof}

\section{The cubic on the radical at an isolated point}
\label{sec:dsres}

Let \(D\ne0\) be real square-zero and orient it by \(H^2D>0\).
Put \(R_D=\ker q_D\) and \(\bar R_D=R_D/\R D\).
The cubic restricts and descends to a cubic \(G_D\) on
\(\bar R_D\), because \(DR_D=0\). In speaking of a
singular restricted cubic we mean a nonzero solution to
its gradient equations, including the case of the zero
polynomial on a nonzero space.

\begin{theorem}\label{thm:dsres}
If the restricted cubic \(G_D\) has a nonzero complex
square-zero vector, \(D\) is nonbig. In particular this
holds at any real point lying on a positive-dimensional
component of the complex projective singular locus.
If \([D]\) is rational, the resulting Calabi--Yau threefolds
are bounded.
\end{theorem}
\begin{proof}
The restriction of \(q_H\) to \(R_D\) is negative definite
modulo \(D\), since \(R_D\subset D^{\perp_{q_H}}\) and
the latter has radical exactly \(\R D\). First suppose \(\bar R_D\)
contains a nonzero real vector whose square vanishes on
\(\bar R_D\), with lift \(u\). Then \(-u^2\) is strictly
positive on \(H\) and kills \(D\). For each prime \(E\)
with \(DE\ne0\), \(D\) is nonradical null for \(q_E\)
and \(EDu=0\), so \(Eu^2\le0\). For \(E\in R_D\)
we have \(Eu^2=0\) by hypothesis.

For a genuinely complex projective solution, write the
lift as \(u+\sqrt{-1}\,v\) with independent real images
in \(\bar R_D\). On \(R_D\) we have
\(u^2=v^2,\ uv=0\). For primes \(E\in R_D\) the matrix
of \(q_E\) on \(u,v\) is scalar and so is nonpositive
by the positive index bound. For all other primes the
preceding orthogonality argument gives \(Eu^2\le0\)
again. Thus in either case \(-u^2\) is a nonzero supporting
functional at the pseudo-effective class \(D\).
This proves nonbigness. Apply Theorem~\ref{thm:dssingle}
to a rational representative for the last assertion.

To verify the geometric assertion, choose an affine slice
through \(D\) transverse to its line. A positive-dimensional
complex germ through the point contains a nonconstant
analytic curve, by cutting to a curve and normalizing a branch.
Write its lift as
\(D+t^m x+O(t^{m+1})\) with \(x\notin\C D\).
The coefficient of \(t^m\) in the square gives \(Dx=0\).
After evaluation on \(R_D\), all terms involving \(D\)
vanish, so the coefficient of \(t^{2m}\) gives
\(x^2|_{R_D}=0\). This provides the required complex
solution in the quotient.
\end{proof}

\begin{proposition}\label{prop:dsbigres}
If \(D\) is big, the prime divisors with \(DF=0\) number
exactly \(\dim\bar R_D\) and their images form a basis of
\(\bar R_D\). Their Gram matrix for \(q_H\) is negative
definite. Moreover for each nonzero \(\bar u\in\bar R_D\)
one of these primes has \(Fu^2>0\).
\end{proposition}
\begin{proof}
The Gram matrix of any finite list is nonpositive, with
nonnegative entries off the diagonal. If singular, the
absolute values of the coefficients of a kernel vector
give a nonzero effective combination proportional to \(D\),
as in Theorem~\ref{thm:dssingle}. But each such prime has
numerically trivial restriction of \(D\), by surface index
using \(DF=0\). This combination would make \(D\) nef by
testing curves in and outside its support. Its cube is zero,
contradicting bigness. Hence the images are independent.
This argument holds for every finite sublist, so the
whole list has at most \(\dim\bar R_D\) members.
For a nonzero \(\bar u\), the covector \(-u^2\) kills \(D\)
and is strictly positive on \(H\). It cannot be nonnegative
on all primes since \(D\) is big. Every violating prime must
have \(DF=0\) by index off \(D\). If the images did not span,
take \(\bar u\) orthogonal to them for \(q_H\). Surface index
off \(H\) for each of these primes would then give
\(Fu^2\le0\), a contradiction.
\end{proof}

\section{Rational spans of singular directions}\label{sec:orbits}
For a real vector \(x\), let \(W(x)\) denote the smallest
rational real subspace containing it. When the projective point
is algebraic, choose an algebraic representative. Then
\(W(x)_\C\) is the span of the Galois conjugates of this representative.
Indeed this span is Galois invariant and every rational subspace
containing \(x\) contains all conjugates after complexification.
Fix a rational ample \(H\) on the model being tested. If \(a^2=0\)
and \([a]\) is irrational, \(W(a)\) is Lorentzian for \(q_H\).
Otherwise it would have a rational radical line, necessarily
the only real null line on this subspace, by ambient index.

\subsection{A rational span of the nef part}

\begin{theorem}\label{thm:lat-orb-nonbig}
Suppose \(a\) is a nonzero real algebraic square-zero class,
oriented by \(H^2a>0\), which is nonbig and not nef.
Each of the following conditions suffices for a fibration.
\begin{enumerate}
\item The negative index of \(q_a\) is at most two.
In particular this applies if \(\operatorname{rank}q_a\le3\).
\item For every conjugate \(z\) of \(a\), one has \(az\bar z=0\).
In particular this applies when the field of the projective
point is totally real or \(F|_{W(a)}=0\).
\end{enumerate}
\end{theorem}
\begin{proof}
By Theorem~\ref{thm:dssingle} write \(a=P+N\) with \(P\)
nef, \(P^3=0\), \(P^2=aP=-N^2\ne0\). The rational span \(L\)
of the components of \(N\) satisfies \(PL=0\) as full covectors.
Consequently \(P\) is obtained from \(a\) by a rational
projection \(\pi\) along \(L\) for \(q_H\). Put \(T=W(P)\).
We have \(TL=0\), hence \(P^2T=0\). For each conjugate \(z\)
put \(P_z=\pi z\) and \(N_z=z-P_z\). Then \(P_z^2=-N_z^2\),
so \(PP_z^2=0\). In particular the complex null vectors of
\(q_P|_T\) span \(T_\C\).

We claim \(q_P|_T=0\). Under the first hypothesis use
\(q_P|_T=q_a|_T\). For \(q_a\) the vector \(P\) is nonradical
null, and \(T\) lies in its orthogonal hyperplane. Thus
the negative index on \(T\) is at most one, by splitting off
a hyperbolic plane in the nondegenerate quotient. On the other
hand \(q_P|_T\le0\) by nef index off \(P\), since \(P^2T=0\).
A rank-one form would have its complex null vectors in a
proper hyperplane, proving the claim in this case.

For the second hypothesis, \(-z\bar z\) is nonnegative on
all primes. Indeed the real and imaginary parts of \(z\)
are orthogonal with equal squares on each resolved prime.
If independent, the scalar matrix on their span cannot be
positive definite by surface index. If dependent, \(z\bar z=0\).
Since \(-z\bar z\) kills \(a\), it kills \(P\) and \(N\).
Thus \(PP_z\overline{P_z}=0\), by \(PL=0\).
The nonpositive form \(q_P|_T\) therefore kills both real
and imaginary parts of every \(P_z\), proving the claim.

For \(v\in T\) the null equality off \(P\) for \(q_P\) now
gives \(Pv\in\R P^2\). Hence \(T=\R P\oplus K\) with
\(K=T\cap R_P\). We show that \(-v^2\) is nonnegative on every
prime for \(v\in K\). If \(Ev^2>0\), index off \(v\) for \(q_E\)
and \(EPv=0\) imply \(EP^2\le0\). Nefness gives equality,
so the restriction of \(P\) to the resolved prime is numerically
zero. In particular \(EP=0\). Since the prime class is rational,
\(ET=0\), contradicting \(Ev^2>0\). Thus \(-v^2\) is nonnegative
on the pseudo-effective cone and annihilates \(P\). By
Lemma~\ref{lem:irunique}, \(v^2\in\R P^2\).
It follows by polarization that \(TT\subset\R P^2\).
A rational vector \(w\in T\) sufficiently close to \(P\) has
\(w^3=0\), \(w^2\in\R_{>0}P^2\), \(H^2w>0\). Apply
Corollary~\ref{cor:dssupport} and Lemma~\ref{lem:nonvanishing}.
\end{proof}

\begin{theorem}\label{thm:lat-orb-zero}
Let \([a]\) be an irrational real algebraic singular point with
\(F|_{W(a)}=0\). On a nonfibered model one of the following holds.
\begin{enumerate}
\item All its conjugate lines are real and big in their
pseudo-effective orientations.
\item Its projective orbit is a real quadratic pair, with
one oriented member big and the other nef.
\end{enumerate}
In the first case the two inertia indices at a member are
both at least \(\dim W(a)-1\).
\end{theorem}
\begin{proof}
Put \(W=W(a)\). If a conjugate \(z\) is projectively nonreal,
the covector \(-z\bar z\) of the last proof is nonzero by
index for \(q_H\). It kills \(W\), hence no real member is big.

Suppose some real member is nonbig, denoting it by \(a\).
It is nef by Theorem~\ref{thm:lat-orb-nonbig}. The space
\(W\) is totally isotropic for \(q_a\), whose positive index
is one. Thus \(aW\) has dimension at most one in \(V^*\);
it is nonzero by nondegeneracy of \(q_H|_W\).
This dimension assertion passes to every conjugate.
Join conjugate lines if
their product is nonzero. In each connected component all
edge covectors are proportional. The spans of the components
annihilate one another and are nondegenerate for \(q_H\),
so their sum is direct. Each has dimension at least two
and is real. Indeed, if a complex component of dimension
\(k\ge2\) and its conjugate were distinct, they would be orthogonal.
On their real sum, \(z+\bar z\mapsto 2\Re(H z^2)\) has signature
\((k,k)\), as seen by diagonalizing the nondegenerate complex form.
This contradicts the positive index bound. Thus on each
span \(W_B\) we have
\[
             uv=(Huv)\ell_B,\qquad \ell_B(H)=1,\quad
             \ell_B(W)=0 .
\]
Write \(W_0\) for the Lorentzian component containing \(a\).
Every other component is negative definite, so surface index
gives \(\ell_B(E)\ge0\) for every prime. The same is true
for \(\ell_0\) if \(\dim W_0\ge3\), because its negative index
for \(q_H\) is then at least two. If \(\dim W_0=2\), its two
null lines are real orbit members \(a,b\). Unless the whole
orbit is this pair with \(b\) big, \(b\) is nonbig: any
additional block gives a nonzero supporting covector killing
\(W\). Then the oriented \(b\) is nef by the preceding theorem,
so \(\ell_0=ab/(Hab)\) is nonnegative on primes as well.

Except for the stated binary alternative, choose a future
timelike \(w\in W_0\). Its square is a positive multiple of
\(\ell_0\), and \(w^3=0\). All \(\ell_B\) annihilate its nef
positive part of numerical dimension two by
Corollary~\ref{cor:dssupport}, hence coincide by
Lemma~\ref{lem:irunique}. The multiplication law therefore
holds on the whole rational space \(W\). A nearby rational
timelike vector in \(W\) gives a fibration as above.

Finally if \(a\) is big, \(R_a=\R a\oplus L\) with \(L\)
spanned by residual primes by Proposition~\ref{prop:dsbigres}.
For each residual prime \(E\), rationality gives
\(WE=0\), hence \(WL=0\). Thus \(W\cap L=0\) by
nondegeneracy of \(q_H|_W\).
The image of \(W\) in \(V/R_a\) is totally isotropic for
\(q_a\) of dimension \(\dim W-1\), proving the index bounds.
\end{proof}

\section{A common nef class from a maximal quadric}
\label{sec:arc-uniform}

We first apply the rational polytope theorem on a fixed support.

\begin{lemma}\label{lem:arc-eff}
Let \(X\) be a Calabi--Yau threefold. A nonzero nef numerical
class \(P\) of cube zero represented by an effective real divisor
gives a fibration.
\end{lemma}
\begin{proof}
Choose an effective representative \(E\) of \(P\) and take
\(\epsilon>0\) sufficiently small that \((X,\epsilon E)\) is klt.
On the support of \(E\), the log canonical boundaries \(\Delta\)
with \(K_X+\Delta\) nef form a rational polytope
\cite[Remark~3.1 and Proposition~3.2(3)]{BirkarPoly}, taking all
extremal rays. Write \(\epsilon E\) as a convex combination of
rational vertices with positive weights. Since \(K_X\sim0\), the
vertices are nef. Every mixed intersection is nonnegative, so
\(P^3=0\) forces each vertex used to have cube zero. At least one
is nonzero, and Lemma~\ref{lem:nonvanishing} applies.
\end{proof}

Fix a space \(W\) of dimension at least three with
\[
 uv=Q(u,v)\ell\quad (u,v\in W),\qquad
 \ell|_W=0,\qquad \operatorname{sign} Q=(1,\dim W-1).
\]
Such a space is provided by Proposition~\ref{prop:irblock}
in the zero-cubic case. Enlarge it to one of maximal dimension
containing the original space and satisfying the same law with
the same \(\ell\), extending \(Q\). For every model and every prime \(E\),
the restriction of \(q_E\) to the original space equals
\(\ell(E)Q\). A negative value of \(\ell(E)\) would give
at least two positive directions, against surface index. In particular \(\ell(H)>0\) for every ample
\(H\), by openness. The time orientation on \(W\) is that
of \(H^2|_W\). Put
\[
        R=\operatorname{span}_{\R}(W\cap\Lambda).
\]

\begin{theorem}\label{thm:arc-uniform}
On any model without a fibration every future timelike
or nonzero future null \(x\in W\) has divisorial Zariski
decomposition \(x=P+N\) with \(P\) nef in \(W\) and \(N\in R\).
Moreover, \(Q|_R\) is negative definite.
For each fixed time orientation, every future timelike or
nonzero future null class in \(W\cap R^{\perp_Q}\) is nef
on all such models with that orientation. In particular
there is a common nef timelike class after passing to a
subsequence. If \([\ell]\) is irrational, \(R=0\).
\end{theorem}

\begin{proof}
Fix one model and an integral ample \(H\).
For timelike \(x\) use Corollary~\ref{cor:dssupport}, and for
null \(x\) use Theorems~\ref{thm:sgpseudo}
and~\ref{thm:dssingle}. In either case \(P\) is nef,
\(PN=0\), and \(P\) annihilates every component of \(N\)
as a covector. If \(N=0\) there is nothing to prove for
this \(x\). Otherwise \(P^2\ne0\) and \(P^3=0\). As
\(\ell(P)=0\), Lemma~\ref{lem:irunique} gives
\(P^2\in\R_{>0}\ell\). For \(w\in W\) one has
\(P^2w=Pw^2=0\), so \(Pw\in\R\ell\) by index off the
nonradical null vector \(P\) for \(q_P\).
Thus \(W+\R P\) satisfies the same multiplication law.
Its form is Lorentzian since it is the restriction of
\(q_H/\ell(H)\) to a space containing a timelike vector.
Maximality gives \(P,N\in W\). In particular
\[
       Q(x,N)=Q(N,N)<0 \qquad(N\ne0)
\]
by \(PN=0\) and timelikeness of \(P\).

\smallskip\noindent
\emph{A relatively open set of nef timelike classes.}
Let \(y\) be the \(q_H\)-orthogonal projection of \(H\) to
\(W\). The complement is negative definite, so \(y\) is future
timelike. For every nonzero pseudo-effective \(N\in W\),
\[
             Q(y,N)=H^2N/\ell(H)>0 .
\]
This stays positive in a common neighbourhood of \(y\) by
compactness of the pseudo-effective slice \(H^2N=1\).
Shrink it to consist of future timelike classes. The strict
negative sign for \(Q(x,N)\) above excludes a nonzero negative
part for any \(x\) in this neighbourhood. Thus it is nef
throughout.

\smallskip\noindent
\emph{Rational weights on the support.}
For the given \(x\) write \(N=\sum n_j F_j\) with all
\(n_j>0\). The support has negative definite Gram matrix
for \(q_H\) by independence and orthogonality to the
timelike \(P\). Each \(\ell(F_j)=0\). Call \(j\) inactive if
\(F_jW=0\), and active otherwise. For active \(j\),
\(HyF_j>0\). Indeed the linear form \(HwF_j\) is nonnegative
throughout the nef neighbourhood. If it vanishes at \(y\),
it vanishes on \(W\). Since \(w^2F_j=0\), surface index
off \(H\) would then give \(wF_j=0\) for every \(w\).

The matrix \(G=(y F_j F_k)\) is negative semidefinite by
index for \(q_y\) off \(y\), since \(y^2F_j=0\).
It has nonnegative off-diagonal entries and \(Gn=0\) since
\(yN\in\R\ell\). The inactive rows are zero. Partition
the active indices into connected components using the
strictly positive off-diagonal entries. In each component
the kernel is one-dimensional. Indeed for \(z_j=n_j t_j\),
\[
           -z^{\mathsf t}Gz
             =\sum_{j<k}G_{jk}n_jn_k(t_j-t_k)^2 .
\]
We claim that each such component has rational positive
kernel weights. This is immediate for a singleton. Otherwise
\(yF_j^2<0\) for each of its indices by \(Gn=0\).

For each such index \(y^2F_j=0\) and \(yF_j^2<0\).
By \eqref{eq:as-null-curve} the line of \(yF_j\) is rational. Thus every row is a
positive scalar times a rational row. In particular the
kernel of the block is rational, as asserted.

For each active block choose positive rational weights
\(b_j\) spanning its kernel and write \(B_0=\sum b_j F_j\)
on that block. For \(w\) in the open nef neighbourhood
the matrix \((w F_j F_k)\) remains nonpositive. Since
\(yB_0^2=0\), linearity gives \(wB_0^2=0\) there.
Also \(w^2B_0=0\), so index off \(w\) for \(q_w\) gives
\(wB_0\in\R\ell\). By linearity this holds for every \(w\in W\).

\smallskip\noindent
\emph{A projection used twice.}
Let \(L_0\) be the span of all primes \(G\) with \(GW=0\).
It is rational and negative definite for \(q_H\) since it
is orthogonal to \(W\). Let \(\pi\) be orthogonal projection
along \(L_0\). We claim
\begin{equation}\label{eq:arc-project}
                  XW\subset\R\ell\quad\Longrightarrow\quad
                  \pi X\in W.
\end{equation}
Indeed \((\pi X)W=XW\). By nondegeneracy of \(Q\), write
\(\pi X=b+s\), \(b\in W\), \(sW=0\). For a prime \(G\)
with \(GW=0\), surface index gives \(Gs^2\le0\) since
\(HGs=0\). Otherwise choose a real null vector \(w\in W\)
with \(Gw\ne0\), possible since such vectors span \(W\).
Then \(Gw^2=Gws=0\) and again \(Gs^2\le0\).
Thus \(-s^2\) is nonnegative on the pseudo-effective cone
and kills \(y\). Lemma~\ref{lem:irunique} gives
\(s^2\in\R\ell\). Moreover \(\ell(s)=0\) since \(sW=0\).
If \(s\ne0\), then \(Hs^2<0\) and \(s\) extends \(W\) by
a negative direction preserving the product law, contrary
to maximality. This proves \eqref{eq:arc-project}.

Now \(\pi\) fixes \(N\in W\), kills the inactive components,
and carries each \(B_0\) to a rational vector of \(W\).
Applying it to the block expansion of \(N\) proves \(N\in R\).

Finally, if \(R\) contains a timelike vector, it contains
a rational one by density. Its positive part is rational
of numerical dimension two by Corollary~\ref{cor:dssupport}.
If \(Q|_R\) is nonpositive but degenerate, its radical
contains a nonzero rational vector since \(q_H\) is rational.
Theorem~\ref{thm:dssingle} applies to its future sign.
Either case gives a fibration by Lemma~\ref{lem:nonvanishing}.
Thus \(R\) is negative definite. Its orthogonal complement
in \(W\) contains a timelike vector. For a future causal
vector there, \(Q(x,N)=0\) forces \(N=0\), as required.
The space \(R\) and the orthogonality condition depend only
on the marked data and the chosen \(W\). The time orientations
on different models have just two possibilities. This is
why the same vector works on a subsequence even if the
prime supports never stabilize. When \(R\ne0\), a nonzero rational \(B\in R\) satisfies
\(B^2=Q(B,B)\ell\ne0\), proving the last assertion.
\end{proof}

\section{Integral curve restrictions along a quadric of singular points}
\label{sec:arc-finish}

\begin{theorem}\label{thm:arcfinish}
In arbitrary rank, if the projective
singular locus contains a nonconstant real analytic arc,
the Calabi--Yau threefolds with the prescribed data are projectively
bounded after forgetting the marking.
\end{theorem}

\begin{proof}
Suppose otherwise. By Proposition~\ref{prop:ac-bounded}(1) and
the boundedness of the fibered collection we can take a
sequence of nonfibered models on which the least norm of an
integral movable birational system tends to infinity.
By Theorem~\ref{thm:dsarc} and Proposition~\ref{prop:irblock}
we have a space of dimension at least three with the
multiplication law of Section~\ref{sec:arc-uniform}. Take
one of largest possible dimension among all such spaces.
We may take this \(W\) to be defined over the real algebraic
numbers. Indeed, fixing an integral ample \(h\) on one
model, the conditions
\[
    ww'=Q(w,w')\lambda\quad(w,w'\in W),\qquad
    \lambda(W)=0,\quad \lambda(h)=1,\quad Q=q_h|_W
\]
and the Lorentzian signature are a finite real algebraic
system with rational coefficients in a basis and a covector. Normalization at \(h\)
is legitimate by the positive index bound and
nondegeneracy of the ample form. Transfer for real closed
fields applies. In particular \(\lambda\) is algebraic.

By Theorem~\ref{thm:arc-uniform}, after extraction we can
choose a fixed timelike \(A\in W\), nef on every retained
model, with
\[
          A^2=\lambda,\qquad Q(A,W\cap V_{\mathbb Q})=0.
\]
Write \(U\) for the smallest rational real subspace containing
\(W\). Its complexification is the sum of the conjugate
spaces \(W^\sigma\) by Galois descent. Put
\(v(E)=\lambda(E)\), nonnegative on every prime by nefness,
and \(J=\ker\lambda\). The form \(q_A\) has positive index
one by approximation and the nonradical null vector \(A\).
In particular \(q_A|_J\le0\).

\smallskip\noindent
\emph{A rational direction test.}
We claim
\begin{equation}\label{eq:arc-rational-test}
 X\in V_{\mathbb Q},\quad XW\subset\R\lambda
                    \quad\Longrightarrow\quad AX=0 .
\end{equation}
Choose an integral ample \(H\) on one retained model.
Apply \eqref{eq:arc-project} with \(\ell=\lambda\).
The proof there uses only maximality, the product law and
a nef timelike vector, here \(A\). The rational projection
satisfies \(\pi X\in W\cap V_{\mathbb Q}\) and
\(AX=A\pi X=Q(A,\pi X)\lambda=0\).

\smallskip\noindent
\emph{Primes of degree zero.}
For all primes with \(v(E)=0\) and \(AE^2<0\) on the retained
models, we show that the full covectors \(AE\) range over a
finite set. Write \(m=-AE^2>0\). On the resolved prime the
restriction of \(A\) is nef and nonzero with square zero.
There is an integral curve covector \(\gamma\) with
\begin{equation}\label{eq:arc-gamma}
       \gamma=c\,AE,\qquad c>0,\qquad
                          1\le -\gamma(E)=cm\le16.
\end{equation}
This is \eqref{eq:as-null-curve} with \(H=A\).

The image \(EW\) has dimension one, since \(W\) is totally
isotropic for \(q_E\), which has positive index one, and
\(AE\ne0\). The inverse image of \(\R\gamma\) under the rational map
\(x\mapsto Ex\) is rational and contains \(W\), so it contains
\(U\). In particular \(EU\subset\R\gamma\).
Also \(\gamma(W)=0\), so \(\gamma(U)=0\). Write
\[
       Eu=\rho_E(u)AE\quad(u\in U),\qquad \rho_E(A)=1.
\]
The kernel of \(\rho_E\) is rational. Only finitely many
\(\rho_E\) occur. Indeed, if \(\rho_E\ne\rho_F\), symmetry
of \(uEF\) gives \(AEF=0\), even if the primes are on
different models. Representatives of distinct functionals
are thus mutually orthogonal negative vectors for \(q_A\).
Indeed \(\rho_E(u)AEF=uEF=\rho_F(u)AEF\) for all \(u\in U\).
Any such finite orthogonal set is independent, so its
cardinality is bounded by the negative index, regardless
of the model on which each prime occurs.

Fix one such \(\rho\) and consider the rational space
\[
 T=\{x\in V:xUU=0,\quad xu=0\ \text{for all }u\in\ker\rho\}.
\]
All primes in this group lie in \(T\subset J\).
Choose rational \(u_0\in U\) with \(\rho(u_0)\ne0\).
For every \(x\in T\) one has \(xu=\rho(u)xA\) on \(U\).
Thus \(q_A|_T\) is a nonzero scalar multiple of
\(q_{u_0}|_T\), and its radical \(T_0\) is rational.
For \(x\in T_0\) equality \(Ax^2=0\) and nonpositivity on
\(J\) give \(Ax\in\R\lambda\).
Applying \eqref{eq:arc-rational-test} to a rational basis
of \(T_0\) yields \(AT_0=0\) on the full divisor space.

By Cauchy--Schwarz on \(T\) we have
\(\|AE|_T\|\le C\sqrt m\). Thus
\(0<\|\gamma|_T\|\le16C/\sqrt m\) by
\eqref{eq:arc-gamma}. The restriction is nonzero since \(E\in T\)
and \(\gamma(E)\ne0\). The nonzero elements of the dual lattice
of \(T\cap\Lambda\) have norms bounded below. Consequently
\(m\) is bounded above, uniformly after taking a maximum
over the finite list of functionals \(\rho\). Negative definiteness on \(T/T_0\)
and rationality of \(T_0\) leave only finitely many
lattice images of \(E\) there. Since \(AT_0=0\), this proves
the asserted finiteness of \(AE\).
The remaining degree-zero primes have \(AE^2=0\) and
\(AE=t\lambda\) with \(t\ge0\), by index on \(J\) and
testing on an ample class on the given model.

\smallskip\noindent
\emph{Positive degrees in a fixed system.}
Approximate the fixed nef ray of \(A\) by ample rays on these
models. Theorem~\ref{thm:av-tangent} gives a fixed integral big
class after extraction, since \(A^2\ne0\). By
\cite[Corollary~1.4]{Birkar}, a uniform multiple gives a
fixed class \(D\) with a birational complete system. On each
model take a general member, written
\[
                        D=\sum_E n_E E
\]
with positive integral coefficients and with a movable
birational prime \(M\) among the terms. In particular
\(v(M)>0\) since the nonzero functional \(\lambda\) is
nonnegative on the pseudo-effective cone and \(M\) is big.

There is a fixed \(\delta>0\) such that every positive
\(v(E)\) in these expressions is at least \(\delta\).
For any embedding \(\sigma\) in a common normal number field
for the data, put \(Z=W^\sigma\) and \(\mu=\lambda^\sigma\).
The form \(Q_Z=q_h|_Z\) is complex nondegenerate and
\(zz'=Q_Z(z,z')\mu\) on \(Z\). For \(Q_Z(z,z)=0\)
the covector \(-z\bar z\) is real and nonnegative on primes.
Indeed the real and imaginary parts of \(z\) have orthogonal
restrictions with equal squares on a resolved prime, and a
strictly positive common square contradicts surface index.
Consequently
\[
       0\le -Ez\bar z\le -Dz\bar z
                  \qquad(Q_Z(z,z)=0).
\]
These evaluations bound the Hermitian forms
\(B_E(z,z')=Ez\overline{z'}\) on \(Z\). Choose a fixed complex
basis \(e_j\) in which \(Q_Z\) is the sum of squares. For
\(j\ne k\) the two null vectors \(e_j\pm\sqrt{-1}\,e_k\)
bound the sum of the corresponding diagonal entries and the
imaginary part of the off-diagonal entry, by adding and
subtracting the evaluations. Since \(\dim Z\ge3\), the pair
sums bound each diagonal entry separately. For a third index
\(l\), the null vectors
\((e_j+e_k)/\sqrt2\pm\sqrt{-1}\,e_l\) now bound the real part
of the same off-diagonal entry.

Now \(|\mu(E)|\) is bounded as well. Otherwise divide
the pullback of \(q_E\) to the underlying real space of
\(Z\) by \(|\mu(E)|\), using the map \(z\mapsto\Re z\).
Indeed for all \(z\in Z\)
\[
 E(\Re z)^2=\tfrac12\Re\bigl(\mu(E)Q_Z(z,z)\bigr)
                         +\tfrac12 B_E(z,z).
\]
After extraction the rescaled form tends to
\(\tfrac12\Re(\zeta Q_Z)\) for some \(|\zeta|=1\), since
\(B_E\) is bounded. This has signature
\((\dim Z,\dim Z)\), contradicting the positive index bound.
All conjugates of \(v(E)\) are thus bounded. Multiplication
by a common positive integer makes them algebraic integers.
Their monic minimal polynomials have bounded degree and
bounded integer coefficients, proving the claim.
The same bounds on \(B_E,\mu(E)\) also show that
\begin{equation}\label{eq:arc-basis}
                       |Ex^2|\le C
\end{equation}
for a fixed real basis of \(U\) chosen among the real and
imaginary parts of vectors in the conjugate spaces.

\smallskip\noindent
\emph{The mixed intersection bound.}
Extract so that the finite set of covectors \(AE\)
occurring at degree zero with \(AE^2<0\) in the chosen
systems is the same on every model. Take \(B\) ample on
one retained model. Only the numerical values of the
covectors are transported. No choice of an ample class
common to the models is required. Then \(ABE\ge0\) for every degree-zero
term on the sequence, since all these covectors either
occur on the chosen model or are nonnegative multiples of
\(\lambda\). We have \(A^2B>0\) and \(AB^2>0\).
Put
\[
 d=\frac{B}{A^2B}-\frac{AB^2}{2(A^2B)^2}A,
                  \qquad A^2d=1,\quad Ad^2=0 .
\]
In the nondegenerate quotient of \(q_A\), write
\(E=tA+v d+z\) with \(z\) orthogonal to the hyperbolic
plane, \(v=v(E)\) and \(|z|^2=-Az^2\).
Then \(t=AdE\), \(AE^2=2tv-|z|^2\), and
\(\|AE\|=O(|t|+v+|z|)\).

For positive-degree terms \(t\) is uniformly bounded below.
Otherwise take \(t\to-\infty\). Since
\(\delta\le v\le\lambda(D)\), we have
\(m=-AE^2\gg|t|+|z|^2\). Apply Lemma~\ref{lem:as-bend}
directly with the nef restriction of \(A\), now of positive
square \(v\). The integral covering covectors satisfy
\[
  0<\gamma(A)\le 8v/m\longrightarrow0,\qquad
  |\gamma(x)|\le\frac8m
      \left(|AEx|+\sqrt{(AEx)^2-v Ex^2}\right).
\]
By \eqref{eq:arc-basis} the right side is bounded on the
chosen basis of \(U\). As \(U\) is rational, the restrictions
\(\gamma|_U\) lie in a finite set. This contradicts the first
inequality since \(A\in U\).

There are at most \(\lambda(D)/\delta\) positive-degree
terms counted with multiplicity. Each has \(ABE\) bounded
below. The equality for \(D\) and the sign on degree-zero
terms now bound \(ABM\) above. Also \(AM^2\ge0\) by
movability and \(A^2M>0\), so \(M\) and \(B\) lie in the same
closed positive component modulo the radical of \(q_A\).
In particular \(ABM\ge0\).

Finally choose ample \(H_i\) on the individual models so
close to \(A\) that \(H_i\to A\) and
\(H_iBM_i-ABM_i\), \(H_i^2M_i-A^2M_i\) both tend to zero.
The volumes of the integral movable birational classes
are at least one. Apply Lemma~\ref{thm:coeffquant}
with the constant test \(B\), rescaling the ample classes
to unit norm if necessary. It bounds \(\|M_i\|\), the desired
contradiction.
\end{proof}

\section{Bounded volume maxima and integral systems}
\label{sec:boundedmax}

\begin{lemma}\label{lem:boundedmax}
On an escaping sequence with a fixed nonzero nef class \(a\)
of square zero and indefinite \(q_a\), the maxima
\(T_i=\max_{\|D\|=1}\vol_{X_i}(D)\) tend to infinity.
\end{lemma}
\begin{proof}
Suppose \(T_i\le C\) on a subsequence. At a unit maximizer
\(y_i\), writing \(g=d\vol/3\), one has
\(g(y_i)=T_i y_i^\flat\).
For any scaling \(t_i>0\) with
\[
 \frac{\|g_i\|^2}{f_i t_i}\longrightarrow0,\qquad
 \frac{\|g_i\|}{t_i^2}\longrightarrow0,\qquad
 P_i/t_i\longrightarrow w\ne0
\]
where \(f_i=\vol(D_i)>0,\ g_i=g(D_i),\ P_i=P_\sigma(D_i)\),
formula~\eqref{eq:av-flop} gives \(q_w\le0\) and a bounded
trace for the scaled flop sum. By~\eqref{eq:av-cone},
\(H_iw^2\ge0\) eventually for ample \(H_i\) on the models.
The equality \(wa^2=0\) implies \(wa=0\), and index off \(a\)
for \(q_{H_i}\) gives \(w\in\R a\), impossible by
indefiniteness.
At \(y_i\) one has \(\|P_i\|\ge1\) by maximality, so this
argument with \(t_i=\|P_i\|\) excludes \(T_i\to0\).
It also bounds \(\|P_i\|\) uniformly whenever
\(f_i\ge\eta>0\) and \(\|g_i\|\le K\) for fixed thresholds.

There is a uniform ball about \(y_i\) of big classes with
bounded movable parts. Choose \(4\eta\le\inf T_i\)
and \(K>C+1\). On the open region \(f_i>\eta,\ \|g_i\|<K\),
the Hessian of volume is bounded in norm in the sense of
the proof of Lemma~\ref{lem:six-gradient}. Indeed its lower bound is
\(6q_{P_i}\) by~\eqref{eq:av-taylor} and its upper bound is
\(6g_i^{\otimes2}/f_i\) by concavity of the cube root.
The same local quadratic comparison and mollification
as in that proof give a uniform Lipschitz
bound for \(g_i\) along each segment in this region.
Starting at \(y_i\), a segment of sufficiently small fixed
length cannot reach either threshold, since the derivative
of volume has norm at most \(3K\) before the first exit.

After taking a limit of the \(y_i\), choose a fixed rational
point in the common ball and clear its denominators. The
resulting integral class \(D\) is big on the tail and the
classes \(P_i=P_\sigma(D)\) have bounded norm by homogeneity.
By \cite[Lemma~2.9]{XLi} some \(1\le d_i\le3^{r-1}\) makes
\(d_iN_\sigma(D)\) integral. Thus \(d_iP_i\) are integral big
classes in the closed movable cone, precisely the convention of
\cite[pp.~3--5, Proposition~1.1]{Wilson}. His proof takes
such a class to a nef and big class by directed flops and
requires no assumption that \(|d_iP_i|\) itself is movable.
The bounded lattice vectors \(d_iP_i\) take only finitely many
values, so their cubes and Chern degrees also do, since the
marking fixes \(F,c\). Wilson's proposition gives projective
boundedness, contradicting escape.
\end{proof}

\section{A nef singular ray and unbounded volume maxima}
\label{sec:nefescape}

We first record two facts about the pseudo-effective cone at a
nef class of numerical dimension one. They apply to a single
threefold. They will also control directions that are invisible
to the polar of that class.

\begin{lemma}\label{lem:nef-tangent}
Let \(a\ne0\) be nef with \(a^2=0\), and let \(J\) be ample.
If \(ad^2>0\) and \(aJd>0\), then \(a+td\) is big for all
sufficiently small \(t>0\). In particular every covector
nonnegative on the pseudo-effective cone and vanishing at \(a\)
is \(a v\), where \(v\) projects to the closed future cone of
\(q_a\) modulo its radical. Here the time orientation is that of \(J\).
\end{lemma}
\begin{proof}
Replace \(J\) by a very ample class in the same time
component, which is possible by rational approximation and scaling. Choose a smooth very
ample surface \(B\) in the class of a sufficiently large multiple
of \(J\) so that \(d+B\) is ample. For \(0\le s\le t\) put
\(D_s=a+td+sB\). On \(B\), the volume of the restriction is at most
\[
 \vol_B(D_s|_B)\le
 \frac{2(aBD_s)(JBD_s)}{aBJ}
 =2aB(td+sB)+O(t^2).
\]
Indeed both factors in the numerator are positive. If the
restriction is big, its surface Zariski positive part has no
larger degrees against either nef class. Projection to the
hyperbolic plane spanned by the restrictions of \(a,J\) gives
the first inequality, upon dropping the nonpositive term
\(-BJ^2(aBD_s)^2/(aBJ)^2\) in the bound for the positive part,
with its own degrees used in this term.

One has
\[
 \vol_X(D_0)\ge D_t^3-3\int_0^t\vol_B(D_s|_B)\,ds .
\]
Indeed on the big part of the interval,
\[
 \frac{d}{ds}\vol_X(D_s)=3\vol_{X|B}(D_s)
               \le 3\vol_B(D_s|_B)
\]
by \cite[Theorem~A and Corollary~C]{BFJ} and the definition of
restricted volume, first for rational classes and then by
continuity for the derivative bound. Integrate from the left
endpoint of the big part, using continuity and zero volume on
the remaining interval. Substitution cancels the terms involving
\(B\) of order two, giving
\(\vol_X(D_0)\ge 3t^2ad^2-O(t^3)\).
A supporting covector as in the statement is therefore
nonnegative on the whole indicated open cone. It kills
\(R_a\) by translation along its lines, and the dual of a
Lorentz cone is the same cone under its defining form.
The form is Lorentzian modulo its radical by nef approximation
and \(aJ^2>0\).
\end{proof}

\begin{lemma}\label{lem:nef-negative}
Suppose in addition that \([a]\) is algebraic, and set \(W=W(a)\).
For a prime \(E\) with \(aE^2<0\), the line of \(aE\) is rational,
\(EWW=0\), and \(Ez\) is a nonzero multiple of \(Ea\) for each
Galois conjugate \(z\) of \(a\).
For every real conjugate line different from \([a]\), orient a
representative \(b\) by \(J^2b>0\). Then \(ab\) is nonnegative
on all primes.
\end{lemma}
\begin{proof}
For \(aE^2<0\), formula \eqref{eq:as-null-curve} gives the
rationality of the line of \(aE\), since \(a^2E=0\).
A rational functional on this line annihilates \(a\), hence
\(W\). Conjugating gives both assertions about the orbit.

In the other case \(aE^2\ge0\), nefness gives \(aJE\ge0\).
Thus \(E\) projects to the closed future cone of \(q_a\).
The same is true of \(b\), since \(aJb>0\) by index for \(q_J\).
This gives \(abE\ge0\), with equality already proved in the
negative case.
\end{proof}

\begin{theorem}\label{thm:nef-escape}
On an escaping sequence with finite real
projective singular locus, suppose a fixed nonzero class
\(a\) with \(a^2=0\) is nef throughout. Then
\[
             T_i=\max_{\|D\|=1}\vol_{X_i}(D)
\]
cannot tend to infinity.
\end{theorem}
\begin{proof}
Suppose it does. We discard the bounded fibered collection.
The line \([a]\) is algebraic by isolation and irrational by
Corollary~\ref{cor:dsrational}. Choose its nef algebraic sign.
We have
\begin{equation}\label{eq:nef-W}
                       F|_W\ne0,\qquad W=W(a).
\end{equation}
Indeed \(a\) is nef of cube zero, hence nonbig. For every
other real conjugate \(b\) choose the sign \(J^2b>0\) for
an ample \(J\). Then \(Jab>0\) by index, and \(ab\) is
nonnegative on all primes by Lemma~\ref{lem:nef-negative}.
As \(ab\) annihilates \(b\), the latter cannot be big either.
Both alternatives of Theorem~\ref{thm:lat-orb-zero} require
a big real member, proving \eqref{eq:nef-W}. Rank one is
excluded by Proposition~\ref{prop:sgrankone}. Thus \(q_a\)
is indefinite of positive index one by nef approximation.

Write \(g_i=d\vol_{X_i}/3\), \(U_i=\vol_{X_i}/T_i\),
\(k_i=g_i/T_i\). Choose ample \(H_i\) on the models, fixing
after extraction the component in the Lorentzian quotient
\(V/R_a\) containing their projections and the signs of all
real orbit members. The quotient norm of \(H_i\) may be
normalized to one when passing to a limit in this quotient.
Call that limit \(B\). It is nonzero and future causal.
For every projectively nonreal conjugate \(z\), the real
covector
\[
                        \mu_z=-z\bar z
\]
is nonnegative on every pseudo-effective cone and strictly
positive on every ample class by the two-dimensional surface
index test in Theorem~\ref{thm:lat-orb-nonbig}. Strictness uses
that \(q_H\) has no totally isotropic real plane for ample \(H\).

\smallskip\noindent
\emph{A conjugate with strict inequality.}
We claim that a projectively nonreal conjugate \(z\) satisfies
\begin{equation}\label{eq:strictmu}
                          \mu_z(a)>0.
\end{equation}
If the whole orbit is real, we just proved that every
oriented member is nonbig. Each is nef by
Theorem~\ref{thm:lat-orb-nonbig} on the nonfibered sequence.
Take a fixed rational class in the relative interior of their
positive cone in the rational space \(W\). It is nonzero and
nef. Cube zero gives the excluded fibration by Lemma~\ref{lem:nonvanishing},
and positive cube gives boundedness directly by
\cite[Theorem 1.5]{Birkar} after clearing denominators.
Both alternatives are impossible.

Suppose now that every projectively nonreal conjugate satisfies
\(\mu_z(a)=0\). On any one of the retained threefolds
Lemma~\ref{lem:nef-tangent} gives \(\mu_z=a v_z\) with
\(v_z\) future causal modulo \(R_a\). The real and imaginary
parts of \(z\) have zero squares for \(q_a\), since
\(z^2=0\) and \(az\bar z=0\), and are orthogonal to \(v_z\)
since \(\mu_z(z)=0\). Index gives \(az\in\C\mu_z\).
If \(az\ne0\), the span of \(a,\Re z,\Im z\) is a
three-dimensional real space on which all pair products
are proportional to \(\mu_z\). The last two vectors span
a negative definite plane for an ample polar, and \(a\)
is null with a nonzero pairing against that plane.
The restricted ample polar is therefore Lorentzian and its
null conic consists of square-zero lines, contradicting
finiteness of the real singular set. Thus \(az=0\) for all
nonreal members.

Join two conjugate lines when their product is nonzero.
The graph is regular by Galois transitivity. At \(a\)
its degree is the number of real members minus one.
Every real pair is joined by index for an ample polar.
Thus every real member annihilates every nonreal one.
If \(b\ne a\) is real with its future sign, \(a+b\)
has cube zero and square \(2ab\) nonnegative on all primes.
Every \(\mu_z\) kills \(a+b\), so it kills its nef positive
part of numerical dimension two by Corollary~\ref{cor:dssupport}.
The same applies to \(ab\). Hence every \(ab\) is proportional
to any one fixed \(\mu_z\) by Lemma~\ref{lem:irunique}.
Since \(\mu_z\) kills all real members, \(aWW=0\).
This also holds when \(a\) is the only real member.
Conjugation gives \(W^3=0\), contrary to \eqref{eq:nef-W}.
This proves \eqref{eq:strictmu}.

\smallskip\noindent
\emph{Normalized limits.}
Consider all bounded sequences of big \(D_i\) with
\(U_i(D_i)\ge\eta>0\), \(\|k_i(D_i)\|\le K\), also allowing
subsequences and arbitrary fixed positive thresholds. Let
\(D_i=P_i+N_i\) be the divisorial Zariski decomposition.
Then \(P_i/T_i\) is bounded. Otherwise put
\(t_i=\|P_i\|\) with \(t_i/T_i\to\infty\).
By \eqref{eq:av-flop} a unit limit \(w\) has \(q_w\le0\),
since the upper bound divided by \(t_i\) is \(O(T_i/t_i)\).
In a fixed orthonormal basis,
\[
 0\le\sum_\nu\frac{a_{i\nu}}{t_i}\|\beta_{i\nu}\|^2
 \le \frac{\|g_i(D_i)\|^2}{t_i\vol_{X_i}(D_i)}
           -\operatorname{tr}q_{P_i/t_i}=O(1).
\]
Moreover \(\|g_i(D_i)\|/t_i^2=O(T_i/t_i^2)\to0\). Thus \eqref{eq:av-cone}
gives \(H_iw^2\ge0\) eventually. As \(wa^2=0\),
semidefiniteness gives \(wa=0\). Index for \(q_{H_i}\) off
\(a\) forces \(w\in\R a\), contradicting indefiniteness of
\(q_a\).

Extract limits
\[
 P_i/T_i\to p,\quad Q_i(P_i)/T_i\to L,\quad
 k_i(D_i)\to k,\quad U_i(D_i)\to u>0.
\]
The polar bound ensures compactness and gives
\begin{equation}\label{eq:nef-limits}
 q_p\le L\le k^{\otimes2}/u,\qquad Lp=0,\qquad k(p)=0,
 \qquad H_i p^2\ge0\quad\text{eventually}.
\end{equation}
Indeed \(Q_i(P_i)P_i=g_i(D_i)\), so division by \(T_i^2\)
gives \(Lp=0\), and \(k_i(D_i)(P_i)=U_i(D_i)\) gives
\(k(p)=0\) since \(U_i(D_i)\le\|D_i\|^3\).
The last sign is again
\eqref{eq:av-cone}, now with scale \(T_i\). Every fixed
covector nonnegative on the pseudo-effective cones kills
\(p\), since it takes values between zero and its value on
\(D_i\) at \(P_i\).

If \(ap=0\), index as above gives \(p\in\R a\), and then
\eqref{eq:strictmu} gives \(p=0\). Otherwise
the image of \(p\) in \(V/R_a\) is a positive multiple of
\(B\), which must be null. Indeed the image of \(P_i\) is
future causal by nefness of \(a\) and movability, and
\(0\le aH_iP_i\le aH_iD_i=O(1)\), using the quotient
normalization. In this case put \(\delta=ap\). We claim
\begin{equation}\label{eq:nef-Wzero}
                    \delta(W)=0.
\end{equation}
Write \(N_i=N_i^-+N_i^+\) according as the prime components
have \(aE^2<0\) or \(aE^2\ge0\), and put \(Y_i=P_i+N_i^+\).
In the quotient, \(Y_i\) is a sum of future vectors and
its norm tends to infinity, as is seen by evaluating on a
fixed timelike vector. The bound
\(0\le aH_iY_i\le aH_iD_i\) forces its normalized direction
to tend to the line of \(B\). Yet
\(aY_i|_W=aD_i|_W\) is bounded by Lemma~\ref{lem:nef-negative}.
This proves \eqref{eq:nef-Wzero}. It also proves that \(\delta\)
belongs to the span of \(aE\) for the negative primes on all
retained models, by taking the same limit in
\(aY_i=aD_i-aN_i^-\).

\smallskip\noindent
\emph{Propagation of volume.}
If there is a nonzero limit, choose one, denoted by \(p\),
and work on its subsequence. Every further nonzero limit
is a positive multiple of \(p\). Indeed all nonzero limits
are transverse to \(R_a\) and project to the same ray.
For transverse limits \(p_1,p_2\), normalize them by positive
constants so that \(ap_1=ap_2\). The comparison of
Proposition~\ref{prop:ac-crossing} applies to the correspondingly
rescaled \(P_{i,j}/T_i\). We may normalize \(H_i\) to unit length
for this comparison since the sign in the conclusion is unchanged
by positive rescaling.
Indeed \(0\le k_i(D_{i,j})(P_{i,l})\le
k_i(D_{i,j})(D_{i,l})=O(1)\). On the nef model of
\(P_{i,j}\) the transform of \(P_{i,l}\) is movable, so
\(Q_i(P_{i,j})(P_{i,l},P_{i,l})\ge0\).
To spell out the mixed convergence, write
\(x_l=P_{i,l}/T_i\), \(L_j=Q_i(P_{i,j})/T_i\),
\(k_j=k_i(D_{i,j})\) and \(u_j=U_i(D_{i,j})\).
For \(S_j=k_j^{\otimes2}/u_j-L_j\) one has
\[
 S_j\ge0,\quad \|S_j\|=O(1),\quad
 0\le S_j(x_l,x_l)\le k_j(x_l)^2/u_j=O(T_i^{-2}).
\]
By Cauchy--Schwarz \(\|S_jx_l\|=O(T_i^{-1})\), hence
\(L_jx_l\to0\) for all four pairs. Fixed positive rescalings
preserve these convergences. The first sequence in the
comparison is the one realizing the chosen \(p\), restricted
to the subsequence realizing the second limit. No two
disjoint subsequences are compared.
Consequently \(H_i(p_1-p_2)^2\ge0\) eventually.
The difference belongs to \(R_a\), hence lies in \(\R a\).
A covector \(\mu_z\) positive on \(a\) annihilates both
limits, so the difference is zero.

For the chosen nonzero limit \(p\), set \(Q_*=q_p\).
At every limit of movable parts \(\lambda p\), including zero,
\eqref{eq:nef-limits} gives
\[
                    \lambda Q_*\le L\le k^{\otimes2}/u .
\]
At the chosen limit \(\lambda=1\), hence \(Q_*\) has positive
index at most one. It has index one since \(a\) is null and
\(Q_*a=ap\ne0\). Let \(\mathcal C\) be the component
of \(Q_*>0\) on which the chosen initial \(k\) is positive.
The upper bound shows that this specifies a component.
For a transverse limit \(k(a)>0\), since \(a\) is nef and
\(k(a)=0\) would force \(Q_*a=0\). Thus this component is
given by \(\delta(x)>0\) inside \(Q_*>0\).

If no nonzero limit occurs, take initial points at the unit
volume maximum, passing to a subsequence on which they tend
to a unit vector \(y\). Here \(U_i=1\) at the initial
points, and the corresponding \(k_i\) tend to \(y^\flat\)
by homogeneity. Take \(\mathcal C=\{y^\flat>0\}\).
All limiting polars are nonnegative in this case.

To apply the proof of Proposition~\ref{prop:six-travel}, fix a compact set
of velocities in \(\mathcal C\). The initial normalized
directional derivatives have a uniform positive lower bound.
On bounded sets with \(U_i\ge\eta>0\), \(\|G_i\|\le K\),
write \(G_i=dU_i,\ x_i=P_i/T_i,\ L_i=Q_i(P_i)/T_i\).
The preceding compactness argument gives, uniformly for these
points and velocities,
\[
    L_i(v,v)\ge-o_K(1),\qquad
    \|x_i\|\le C_\eta |G_i[v]|^2+o_K(1).
\]
In the nonzero case \(\lambda Q_*(v,v)\le k(v)^2/u\)
at every limit, so take \(C_\eta=\|p\|/(9\eta\min_v Q_*(v,v))\),
with the minimum over the compact velocity set. If all limits
vanish take \(C_\eta=0\). Compactness gives uniformity for
fixed \(K\), and \(C_\eta\) is independent of \(K\). This verifies
\eqref{eq:six-lower}. To check the accompanying Hessian bound,
the local quadratic comparison in \eqref{eq:av-taylor} and
concavity of \(U_i^{1/3}\) give, as in the proof of
Lemma~\ref{lem:six-gradient},
\[
       6q_{x_i}\le 6L_i\le D^2U_i\le
                  \frac{2}{3U_i}G_i^{\otimes2}
                  \qquad\text{almost everywhere}.
\]
The difference between the upper form and the Hessian has
norm at most \(C'_\eta\|G_i\|^2+o_K(1)\) by the bound on
\(\|x_i\|\). The proof of Lemma~\ref{lem:six-gradient} allows
precisely this error. The continuation argument of
Proposition~\ref{prop:six-travel} now shows that every fixed
class in \(\mathcal C\) is big on the tail. In particular
\begin{equation}\label{eq:nef-cone}
  \ell\ge0\ \text{on every retained effective cone}
 \quad\Longrightarrow\quad \ell|_{\mathcal C}\ge0,\quad
 \ell|_{\operatorname{Lin}(\mathcal C)}=0.
\end{equation}
A common nonnegative covector means one nonnegative on
each retained pseudo-effective cone. The translation directions
\(\operatorname{Lin}(\mathcal C)\) are \(\ker Q_*\) in the quadratic case and \(\ker y^\flat\)
in the half-space case.

\smallskip\noindent
\emph{Excluding the half-space.}
In the half-space case \(aB\) is nonnegative on \(\mathcal C\)
by passing to the limit in \(aH_i\), so this nonzero covector
is a positive multiple of \(y^\flat\). Every \(\mu_z\) is
also a multiple of \(y^\flat\) by \eqref{eq:nef-cone}.
This is impossible since \(aB\) annihilates \(a\) whereas
\eqref{eq:strictmu} holds.

\smallskip\noindent
\emph{The transverse limit.}
We are left with \(ap=\delta\ne0\). On \(\ker\delta\)
the form \(q_p\) is nonpositive by index off \(a\).
This hyperplane contains \(W\). The real and imaginary parts
of each orbit member are null for \(q_p\), since \(b^2=0\)
and every \(\mu_z(p)=0\). Consequently
\[
                          pW\subset\R\delta .
\]
Choose a nonreal conjugate \(z\) with \(\mu_z(a)>0\), whose
existence was proved above. If \(pz=\kappa\delta\), then
\(z-\kappa a\) lies in the complexification of
\(\ker Q_*\). By \eqref{eq:nef-cone},
\(\mu_z(z-\kappa a)=0\). Thus \(pz=0\), and this holds for
every nonreal conjugate with \(\mu_z(a)>0\).

For each prime \(E\) with \(aE^2<0\) on any retained model
we have \(Ez\in\C^* Ea\) by Lemma~\ref{lem:nef-negative}.
Therefore \(0=pzE\) gives \(\delta(E)=0\).
Let \(S^-\) be the span of all these primes, and \(J^-=aS^-\).
Both spaces are rational, the latter by the rationality
assertion of the same lemma. We proved above that
\(\delta\in J^-\), so it belongs to
\[
                          J^-\cap(S^-)^\circ ,
\]
where the circle denotes the annihilator. This intersection
is the image under \(q_a\) of the radical of its restriction
to \(S^-\). In the Lorentzian quotient a totally isotropic
space has dimension at most one. The intersection is therefore
the rational line \(\R\delta\).

Fix one retained model and an integral ample divisor \(J\)
on it. Let \(S\) be the span of all prime classes \(E\)
with \(aE=0\) on this model. Then \(SW=0\) by rationality.
The space \(S\) misses \(\R a\), since some \(az\ne0\)
by \(\mu_z(a)>0\), and is negative definite for \(q_J\)
by index off \(a\). Consider the rational spaces
\[
 T=\{x:xW\subset\R\delta,\ \delta(x)=0\},
 \qquad T_0=T\cap S^{\perp_{q_J}} .
\]
We have \(S\subset T\), \(p\in T\). Projecting \(p\)
along \(S\) gives \(p_0\in T_0\) with \(p_0w=pw\)
for \(w\in W\).

For every \(r\in T_0\cap R_a\), one has
\begin{equation}\label{eq:nef-hyper}
                            r^2\in\R\delta .
\end{equation}
Indeed, \(-r^2\) is nonnegative on all primes of the fixed
model. For \(aE\ne0\) use index off the nonradical null
restriction of \(a\), and for \(aE=0\) use index off the
positive restriction of \(J\). By Lemma~\ref{lem:nef-tangent},
\(-r^2=a v\) with \(v\) future causal modulo \(R_a\).
In particular \(r^2 R_a=0\), so the same sign on primes
holds on every retained model: at each residual prime
there is now equality. Thus \(-r^2(p)=0\) by boundedness
of \(D_i\) and pseudo-effectivity of its two parts in the
limiting argument. The causal vector \(v\) is orthogonal to
the null vector \(p\) for \(q_a\). This proves \eqref{eq:nef-hyper}.

For each orbit member \(b\), let \(K_b\) denote the kernel
on \((T_0)_\C\) of \(x\mapsto xb\). These are hyperplanes.
The images lie in \(\C\delta\), and nonvanishing for \(a\)
follows from \(p_0 a=\delta\), hence for all by conjugation.
The vector \(p_0\) belongs to \(K_z,K_{\bar z}\) but not
to \(K_a\). These three hyperplanes are distinct. Otherwise
\(K_z=K_{\bar z}\). Choose a normal number field containing
the chosen coordinates and an automorphism \(\sigma\)
carrying the line of \(z\) to the line of \(a\).
Write \(b=\sigma(\bar z)\). Because \(T_0\) is rational,
the assumed equality gives \(K_a=K_b\). Also
\(ab\,\sigma(a)\ne0\) by applying \(\sigma\) to
\(z\bar z a\ne0\), allowing a nonzero scalar. Thus
\(abW\ne0\). This uses no commutation of \(\sigma\)
with complex conjugation. Then \(pb=p_0b\ne0\), so \(b\) is real
or \(ab\bar b=0\). The real and imaginary parts of \(b\) thus have zero
squares for \(q_a\), and are orthogonal to the nonradical
null vector \(p\) by \eqref{eq:nef-Wzero}. Index gives
\(ab\in\C\delta\), contradicting \(abW\ne0\).

The vector-valued quadratic map \(x\mapsto x^2\bmod\C\delta\)
on \((T_0)_\C\) vanishes on \(K_a\) by
\eqref{eq:nef-hyper} and complexification. It vanishes on
all conjugate hyperplanes because the map and space are
rational. A quadratic polynomial divisible by three distinct
linear forms is zero. Hence \(T_0T_0\subset\R\delta\).
The space \(\R a+T_0\) has dimension at least three,
because distinct hyperplanes imply \(\dim T_0\ge2\), and
\(a\notin T_0\). Indeed if \(aW\subset\R\delta\), then
\(aWW=0\) by \eqref{eq:nef-Wzero}. Conjugating and using
the span of the orbit gives \(W^3=0\), contradicting
\eqref{eq:nef-W}. All its pair products lie in
\(\R\delta\), while its \(q_J\)-restriction contains a
hyperbolic plane spanned by \(a,p_0\) since \(Jap_0\ne0\).
The real null quadric consists entirely of square-zero lines
and has positive dimension. This final contradiction proves
the theorem.
\end{proof}

\section{Reduction to finitely many big singular rays}\label{sec:bigreduction}
We now put the reductions together. The reflection in the
following lemma only uses a single model. It prevents the
positive parts of exceptional nonbig classes from moving
uncontrollably as the marking varies.

\begin{lemma}\label{lem:reflection}
Suppose the real projective singular set is finite and the
Calabi--Yau threefold has no fibration. If a nonzero real square-zero
class is nonbig in its pseudo-effective orientation, there
exists a nonzero nef real square-zero class.
\end{lemma}
\begin{proof}
Take the oriented class \(a\). If it is not nef, write
\(a=P+N\) as in Theorem~\ref{thm:dssingle}. Thus
\[
 P^2=-N^2=\lambda\ne0,\qquad PN=0,\qquad
 P\ \text{nef},\qquad P^3=0.
\]
The reflected class \(b=P-N\) has \(b^2=0\), and \(ab=2\lambda\).
For an ample \(H\), \(Hab>0\), so \(b\) is future null and
pseudo-effective. It is nonbig because the nonzero supporting
functional \(\lambda\) kills it. If \(b\) is nef we are done.

Otherwise write \(b=P'+N'\) by the same theorem.
Since \(P^2\) is nonnegative on primes and \(P^2b=0\),
both pseudo-effective summands have zero degree against
\(\lambda\). Thus \(\lambda(P')=0\). Lemma~\ref{lem:irunique} gives
\((P')^2\in\R_{>0}\lambda\). Indeed \((P')^2\ne0\) since \(N'\ne0\). For \(x=P,N\)
we have \(P'x^2=\pm\lambda(P')=0\) and
\((P')^2 x=0\) since \(\lambda(P)=\lambda(N)=0\).
Index on the orthogonal hyperplane of the nonradical null
vector \(P'\) therefore gives \(P'x\in\R\lambda\). If \(P,N,P'\)
were independent, their span would have all products in
\(\R\lambda\) and Lorentzian restriction of \(q_H\), since
it contains the timelike vector \(P\). Its projective null
conic would consist of singular points, a contradiction.

Write \(P'=u b+v a\). From \(bP'=(P')^2\) we get
\(2v\lambda=4uv\lambda\ne0\), so \(u=1/2\) and \(t=2v>0\).
Substituting \(2P'=b+ta\) in \(b=P'+N'\)
gives \(b=ta+2N'\), hence
\[
                (1-t)P=(1+t)N+2N'.
\]
Intersection with \(H^2\) gives \(t<1\). Thus \(P\) is
represented by an effective real divisor. Lemma~\ref{lem:arc-eff}
gives the excluded fibration.
\end{proof}

\begin{corollary}\label{cor:allbig}
Fix an escaping sequence outside the
fibered collection. The real projective singular locus is finite,
and on a tail every singular ray in its pseudo-effective
orientation is big.
\end{corollary}
\begin{proof}
A positive-dimensional real semialgebraic set contains a
nonconstant immersed real analytic arc. Hence
Theorem~\ref{thm:arcfinish} proves finiteness of the real singular
set. Since \(d(X_i)\to\infty\), we may discard projectively
bounded subcollections. If the last assertion fails,
Lemma~\ref{lem:reflection} and finiteness give a fixed nonzero
nef square-zero vector \(a\) on a subsequence. Its line cannot
be rational by Lemma~\ref{lem:nonvanishing}. By Proposition~\ref{prop:sgrankone}
the rank is at least two and nefness makes its polar
indefinite of positive index one. Lemma~\ref{lem:boundedmax}
and Theorem~\ref{thm:nef-escape} contradict each other.
\end{proof}

After extraction, choose once and for all the big orientation on
each of the finitely many singular lines. Their projective points
are real algebraic, by isolation in a semialgebraic set over
\(\mathbb Q\). This observation will allow the use of real
endpoints throughout the secant argument. A rational normalized
direction always means a point on a rational ray, even if the
unit vector on that ray has irrational coordinates.

\section{Residual lattices and contraction matrices}
\label{sec:rb-start}

We first record a fact about real cubics. We will use it for
cubics on quotients of polar kernels, which need not be cup
cubics of threefolds.

\begin{lemma}[Real stabilizers]\label{lem:realstab}
If a real cubic on a finite-dimensional vector space has no
nonzero real critical vector, its real linear stabilizer is compact.
In particular the subgroup preserving a fixed lattice is finite.
\end{lemma}
\begin{proof}
The assertion is clear in dimension zero. Otherwise the
continuous function \(\|x^2\|\) on the unit sphere has
a positive minimum \(m\) and finite maximum \(M\).
For \(g\) preserving the cubic, polarization gives
\((gx)^2=(g^{-1})^*x^2\). Consequently
\[
  \|g\|^2\le(M/m)\|g^{-1}\|,\qquad
  \|g^{-1}\|^2\le(M/m)\|g\|.
\]
Substitution bounds both norms by \(M/m\). The group is
closed with inverses uniformly bounded, hence compact.
Integral matrices in this bounded set form a finite set.
\end{proof}

Let \(A\) be a big real class with \(A^2=0\). Put
\[
 R=R_A,\qquad S=R/\R A,\qquad k=\dim S,\qquad
 \Lambda_S=\pi(R\cap\Lambda),\qquad \pi:R\longrightarrow S.
\]
By Theorem~\ref{thm:dsres} the induced cubic \(G\) on \(S\)
has no nonzero complex critical vector. By
Proposition~\ref{prop:dsbigres} the residual primes, namely the
primes \(F_j\) with \(AF_j=0\), project to a basis \(f_j\) of \(S\).

We claim that \(\Lambda_S\) is a full lattice. For a rational ray
it is the usual quotient by the primitive integral generator.
For an irrational ray \(R\) cannot be rational. Indeed the map
\[
 R\longrightarrow\operatorname{Sym}^2(R^*),\qquad
 x\longmapsto q_x|_R
\]
has kernel exactly \(\R A\), since the image in \(S\) of any
kernel vector is a critical vector of \(G\). A rational \(R\)
would make this kernel rational. Hence \(R\cap\Lambda\) has
rank at most \(k\), and the residual primes give the opposite
inequality. Thus
\[
 L_A=\operatorname{span}_{\R}(R\cap\Lambda),\qquad
 R=\R A\oplus L_A
\]
in the irrational case. Projection identifies the lattice in
this rational complement with \(\Lambda_S\).

In both cases \(G\) is integral on \(\Lambda_S\), and integral
covectors killing \(A\) induce integral covectors there. We
also write \(F_j\) for \(f_j\) on \(S\). Outside \(R\) we use
the actual prime classes and specified lifts. We may assume \(k>0\).

\begin{lemma}\label{lem:rb-open}
The open convex cone
\[
       \mathcal K=\{z\in S:q_z|_S>0\}
\]
is nonempty. Every element has strictly positive coordinates
in every residual basis.
\end{lemma}
\begin{proof}
For an ample \(H\), \(q_H|_R\) induces a negative definite
form on \(S\), by index off the nonradical null vector \(A\)
for \(q_H\). The analogous induced form for every nonresidual
prime is nonpositive by surface index off \(A\).
Subtract a small multiple of \(H\) from the big class \(A\)
and express the difference as an effective real combination
of primes. Restriction to \(S\) shows that the residual
contribution has positive definite polar. Perturb the
coefficients slightly to make all strictly positive.
Fix such a combination with coefficient vector \(r>0\).
For each \(i\) choose \(v_i\ne0\) in \(S\) orthogonal to the other
basis primes for \(q_H\). Then \(T_{ij}=F_jv_i^2\) is nonpositive
for \(j\ne i\) by surface index, and \(Tr>0\). In particular
\(F_iv_i^2>0\) and \(T^{-1}\ge0\) by \cite[Theorem~4.3]{FP}.
The coefficient vector of \(z\in\mathcal K\) is
\(T^{-1}(zv_i^2)_i\), strictly positive since no row of the
inverse vanishes.
\end{proof}

\subsection{A lattice index bound}
Run the program of Section~\ref{sec:ac-bound} separately for
each \(F_i\). Since \(HF_i^2<0\), every member of \(|nF_i|\)
contains \(F_i\), and induction gives \(|nF_i|=\{nF_i\}\)
for \(n>0\). At a nef endpoint, log abundance for the effective boundary
\(\epsilon F_i\) with \(0<\epsilon\ll1\) would contradict this
rigidity.
The program therefore ends in a divisorial contraction.
Every flopping curve in this program has degree zero
against \(A\). Indeed \(A\) is numerically trivial on
\(F_i\) by surface index since \(AF_i=0\). The curves
of negative \(F_i\)-degree are contained in \(F_i\),
and the flop formula preserves \(AF_i=0\), proving the
assertion inductively. Thus \(q_A\) does not change.

On the last smooth model \(X_i^*\), just before the
divisorial contraction, put \(D=F_i^*\).
Use the covector \(\phi_i\) given in the point case by
\(D^2(\cdot)/D^3\), and in the curve case by
\(f(\cdot)/(fD)\) for the image of a general connected
fibre on the resolved normalization. In the first case
\(1\le D^3\le9\), since \(-D\) restricts amply to \(D\).
In the second case, for a general connected fiber \(\Gamma\)
on the resolved normalization \(u:S_D\to D\), adjunction and
\eqref{eq:as-conductor} give
\[
     -2\le K_{S_D}\Gamma\le u^*D\cdot\Gamma=fD<0 .
\]
Thus \(1\le-fD\le2\). Both covectors kill \(A\)
and can be used on \(S\). The elementary contraction has
relative Picard number one, hence its pullback space is
\(\ker\phi_i\) on the full divisor space. Products
against \(D\) of two classes in this kernel vanish
because the image of \(D\) has dimension at most one.
With \(v_i=D^2(\cdot)-(D^3/2)\phi_i\), this gives
\[
 q_i^*=\phi_i\otimes v_i+v_i\otimes\phi_i,\qquad
 R_i=q_i^*-q_{F_i}=\sum_{\beta}(-\beta F_i)\beta^{\otimes2}
 \ \ge0
\]
on \(S\), by \eqref{eq:ac-W}. Both identities also hold on
the entire divisor space, with the functionals defined there
before restriction. For the first identity, decompose each
argument \(u\) as \(\phi_i(u)D+(u-\phi_i(u)D)\) on the
last smooth model and use the vanishing on two kernel
arguments. For the second, polarize each cubic jump and
use its value in the first slot at \(F_i\).
In particular the hyperplane
\(\ker\phi_i\) is nonpositive for \(q_{F_i}\).
The entries of \(M=(\phi_i(F_j))=I-B\) have bounded
denominators, \(B_{ii}=0\), and \(B_{ij}\ge0\) for
\(i\ne j\) by proper intersection on the last model.

\begin{lemma}[A common positive combination]\label{lem:lg-interior}
There are \(r_i>0\) for which \(r=\sum_i r_i f_i\) satisfies
\[
             q_r|_S>0,\qquad
             r_i>\sum_j B_{ij}r_j\quad(1\le i\le k).
\]
The same \(r\) works simultaneously for all choices of the
directed programs on the given model.
\end{lemma}
\begin{proof}
Choose a rational ample \(H\). By bigness write numerically
\[
 A=\delta H+N+\sum_j r_j F_j,\qquad \delta>0,
\]
where \(N\) is a nonnegative combination of nonresidual
primes and \(r_j\ge0\). On \(S\) this gives
\(q_r=-\delta q_H-q_N>0\), by the two index inequalities
of Lemma~\ref{lem:rb-open}. In particular \(r_j>0\).

Fix one row. Use \(\phi_i\) also for the functional on the
full space obtained by strict transform to \(X_i^*\).
Then \(\phi_i(A)=0\) and \(\phi_i(N)\le0\), since the
strict transform of \(N\) does not contain \(D=F_i^*\).
Every rational ample class on \(X\) admits an effective rational
representative avoiding \(F_i\), whose transform avoids \(D\).
Hence \(\phi_i\le0\) on the ample cone by density. The inequality
is strict by openness since \(\phi_i(F_i)=1\). Consequently
\[
       (Mr)_i=-\delta\phi_i(H)-\phi_i(N)>0 .
\]
The decomposition of \(A\) was chosen before any row.
\end{proof}

\begin{proposition}\label{prop:rb-index}
One has \(\rho(B)<1\), where \(\rho\) is the spectral
radius. The index of \(\sum_j\Z f_j\) in \(\Lambda_S\)
is uniformly bounded. In particular there are only finitely
many possible matrices inside any strongly connected component
of the directed graph of positive \(B_{ij}\).
\end{proposition}
\begin{proof}
Lemma~\ref{lem:lg-interior} gives \(r>0\) with \(Mr>0\).
Since \(M=I-B\) and \(B\ge0\), the nonsingular \(M\)-matrix
criteria and determinant comparison in \cite[Theorems~4.2
and~4.3]{FP} give
\[
 \rho(B)<1,\qquad M^{-1}\ge0,\qquad 0<\det M\le1 .
\]
Put \(d_i=D^3\) for a point contraction and \(d_i=-fD\) for a
curve contraction, in the notation of the \(i\)-th row. Then
\(1\le d_i\le9\) and \(d_i\phi_i\) is integral on \(\Lambda_S\).
Factoring the determinant of \((d_i\phi_i(f_j))\) in lattice
coordinates gives
\[
  [\Lambda_S:\textstyle\sum_j\Z f_j]\le
       \det M\prod_i d_i\le9^k,
\]
since the covector determinant is a nonzero integer.
Every positive edge in a strongly connected component lies on a
simple directed cycle. Its product of weights is less than one
by \(Br<r\). Every positive weight is at least \(1/9\), so each
weight on the cycle is bounded, with denominator at most nine.
\end{proof}

In particular, for \(U_j\in S\) dual to the rows \(\phi_i\)
one has \(U_j=\sum_i(M^{-1})_{ij} f_i\) with uniformly
bounded denominators, even when some entries of \(M\)
are unbounded. Indeed \(\det M\) ranges over a fixed finite
set of nonzero rationals. The same statement holds for
the indicated lifts made with the primes \(F_i\).

\subsection{Adjunction and the matrix inequalities}
\label{sec:rb-trace}

We first give a surface estimate that applies to an integral
divisor with fixed components.

\begin{lemma}\label{lem:rb-adjunction}
Let \(D\) be an effective Cartier divisor with integral multiplicities on a smooth
projective surface \(T\) over \(\C\), with \(D^2\ge2\).
Then \(K_T+2D\) is pseudo-effective.
\end{lemma}
\begin{proof}
Choose a subdivisor \(L\le D\) minimal among the effective
integral subdivisors of square at least two.
Every decomposition \(L=L_1+L_2\) into two nonzero effective
divisors satisfies \(L_1L_2>0\).
Indeed, if \(L_1L_2\le0\), then the two squares cannot both be
positive by Hodge index, since both classes pair positively
with an ample class. One summand would have square at least
\(L^2\), contrary to minimality.
Thus \(L\) is \(1\)-connected. We claim \(p_a(L)\ge q(T)\).
For \(q(T)=0\) this follows from \(h^0(\mathcal O_L)=1\)
\cite[Proposition~2.4]{MPP}. Otherwise the Albanese image of \(L\)
generates \(\operatorname{Alb}(T)\) up to translation. Indeed
quotienting by the abelian subvariety generated by its differences
would otherwise give a nonconstant map contracting \(L\). The
pullback of an ample class would be nef, nonzero and orthogonal
to \(L\), contrary to \(L^2>0\). Now apply \cite[Lemma~4.1]{MPP}.
Riemann--Roch gives
\[
 \chi(\mathcal O_T(K_T+2L))
   =1-q(T)+p_g(T)+2p_a(L)-2+L^2\ge1+q(T)+p_g(T).
\]
Serre duality gives vanishing of the second cohomology since
\(-2L\) has negative ample degree. Hence \(K_T+2L\) is linearly
equivalent to an effective divisor. Adding \(2(D-L)\) proves
the claim.
\end{proof}

For each \(i\), use the model \(X_i^*\) just before the
divisorial contraction in the \(F_i\)-directed program and
write \(F_j^*\) for the strict transforms on that model.
Use the normalization
\[
 \phi_i(F_i)=1,\qquad \phi_i(F_j)=-B_{ij}\quad(j\ne i),
 \qquad B_{ii}=0,\qquad M=I-B .
\]
Write \(q_i=q_{F_i}\) on the residual quotient and
\[
 q_i^*=\phi_i\otimes v_i+v_i\otimes\phi_i,\qquad
 R_i=q_i^*-q_i\ge0,\qquad W_{ij}=v_i(F_j).
\]
Here \(2W_{ii}=(F_i^*)^3\le9\). In particular, if
\(i\ne j\) and \(B_{ij}=0\), then \(W_{ij}\le0\).
Indeed, for a point center the form is a multiple of
\(\phi_i^{\otimes2}\). For a curve center the effective
restriction of \(F_j^*\) to the resolved \(F_i^*\) has degree
zero on the general fibre, so is vertical. Relative
anti-ampleness gives
\((F_i^*)^2 F_j^*\le0\), allowing components contracted by
the resolution, which contribute zero.

\begin{lemma}\label{lem:rb-directed}
Form a directed graph \(P\) by drawing \(i\to j\) for
\(i\ne j\) if
\[
       (F_i^*)^2F_j^*=W_{ij}-B_{ij}W_{ii}\ge2
                 \quad\text{on }X_i^*.
\]
Then every edge has \(B_{ij}>0\). There is no simple directed
cycle of length at least three.
\end{lemma}
\begin{proof}
The first assertion follows from verticality as above.
Fix an ample class \(H\) on the original threefold \(X\), and
put \(a_j=-HF_j^2>0\), \(h_{ij}=HF_iF_j\ge0\) for \(i\ne j\).
We prove that each edge satisfies
\begin{equation}\label{eq:rb-reverse}
                  2h_{ij}\ge a_j.
\end{equation}
Take the minimal resolution \(u:T\to F_j\subset X\)
of the normalization, and a resolution
\(u_*:T_*\to F_j^*\subset X_i^*\) of the normalization there.
On \(T_*\) the effective integral divisor
\(D_*=u_*^*F_i^*\) has square \((F_i^*)^2F_j^*\ge2\) by
the projection formula. Thus \(K_{T_*}+2D_*\) is
pseudo-effective by Lemma~\ref{lem:rb-adjunction}.

On a common resolution \(p:Y\to X\), \(q:Y\to X_i^*\)
of the threefolds one has
\[
                      p^*F_i-q^*F_i^*\ge0 .
\]
For a single flop the difference is exceptional and its
negative is nef over the initial model, since the transformed
divisor is relatively ample on the other side of the flop.
This proves the inequality by the negativity lemma, and the
inequalities add after pullback to a resolution dominating
all the steps. The difference is exceptional for both
projections, so it does not contain the strict transform of
\(F_j\). Choose a smooth resolution \(T'\) of this transform
dominating both \(T\) and \(T_*\), with maps \(s,t\)
respectively. Restriction gives
\(s^*u^*F_i-t^*D_*\ge0\). Here the inequality of divisors is obtained by restricting
the canonical section of the effective difference. This section
does not vanish identically on the strict transform. Since
\(K_{T'}-t^*K_{T_*}\) is effective, the divisor
\(K_{T'}+2s^*u^*F_i\) is pseudo-effective. Pushforward by
\(s\) gives the same property for \(K_T+2u^*F_i\).
Adjunction on the resolved normalization gives
\(u^*F_j=K_T+\Delta\) up to linear equivalence, with
\(\Delta\ge0\). Intersecting with the nef \(u^*H\) proves
\eqref{eq:rb-reverse}.

On a simple directed cycle of length at least three the
unordered pairs of consecutive vertices are distinct. The
quadratic form \((-HF_iF_j)_{ij}\), evaluated at the
indicator vector of those vertices, would have value at most
\(\sum_j a_j-2\sum_{i\to j}h_{ij}\le0\), where the second
sum runs just over the cycle. This contradicts positive
definiteness.
\end{proof}

\begin{lemma}\label{lem:rb-matrix}
Let \(B\) be an entrywise nonnegative square matrix with
zero diagonal and spectral radius less than one. Let \(P\)
be any subgraph of its directed support with no simple
directed cycle of length at least three.
There is an entrywise nonnegative matrix \(Y\), with
strictly positive diagonal, such that
\[
     Y_{ji}=0\quad(i\to j\text{ in }P),\qquad
     X=(I-B)Y\quad\text{is symmetric positive definite}.
\]
\end{lemma}
\begin{proof}
Set \(d=(I-B)^{-1}{\bf 1}\), so \(d_i\ge1\) and
\((Bd)_i=d_i-1\). We seek
\(Y_{ij}=L_{ij}y_j\) with \(y_j>0\), \(L_{ii}=1\)
and \(0\le L_{ij}\le d_i\). Put \(T=BL\). Thus
\[
        B_{ij}\le T_{ij}\le d_i-1 \qquad(i\ne j).
\]
For symmetry it suffices to solve
\begin{equation}\label{eq:rb-box}
 L_{ij}=\max\{0,T_{ij}-T_{ji}y_i/y_j\}
                         \qquad(i\ne j).
\end{equation}
Indeed the off-diagonal entries of \((I-B)Y\) then equal
\(-\min\{T_{ij}y_j,T_{ji}y_i\}\).

Each strongly connected component of \(P\) is a tree with
both orientations on every edge, or a single vertex. An
edge in a component admits a return path, which must have
length one if chosen shortest. An undirected cycle of
such edges is impossible. Order the components topologically,
with index \(m\) increasing along edges between components.
For each \(L\) in the box, give the root of tree \(m\) weight
\(c^m\), and set \(y_j=y_iT_{ji}/T_{ij}\) from parent to child.
Both entries are bounded below by positive entries of \(B\),
so these ratios vary continuously and stay bounded above and
away from zero. A single sufficiently large \(c\) therefore gives
\(T_{ij}y_j>T_{ji}y_i\) on every edge \(i\to j\) between
components, uniformly in \(L\).

With these weights the right side of \eqref{eq:rb-box} defines
a continuous self-map of the box for \(L\). At a Brouwer fixed
point the tree edges balance, and the strict inequalities between
components give all remaining required zeros. Finally, for
\(a=(I-B)^{-t}{\bf1}>0\), symmetry gives \(Xa=Y^t{\bf1}>0\).
Since \(X\) has nonpositive off-diagonal entries, all its principal
minors are positive by \cite[Theorem~4.3]{FP}. Thus \(X\) is
positive definite.
\end{proof}

\subsection{Bounded contraction matrices and arbitrary coefficient scales}
\label{sec:rb-bounded}

\begin{theorem}\label{thm:rb-bounded}
In the residual setting fix the dimension and suppose
\(M=I-B\) ranges over finitely many matrices, with \(B\ge0\)
entrywise and \(\rho(B)<1\). Write \(U_i\) for the basis dual
to the \(\phi_i\). Suppose some \(b_i>0\) give
\(\sum_i b_i q_i>0\) on the residual quotient. Suppose the cubic \(G\)
on the fixed residual quotient is rational and its gradient
has no nonzero complex zero. Then there are only finitely
many projected residual bases \((F_i)\). No comparison among
the positive coefficients \(b_i\) is required.
\end{theorem}
\begin{proof}
We first bound the tensor in the moving basis \((U_i)\).
This part is uniform for varying cubics. It uses only the
decompositions of the polars, the upper bounds on \(W_{ii}\),
the directed graph condition and the positive combination
of the polars. The fixed lattice and the smoothness of \(G\)
enter only in the final passage from tensors to bases.
Suppose to the contrary, passing to a subsequence with fixed
\(M\), that
\[
       t=\max_{i,j,l}|G(U_i,U_j,U_l)|\longrightarrow\infty .
\]
Use a fixed coordinate space with basis \(e_i\), dual
\(e_i^\vee\), and write \(f_i=\sum_j M_{ji} e_j\).
The map \(e_i\mapsto U_i\) sends \(f_i\) to \(F_i\).
After division by \(t\) the pulled-back cubic tensors converge
along a subsequence to a nonzero symmetric tensor \(T\).
Write \(Q_i=T(f_i,\cdot,\cdot)\).

In these coordinates the forms \(R_i/t\) are bounded.
Indeed, for \(j\ne i\) their values on \(e_j^2\) equal
\(-q_i(U_j,U_j)/t\), which are bounded. On \(f_i^2\) the
values are bounded above by \((9-q_i(F_i,F_i))/t\).
The vectors \(f_i,e_j\) for \(j\ne i\) form a fixed basis,
so positive semidefiniteness gives the assertion by
Cauchy--Schwarz. It follows from \(q_i^*=q_i+R_i\) that
the pulled-back covectors \(v_i/t\) are also bounded.
Take limits, denoted by \(P_i\) and \(w_i\) respectively.
We obtain
\begin{equation}\label{eq:rb-limit}
 Q_i=e_i^\vee\otimes w_i+w_i\otimes e_i^\vee-P_i,
 \qquad P_i\ge0,\qquad w_i(f_i)\le0.
\end{equation}
The graph with edges \(i\to j\) when \(w_i(f_j)>0\)
is a subgraph of the support of \(B\) and has no simple
directed cycle of length at least three. Indeed, each such
edge satisfies \(W_{ij}-B_{ij}W_{ii}\ge2\) eventually,
since \(W_{ii}\le9/2\) and \(B\) is fixed.
Lemma~\ref{lem:rb-directed} applies simultaneously to
these finitely many edges.

Pass to a subsequence on which all ratios of the \(b_i\)
have limits in \([0,\infty]\). Group the indices by ratios
with positive finite limit, in decreasing order of magnitude.
We show that \(Q_i=0\) one group at a time.
Let \(H\) be the union of the preceding groups, \(I\)
the current group, and
\(E=\langle e_j:j\notin H\rangle\).
Inductively \(Q_h=0\) for \(h\in H\), so \(f_h\)
lies in the radical of \(T\). In particular
\(Q_i(f_h,\cdot)=0\) for every \(i\). We have
\[
        \R^k= E\oplus\langle f_h:h\in H\rangle ,
\]
since the principal submatrix \(M_H\) is invertible.
For empty \(H\) the second summand is zero.
Fix \(i_0\in I\) and put \(d_i=\lim b_i/b_{i_0}>0\)
for \(i\in I\). On the moving copy of \(E\) each original
\(q_h\), \(h\in H\), is nonpositive by the kernel
inequality. Dropping these terms from \(q_z=\sum b_iq_i\),
dividing by \(t b_{i_0}\) and passing to the limit gives
\begin{equation}\label{eq:rb-level}
                  \sum_{i\in I}d_i Q_i\big|_E\ge0.
\end{equation}

Let \(J\subset I\) consist of those indices for which
\(Q_i\) has a positive direction. Dropping the other terms
preserves \eqref{eq:rb-level}. We show that \(J\) is empty.
Suppose otherwise. For \(i\in J\), \(h\in H\), one has
\(e_i^\vee(f_h)=0\), since otherwise any vector could be moved
into \(\ker e_i^\vee\) by adding a multiple of \(f_h\)
without changing its \(Q_i\)-square. By \eqref{eq:rb-limit},
\(P_i(f_h,f_h)=0\), hence \(P_i(f_h,\cdot)=0\)
and \(w_i(f_h)=0\).

For \(l\notin H\cup J\) the square of \(e_l\) in
\(\sum_{i\in J}d_i Q_i\) equals
\(-\sum_{i\in J}d_iP_i(e_l,e_l)\). Nonnegativity on \(E\)
gives \(P_i(e_l,\cdot)=0\) for every \(i\in J\), and the
sum pairs \(e_l\) trivially with \(E\).
Pairing with \(e_i\) now gives \(d_iw_i(e_l)=0\).
Thus for each \(i\in J\) we have
\[
                   w_i(e_l)=0\quad(l\notin J).
\]
For the remaining indices \(l\in H\) in this assertion, use
\(w_i(f_h)=0\) and \(e_j^\vee(f_h)=0\) for every
\(j\in J,h\in H\), then invert \(M_H\).

Put \(V'=(w_i(e_j))_{i,j\in J}\) and
\(D=\operatorname{diag}(d_i)_{i\in J}\).
By the support property,
\((V'M_J)_{ij}=w_i(f_j)\) for \(i,j\in J\).
On \(E_J=\langle e_i:i\in J\rangle\) the matrix
\[
 S=DV'+(V')^{\mathsf t}D
       =\sum_{i\in J}d_i(Q_i+P_i)\big|_{E_J}
\]
is positive semidefinite. Use Lemma~\ref{lem:rb-matrix}
for \(B_J\) with the graph of positive \(w_i(f_j)\)
on \(J\). Its matrices \(X=M_JY>0\) and \(Y\ge0\)
give
\[
 0\le\operatorname{tr}(SX)
   =2\sum_{i,j\in J}d_i w_i(f_j)Y_{ji}\le0 .
\]
Here all positive terms vanish by the designated zeros of
\(Y\). Thus \(S=0\). Both positive semidefinite summands
\(\sum d_i Q_i|_{E_J}\) and \(\sum d_i P_i|_{E_J}\)
vanish. In particular each \(P_i\), \(i\in J\), annihilates
\(E_J\). It also annihilates every \(e_l\) outside
\(H\cup J\) and every \(f_h\), \(h\in H\), as shown above.
Hence \(P_i=0\) on the full space. By the support of the
\(w_i\), the equality \(\sum_{i\in J} d_i Q_i=0\)
also holds there.

To conclude, put \(x=\sum_{i\in J} d_i f_i\).
The last equality says \(T(x,\cdot,\cdot)=0\).
Symmetry gives \(Q_i(x,\cdot)=0\) for every \(i\in J\).
Each \(Q_i=e_i^\vee\otimes w_i+w_i\otimes e_i^\vee\)
is nonzero, so this implies \(e_i^\vee(x)=0\), also when
\(w_i\) is a multiple of \(e_i^\vee\). Thus
\(M_J(d_i)_{i\in J}=0\), contradicting invertibility.
This proves \(J=\varnothing\). Now all terms on the left of
\eqref{eq:rb-level} are nonpositive, so each vanishes on
\(E\), and hence on the full space by the radical property
of the \(f_h\). The induction is complete. Since the
\(f_i\) form a basis, this contradicts \(T\ne0\).

We have bounded every coefficient of the original tensor
in the \(U\)-basis. The \(F_i\) lie in the fixed projected
lattice and \(U=FM^{-1}\) in column notation. Thus the
coefficients have bounded denominators and admit only
finitely many values. For each tensor fix one realizing basis.
All other bases with that tensor are in its orbit under the real
stabilizer of \(G\). This orbit is bounded by
Lemma~\ref{lem:realstab}, since \(G\) has no real projective
singular point. The columns of \(U\) lie in a fixed lattice
up to a bounded denominator. Thus only finitely many \(U\)-bases
and consequently only finitely many projected \(F\)-bases occur.
\end{proof}

\section{Positivity on all contraction models}
\label{sec:lg-main}

We prove a uniform restriction on the cup cubic at a big
square-zero class. The proof requires no convergence of
ample classes and no hypothesis on the other singular points.
Keep the notation of
Section~\ref{sec:rb-start}. The statements on matrices apply
to every choice of the directed programs used to construct
their rows. We treat \(k>0\), since the residual basis is empty
for \(k=0\).

The common positive combination was constructed in
Lemma~\ref{lem:lg-interior} before bounding the lattice index.
We now use its inequalities between different components of
the directed graph.

We use \(r\) for both the vector and its column of coefficients
in the prime basis. In this section \(V_{ij}=v_i(U_j)\) refers
to a matrix entry, while \(V\) in a statement about the full
divisor space refers to the ambient vector space.

\subsection{Controlling the weights between components}
\label{sec:lg-block}
Use the notation of Section~\ref{sec:rb-start}. For identities
on the full divisor space take the lifts
\(U_i=\sum_a(M^{-1})_{ai}F_a\), using also the full forms
\(\phi_i,v_i,R_i\) from the contraction and flop formulas.

\begin{theorem}\label{thm:lg-block}
For fixed \(k=\dim S\) in the above geometric setting,
the matrices \(M\) belong to a finite set. In particular,
for a fixed marked quotient cubic, the
projected residual prime bases belong to a finite set.
\end{theorem}
\begin{proof}
Take \(r\) from Lemma~\ref{lem:lg-interior}, so
\(q_r|_S>0\) and \(Mr>0\). Along an edge \(a\to b\) we have
\(r_a>B_{ab}r_b\). Positive entries of \(B\) are uniformly
bounded below, so weights within any strongly connected
component are comparable. We have
\begin{equation}\label{eq:lg-spd}
 S_r=\operatorname{diag}(r_i)V+V^{\mathsf t}\operatorname{diag}(r_i)
       =q_r+\sum_i r_i R_i>0
\end{equation}
in the \(U\)-basis. In particular \(V_{ii}>0\).
All \(V_{ij}\) and \(R_i(U_j,U_l)\) have uniformly bounded
denominators by Proposition~\ref{prop:rb-index} and the formulas
for the last smooth models.

\smallskip\noindent
\emph{Restriction to a set of coordinates.}
Assume for a contradiction that some entries are unbounded.
Pass to a subsequence with the same directed support, each
entry of \(B\) either constant or tending to infinity. Order
the strongly connected components topologically, making \(M\)
block upper triangular. Its diagonal blocks can all be taken
constant by Proposition~\ref{prop:rb-index}.

We first record the precise use of the tensor estimate in
Theorem~\ref{thm:rb-bounded}. Let \(P\) be an initial union
of blocks. Within \(P\) let \(T\) be closed under predecessors,
meaning that every vertex with a path to \(T\) belongs to \(T\).
Put \(L=P\setminus T\). Reordering these indices as \(T,L\),
write
\[
     M_P=\begin{pmatrix}M_T&-C'\\0&M_L\end{pmatrix},
       \qquad \mu'=M_T^{-1}C'\ge0 .
\]
For \(j\in L\) put
\[
 H'_j= F_j+\sum_{a\in T}\mu'_{aj} F_a
     =\sum_{l\in L}(M_L)_{lj} U_l.
\]
The empty set \(T\) is permitted. On
\(E_L=\langle U_j:j\in L\rangle\), the form of \(H'_j\) is
\[
 q_{H'_j}
   =\phi_j\otimes v_j+v_j\otimes\phi_j-R'_j,
 \qquad
 R'_j=\left(R_j+\sum_{a\in T}\mu'_{aj}R_a\right)\bigg|_{E_L}
 \ge0 .
\]
Indeed \(\phi_a|_{E_L}=0\) for \(a\notin L\).
Furthermore
\[
 v_j(H'_l)\le W_{jl}\quad(j,l\in L)
\]
since \(B_{ja}=0\) and \(W_{ja}\le0\) for \(a\in T\).
Writing the rows indexed by \(T\) in \(Mr>0\), and
omitting the nonpositive entries with column outside \(P\),
gives \(M_T r_T-C'r_L>0\) if \(T\ne\varnothing\).
Multiplication by \(M_T^{-1}\ge0\) gives
\(r_T-\mu' r_L\ge0\). Consequently
\[
 \sum_{j\in L}r_j q_{H'_j}\big|_{E_L}
  =\left(q_r+\sum_{a\in T}(r_T-\mu' r_L)_aR_a
                      +\sum_{a\notin P}r_aR_a\right)\bigg|_{E_L}>0.
\]

If \(M_L\) is fixed, it follows that
\begin{equation}\label{eq:lg-compressed}
 G(U_j,U_l,U_p),\qquad V_{jl},\qquad R'_j(U_l,U_p)
      \quad(j,l,p\in L)
\end{equation}
are uniformly bounded. To check this application, use the
tensor-bounding part of the proof of
Theorem~\ref{thm:rb-bounded}, up to the contradiction with
the nonzero limiting tensor. In the fixed coordinate space
for \(L\), replace \(f_j\) by the columns of \(M_L\), \(R_j\)
by \(R'_j\), and \(W_{jl}\) by \(v_j(H'_l)\).
The upper diagonal bound \(v_j(H'_j)\le9/2\) holds.
Every strictly positive limiting off-diagonal entry
after division by the tensor norm forces
\(W_{jl}-B_{jl}W_{jj}\ge2\) eventually, since \(B_{jl}\)
is fixed on \(L\). Thus the same directed graph lemma
applies. The displayed positive sum supplies the weighted
positivity needed at each scale. Neither a fixed ambient
embedding of \(E_L\) nor smoothness of its restricted cubic
is needed for that part of the proof. Once the tensor is
bounded, \(R'_j\) is bounded on the squares of the basis
\(H'_j,U_l\ (l\ne j,\ l\in L)\), since
\[
 \begin{aligned}
 0\le R'_j(H'_j,H'_j)&=2v_j(H'_j)-G(H'_j,H'_j,H'_j)
                       \le9-G(H'_j,H'_j,H'_j),\\
 0\le R'_j(U_l,U_l)&=-G(H'_j,U_l,U_l)\quad(l\ne j).
 \end{aligned}
\]
Cauchy--Schwarz gives boundedness
of \(R'_j\) and then of \(v_j|_{E_L}\), as asserted.

\smallskip\noindent
\emph{The first block with unbounded incoming weights.}
Let \(J\) be the first component with an unbounded entry
in its columns, and \(I\) the union of all preceding components.
Write
\[
 M_{I\cup J}=\begin{pmatrix}M_I&-C\\0&M_J\end{pmatrix},
 \qquad N=M_I^{-1},\qquad \mu=NC .
\]
Both diagonal blocks are fixed. Let
\[
 H_j=F_j+\sum_{a\in I}\mu_{aj}F_a
     =\sum_{l\in J}(M_J)_{lj}U_l \quad (j\in J).
\]
Use \eqref{eq:lg-compressed} with \(P=I,T=\varnothing\)
and then with \(P=I\cup J,T=I\).
In particular the tensors restricted to \(E_I,E_J\) and
the matrices \(V_I,V_J\) are bounded. For \(j,l\in J\),
\begin{equation}\label{eq:lg-cost}
 R_j(U_l,U_l)+\sum_{a\in I}\mu_{aj}R_a(U_l,U_l)=O(1),
 \qquad v_j(H_j)= W_{jj}+\sum_{a\in I}\mu_{aj}W_{ja}=O(1).
\end{equation}
Every \(W_{ja}\) in this sum is nonpositive and integral
because \(B_{ja}=0\), and \(W_{jj}\le9/2\).

For \(p\in J\) put \(D_p=\{i\in I:\mu_{ip}\to\infty\}\)
and \(D=\bigcup_{p\in J} D_p\). These sets are closed under
predecessors since \(N_{ai}>0\) exactly when \(a=i\)
or there is a path from \(a\) to \(i\) in \(I\).
Every \(\mu_{ip}\) either stays bounded or tends to infinity.
By \eqref{eq:lg-cost} and bounded denominators,
\begin{equation}\label{eq:lg-pre}
 W_{pi}=0\ (i\in D_p),\qquad
 R_i(U_j,U_j)=0\ (i\in D,\ j\in J)
\end{equation}
on a tail. Hence \(F_p^*\) and \(F_i^*\) are disjoint on
\(X_p^*\) when \(i\in D_p\). Indeed every curve component
of their intersection would be vertical by \(\phi_p(F_i)=0\),
and relative anti-ampleness would give \(W_{pi}<0\).
Also, the full positive semidefinite form \(R_i\)
annihilates \(U_j\) for \(i\in D,j\in J\), giving
\begin{equation}\label{eq:lg-mixed}
                   F_i U_j=V_{ij}\phi_i
\end{equation}
on the full divisor space.

\smallskip\noindent
\emph{Vanishing of the mixed products.}
We claim \(V_{ij}=0\) for all \(i\in D,j\in J\).
Fix these two indices. Since \(r_I\ge\mu r_J\)
and the weights on \(J\) are comparable, \(s=r_i/r_j\to\infty\).
By \eqref{eq:lg-spd}, bounded diagonal entries of \(V\)
and Cauchy--Schwarz,
\begin{equation}\label{eq:lg-cross}
 |s V_{ij}+ V_{ji}|\le C_0\sqrt{s},\qquad
 |R_j(U_i,U_j)|\le C_0\sqrt{s}.
\end{equation}
For the latter inequality use
\(r_j R_j(U_a,U_a)\le 2r_a V_{aa}\) for \(a=i,j\).
If \(i\in D_j\), then \(V_{ji}=\sum_{a\in I}W_{ja}N_{ai}=0\)
by predecessor closure and \eqref{eq:lg-pre}. Thus
\(V_{ij}=O(s^{-1/2})\), proving the claim by discreteness
in this case.

Suppose \(\mu_{ij}\) is bounded. For \(a,h\in D\),
symmetry and \eqref{eq:lg-mixed} give
\[
                    M_{ah} V_{aj}=M_{ha} V_{hj}.
\]
Along a directed path in \(I\) ending at \(i\) this bounds
\(|V_{aj}|\) by a constant times \(|V_{ij}|\) at any vertex
\(a\) of the path, since the entries of \(M_I\) are fixed.
It forces \(V_{aj}=0\) whenever \(a\) is on such a path
and outside the component of \(i\), because an edge
between components has no reverse edge. For \(a\) in the
component of \(i\), \(N_{ia}>0\), so \(C_{aj}\) is bounded
by \(\mu_{ij}/N_{ia}\). We conclude
\[
  |F_j U_i U_j|
     =\left|\sum_{a\in I:\ N_{ai}>0} N_{ai} M_{aj} V_{aj}\right|
     \le C_1 |V_{ij}|.
\]
All terms in the sum use indices in \(D\). Because
\(V_{ji}=F_j U_i U_j+R_j(U_i,U_j)\), \eqref{eq:lg-cross}
now gives
\[
             (s-C_1)|V_{ij}|\le 2C_0\sqrt{s}.
\]
This proves the claim also in this case. Thus
\begin{equation}\label{eq:lg-zero}
                 F_i U_j=0\qquad(i\in D,\ j\in J)
\end{equation}
on the full space.

\smallskip\noindent
\emph{Separating the unbounded coefficients in one column.}
Choose \(p\in J\) with \(D_p\ne\varnothing\).
Use \eqref{eq:lg-compressed} a third time with
\(P=I\cup J\) and \(T=D\). The remaining principal
matrix is bounded because any unbounded entry \(C_{ij}\)
has \(i\in D_j\). It follows that \(H_p U_h^2\) is
bounded for \(h\in I\setminus D\). For \(h\in D\) it
vanishes, since \(U_h\) is a combination of \(F_i\)
with \(i\in D\) and \eqref{eq:lg-zero} applies.

For \(h\in I\), the identity \(\phi_p(U_h)=0\) gives
\begin{equation}\label{eq:lg-diag}
 0\le R_p(U_h,U_h)=-F_p U_h^2
          =-H_p U_h^2+\sum_{a\in I}\mu_{ap} F_a U_h^2 .
\end{equation}
All \(F_a U_h^2\) in the sum are bounded by the tensor
bound on \(E_I\), and they are nonpositive for \(a\ne h\).
Thus \(R_p(U_h,U_h)=O(1+\mu_{hp})\).
For \(h\in I\setminus D_p\) this is \(O(1)\), and each
\(F_i U_h^2\), \(i\in D_p\), must vanish by
\eqref{eq:lg-diag} and discreteness. Since \(\phi_i(U_h)=0\),
we get \(R_i(U_h,U_h)=0\), hence \(F_i U_h=V_{ih}\phi_i\)
on the full space.

For \(i\in D_p,\ h\in I\setminus D_p\) we now have
\[
 R_p(U_i,U_h)
 =-H_p U_i U_h+\sum_{a\in I}\mu_{ap}F_a U_i U_h
 =\mu_{ip} V_{ih}+O(1).
\]
The first term vanishes by \eqref{eq:lg-zero}. In the
sum over \(D_p\) we used \(F_a U_h=V_{ah}\phi_a\)
and \(\phi_a(U_i)=\delta_{ai}\). The terms outside \(D_p\)
are bounded by the tensor bound on \(E_I\).
Cauchy--Schwarz for \(R_p\) bounds the left hand side by
\(O(\sqrt{\mu_{ip}})\). Once more bounded denominators
give \(V_{ih}=0\) on a tail. We have proved
\begin{equation}\label{eq:lg-out}
            F_i U_h=0\qquad(i\in D_p,\ h\in I\setminus D_p)
\end{equation}
as full covectors.

\smallskip\noindent
\emph{Transport and contradiction.}
Define the class
\[
 Z=H_p-\sum_{h\in I\setminus D_p} C_{hp} U_h
   = F_p+\sum_{h\in D_p}C_{hp}U_h
   = F_p+\sum_{i\in D_p} d_i F_i .
\]
Indeed, predecessor closure gives
\(d_i=\sum_{h\in D_p}N_{ih} C_{hp}\), and
\(\mu_{ip}-d_i=O(1)\) because \(C_{hp}\) is bounded
outside \(D_p\). Thus every \(d_i\to\infty\).
All the coefficients in these expressions have uniformly
bounded denominators. Equations \eqref{eq:lg-zero}
and \eqref{eq:lg-out} show that \(F_i Z=0\) on the full
space for every \(i\in D_p\).
By \eqref{eq:lg-cost}, \(R_p(H_p,H_p)=O(1)\).
Together with the bounds for \(R_p(U_h,U_h)\) outside
\(D_p\), the first expression for \(Z\) therefore gives
\[
             R_p(Z,Z)=\sum_\beta(-\beta F_p)\beta(Z)^2
             =O(1)
\]
over all \(F_p\)-directed flops, with multiplicities.

We propagate \(F_i Z=0\) along these flops simultaneously
for every \(i\in D_p\). Suppose the identities hold before
one step. The restriction of \(Z\) to each resolved prime
\(F_i\) is numerically trivial, by surface index using
\(F_i Z^2=0\) and \(F_i Z H=0\) for an ample class on
the current model. Hence every curve in \(F_i\) has zero
\(Z\)-degree. If \(\beta(Z)\ne0\) on the flopping ray,
a negative \(\beta(F_i)\) would force its contracted
curves to lie in \(F_i\), which is impossible. Thus
\(\beta(F_i)\ge0\) for every \(i\in D_p\).
For each integral functional in the flop sum with
\(\beta(Z)\ne0\), the bound on \(R_p(Z,Z)\), the integrality
of \(-\beta(F_p)>0\) and bounded denominators for \(Z\)
bound both \(|\beta(Z)|\) and \(|\beta(F_p)|\) uniformly.
The equality
\[
            \sum_{i\in D_p}d_i\beta(F_i)
                    =\beta(Z)-\beta(F_p)
\]
forces every \(\beta(F_i)=0\) for such terms, uniformly
on a tail. Thus \(\beta(Z)\beta(F_i)=0\) in all cases,
and \eqref{eq:ac-W} preserves the full covectors asserted
to vanish. This proves the induction, with no bound needed
on the number of flops.

On the last smooth model \(X_p^*\) the primes \(F_i^*\)
for \(i\in D_p\) are disjoint from \(F_p^*\) by
\eqref{eq:lg-pre}. Therefore
\[
   F_i^*\left(\sum_{a\in D_p}d_a F_a^*\right)
            =F_i^*(Z^*-F_p^*)=0\qquad(i\in D_p).
\]
This is impossible. The class \(A\) remains big by
invariance of sections, and \(q_A\) is unchanged since
all flops have degree zero against \(A\). The indicated
primes are still residual. Proposition~\ref{prop:dsbigres}
on this last smooth model gives a negative definite Gram
matrix against any ample class, whereas the displayed
identity gives a nonzero kernel vector.
This excludes an unbounded entry. Discreteness and
Theorem~\ref{thm:rb-bounded} finish the proof.
\end{proof}

\section{Restrictions on the integral cubic}
\label{sec:lg-geometry}

\begin{theorem}[Residual lattice finiteness]\label{thm:lg-finite}
Let \(X\) range over Calabi--Yau threefolds and let
\(A\) be a big real class with \(A^2=0\).
Fix only \(k=\dim(\ker q_A/\R A)\).
\begin{enumerate}
\item Up to integral isomorphism the quotient lattice with
its cubic and the ordered images of the residual primes
has only finitely many possibilities.
\item For each residual prime the number of steps in a
directed program up to its divisorial contraction is bounded
as a function of \(k\). The ranks of the full polars of
the residual primes are likewise bounded in terms of \(k\).
\item If the quotient lattice with its cubic is fixed and
marked, the images of the residual primes belong to a
finite set in this marking.
\end{enumerate}
\end{theorem}
\begin{proof}
The case \(k=0\) is immediate. For the first assertion,
Lemma~\ref{lem:lg-interior} and Theorem~\ref{thm:lg-block}
give a finite list of matrices. This bound is uniform when
the ambient cubic varies. In the contradiction argument
all coordinates are indexed by the \(k\) residual labels.
The denominator bounds use only \(k\) and contraction degrees.
The bound on entries within a component follows from the
product bound on a cycle of length at most \(k\).
The estimates in \eqref{eq:lg-compressed} use the tensor
argument with the cubic allowed to vary. The last contradiction
on the smooth model uses the sign of the Gram matrix, with
no lower bound on the absolute values of its eigenvalues. Thus one can take the
putative unbounded sequence from the whole collection for
this \(k\).

Applying the tensor part of Theorem~\ref{thm:rb-bounded}
to the full matrix now bounds \(G(U_i,U_j,U_l)\).
Since \(F=UM\) in column notation, the integral coefficients
\(G(f_i,f_j,f_l)\) belong to a finite set. In coordinates
in which the \(f_i\) are the standard basis of \(\Z^k\),
the quotient lattice is an overlattice of index at most
a constant \(c(k)\) by Proposition~\ref{prop:rb-index}.
It lies between \(\Z^k\) and \((1/m)\Z^k\), where
\(m\) is the least common multiple of the positive integers
up to \(\lceil c(k)\rceil\). The finite quotient has only
finitely many subgroups. This proves the integral assertion.

For the second assertion put \(e_i=G(f_i,f_i,f_i)=F_i^3\).
For each elementary flop the directed prime's cube increases
by a positive integer. On the last smooth model it is at most
nine. In fact
\[
    \#\{\text{flops for }F_i\}\le
    \sum_{\beta}(-\beta F_i)^3=(F_i^*)^3-e_i\le9-e_i .
\]
The values of \(e_i\) are bounded below by the first assertion.
Each \(F_i\) is rigid in every multiple by
Section~\ref{sec:rb-start}. Thus \cite[Lemma~3.3]{ASXu} gives
\begin{equation}\label{eq:lg-rank}
       \operatorname{rank}(q_{F_i}\text{ on }V)+e_i\le10 .
\end{equation}
For the last assertion use the compact stabilizer and lattice
discreteness argument of Theorem~\ref{thm:rb-bounded}.
\end{proof}

\subsection{Tests on the full lattice}

For the following lifting argument let \(A\) denote
the primitive integral generator of a rational big square-zero ray.
For a rational splitting \(R_A=\R A\oplus L_0\), take
\(f\in L_0\) representing a residual prime \(F=f+tA\).
The polar on \(L_0\) has a positive direction by
Lemma~\ref{lem:rb-open} and its proof. Fix \(x\in L_0\)
with \(fx^2>0\). For all \(y\in V\) one has
\begin{equation}\label{eq:lg-lift}
 tAy^2\ \le\ (fxy)^2/(fx^2)-fy^2.
\end{equation}
Indeed this is the index inequality for \(q_F\) on
\(\langle x,y\rangle\), using \(Ax=0\).
Consequently for fixed marked data with indefinite \(q_A\),
both \(t\) and the full prime \(F\) take only finitely
many values. Use two test vectors with opposite signs of
\(Ay^2\), Theorem~\ref{thm:lg-finite}, and integrality.
When \(q_A\) is positive semidefinite of rank one this
argument supplies only an upper bound on \(t\).

\subsection{Uniform separation of the nef cone and full lifts}
\label{sec:lg-slice}

\begin{theorem}\label{thm:lg-slice}
Fix the full marked lattice, its cubic and a big primitive
square-zero class \(A\) with \(\operatorname{rank}q_A=1\).
As the threefold varies subject to these conditions, there
is a constant \(C\), for any fixed norm, such that
\[
        \|h\|\le C\sqrt{Ah^2}
             \qquad\text{for every nef class }h .
\]
In particular, the full classes of the residual primes,
including their coefficients along \(A\), form a finite set.
No condition on the other singular points is needed.
\end{theorem}
\begin{proof}
Write \(q_A=\lambda^{\otimes2}\), possible by \(Ah^2>0\).
It suffices to bound all ample \(h\) with \(\lambda(h)=1\),
using either of the two signs of \(\lambda\) separately.
Indeed \(Ah^2>0\) for ample \(h\), and the asserted estimate
then extends by homogeneity and continuity.
Fix \(b\) with \(\lambda(b)=1\) and a rational complement
\(L_0\) to \(\R A\) in \(R_A\). Write
\[
              h=tA+b+u,\qquad u\in L_0 .
\]
Suppose that a sequence of such \(h\)'s is unbounded in norm,
passing to a subsequence on which the norms tend to infinity.
We will prove along a further subsequence that
\begin{equation}\label{eq:lg-quad}
                    t\le C_1(1+\|u\|^2).
\end{equation}

By Theorem~\ref{thm:lg-finite}, on a subsequence the residual
primes have expressions \(F_j=f_j+\tau_j A\) with fixed
\(f_j\in L_0\). By \eqref{eq:lg-lift} the discrete
\(\tau_j\) are bounded above. Passing to a further subsequence
makes each constant or tending to minus infinity. Choose one
reference member, marked with a subscript \(0\), such that
\(\tau_j\le\tau_{j0}\) on the tail, for every \(j\).

For sufficiently small \(\delta>0\) the class \(A-\delta h\)
is big and has negative \(\lambda\)-degree, since \(\lambda(A)=0\)
and \(\lambda(h)=1\). An effective real representative thus has a
prime component \(E\) with \(\lambda(E)<0\). Write
\[
                E=pA-lb+\sum_j x_j f_j,\qquad l>0 .
\]
The number \(l\) is bounded away from zero by integrality
and the rationality of the kernel of \(\lambda\).
All \(x_j/l\) are bounded above. In fact \(q_E|_{L_0}\le0\)
by surface index off \(A\). If \(k>0\), take \(z\in L_0\)
with positive definite polar there. Then for large fixed
\(c\) the polar of \(cz-\sum_j(x_j/l)f_j\) is positive
definite on \(L_0\), since it dominates \(c q_z-q_b\)
there. Use Lemma~\ref{lem:rb-open}.

On a subsequence let \(I\) be the indices for which
\(x_j/l\to-\infty\), with all other ratios bounded. Choose
\[
 Y=-lb+\sum_{j\notin I}x_j f_j+\sum_{j\in I}y_j f_j,
 \qquad h_0 F_{j0}Y=0 \quad(j\in I).
\]
The fixed matrix \((h_0F_{j0}f_m)_{j,m\in I}\) is negative
definite since \(AF_{j0}=0\). Thus \(\|Y\|=O(l)\).
For \(j\in I\), surface index and the choice of the reference
member imply
\[
       F_jY^2=F_{j0}Y^2+(\tau_j-\tau_{j0})l^2\le0 .
\]
Put
\[
             Z=E+\sum_{j\in I}(y_j-x_j)F_j=p'A+Y .
\]
The added coefficients exceed two eventually. The construction
also applies to empty \(I\), including \(k=0\).
Since \(F_jZ^2=F_jY^2\) for every \(j\in I\), one has
\[
                  3p'l^2+Y^3=Z^3\le EZ^2\le9 .
\]
For the last inequality, if \(EZ^2>0\), the opposite signs
of \(EAh=-l\) and \(EAZ=l^2\) put \(h\) and \(Z\) in
opposite positive cones on the resolved prime \(E\), since
the restriction of \(A\) is nonzero isotropic. Thus \(hEZ<0\)
and Lemma~\ref{lem:as-transport} applies.
We get \(p'\le C_2 l\). Effectivity gives
\[
      0<h^2 Z=p'-2tl+(b+u)^2Y ,
\]
proving \eqref{eq:lg-quad}.

On the other hand
\[
            q_{b+u}|_{L_0}<0,\qquad 3t+(b+u)^3>0
\]
by index off \(A\) for \(q_h\) and positivity of volume.
If \(\|u\|\to\infty\), pass to a unit limit \(w\)
of \(u/\|u\|\). The first inequality gives \(q_w|_{L_0}\le0\).
In fact \(w^3<0\). Equality would imply \(w^2|_{L_0}=0\)
by semidefiniteness, contrary to smoothness of the residual
cubic. The second inequality now requires
\[
           \liminf\frac{t}{\|u\|^3}\ \ge\ -w^3/3>0 ,
\]
contradicting \eqref{eq:lg-quad}. Thus \(u\) is bounded.
The same two bounds on \(t\) give the required contradiction.
Finally, \(0<h^2F_j=h^2 f_j+\tau_j\) on the normalized
ample slice supplies the missing lower bound on \(\tau_j\).
Together with \eqref{eq:lg-lift} this proves finiteness.
\end{proof}

\subsection{Projection of the other singular points}

\begin{proposition}\label{prop:lg-local}
Let \(A\) be a big real square-zero vector. Put
\(d=\operatorname{rank}q_A\) and \(k=\dim V-1-d\).
Projection from \(\mathbb P(R_{A,\C})\) maps all
other singular points to the smooth null quadric of the
nondegenerate form on \(V_\C/R_{A,\C}\). Each fibre has
at most \(2^k\) distinct points. Thus \(d=1\) forces
uniqueness even over \(\C\). For \(d=2\) there are at
most \(2^{k+1}\) other complex singular points.
\end{proposition}
\begin{proof}
Choose coordinates \(xA+u+w\) in the complexification of
a splitting \(\R A\oplus L_0\oplus W\) as above. Write
the cubic as
\[
       3x g(w,w)+C(u,w),\qquad
       g=q_A|_W,\qquad C(u,0)=G(u).
\]
The \(x\)-derivative at any singular point gives \(g(w,w)=0\).
If \(w=0\), then \(\nabla G(u)=0\) forces \(u=0\).
Otherwise fix a representative \(w\) of the projected direction.
The equations \(\partial_u C(u,tw)=0\) in \(\mathbb P^k_{[u:t]}\)
have no point at infinity \(t=0\) by Theorem~\ref{thm:dsres}.
Their intersection is therefore finite and contains at most
\(2^k\) points by B\'ezout (one point if \(k=0\)). The remaining
equations \(6xg(w,\cdot)+\partial_w C(u,w)=0\) determine
at most one \(x\) for each solution. For \(d=1\) the null
quadric is empty, and for \(d=2\) it consists of two points.
\end{proof}

\section{Projections along a fixed list of primes}\label{sec:proj-common}

The preceding lattice theorem lets us fix the residual primes
at a rational big singular point with indefinite polar. We now
give estimates that also apply to real singular points once
such a list is fixed. Only the curve estimate below will require
the ample classes to lie on rational rays.

Let \(a^2=0\), \(a\ne0\), and let \(F_1,\ldots,F_k\) be fixed
linearly independent prime classes on every model, with
\(aF_j=0\). Put \(L=\langle F_1,\ldots,F_k\rangle\). Suppose
\(a\notin L\) and some positive combination of the \(F_j\)
has positive definite polar on \(L\). The empty list is allowed.
Let \(H=H_i\) range over a bounded sequence of ample classes.
By index off \(a\), \(q_H|_L<0\). The last paragraph of the
proof of Lemma~\ref{lem:rb-open} uses only this definiteness
and the assumed positive combination. With \(v_i,T\) as there
for one ample polar, the dual coordinates are
\begin{equation}\label{eq:rb-dual}
 \lambda_j(\ell)=\sum_i(T^{-1})_{ji}\ell v_i^2
       =\sum_i\ell v_{ji}^2,\qquad
 v_{ji}=\sqrt{(T^{-1})_{ji}}\,v_i,\qquad \ell\in L.
\end{equation}
In particular every \(z\in\mathcal K=\{z\in L:q_z|_L>0\}\)
has strictly positive coordinates.

\begin{lemma}[Projection bounds]\label{prop:rb-graph}
The \(q_H\)-orthogonal projections along the span of any
sublist of the \(F_j\) are uniformly bounded.
\end{lemma}
\begin{proof}
The empty list gives the identity. For the full list,
normalize the rows \(-HF_j\) to unit norm and take subsequential
limits. The kernel of each limiting row is nonpositive for
\(q_{F_j}\) by surface index and approximation in the moving
kernels. A common kernel vector in \(L\) is therefore zero,
by the positive definite combination. In particular the limiting
matrix of the rows restricted to \(L\) is invertible.
As in the proof of Lemma~\ref{lem:lift}, before row normalization
the matrices are positive definite with nonpositive off-diagonal
entries. Thus the limiting inverse is entrywise nonnegative.
By \cite[Theorem~4.3]{FP} every limiting principal block is
invertible, so the normalized projection equations have uniformly
bounded inverses for all sublists.
\end{proof}

Write \(\pi=\pi_H\) for projection along \(L\) to
\(C_H=L^{\perp_{q_H}}\). For any prime \(E\) outside the list set
\[
       Z=\pi E=E+P,\qquad P=\sum P_j F_j\ge0,\qquad r_0=-HP^2 .
\]
Indeed \((-HF_j F_k)_{jk}\) has nonpositive off-diagonal
entries and nonnegative inverse. For \(v\in C_H\),
\(F_jv^2\le0\) by surface index. We have
\begin{equation}\label{eq:rs-basic}
 HE^2=HZ^2-r_0,\quad \|HP\|\le C\sqrt{r_0},\quad
 E v^2\ge Z v^2\quad (v\in C_H).
\end{equation}
The norm bound uses \(HPw=HP(w-\pi w)\) and Cauchy--Schwarz
on \(L\). If \(aE\ne0\), then also \(q_E|_L\le0\) by surface
index off the null class \(a\). For \(E\) in an effective
decomposition of a class \(T\), with coefficient at least one,
\[
                    0<H^2E\le H^2Z\le H^2\pi T .
\]
Indeed projection kills the listed primes and increases the
degrees of the remaining primes. It follows by continuity that
\(H^2\pi\) is nonnegative on the pseudo-effective cone.

\begin{lemma}\label{lem:rs-bend}
Assume the \(H_i\) lie on rational rays.
For a prime \(E\) outside the projected list, put
\(n=1+\|Z\|\). Then
\[
 -HZ^2+\tfrac12r_0
       \le C\bigl(1+\|HZ\|+\sqrt{H^2E\,n}\bigr).
\]
When \(m_E=-HE^2>0\), the covering curve functional
\(\gamma\) of Lemma~\ref{lem:as-bend} restricts nontrivially
to the fixed rational space \(\Pi=\sum_i C_{H_i}\), with
\[
 m_E\|\gamma|_\Pi\|
       \le C\bigl(\|HZ\|+\sqrt{r_0}+\sqrt{H^2E\,n}\bigr).
\]
\end{lemma}
\begin{proof}
Each \(C_{H_i}\) is rational, so their span is rational.
Choose a basis of \(\Pi\) among the individual \(C_{H_i}\).
Every such vector \(w\) satisfies \(E w^2\ge Z w^2\ge-C_w n\)
on every model because all the \(F_j\) are fixed and each
\(F_j w^2\le0\). Apply Lemma~\ref{lem:as-bend} on these tests
and use \eqref{eq:rs-basic}. The covering functional is positive
on \(\pi H\), since this class is \(H\) plus a nonnegative
combination of other primes. The restrictions are integral on
the lattice of \(\Pi\), hence their nonzero norms have a positive
lower bound. Using \(m_E=r_0-HZ^2\), absorb the square root of
\(r_0\) into \(r_0/2\) plus a constant.
If \(m_E\le0\) the first estimate is immediate.
The proof applies to any fixed sublist with its own
projections, since it uses only the correction signs,
boundedness of the projections and surface index.
\end{proof}

\begin{lemma}[A bound for the projected cube]\label{lem:projcube}
Let \(Z=\pi E=E+P\) as above, for a full list or a sublist
with span \(L'\). Suppose \(HZ^2<0\). If
\(Z=T+U\) with \(TL'=0\) as full covectors, then
\[
                    Z^3\le 9+O((1+\|U\|)^2).
\]
\end{lemma}
\begin{proof}
If the bound fails, take a sequence on which the excess over
nine divided by \((1+\|U\|)^2\) tends to infinity.
Extract so that each coefficient of \(P\) is bounded or tends
to infinity. Let \(I\) consist of the latter indices. Project
the bounded part along the span of \(I\) to obtain
\(P_b\in L'\) of bounded norm by Lemma~\ref{prop:rb-graph}.
Set \(D'=Z-P_b\). Then \(D'-E=P-P_b\) is supported on \(I\)
with all coefficients eventually greater than two. Since
\(HZL'=0\) and \(HP_b(P-P_b)=0\),
\[
              HED'=HZ^2+HP_b^2<0 .
\]
For \(j\in I\), \(HF_jD'=0\), hence \(F_j(D')^2\le0\) by
surface index. Lemma~\ref{lem:as-transport} now gives
\((D')^3\le E(D')^2\le9\), also if \(I\) is empty.
But \(TL'=0\) gives
\[
        (D')^3-Z^3=-3U^2P_b+3UP_b^2-P_b^3
                  =O((1+\|U\|)^2),
\]
a contradiction.
\end{proof}

\begin{lemma}[Equality in the projection test]\label{lem:rb-eq}
Suppose \(\pi_i\to\pi_\infty\) and \(B\in\operatorname{im}\pi_\infty\).
If on one retained model \(B(\pi_hB)^2=0\) for every ample
class \(h\), then \(BL=0\) as full covectors.
\end{lemma}
\begin{proof}
We may assume \(L\ne0\). Write \(b_h=\pi_hB\). The identity
\(B b_h^2=0\) is rational in \(h\) and holds on an open set, so
it holds wherever \(q_h|_L\) is invertible.
Take \(z\) in the open subset of \(L\) of positive combinations
with \(q_z|_L>0\). Differentiate at \(z\) in direction \(B\).
Writing \(v\in L\) for the derivative of \(b_h\), we get
\[
       B b_z v=0,\qquad z v l=-B b_z l\quad(l\in L).
\]
Taking \(l=v\) gives \(v=0\). In particular \(B b_z z=0\).
Write \(b_z=B+\delta\), with \(\delta\in L\). The projection
equation gives \(0=B b_z z=zB^2-z\delta^2\).
But \(F_j B^2\le0\) by taking limits of \(F_j(\pi_iB)^2\le0\).
Thus \(\delta=0\) throughout this open set and \(BLL=0\),
\(B^2F_j=0\) for every \(j\). Each \(q_{F_j}\) has a positive
direction on \(L\) as shown at the start of this section.
Index therefore gives \(BF_j=0\) on the full space.
\end{proof}

\section{Scale and projection at a singular limit}\label{sec:rb-graph}

\begin{lemma}[Scale and orientation]\label{lem:scale}
Let \(H_i\to A\ne0\) be ample with \(A^2=0\), and choose
\[
        V=\R A\oplus L_0\oplus W_0,\qquad R_A=\R A\oplus L_0 .
\]
Suppose the cubic on \(L_0\) has no nonzero real critical vector.
After positive rescaling and extraction write
\[
 H_i=A+u_i+\epsilon_i B_i,\qquad u_i\in L_0,\quad
 B_i\in W_0,\quad \|B_i\|=1,\quad\epsilon_i>0,\quad B_i\to B.
\]
Then \(\|u_i\|=O(\epsilon_i^{2/3})\),
\(H_i^2/(2\epsilon_i)\to AB\ne0\), \(AB^2\ge0\), and
\(H_i^2A>0\) eventually. The form \(g=q_A|_{W_0}\) is Lorentzian.
\end{lemma}
\begin{proof}
Suppress the index on \(H,u,\epsilon\). The ample index
theorem gives \(H^2A\ne0\) since \(A\) is nonzero and null
for \(q_H\). Thus \(H\notin R_A\), and \(q_H|_{L_0}<0\)
since \(L_0\) is orthogonal to \(A\) and misses its line.
Rescale the \(A\)-coordinate to one. We have
\[
 0<H^3=3\epsilon^2AB_i^2+u^3+
 O(\epsilon\|u\|^2+\epsilon^2\|u\|+\epsilon^3).
\]
If \(\|u\|/\epsilon\) is bounded, this gives both the asserted
bound on \(u\) and \(AB^2\ge0\). Otherwise pass to a subsequence
with this ratio tending to infinity and \(u/\|u\|\to u_0\).
Dividing \(q_H|_{L_0}\) by \(\|u\|\) gives \(q_{u_0}|_{L_0}\le0\)
in the limit. Equality \(u_0^3=0\) would force
\(u_0^2|_{L_0}=0\) by semidefiniteness. Thus \(u_0^3<0\).
The error in the expansion is \(o(\|u\|^3)\), so positivity
forces \(\|u\|^3=O(\epsilon^2)\) and \(AB^2\ge0\).
These subsequence arguments give the conclusions on the original
sequence. Now \(Au=0\) gives \(H^2/(2\epsilon)\to AB\ne0\),
since \(B\) is a unit vector in a complement to the radical.
The restriction of \(q_A\) to \(W_0\) is nondegenerate of positive
index at most one. Since \(B\ne0\) and \(AB^2\ge0\), it is
Lorentzian. Choose \(d\in W_0\) with \(Ad^2>0\) and \(ABd>0\).
Then \(Hd^2,H^2d,HAd>0\) eventually. For \(q_H\) the
vectors \(H,d\) are in the same timelike cone, and the null
vector \(A\) pairs positively with \(d\). This proves \(H^2A>0\).
\end{proof}

\subsection{A second singular point from a divergent sum}
We now determine what divergence of the sum of the projected
norms would imply when the total class is fixed.
Assume that \(H_i\to a\ne0\), the \(H_i\) are ample and rational
up to scale, \(a^2=0\), and \(\operatorname{rank}q_a\ge3\).
Suppose that
\[
 R_a=\R a\oplus L,\qquad L=\langle F_1,\ldots,F_l\rangle
\]
with a fixed prime basis accounting for all primes annihilated
by \(a\). Assume that \(F|_L\) has no nonzero real critical
vector and that a positive combination of the basis primes
has positive definite polar on \(L\). The assertions about
\(L\) are vacuous for \(L=0\). The following implication
uses neither the bigness nor the rationality of \(a\).

\begin{lemma}[Projection test]\label{lem:projtest}
Let \(D_0=\sum_E m_{iE}E\) be effective expressions of a fixed
class on the respective models, with positive integral
multiplicities. If
\begin{equation}\label{eq:pr-test}
                   \sum_E m_{iE}\|[E]\|_{V/L}\to\infty ,
\end{equation}
there is a second square-zero vector \(b\) satisfying
\(ab\ne0,\ bL=0\). In addition, in the splitting constructed
below the transverse direction of the ample classes is a
positive multiple of \(b\) modulo \(\R a+L\).
\end{lemma}
\begin{proof}
Denote by \(\pi_i\) the orthogonal projection along \(L\) for
\(q_{H_i}\), and set \(C_i=\operatorname{im}\pi_i\).
Lemma~\ref{prop:rb-graph} bounds these projections and
those along all sublists.
Pass to \(\pi_i\to\pi_\infty\).
Since these maps kill \(L\) and induce the identity modulo
\(L\), the limit is a projection along \(L\).
Write \(C=\operatorname{im}\pi_\infty=\R a\oplus W\).

Rescale by factors tending to one and write
\[
 H=a+u+\epsilon B_i,\quad u\in L,\quad
 B_i\in W,\quad \|B_i\|=1,\quad B_i\to B .
\]
By Lemma~\ref{lem:scale} we have \(aB^2\ge0\), \(H^2a>0\) and
\begin{equation}\label{eq:pr-scale}
 \|u\|=O(\epsilon^{2/3}),\qquad
 H^2/(2\epsilon)\longrightarrow aB\ne0 .
\end{equation}
The form \(q_a|_W\) is Lorentzian, so we can take \(d\in W\)
with \(ad^2>0\), \(aBd>0\). In particular \(Hd^2,H^2d>0\)
eventually.

For each term with nonzero image put \(Z=\pi_i E\).
Then \(Z=E+P\), where \(P\) is a nonnegative combination of
the basis primes, by the inverse Gram matrix sign. Thus
\[
   0<H^2E\le H^2Z\le H^2\pi_iD_0=O(1),\qquad
   q_Z|_{C_i}\le q_E|_{C_i}.
\]
The second inequality follows by index on each prime in \(P\).
In particular the positive index of the left hand side is at
most one. The norms of \(Z\) and \([E]\) are uniformly
comparable. Put \(S_i=\sum_E m_{iE}\|Z\|\). The weighted mean of
\(Z/\|Z\|\) with weights \(m_{iE}\|Z\|/S_i\) is
\(\pi_iD_0/S_i\to0\). Apply Carath\'eodory's theorem on each
model, extract simultaneously for at most \(1+\dim V\) selected
terms, and discard zero limiting weights. We obtain
\[
         \sum_j b_j y_j=0,\qquad b_j>0,\quad
         y_j=\lim Z_{ij}/\|Z_{ij}\|\in C .
\]
Every selected sequence is present on each retained model.
By \eqref{eq:pr-scale} and positivity, \(aBy_j\ge0\) and
therefore \(aBy_j=0\) for every \(j\).

A term with \(\|Z\|\to\infty\) satisfies \(ay_j^2\ge0\).
Indeed Lemma~\ref{lem:rs-bend} bounds \(-HZ^2\) above by
\(O(1+\|Z\|)\), since \(H^2E=O(1)\).
Divide by \(\|Z\|^2\). For a bounded term the rational
quotient lattice allows us to fix a nonzero class \([e_j]\)
on a subsequence, and
\(y_j=\pi_\infty e_j/\|\pi_\infty e_j\|\).
For both bounded and unbounded sequences, a limit on
\(\R a\) must be a positive multiple of \(a\). Indeed
\(-q_a|_C\) has at least two positive directions, so for
a negative multiple the positive plane for \(q_{y_j}\) would persist
for \(q_{Z_{ij}/\|Z_{ij}\|}\) on \(C_i\), by applying
\(\pi_i\) to a basis. This violates the index bound. If all unbounded terms were pure multiples of \(a\),
choose one common late index \(h\). The functional
\(H_h^2\pi_h\) is positive on \(a\) and on every bounded term,
since \(\pi_h\pi_\infty=\pi_h\) and all the representatives
occur on model \(h\). This contradicts the relation.

Write the resulting transverse unbounded limit as
\(\alpha a+x\) with \(0\ne x\in W\). Now
\(ax^2\ge0\), \(aBx=0\), and \(aB^2\ge0\) imply
\(aB^2=0\) and \(x\in\R^*B\).

Fix an ample \(h\) on any one retained model. Put
\(C_h=L^{\perp_{q_h}}\) and \(b_h=\pi_h B\).
For all \(i,j\) we have \(q_{Z_{ij}}\le q_{E_{ij}}\) on
\(C_h\), by surface index on the fixed correction primes
at \(h\). Write \(y_j=\alpha_j a+x_j\), \(x_j\in W\).
If \(x_j\ne0\), then
\[
             q_{y_j}\le0\quad\text{on } C_h\cap\ker(ax_j).
\]
Indeed \(aE_{ij}/\|Z_{ij}\|\to ax_j\), nonzero on \(C_h\)
because it kills \(L\) and \(q_a|_W\) is nonsingular. Thus
the kernels in \(C_h\) converge. Use index off \(a\) on
\(E_{ij}\) before taking the limit. Since \(aBx_j=0\),
we get \(y_j b_h^2\le0\). For \(x_j=0\) equality is immediate.
The positive relation forces equality throughout. In particular
the selected term gives \(B b_h^2=0\).
Lemma~\ref{lem:rb-eq} now gives \(BL=0\), so \(b_h=B\). Equality
for the selected term on \(C_h\cap\ker(aB)\) implies that
its polar at \(B\) annihilates this hyperplane, by
semidefiniteness. It kills \(L\) as well. Since the selected
term is \(\alpha a+\beta B\), \(\beta\ne0\), this gives
\(B^2=c\,aB\) on \(V\). Finally take
\(b=B-ca/2\). Then \(b^2=0\), \(ab=aB\ne0\) and \(bL=0\).
\end{proof}

\subsection{Application to rational singular limits}
Let \(A\) be primitive integral with \(A^2=0\), and suppose
ample classes \(H_i\) on rational rays tend to \(A\). Assume
one sign of \(A\) is big on each model. Put \(d=\operatorname{rank}q_A\)
and assume \(d\ge2\). The critical-vector
hypothesis follows from Theorem~\ref{thm:dsres} for the big sign
and is independent of the sign. Lemma~\ref{lem:scale}
gives \(H_i^2A>0\) on the tail, so \(A\) itself is big,
and \(q_A\) is indefinite since \(d\ge2\).
Fix \(m>0\) such that \(|mA|\) is birational on each
remaining model by \cite[Corollary 1.4]{Birkar}. We can therefore fix the residual
prime list after extraction by Theorem~\ref{thm:lg-finite}
and \eqref{eq:lg-lift}. Let \(L\) be its span. The hypotheses
of Section~\ref{sec:proj-common} hold by Lemma~\ref{lem:rb-open}.

By Lemma~\ref{prop:rb-graph} pass to convergent projections
\(\pi_i\) along \(L\) with images \(C_i\). Their limit
is a projection with kernel \(L\), since they kill \(L\)
and induce the identity modulo \(L\). Choose a complement
\(W\) of \(\R A\) in its image \(C\), so
\(w_i=\pi_i|_W\to\mathrm{id}|_W\). Repeat the scale
calculation in this splitting and put \(g=q_A|_W\).
On each model take a general member of \(|mA|\), keeping
all its distinct nonresidual prime terms \(E\) with their
original multiplicities. There is at least one such term.
Indeed, the general member of the moving part is a prime \(M\)
by Bertini, and \(HM^2>0\) by \eqref{eq:av-ht}, whereas
\(q_H\) is nonpositive on \(R_A\). Write
\[
 Z=\pi_i E=pA+w_i(X)=E+P,\quad P\in L,\quad
       l=\|X\|,\qquad n=\|Z\|\asymp |p|+l .
\]
By the projection formula of Section~\ref{sec:proj-common},
\(P\) is a nonnegative combination of the residual primes.
Both \(l\)
and \(n\) are bounded away from zero. The pairs \((p,X)\)
are discrete because they are fixed coordinates on the
quotient by the rational space \(L\). The vectors \(X\)
separately are discrete as well, since they represent the
quotient by \(R_A\), also rational. This second assertion
does not follow from discreteness of the pairs alone.
Counting multiplicities, \(\sum Z=mA\) and \(\sum X=0\).
One has \(q_Z|_{C_i}\le q_E|_{C_i}\) by surface index.

Expansion of \(H^2 Z\), using \(AL=0\) and
\(\|u\|^2=o(\epsilon)\), gives
\begin{equation}\label{eq:irmdeg}
 0<H^2Z=2\epsilon g(B_i,X)+\epsilon^2 p\,g(B_i,B_i)
                    +o(\epsilon)\|X\|\le m\epsilon^2 g(B_i,B_i).
\end{equation}
Indeed the error is \(O((\|u\|+\epsilon)^2\|X\|)\) by the
boundedness of \(w_i\). All terms have positive degree and their
degrees sum to \(mH^2A\).

\begin{lemma}\label{lem:rb-bend}
For \(d\ge2\), one has
\begin{equation}\label{eq:rb-bend}
 HZ^2-\tfrac12 r_0\ge
 -C_0(1+l+\epsilon |p|+\epsilon\sqrt n),\qquad r_0=-HP^2\ge0 .
\end{equation}
For every sequence with \(n\) bounded, \(HAE>0\) eventually.
\end{lemma}
\begin{proof}
The estimate follows from Lemma~\ref{lem:rs-bend} since
\(\|HZ\|=O(l+\epsilon |p|)\) and \(H^2E=O(\epsilon^2)\).
For bounded \(n\), fix \(p,X\) by discreteness. Apply
Lemma~\ref{lem:null-sign} with \(D=A\) and the fixed span
\(L\). Indeed \(AE=AX\ne0\), and on \(C_i\) surface index
applies to each correction prime on its own model. Thus
\(HAE>0\) eventually.
\end{proof}

\begin{theorem}\label{thm:rb-high}
Under the preceding assumptions the sum of the norms of
the prime terms of a general member of \(|mA|\) in \(V/L\),
counted with multiplicities, tends to infinity.
If \(d\ge3\), then \(B^2\in\R AB\) and \(BL=0\).
In particular there is a second real square-zero direction
in this case.
\end{theorem}
\begin{proof}
If the sum of the quotient norms in \(V/L\) stayed bounded
on a subsequence, every \(n\) would be bounded there by
Lemma~\ref{prop:rb-graph}. Lemma~\ref{lem:rb-bend} would
give \(HAE>0\) for every nonresidual term at each late
index, contradicting \(HA(mA)=0\). Thus the sum diverges.
For \(d\ge3\) apply Lemma~\ref{lem:projtest}
with \(D_0=mA\) in the chosen splitting. It gives \(B^2=cAB\) and \(BL=0\), so that
\(B-cA/2\) is the required second vector.
\end{proof}

\section{Two transverse directions}\label{sec:rb-plane}

\begin{theorem}\label{thm:rb-plane}
In the setting of Section~\ref{sec:rb-graph}, if \(d=2\)
there is a second real square-zero direction.
\end{theorem}
\begin{proof}
Use Section~\ref{sec:rb-graph}. We have
\begin{equation}\label{eq:rb-upper}
  3p g(X,X)+w_i(X)^3=Z^3\le C_0(1+l^2).
\end{equation}
If \(HZ^2<0\), apply Lemma~\ref{lem:projcube} with \(T=pA\)
and \(U=w_i(X)\), using \(AL=0\). Otherwise
\(HEZ=HZ^2\ge0\) by orthogonality. We have \(Z^3\le EZ^2\)
by surface index on the correction primes. For \(EZ^2>0\)
the index theorem on \(E\) gives \(HEZ>0\). Proper intersection
after subtracting all copies of \(Z\) from \(mA\) gives
\(0<HEZ\le m HEA\). Indeed \(\pi_i(mA)=mA\), and every
other projected prime is the sum of a different prime and
an effective combination of residual primes. Thus the
remaining sum has nonnegative intersection with \(HE\).
In the Lorentzian quotient for \(q_E\), project \(H,A\)
orthogonally off \(Z\). Since \(EA^2=0\), Cauchy--Schwarz
on the negative definite complement gives
\[
       (EZ^2)(HEA)\le 2(HEZ)(EAZ).
\]
Indeed \(H,Z\) are in the same positive cone and \(HEA>0\).
Hence \(EZ^2\le2m\,EAZ=2m\,g(X,X)\).

Put \(x_i=X/l\to x\) after extraction and \(a_i=p/l\).
In null coordinates on the Lorentzian plane take the reflection
\(u_i\) of \(x_i\) fixing one axis and negating the other.
It satisfies \(g(x_i,u_i)=0\) and
\(g(u_i,u_i)=-g(x_i,x_i)\).
Index on \(C_i\cap\ker(AE)\) gives
\begin{equation}\label{eq:rb-reflect}
    w_i(x_i) w_i(u_i)^2\le a_i g(x_i,x_i).
\end{equation}
If \(|a_i|\to\infty\) then \eqref{eq:rb-upper} and
\eqref{eq:rb-reflect} imply \(g(x,x)=0\), by bounding
\(a_i g(x_i,x_i)\) above and below. For bounded \(a_i\)
and \(l\to\infty\), equations \eqref{eq:irmdeg} and
\eqref{eq:rb-bend} give \(g(B,x)=0\), \(g(x,x)\ge0\),
so again \(x\) is null. For bounded \(l,a_i\) and null
\(B\), the degree identity alone gives the same conclusion.

If \(B\) is timelike, an unbounded \(l\) would therefore give
\[
  \epsilon p/l\longrightarrow
   -2g(B,x)/g(B,B)\ne0,\qquad
  HZ^2/l^2\longrightarrow-4g(B,x)^2/g(B,B)<0
\]
by \eqref{eq:irmdeg} and expansion of the square.
This contradicts \eqref{eq:rb-bend}. Consequently
\(X\) stays bounded. By Lemma~\ref{lem:rb-bend} not all
\(p\) can remain bounded. Extract a fixed \(X\ne0\)
and \(|p|\to\infty\). As above \(X\) is null,
\(\epsilon p\to b_*=-2g(B,X)/g(B,B)\ne0\), and \(HZ^2\)
has strictly negative limit. Set \(N=-HE^2\ge-HZ^2\gg1\).
Since \(HAE=\epsilon g(B_i,X)\) and \(H^2E=O(\epsilon^2)\),
Lemma~\ref{lem:as-bend} gives an integral covering curve
functional \(\gamma\) with
\[
   |\gamma(A)|\le16|HAE|/N=O(\epsilon),\qquad
   0<\gamma(H)\le8H^2E/N=O(\epsilon^2).
\]
Thus \(\gamma(A)=0\) by integrality. On the resolved prime
the nonzero null restriction of \(A\) is orthogonal to a
nonzero covering class of nonnegative square. By index they are
proportional, so \(\gamma=tAE=tAX\) on the full space.
Since \(AX\ne0\) is fixed and \(\gamma\) is nonzero integral,
\(|t|\) is bounded below. Now \(|g(B_i,X)|\to|g(B,X)|>0\),
so \(\gamma(H)\gg\epsilon\), a contradiction.

Let \(B\) be null. Every limiting \(x\) is null as proved
above. Choose the reflection fixing its axis, so \(u_i\to x\).
For \(l\to\infty\), \eqref{eq:rb-reflect} and
\eqref{eq:rb-upper} divided by \(l^3\) in the latter case give
\[
 x^3\le\liminf a_i g(x_i,x_i)
 \le\limsup a_i g(x_i,x_i)\le -x^3/3.
\]
When \(l\) stays bounded we may fix \(X\), and
\(g(x_i,x_i)=0\) identically. Thus in both cases
\(x^3\le0\) and equality implies \(a_i g(x_i,x_i)\to0\).
Since \(\sum X=0\), a positive relation among unit
accumulation directions exists by compactness and
Carath\'eodory's theorem. As the two null axes are
independent, some pair must be \(x,-x\).
Both have cube zero.

Fix an ample \(h\) on one retained model. For either
sequence \(x_i\to\pm x\), take \(v_i=\pi_h(\pm u_i)\)
with matching sign, so \(v_i\to\pi_hx\). Then \(AEv_i=0\).
Surface index off \(A\) on \(E\), followed by surface index
on the fixed correction primes at \(h\), gives
\[
  0\ge E v_i^2/l\ge Z v_i^2/l
    =-a_i g(x_i,x_i)+w_i(x_i)v_i^2\longrightarrow
                      \pm x(\pi_hx)^2 .
\]
Both signs occur, hence \(x(\pi_hx)^2=0\). Since \(h\) was
arbitrary, Lemma~\ref{lem:rb-eq} gives \(xL=0\). On the
two-dimensional \(W\), \(x^3=0\) implies
\(x^2|_W\in\R Ax|_W\) because both annihilate \(x\)
and \(Ax|_W\ne0\). Both covectors kill \(A\) and \(L\).
This again gives a second real square-zero direction.
\end{proof}

\section{A unique rational real singular point}
\label{sec:lg-finish}

\begin{theorem}\label{thm:lg-final}
Fix the marked data of Section~1 in rank at least three.
Suppose the projective cubic has exactly one real singular
point and that this point is rational. The Calabi--Yau threefolds
form a projectively bounded collection after forgetting the
markings.
\end{theorem}
\begin{proof}
Suppose boundedness fails. Remove the bounded locus of
Corollary~\ref{cor:dsrational} and take an escaping sequence.
By Proposition~\ref{prop:ac-bounded}(1) it is unbounded in
the marked lattice.
Choose unit ample classes on rational rays and pass to a
convergent subsequence. Its limit cannot be regular by
Theorem~\ref{thm:dsreg}, since no real secant is available.
Thus, after passing to a subsequence and rescaling by
positive numbers, the ample classes tend to a primitive
representative \(A\) of the unique real point. At this stage
the sign of \(A\) is determined by convergence. By Theorem~\ref{thm:sgpseudo}
and the exclusion of the nonbig case, one of \(A,-A\)
is big. Fix this sign on a subsequence. The polar is
nonzero by nondegeneracy of \(q_H\) at any ample \(H\).

If \(\operatorname{rank}q_A=1\), apply
Theorem~\ref{thm:lg-slice} to the big sign. The norm of
the rescaled ample class would tend to zero since \(A^3=0\),
contradicting convergence to a nonzero vector.
For polar rank at least two, Lemma~\ref{lem:scale} gives
the big orientation and Theorems~\ref{thm:rb-high}
and~\ref{thm:rb-plane} give a second real singular point.
This contradicts uniqueness.
\end{proof}

\section{A rational singular point of polar rank two}
\label{sec:rs-main}

\begin{theorem}\label{thm:rs-main}
Fix the marked data of rank at least three.
Suppose there is a rational projective singular
point \([a]\) of the cubic with \(\operatorname{rank} q_a=2\).
Then the threefolds are projectively bounded after forgetting
the markings. The number, type and fields of definition of the
other real singular points are unrestricted.
\end{theorem}

By Theorem~\ref{thm:lg-final} we may assume that there are
several real singular points. Suppose that boundedness fails.
Choose an escaping sequence outside the bounded fibered locus.
By Corollary~\ref{cor:allbig}, after extraction the real
projective singular points form a finite set with fixed big
orientations. They are algebraic by isolation in a rational
semialgebraic set. These properties persist under any change of
lattice marking preserving the cubic, after passing to fixed
signs again. The change permutes the singular lines and
transports the cones on each model.

Choose a primitive integral generator \(a\) in the big
orientation. A fixed multiple \(ma\) gives a birational
system on each model by \cite[Corollary 1.4]{Birkar}.
We use the same convention for any fixed rational big class.
Take ample classes \(H_i\) on rational rays with a nonzero
limit \(D\), suppressing the index and allowing positive
rescalings. The prescribed rank is that of \(q_a\).
We make no assumption on the rank of \(q_D\) at a regular limit.

The form \(q_a\) is indefinite. Indeed every other real singular
vector \(b\) projects to a nonzero null vector modulo \(R_a\),
since \(ab\ne0\) by index for an ample class. By
Theorem~\ref{thm:lg-finite} and \eqref{eq:lg-lift}, after extraction
the full list of residual primes \(F_j\) is fixed in the marking.
Put \(L=\langle F_j\rangle\), so \(R_a=\R a\oplus L\).
The cubic on \(L\) is smooth in the gradient sense. There is a
positive combination of the \(F_j\) with positive definite polar
on \(L\). The projective singular locus is finite over \(\C\) by
Proposition~\ref{prop:lg-local}. All its points are algebraic.
When \(L=0\) the projection below is the identity.

\subsection{Regular limits after a change of marking}

\begin{lemma}\label{lem:rs-change}
On a sequence escaping every bound on least very ample degree,
allow arbitrary lattice markings preserving the cubic, with
no condition on the new Chern pairings. Suppose \(H_i\to D\)
are ample, \(D^2\ne0\). Then \(D^3=0\), \([D]\) belongs to a
real secant, and there is no sequence of integral movable
birational classes \(M\) with \(\|HM\|=O(1)\), even after
extraction.
\end{lemma}
\begin{proof}
Normalize \(H_i\) to unit norm, rescaling the nonzero limit accordingly.
If \(\|HM\|=O(1)\), then \(s=H^2M=O(1)\).
For \(D^3>0\) put \(B_i=H_i\). For \(D^3=0\) choose a
fixed \(B_i=B\) with \(D^2B,DB^2>0\), adding a multiple of
\(D\) if needed. Then \(H^2B_i,HB_i^2\gg1\) and
\(HB_iM=O(1)\). Since \(M\) is integral and birational,
\(\vol(M)\ge1\). Lemma~\ref{thm:coeffquant} bounds \(M\) and
\(d\vol|_M\). Euler's identity \(3\vol(M)=d\vol|_M(M)\) bounds
the volume, and the fixed cubic bounds \(M^3\). This contradicts
escape by Proposition~\ref{prop:ac-bounded}(2). In particular
\(\mu(X_i)\to\infty\), since a bounded \(M\) would give bounded
\(H_iM\). Theorems~\ref{thm:av-tangent} and~\ref{thm:dsreg}
give the remaining assertions.
\end{proof}

\subsection{Three-dimensional orthogonal projections}

Write \(\pi=\pi_H\) for projection along \(L\) to
\(C_H=L^{\perp_{q_H}}\). Apply Section~\ref{sec:proj-common}
to the fixed list, including the sublist bounds in
Lemma~\ref{prop:rb-graph}. For a nonresidual prime \(E\)
we retain \(Z=\pi E=E+P, P=\sum P_jF_j\ge0\), and
\(r_0=-HP^2\). In particular \eqref{eq:rs-basic} holds and
\(q_E|_L\le0\).
Pass to convergent projections. Write \(C_\infty\) for the limit
of \(C_H\).

If \(M\) is the general movable member of a birational system
after removing its fixed components, it can be taken prime
and satisfies
\begin{equation}\label{eq:rs-mov}
       HM^2\ge\sqrt{H^2M}>0
\end{equation}
by \eqref{eq:av-ht} and \(\vol(M)\ge1\).
For any two square-zero vectors \(b,c\) oriented by \(H\)
one has \(bcM\ge0\). Indeed \(HbM,HcM\ge0\) by index
for \(q_H\), so the restrictions to \(M\) are future
null or zero. For \(D^2\ne0\), Lemma~\ref{lem:rs-change}
gives in particular
\begin{equation}\label{eq:rs-div}
     H^2M=O(1)\quad\Longrightarrow\quad \|HM\|\to\infty .
\end{equation}
In particular \(\pi M\) cannot stay bounded, since
\(r_0\le H(\pi M)^2\) and \eqref{eq:rs-basic} would bound
\(\|HM\|\). This argument uses only the first three estimates
in \eqref{eq:rs-basic}, so also applies to projections along sublists.

\subsection{The radical of a limiting Gram matrix}
We will use the following elementary observation. Suppose
\(D^2L=0\) and \(Q=q_D|_L\le0\). Put
\[
 K=\ker Q,\qquad I=\{j:DF_j\ne0\}.
\]
Then
\begin{equation}\label{eq:rs-K}
 K=\langle F_j:j\notin I\rangle,\qquad
 Q|_{\langle F_j:j\in I\rangle}<0,\qquad \pi D\longrightarrow D.
\end{equation}
Indeed for an active \(j\in I\), \(D\) is nonradical null
on \(F_j\), so \(F_j z^2\le0\) for \(z\in K\). If the
indicated inactive labels failed to span \(K\), choose
a nonzero \(z\in K\) orthogonal to all of them for the
negative definite form of one fixed ample class on \(L\).
Then all \(F_j z^2\le0\), a contradiction. For the last
assertion write a limit of \(\pi D\) as \(D+z\).
Orthogonality gives \(z\in K\), hence \(Dz=0\).
Now \(F_j(D+z)^2\le0\) gives \(F_j z^2\le0\) for all \(j\),
and the positive combination on \(L\) forces \(z=0\).
Likewise, if \(z\in K\) and \(z^2|_K=0\), all the inactive
squares \(F_jz^2\) vanish and the active ones are nonpositive
by index off \(D\). Again \(z=0\).

For each active label \(DF_j\) spans a rational line.
Indeed \(HF_j^2\to DF_j^2<0\), \(H^2F_j\to0\), and the
covering functionals of Lemma~\ref{lem:as-bend} are bounded
on a fixed lattice basis and tend to zero on \(\ker(DF_j)\).
A constant nonzero subsequence proves the claim.
Also
\begin{equation}\label{eq:rs-active}
          |P_j|\le C\sqrt{r_0}\qquad(j\in I).
\end{equation}
In fact the \(j\)-th diagonal entry of the inverse negative
Gram matrix is bounded, by the row normalization above and
\(\|HF_j\|\gg1\). Use Cauchy--Schwarz for the corresponding
coordinate functional on \(L\).

For the dual coordinates \(\lambda_j\) on \(L\), fix sums
\(\lambda_j(z)=\sum_t z v_{jt}^2\), \(v_{jt}\in L\),
as in \eqref{eq:rb-dual}. For active \(j\),
\begin{equation}\label{eq:rs-dual}
                         \sum_t Dv_{jt}^2<0 .
\end{equation}
Otherwise all \(v_{jt}\in K\), and
\(1=\sum_tF_jv_{jt}^2\le0\). This is impossible.

\section{Secants through the prescribed point}
\label{sec:rs-incident}

We treat together two possible limits. Write \(b^2=0\),
\(b\) independent of \(a\), and suppose
\[
             H\longrightarrow D=x_0 a+b,\qquad x_0\ge0 .
\]
For \(x_0>0\) assume \(Hab>0\). This follows on a regular
secant from \(HD^2>0\) and the orientation of \(a\). The
future signs of both summands follow from \(H^2D>0\)
and their positive mutual pairing. Thus the coefficient
of the already oriented \(a\) is positive.
When \(x_0=0\), the orientation is automatic on a tail:
the following coordinates are chosen with \(abd=1\), so
\(H^2a=2\eta>0\) after rescaling the coefficient of \(b\)
to one. In either case \(b\) is future null.

Here \(D^2L=0\) and \(q_D|_L=q_b|_L\le0\). The last sign
follows by passage to the limit from \(q_H|_L<0\).
Use \eqref{eq:rs-K} with these data.
Choose \(d\in C_\infty\) with \(abd=1\) and \(ad^2=bd^2=0\),
by adding multiples of \(a,b\). Indeed \(b\in C_\infty\) by \eqref{eq:rs-K} and \(\pi a=a\).
For each \(j\) the form \(q_{F_j}\) is nonpositive on
\(C_\infty\), and \(F_j b^2=0\). Thus \(bdL=0\), and
\[
 H=x a+b+\eta d+u,\quad u\in L,\quad
 x\to x_0,\quad \eta\to0^+,\quad u\to0 .
\]
In fact \(0<H^2b=2x\eta+bu^2\), hence \(x>0\) and the
component of \(u\) along the active indices is \(O(\sqrt{x\eta})\).
Write \(b_i=\pi b=b+\delta,\ d_i=\pi d\).
Then
\begin{equation}\label{eq:rs-delta}
        \|\delta\|=O(\sqrt{x\eta}),\qquad d_i\to d .
\end{equation}
For the first assertion the right side of the row-normalized
projection equations is zero on inactive rows because
\(bF_j=0\), and is \(O(\sqrt{x\eta})\) on active rows
by \(bdL=0\) and \(bK=0\).

\begin{lemma}\label{lem:rs-energy}
Suppose \(x\ge c\eta\) for some fixed \(c>0\) on a subsequence.
Let \(M\) be a big integral movable prime with
\(H^2\pi M\le C x\eta\). In
\[
                   Z=\pi M=p a+s b_i+v d_i
\]
one has \(p=O(x),\ s=O(1),\ v=O(\eta)\).
\end{lemma}
\begin{proof}
Set \(A_i=Hb_i^2,\ B_i=Hb_i d_i,\ C_i=Hd_i^2\).
Projection and \eqref{eq:rs-delta} give
\[
  A_i=-H\delta^2\ge0,\quad B_i=H b_i d
  =x+o(x),\quad C_i=o(1).
\]
Indeed \(Hbd=x\), \(Hd|_L=o(1)\), and \(\sqrt{x\eta}=O(x)\).
The vector \(b_i-\eta d_i\) is orthogonal to \(a\) for
\(q_H\). Hence \(A_i\le2\eta B_i-\eta^2 C_i\).
Put \(g=A_i/(x\eta)\), so \(0\le g\le2+o(1)\).
For \(\Delta=H^2 Z/(2\eta)=O(x)\), exact expansion gives
\begin{align}
  2p&=2\Delta-(x+B_i+A_i/\eta)s
                     -(x+B_i+\eta C_i)v/\eta,\label{eq:rs-p}\\
 HZ^2&=2\Delta(\eta s+v)
 -(x+B_i)(\eta s^2+v^2/\eta)
 -(2x+A_i/\eta+\eta C_i)sv .\label{eq:rs-z}
\end{align}
Use \(H-\pi H\in L\) and \(HZL=0\) for the first line.
Here \(v=abM\ge0\) by \eqref{eq:rs-mov} and surface index.

If \(n=|s|+v/\eta\to\infty\), divide the second formula
by \(x\eta n^2\). Denote limits of \(s/n,v/(\eta n),g\)
by \(S,V',g_0\), respectively. Then
\[
  2(S^2+(V')^2)+(2+g_0)SV'\le0,\qquad
  |S|+V'=1,\quad V'\ge0,\quad 0\le g_0\le2 .
\]
The quadratic form can vanish only when \(g_0=2\) and
\(S=-V'\). Thus only
\(g\to2,\ s/n\to-1/2,\ v/(\eta n)\to1/2\) is possible.
There must be an active row since otherwise \(b_i=b\).
For such a row, the inequality \(q_M|_L\le0\) gives
\[
 P_j\ \ge\ \sum_t Z v_{jt}^2
               =s\sum_t b v_{jt}^2+o(n)\ \gg\ n
\]
by \eqref{eq:rs-dual}. But \eqref{eq:rs-active} and
\(r_0\le HZ^2=O(x\eta n^2)\) give \(P_j=o(n)\).
This proves the bounds for \(s,v\), and \eqref{eq:rs-p}
bounds \(p\).
\end{proof}

In particular a regular secant limit through \(a\) is
impossible. Use the movable prime of \(ma\) and
\(H^2\pi M\le2m\eta\). Since \(x_0>0\), the lemma contradicts
\eqref{eq:rs-div}.

\subsection{A different rational singular limit}

Suppose next \(x_0=0\) and \([b]\) is rational. The ray is
big on our sequence and a fixed multiple has a birational
system. If \(x\gg\eta\) in the sense \(x\ge c\eta\), take
its general movable prime \(M\). Then \(H^2\pi M=O(x\eta)\),
since \(H^2\pi b=\eta(x+B_i)+A_i\). The lemma gives
\(p,v\to0\) and \(s=O(1)\). The triples \((p,s,v)\)
are coordinates in the quotient by the fixed rational space
\(L\), hence lie in a discrete lattice. Thus \(p=v=0\)
eventually. Write \(M=s b+z\), \(z\in L\). Here \(s\ne0\)
since the Gram matrix on \(L\) is negative definite.
On a resolution of \(M\), \(a,b\) are mutually orthogonal
null classes and \(aM=s ab\ne0\). Thus \(bM\) is proportional
to \(aM\). Evaluation at \(d\) gives \(bM=0\) because
\(bdL=0\). But \(q_H\) is nonpositive on \(R_b\), by index
off \(b\). This contradicts \(HM^2>0\).

We will treat a rational singular limit of polar rank two
separately in Section~\ref{sec:rs-origin}. Assume here
\(\operatorname{rank}q_b\ge3\) and \(x=o(\eta)\).
Then \(R_b=\R b\oplus K\). Indeed \(q_b\) is
nondegenerate on \(\langle a,d\rangle\), with \(q_b(a,d)=1\)
and both diagonal entries zero. This plane is orthogonal to
\(L\) by \(aL=0\) and \(bdL=0\), and the remaining direction
\(b\) lies in the radical. The inactive labels are precisely
the residual primes for \(b\) by \eqref{eq:rs-K} and
Proposition~\ref{prop:dsbigres}. The transverse direction of
the ample limit at \(b\), modulo \(R_b\), is \(d\), since
the active part of \(u\) is \(o(\eta)\).
Choose the transverse complement for \(b\) inside the
limiting orthogonal space of the inactive labels and containing
\(d\). This is possible by the normalized row equations and
\(d\in C_\infty\). Apply the argument of
Theorem~\ref{thm:rb-high} to the system of \(b\). It gives
\(d^2\in\R bd\), since \(d\) is the limiting transverse
direction. This step uses only the degree and bend estimates,
the positive relation and Lemma~\ref{lem:projtest}. Pairing with
\(a\) now gives \(d^2=0\), since \(ad^2=0\) and \(abd=1\).

We record the consequence whenever \(d^2=0\) and \(bdL=0\).
The class \(d\) is future null since \(Had=1\).
In the decomposition of the movable prime in the system of
\(b\), the coordinates
\[
              p=bdM,\qquad s=adM,\qquad v=abM
\]
are all nonnegative. Write \(\alpha=H^2\pi b\) and
\(\beta=H^2\pi d\). Lemma~\ref{lem:rs-comparison} below with
\(y=1,\ z=\eta,\ c=d\) gives \(0<\alpha/\eta\asymp\beta\).
Here \(\beta\to0\) since \(H^2\to b^2=0\) and \(\pi d\) is bounded.
Thus from \(H^2Z\le m\alpha\) we get
\[
          0\le p\le m\alpha/(2\eta),\qquad
          0\le s\le m,\qquad 0\le v\le m\alpha/\beta .
\]
Here \(m\) absorbs the fixed denominator of the ray of \(b\).
Discreteness gives \(p=v=0\) and the same contradiction.

\begin{lemma}[Comparison for two null directions]\label{lem:rs-comparison}
Let \(b,c\) be square-zero vectors with \(abc=1,\ bcL=0\)
and write \(H=x a+y b+z c+u\) with \(u\in L\) and
\(x,y,z>0\). Then
\[
       yH^2\pi b\asymp zH^2\pi c\asymp
           xyz+\|y(\pi b-b)\|_{-H}^2+\|z(\pi c-c)\|_{-H}^2 ,
\]
where \(\|v\|_{-H}^2=-Hv^2\) on \(L\).
\end{lemma}
\begin{proof}
Put \(U=y(\pi b-b)\) and \(V'=z(\pi c-c)\) in \(L\), with
the inner product of \(-q_H\). Index off \(a\) applied
to \(y\pi b-z\pi c\) gives
\(\|U-V'\|_{-H}^2\le2xyz\).
By direct expansion,
\[
 yH^2\pi b=2xyz+2\|U\|_{-H}^2-\langle U,U-V'\rangle_{-H}.
\]
This is at least \(xyz+\|U\|_{-H}^2\) by the elementary
product inequality. Use the bound on the difference and
the symmetric expansion to conclude.
\end{proof}

\section{Secants not passing through the prescribed point}
\label{sec:rs-other}

Suppose \(D^2\ne0\). By Theorem~\ref{thm:dsreg} and the
definition of our sequence we can write \(D=b+c\) with
\(b,c\) independent real square-zero classes. The signs
are future by \(HD^2>0,\ H^2D>0\). If \(D^2 a=0\),
then \(a\in\R D+\ker q_D\) by \eqref{eq:dsT}. Write \(a=\alpha D+z\) with \(Dz=0\). Then
\(\alpha HD^2=HaD>0\), since at least one of \(b,c\)
is independent of the future null vector \(a\). Moreover
\(0=a^2=\alpha^2 D^2+z^2\), so \(\alpha D-z\) is
square-zero and independent of \(a\). The identity
\(D=(a+(\alpha D-z))/(2\alpha)\) reduces to
Section~\ref{sec:rs-incident}.

Otherwise \(abc>0\). Indeed \(a\) is big and \(H^2a>0\),
so the limit gives \(D^2a>0\). Rescale \(H,D,b,c\) by one
positive constant to arrange \(abc=1\), and put \(\ell=bc\).
The space \(V\) is the direct sum of
\(\langle a,b,c\rangle\) and \(L\), even before knowing the
values of \(\ell\) on \(L\).

\begin{lemma}\label{lem:rs-ell}
One has \(\ell L=0\).
\end{lemma}
\begin{proof}
Use the moving prime \(M\) of \(ma\). The class \(Z=\pi M\)
is unbounded in norm by \eqref{eq:rs-div}. On a subsequence
let \(Y\) be a unit limit of \(Z/\|Z\|\). Then
\[
             D^2Y=0,\qquad DY^2\ge0,\qquad DYL=0 .
\]
The first follows from \(0<H^2Z\le mH^2a\), the second from
\(HZ^2\ge HM^2>0\). Thus \(DY\in\R D^2\) by index on the
Lorentzian quotient of \(q_D\). If \(DY\ne0\), this gives
the claim immediately. If \(DY=0\), pairing with \(a\)
shows that the \(b,c\) coordinates of \(Y\) add to zero.
They are both nonnegative by \(acM,abM\ge0\) and \(aL=0\).
Thus \(Y\in C_\infty\cap R_a=\R a\), impossible since
\(D^2a>0\).
\end{proof}

\begin{lemma}\label{lem:rs-rational}
The open sector \(\R_{>0}b+\R_{>0}c\) contains a rational vector.
\end{lemma}
\begin{proof}
Now \(D^2L=0\) and \(Q=q_D|_L\le0\) by index on
\(\ker D^2\). Use the active indices and \(K\) from
\eqref{eq:rs-K}. The subspace
\[
 U=\bigcap_{j\in I}\ker(DF_j)
         =\langle a,b,c\rangle\oplus K
\]
is rational by the covering-curve assertion following
\eqref{eq:rs-K}. The equality uses \(bcL=0\).
The lines of \(b,c\) are algebraic by finiteness of the
singular locus. Every conjugate lies in \(U_\C\) and projects
modulo \(R_a\) to one of the two null axes, unless it lies
in \(R_{a,\C}\). This last alternative is impossible because
\(R_a\) is rational and neither original point belongs to it.
So a representative is \(b+t a+z\) or \(c+t a+z\) with
\(z\in K_\C\). In the first case testing its square on
\(b,c\) gives \(bz^2=0,\ 2t+cz^2=0\). Since \(Dz=0\),
we get \(t=0\), and the other case is identical.
Thus \(\ker\ell=\langle b,c\rangle+L\) is rational: its
complexification contains all conjugates of its generators.
Consequently \(W=U\cap\ker\ell=\langle b,c\rangle\oplus K\)
is rational.

In \(W\) take the rational subspace of vectors annihilating
\(K\) as full covectors. For \(v=s b+t c+z\) in it, \(z\in K\),
the equations \(vKb=vKc=0\) imply \(bzK=czK=0\).
Hence \(z^2|_K=0\) and \(z=0\) by \eqref{eq:rs-K}.
The subspace contains \(D\), so is either its line or the
whole plane. In either case the open sector contains a
rational vector.
\end{proof}

Both \(b\) and \(c\) are big by Corollary~\ref{cor:allbig}.
By Lemma~\ref{lem:rs-rational} we may therefore
fix a rational \(T=\sigma b+\tau c\) in the open sector and
take a movable prime \(M\) from a common birational multiple
\(mT\). Write \(H=x a+y b+z c+u\) as in
Lemma~\ref{lem:rs-comparison}. Here \(y,z\to1\) and
\(x=Hbc>0\). In
\[
                    \pi M=p a+s\pi b+t\pi c
\]
all three coefficients are nonnegative by Lemma~\ref{lem:rs-ell}
and the null-vector test on \(M\). We have
\[
 p H^2a+s H^2\pi b+tH^2\pi c
    \le m(\sigma H^2\pi b+\tau H^2\pi c).
\]
Since \(H^2a\to2\), the comparison bounds all three
coefficients. This contradicts \eqref{eq:rs-div}, excluding
every regular limit.

\section{A singular limit at a rational rank-two point}
\label{sec:rs-origin}

Here we prove that the limit cannot be the line of \(a\).
The argument applies also to any other rational singular
point of polar rank two by changing the initial choice of \(a\).
The orientation and scale argument in
Section~\ref{sec:rb-graph} gives, after rescaling,
\[
          H=a+\epsilon B_i+u,\qquad u\in L,\quad
          \|u\|=O(\epsilon^{2/3}),\qquad B_i\to B\ne0
\]
in a fixed transverse complement inside \(C_\infty\).
Indeed if the ample limit has the opposite sign, repeat the
calculation with that sign: a transverse timelike vector
pairing positively with \(B\) then puts the limiting sign
in the future cone for \(q_H\), contradicting bigness of
the other sign. The quotient cubic and the negative sign
on \(L\) are independent of this choice.
For each nonresidual prime \(E\) of \(ma\) write
\[
           Z=\pi E=p a+\pi X,\qquad l=\|X\|.
\]
The pairs \((p,X)\) and the vectors \(X\) separately lie in
fixed lattices modulo \(L\) and \(R_a\), respectively. In
particular \(l\) is bounded away from zero. The proof of
Theorem~\ref{thm:rb-plane} excludes timelike \(B\) and
shows that every limit of \(X/l\) lies on one of the two
null axes. Here we need to determine which axis occurs.
Use null vectors \(b,d\) in this complement for \(q_a\),
with \(b\) on the ray of \(B\) and \(abd=1\), and write
\[
 H=a+y b+\eta d+u,\qquad y\to0^+,\quad 0<\eta=o(y),
 \qquad X=s b+v d .
\]
At this stage \(b^2,d^2\) need not vanish as full covectors.

We exclude the \(d\)-axis. Put \(b_i=\pi b,\ d_i=\pi d\),
\(A_i=Hb_i^2,\ B_i'=Hb_i d_i\to1,\ C_i'=Hd_i^2\to0\).
Index off \(a\) at \(b_i-(\eta/y)d_i\) gives
\(A_i y/\eta\le2B_i'-(\eta/y)C_i'\).
Also \(H(\pi H)^2>0\), so \(4+2B_i'+A_i y/\eta+
(\eta/y)C_i'>0\). Thus \(A_i=O(\eta/y)\).
The degree equation \(0<H^2Z\le2my\eta\) becomes
\[
 2p=O(1)-(1+B_i'+A_i y/\eta)s/y
             -(1+B_i'+C_i'\eta/y)v/\eta .
\]
If \(s=o(|v|)\), then \(p\sim-v/\eta\) and
\[
      HZ^2=-(2+o(1))yv^2/\eta .
\]
Here \(|v|\) is bounded below. The covering curve
\(\gamma\) on \(E\) has
\[
       |\gamma(a)|\le16|HaE|/(-HE^2)
                 =O(\eta/|v|).
\]
As \(a\) is integral, \(\gamma(a)=0\). The nonzero null
restriction of \(a\) is proportional to the covering class
by surface index, so the full integral functional
\(\gamma\) is proportional to \(aE=s ab+v ad\).
It follows that \(|\gamma(b_i)|\) is bounded below since
\(\|\gamma\|\) is and \(aE b_i=v\).
But \(HE b_i=HZ b_i=O(|v|)\),
\(E b_i^2\ge Z b_i^2\ge-O(|v|)\), and \(H^2E\le2my\eta\).
Lemma~\ref{lem:as-bend} bounds \(|\gamma(b_i)|\) by
\(O(\eta/(y|v|))\), a contradiction.

Both opposite directions on the \(b\)-axis now occur, since
\(\sum X=0\). The reflected tests in
Theorem~\ref{thm:rb-plane} give
\((p/l)q_a(X/l,X/l)\to0\) on both sequences. Hence the
discarded \(a\)-term vanishes in the auxiliary projection test.
As at the end of the proof of Theorem~\ref{thm:rb-plane},
the two signs give \(b(\pi_h b)^2=0\) for every ample \(h\)
on one retained model. Lemma~\ref{lem:rb-eq} gives \(bL=0\),
and \(b^3=0\) on the transverse plane then gives \(b^2\in\R ab\).

First replace \(b\) by \(b-(c/2)a\) if \(b^2=c ab\).
With this new \(b\), also replace \(d\) by
\(d-(bd^2/2)a\). This preserves \(abd=1\) and \(ad^2=0\),
and gives \(bd^2=0\), since \(a^2=0\).
Both replacements lie in \(C_\infty\) and induce the same
basis modulo \(R_a\), so the lower bound on \(l\) is unchanged.
The coefficient of \(a\) in \(H\) is now \(1+O(y+\eta)>0\).
Divide by it and retain the symbols \(H,y,\eta,u\).
Then \(b^2=0,\ bL=0,\ b_i=b,\ A_i=0\) and
\(B_i'=Hbd_i=Hbd=1\).
For the movable member \(M\) of \(ma\) the same expansion
as \eqref{eq:rs-z}, with the coefficient \(y\) restored,
gives
\[
 0<HZ^2\le 2m(\eta |s|+y|v|)
               -c_0(\eta s^2/y+yv^2/\eta)
\]
for a uniform \(c_0>0\). In fact with \(e_0=H^2Z/(2y\eta)\)
one has \(0<e_0\le m\) and
\[
 HZ^2=2e_0(\eta s+yv)
       -2\eta s^2/y-2yv^2/\eta-(2+C_i'\eta/y)sv .
\]
Here \(C_i'=Hd_i^2=o(1)\). The last three terms are
uniformly negative definite in the two variables
\(\sqrt{\eta/y}\,s,\sqrt{y/\eta}\,v\). This forces \(|s|=O(y),\ |v|=O(\eta)\),
contradicting the positive lower bound on \(l\).

\section{Quadratic conjugates and the conclusion}
\label{sec:rs-galois}

It remains to exclude \(H\to b\) for an irrational singular
line distinct from \([a]\). Use \(K,I\) of \eqref{eq:rs-K}
at \(D=b\). In particular \(bK=0\).
We need the complex version of one observation there.
If \(z\in K_\C\) satisfies \(z^2|_K=0\), then \(z=0\).
For a real vector we already proved this. Otherwise take
independent real and imaginary parts \(u,v\) after excluding
real lines. Each inactive polar is scalar on the plane
in this basis, since \(F_j u^2=F_j v^2,\ F_j uv=0\).
The scalar is nonpositive by surface index. Active polars
are nonpositive on \(K\), contradicting the existence of
a combination positive definite on \(L\).

\begin{lemma}\label{lem:rs-conjugates}
The projective point \([b]\) has degree two over \(\mathbb Q\).
Writing \(c\) for a representative of its other conjugate,
we can normalize \(abc=1\). Then
\[
       bcL=0,\qquad cK=0,\qquad \ell=bc\ \text{is rational}.
\]
\end{lemma}
\begin{proof}
Every conjugate \(b'\) satisfies \(b F_j b'=0\), because
\(bF_j\) is zero or proportional to a rational functional
and \(bF_j b=0\). Since \(R_a\) is rational and \(b\notin R_a\),
every conjugate has nonzero image in \(V_\C/(R_a)_\C\).
The images are on the two null axes of the rank-two form.
For a point on the axis of \(b\), first rescale its lift to
write \(b'=b+t a+z\) with \(z\in L_\C\). Then
\(bF_jz=0\) for every \(j\), hence \(z\in K_\C\)
by \eqref{eq:rs-K}.
Restricting \((b')^2=0\) to \(K\) now gives \(z^2|_K=0\);
hence \(z=0\) and \(t=0\). There is at most one conjugate
on the other axis as well, by mapping one of any two
such conjugates back to \([b]\). This uses that the two
axes form a Galois invariant set. All points in question
are algebraic. Irrationality now gives exactly two and
both are real. The equations on \(K\) are rational,
so conjugating \(bK=0\) gives \(cK=0\). The initial
orthogonality \(bF_jc=0\) gives \(bcL=0\).
Finally the product covector is projectively rational
because conjugation exchanges the two lines. Normalization
at the rational vector \(a\) gives rationality itself.
\end{proof}

Rescale \(H\) by a factor tending to one and write
\[
 H=x a+b+\eta c+u,\qquad
 E=p a+s b+v c+z,\qquad u,z\in L ,
\]
where \(E\) runs through all nonresidual primes of \(ma\).
Here \(H^2a=2\eta>0\), so \(Hab=\eta,\ Hac=1\)
put \(b,c\) in the future cone and \(x=Hbc>0\).
Both \(x,\eta\) tend to zero. In particular \(p=bcE\)
has bounded denominator, \(s=acE,\ v=abE\).
Neither \(s\) nor \(v\) is zero: their projective functionals
are conjugate, and simultaneous vanishing would give \(aE=0\).
We will use
\begin{equation}\label{eq:rs-integer}
                    2sv=aE^2\in\Z\setminus\{0\}.
\end{equation}
The restrictions \(b|_K,c|_K\) in the sense of mixed
products vanish. As in \eqref{eq:rs-delta}, for
\(b_i=\pi b,\ c_i=\pi c\) we have
\[
     \|b_i-b\|+\|c_i-c\|=O(\sqrt{x\eta}).
\]
Indeed \(b u^2>-2x\eta\) bounds the active part of \(u\),
and both sets of normalized projection equations have
zero right sides on the inactive rows.
Consequently, with \(\alpha=H^2 b_i,\ \beta=H^2 c_i\),
\begin{align}
       &Hb_i^2,\ Hc_i^2=O(x\eta),\quad
           Hb_i c_i=x+O(x\eta),\nonumber\\
       &0<\alpha\asymp x\eta,\qquad
           \beta=2x+O(x\eta),\nonumber\\
       &0< H^2 Z=2\eta p+\alpha s+\beta v\le2m\eta,
                                                  \label{eq:rs-quaddegree}\\
       &HZ^2=2p(\eta s+v)+2xsv+O(x\eta l^2),\qquad
                  l=|s|+|v| .\label{eq:rs-quadsquare}
\end{align}
Use Lemma~\ref{lem:rs-comparison} and expand, observing
that all products of two of \(b,c\) with \(L\) vanish.
The quantity \(l\) is bounded away from zero.

\begin{lemma}\label{lem:rs-negative-v}
Assume the active set is nonempty. No sequence of the indicated primes has \(v\le-c_0 l\)
for a fixed \(c_0>0\).
\end{lemma}
\begin{proof}
Such a sequence has \(p>0\) by \eqref{eq:rs-quaddegree},
so \(p\gg1\) by discreteness. Also \(x l=O(\eta p)\).
Thus \eqref{eq:rs-quadsquare} gives
\(-HZ^2\ge c_1 p l\). Since \(\|HZ\|=O(p+l)\), the bend
estimate of Lemma~\ref{lem:rs-bend} gives
\[
        p l+r_0\le C(p+l),\qquad
        \|\gamma|_\Pi\|\le C .
\]
The second inequality uses \(-HE^2\ge c_1 p l+r_0\).
Pass to a fixed nonzero restriction. Both \(b,c\) belong
to \(\Pi\) since \(b_i,c_i\in\Pi\) converge to them and
this fixed finite-dimensional subspace is closed.

If \(p\to\infty\), the bend estimate at \(a\) gives
\(|\gamma(a)|\le16|\eta s+v|/(-HE^2)=O(1/p)\).
Thus \(\gamma(a)=0\). Surface index makes the covering
functional proportional to \(aE\). On \(b_i,c_i\) this
last functional has values \(v,s\), with \(|v|\gg l\).
In particular \(\gamma(b_i)\) cannot tend to zero:
the full integral functional is nonzero and
\(\|aE\|=O(l)\).

In fact \(\gamma(b_i)\to0\) in all cases. Indeed
\[
 HE b_i=HZ b_i=O(\eta p+x l),\qquad
 E b_i^2\ge Z b_i^2\ge -C l ,
\]
since \(ab_i^2=0\). Use Lemma~\ref{lem:as-bend} with
\(H^2 E\le2m\eta\) and \(-HE^2\gg p l\). This excludes
unbounded \(p\). For bounded \(p\), the fixed restriction
therefore kills \(b\), and also \(c\) by rationality and
conjugacy. But \(E(b+c)^2=2p>0\), and a nonzero covering
class of nonnegative square on the resolved prime cannot
be orthogonal to this positive-square restriction.
\end{proof}

\begin{lemma}\label{lem:rs-negative-s}
Assume the active set is nonempty. There is no sequence with \(s/l\to-1\) and \(v/l\to0\).
\end{lemma}
\begin{proof}
Here \(l\to\infty\) by \eqref{eq:rs-integer} and \(s<0\).
The degree equation gives
\[
        p=O(1+x l)-(1+O(\eta))xv/\eta .
\]
If \(|p|\ge c l\) on a subsequence, then \(pv<0\)
and \(\eta|p|\asymp x|v|\). Thus
\(\eta l/|v|=O(xl/|p|)=o(1)\), and
\(x\eta l^2/|pv|=O(x^2l^2/p^2)=o(1)\). Consequently
\[
 HaE=(1+o(1))v,\qquad HZ^2=(2+o(1))pv
\]
by \eqref{eq:rs-quadsquare}. Put \(N=-HE^2\ge-HZ^2\gg|pv|\).
Lemma~\ref{lem:as-bend} gives \(|\gamma(a)|\le16|HaE|/N
=O(1/|p|)\). Thus \(\gamma(a)=0\) by integrality. As in
Lemma~\ref{lem:rs-negative-v}, surface index gives
\(\gamma=t\,aE\) with \(|t|\gg1/l\), since the nonzero
functional is integral and \(\|aE\|=O(l)\). Now
\[
 l^{-2}\ll |v|/l\ll\gamma(H)\le8H^2E/N
         \ll \eta/|pv|\ll x/p^2=o(l^{-2}),
\]
where we used \eqref{eq:rs-integer} and \(H^2E\le2m\eta\).
This contradiction proves \(p=o(l)\).
It follows that \(HZ^2=o(l^2)\). By
Lemma~\ref{lem:rs-bend}, \(r_0=o(l^2)\).
If an active row exists, \eqref{eq:rs-dual} gives
\[
              P_j\ge\sum_t Z v_{jt}^2\gg l ,
\]
contrary to \eqref{eq:rs-active}.

\end{proof}

If \(I\ne\varnothing\), these two lemmas finish the argument.
Indeed the nonzero pairs \((s,v)\) sum to zero with
multiplicities. Normalize each pair by \(l\), take a positive
relation by compactness and Carath\'eodory, and pass to limits.
Every limiting second coordinate is nonnegative, hence is zero
in the relation. Every remaining first coordinate must be
positive, an impossibility.

\subsection{The direct summand and changes of marking}

If \(I=\varnothing\), then \(a,b,c\) annihilate \(L\).
The space \(W=\langle a,b,c\rangle\) is rational, as is the plane
\(\langle b,c\rangle\), and the full cubic is the direct sum of
\(6p s v\) and the cubic on \(L\). The complementary projection
\(\pi\) is independent of \(H\). We explain the boundedness
argument here without assuming that changes of marking fix
the second Chern pairing.

\smallskip\noindent
\emph{Balancing conjugate coordinates.}
We record the unit argument for this pair and for a later
three-axis case. Let two or three independent real lines
form one Galois orbit, and suppose that the cubic depends on
their coordinates only through their product in a splitting
with rational complement.
Their span is rational. Choose a nonzero rational vector in
it. All its components are nonzero by transitivity.
Multiplying the components by the corresponding embeddings
of an element of the totally real field of definition of one
line gives a rational vector by Galois invariance. This
identifies the rational span with the field, by injectivity
and equality of dimensions.

Totally positive units have norm one, so their action, extended
by the identity on the complement, preserves the cubic.
A finite-index subgroup preserves the marked lattice. Indeed
let \(\Gamma\) be the direct sum of the ring of integers and
a full lattice on the complement. Choose \(N\ge1\) with
\(N\Gamma\subset\Lambda\subset N^{-1}\Gamma\) and take
the kernel of the action on \(N^{-1}\Gamma/N\Gamma\).
Dirichlet's unit theorem \cite[Theorem~5.9]{MilneANT} implies
that the logarithms of this finite-index subgroup form a full
lattice in the hyperplane of coordinate sum zero.
Subtracting the mean of the logarithms of the positive
coordinates and translating into a bounded fundamental domain
makes the coordinates comparable with fixed constants.
We transport all numerical classes and cones by the same
change of marking on each model.

Return to the pair of axes and take the movable prime of \(ma\). Its projected coordinates
\(p,s,v\) are nonnegative, and \(2sv\ge1\) by
\eqref{eq:rs-integer}. Hence
\[
                x(\eta s+v)\le m\eta,\qquad x=O(\sqrt\eta).
\]
Balance the coefficients \(1,\eta\) on the axes of
\(b,c\) and rescale by \(1/\sqrt\eta\). The projected ample
classes have the form
\[
     H'=X a+Y b+T c,\qquad X=O(1),\quad Y,T\asymp1,
                  \qquad YT=1.
\]
They are big and nef by Section~\ref{sec:as-surface}.
On the segment towards the actual ample class choose ample
\(H\) as close to \(H'\) as desired, so that \(H-H'\to0\).
Both have the same projection. A limit with \(X\to X_0>0\)
has cube \(6X_0>0\), contrary to Lemma~\ref{lem:rs-change}.

Otherwise \(X\to0\) and the limit is regular, with square
\(2bc\). The rays of \(b,c\) remain big, since the unit action
preserves both positive rays. Take a fixed rational vector in
their open sector and let \(M\) be the movable prime of a
common birational multiple. In
\(\pi M=p a+s b+v c\) all coefficients are nonnegative by
the null-vector test on \(M\). Since the system has degree
\(O(X)\) against \(H^2\),
\[
                0<2p+2X(Ts+Yv)=H^2\pi M=O(X).
\]
This bounds the projection, contradicting \eqref{eq:rs-div}
and the observation following it.

\begin{proof}[Conclusion of Theorem~\ref{thm:rs-main}]
Any limit is regular or singular. Theorem~\ref{thm:dsreg}
and Sections~\ref{sec:rs-incident}--\ref{sec:rs-other}
exclude regular limits. For singular limits use
Section~\ref{sec:rs-origin} at any rational point of polar
rank two, Section~\ref{sec:rs-incident} at any other rational
point, and the present section for irrational points.
Polar rank one cannot occur with another real singular point
by Proposition~\ref{prop:sgrankone}. This exhausts the cases.
\end{proof}

\section{Galois orbits of real rank-two singular points}
\label{sec:rs-orbit}

We now remove the rationality hypothesis for cubics with
several real singular points.

\begin{theorem}\label{thm:rs-real}
Fix the marked data of rank at
least three. Suppose that there are at least two distinct
real projective singular points and at least one of them has
polar rank two. Then the collection is projectively bounded
after forgetting the markings.
\end{theorem}

Take an escaping sequence outside the fibered locus.
By Corollary~\ref{cor:allbig} there are finitely many real
singular lines, with big representatives after extraction.
By Theorem~\ref{thm:rs-main} we may assume that no rank-two
singular point is rational. Choose one such real point,
algebraic by isolation. Take its projective Galois orbit,
with representatives \(a_i\) and \(a_1=a\) real and big.
Let \(W=W(a)\) be its rational span. For any rational ample
\(J\) on one retained model, \(q_J|_W\) is nondegenerate
Lorentzian. Indeed a degenerate restriction would have a
rational radical line containing every real null vector of
\(W\), contrary to irrationality of \([a]\).

By Proposition~\ref{prop:dsbigres} we have
\(R_a=\R a\oplus L_a\), where the residual primes span \(L_a\).
Their rationality gives \(WL_a=0\), so \(W\cap L_a=0\) by
nondegeneracy of \(q_J|_W\). Since \(\dim L_a=r-3\) and the
ray is irrational, \(2\le\dim W\le3\).

If \(\dim W=2\), the two null lines of \(q_J|_W\) are real and
contain the entire projective orbit. It is therefore a real
quadratic pair.

If \(\dim W=3\), then \(V=W\oplus L_a\) is a rational splitting
of the cubic. Choose three independent orbit vectors as a basis
of \(W_\C\). Their squares vanish, so the restriction of the
cubic is \(c_0 x_1x_2x_3\), with \(c_0\ne0\) by nondegeneracy
of \(q_J|_W\). Its only projective singular points are the three
axes, which therefore form the entire orbit. Since \(q_J|_{L_a}\)
is negative definite and \(WL_a=0\), every real square-zero
line lies in \(W\). At least two axes are real by hypothesis,
so complex conjugation fixes the third as well.

\section{Balancing the conjugate directions}
\label{sec:rs-balance}

Use the unit argument of Section~\ref{sec:rs-galois} for the
two remaining cases of Theorem~\ref{thm:rs-real}.

\subsection{Three conjugate axes}

Suppose first that \(\dim W=3\) and denote the axes by \([e_i]\). Write
\(H=\sum x_i e_i+u\), \(u\) in the rational complementary
summand. Orient each axis by \(H\), passing to a subsequence
with fixed signs. For \(i\ne j\) one has \(He_i e_j>0\).
In particular \(e_1e_2e_3>0\) since \(H^2e_i>0\),
and \(x_i>0\); normalize the triple product to one.
Balance the coordinates and rescale so that
\(x_1x_2x_3=1\). The \(x_i\) are now bounded above and below.
The complement is negative definite for \(q_H\) for every
such marking since the three-space contains a positive vector.
Thus \(-6<u^3\le0\). If \(\|u\|\) diverges, a unit limit
\(w\) has \(q_w\le0\) on the complement and \(w^3=0\).
Then \(w^2\) vanishes on the complement, hence everywhere,
impossible by negative definiteness for \(q_J\) there.
So \(H\) has a subsequential limit with all three coordinates
nonzero. Its square is nonzero and it lies on no line joining
two real singular points, contrary to Lemma~\ref{lem:rs-change}.

\subsection{The quadratic pair and the residual lattice}

For the quadratic pair take both generators \(a,b\) in
their big orientations. Choose \(a\) over the quadratic
field and \(b\) equal to its conjugate up to sign, so
\(ab\) is a nonzero rational covector. Set
\[
                       L=R_a\cap R_b .
\]
Each residual prime for \(a\) lies in \(L\) by rationality.
There are \(r-3\) independent such primes, by
Proposition~\ref{prop:dsbigres}. Also \(a\notin R_b\).
It follows that \(L\) is rational of dimension \(r-3\)
and \(R_a=\R a\oplus L,\ R_b=\R b\oplus L\).
Its cubic is smooth by Theorem~\ref{thm:dsres}.
Take a rational \(d_0\) with \(abd_0=1\), and put
\[
             d=d_0-\tfrac12(bd_0^2)a-\tfrac12(ad_0^2)b .
\]
Then \(d\) is rational, \(abd=1,\ ad^2=bd^2=0\).
The full cubic is
\begin{equation}\label{eq:rs-pair}
             (x a+y b+t d+u)^3=6xyt+(t d+u)^3,
                 \qquad u\in L .
\end{equation}
The singular locus is finite over \(\C\) by the projection
calculation in Proposition~\ref{prop:lg-local}, which only
uses smoothness of the restricted cubic for this conclusion.

Since \(a\) is irrational, Section~\ref{sec:rb-start} identifies
\(L\cap\Lambda\) with the residual lattice. By
Theorem~\ref{thm:lg-finite}(3) the residual primes for \(a\)
therefore belong to a fixed finite subset of \(L\cap\Lambda\).
Fix the residual list after extraction. The projection bounds,
the active-row analysis and the tests on movable primes in
Section~\ref{sec:rs-main} use only \(aL=0\), the fixed
residual primes and the positive combination. The unit action
on the two axes fixes \(L,d\), so preserves this list
and \eqref{eq:rs-pair}. It preserves the oriented rays.
Write \(H=x a+y b+t d+u\). We have \(t=Hab>0\),
\(2yt=H^2a>0,\ 2xt=H^2b>0\).
After balancing and rescaling assume
\[
             x\asymp y,\qquad \max(x,y,t)=1.
\]
The vector \(u\) is bounded: otherwise a unit limit of
\(u/\|u\|\) has nonpositive polar on \(L\) and nonnegative
cube by \(H^3>0\), contrary to smoothness on \(L\).
Take a limit \(D\). We distinguish three possibilities.

\subsection{The three possible limits}

\emph{All three coefficients stay positive in the limit.}
Then \(D^2\ne0\). Testing the square on \(a,b\) in
\eqref{eq:rs-pair} shows that any singular vector either
has \(t=0\) or has \(x=y=0\). In the former case smoothness
on \(L\) gives \(u=0\) and then \(xy=0\).
Thus any secant of singular points has at least one of
its three coordinates zero. This contradicts
Lemma~\ref{lem:rs-change}.

\emph{The coefficient \(t\) tends to zero.}
Here \(x,y\asymp1\) and \(u\to0\), by the same nonpositive
polar argument on \(L\) at the limit. Choose a fixed rational
\(T=\sigma a+\tau b\), \(\sigma,\tau>0\).
It is big since the positive rays of \(a,b\) remain big.
Take a movable prime \(M\) from the common
birational system \(mT\). Put \(d_i=\pi d,\ C_i=Hd_i^2=O(1)\).
In \(Z=\pi M=p a+s b+v d_i\) one has \(v=abM\ge0\).
Since \(\pi a=a,\ \pi b=b\), we have
\begin{align*}
  0<H^2Z&=2t(yp+xs)+(2xy+t C_i)v\le mH^2T=O(t),\\
  0<HZ^2&=2tps+2v(yp+xs)+C_i v^2 .
\end{align*}
If \(n=|p|+|s|+v/t\to\infty\), take limits
\((P,S,V')\) of \((p,s,v/t)/n\). Dividing by \(2tn\)
and \(2tn^2\), respectively, gives, with \(x,y\) now their
positive limits,
\[
 yP+xS=-xyV',\qquad PS\ge xy(V')^2 .
\]
But \(4xyPS\le(yP+xS)^2\), forcing \(V'=P=S=0\).
Thus \(Z\) stays bounded. By \eqref{eq:rs-basic}, so does
\(\|HM\|\), contrary to Lemma~\ref{lem:rs-change} since
\(D^2=2(\lim xy)ab\ne0\).

\emph{Both \(x,y\) tend to zero.}
Now \(t=1\) eventually and \(D=d+u_0\).
The form \(q_D\) is hyperbolic on \(\langle a,b\rangle\),
and \(D\) is orthogonal to that plane since \(D^2a=D^2b=0\).
As its positive index is at most one and \(D^3\ge0\),
we obtain \(D^2=0\).

In fact \(D\) is rational. Apply \eqref{eq:rs-K} with
\(Q=q_D|_L\le0\); in particular \(DK=0\).
The point is algebraic by finiteness, normalized by \(abD=1\).
Every conjugate has the form \(D'=d+u_0'\) with \(u_0'\in L_\C\).
For each residual label, \(DF_j\) is zero or spans a rational
line, so \(DF_jD'=0\). Hence \(z=D'-D\) lies in \(K_\C\).
The equation \((D')^2=0\) gives \(z^2=0\).
By the complex argument at the start of
Section~\ref{sec:rs-galois}, this implies \(z=0\).
Thus every conjugate fixes \(D\).

Write \(H=D+x a+y b+w\), with \(w\in L,\ w\to0\).
The relation \(HaD=y>0\) makes \(D\) future null, so
\[
             0<H^2D=2xy+Dw^2 .
\]
By \eqref{eq:rs-K} the active part of \(w\) is
\(O(\sqrt{xy})\). As in \eqref{eq:rs-delta} the normalized
projection equations have zero right sides on inactive rows,
and \(\delta=\pi D-D=O(\sqrt{xy})\).
Since \(\pi H=\pi D+x a+y b\) and \(aL=bL=0\),
\[
                H^2\pi D=2xy-H\delta^2\asymp xy .
\]
The rational ray of \(D\) is big since the marking changes
preserve the bigness of all future singular rays.
Take a movable prime \(M\)
of a common birational system \(mD\). In
\(\pi M=p\pi D+s a+v b\), the coordinates are
\(abM,bDM,aDM\), respectively, so are nonnegative.
From \(H^2\pi M\le mH^2\pi D\) we obtain
\[
            0\le p\le m,\qquad s=O(x),\qquad v=O(y).
\]
The coordinates are in a discrete lattice modulo the fixed
rational subspace \(L\). Thus \(s=v=0\) eventually, \(p>0\),
and \(M=pD+z\) with \(z\in L\). On the resolved prime
the classes \(a,b\) span a hyperbolic plane since \(abM=p\).
The null restriction of \(D\) is orthogonal to this plane,
hence numerically trivial. Thus \(DM=0\), contradicting
\(HM^2>0\) by index off \(D\) for \(q_H\).

This exhausts the limits and proves Theorem~\ref{thm:rs-real}.

\section{Common residual primes and bounded projections}\label{sec:rs-higher}

Take an escaping sequence as in Corollary~\ref{cor:allbig}.
We work with finitely many prescribed big real singular rays.
Assume that there are at least two such rays. Their polars
are indefinite: the other endpoint is a nonradical null vector
since two independent real square-zero vectors cannot be
orthogonal for an ample polar.

\begin{lemma}\label{lem:fixedres}
After extraction each ray admits a fixed list of residual prime
classes \(F_j\), spanning a rational space \(L_a\) with
\(R_a=\R a\oplus L_a\). This also holds for a single irrational
big ray on a sequence with fixed lattice and cubic, without
any escape hypothesis.
\end{lemma}
\begin{proof}
For a rational ray take its primitive generator in the big
orientation. Use Theorem~\ref{thm:lg-finite} and \eqref{eq:lg-lift}
with test vectors of both signs. For an irrational ray the
residual primes lie in the fixed rational complement
\(L_a=\operatorname{span}_{\R}(R_a\cap\Lambda)\) by
Section~\ref{sec:rb-start}. Its lattice maps isomorphically to
the residual lattice, so Theorem~\ref{thm:lg-finite}(3) applies
to the primes themselves. In both cases fix the list by
extraction. The positive combination required for the projection
test is supplied by Lemma~\ref{lem:rb-open}.
\end{proof}

For an irrational projective point it will be useful to write
\[
 L(a)=\bigcap_{w\in W(a)}R_w
     =\operatorname{span}_{\R}(R_a\cap\Lambda).
\]
Indeed the intersection is rational and a rational \(x\) with
\(xa=0\) annihilates the rational span \(W(a)\).
At a big irrational point the preceding proof identifies \(L(a)\)
with \(L_a\). Thus \(W(a)L_a=0\), and conjugating the splitting
gives \(R_z=\C z\oplus L(a)_{\C}\) over \(\C\) at every conjugate.

\subsection{The common subspace}
Let \(D=a+b\) be a regular limit of ample classes with distinct
square-zero endpoints in their big orientations. Put
\(K=R_a\cap R_b\). Both lists have been fixed.
For \(L_a\) apply \eqref{eq:rs-K}, since \(D^2 L_a=0\)
and \(q_D|_{L_a}\le0\). That proof needs only the residual
basis and the positive combination, in any rank.
The inactive labels are exactly the common primes, since
\(DF=bF\) for a residual prime of \(a\). They span \(K\):
indeed for \(z=\lambda a+u\in K,\ u\in L_a\), we have
\(Du^2=bz^2=0\). Thus \(u\) is in the inactive span and
\(bu=0\), forcing \(\lambda=0\). The reverse inclusion is
immediate. The same argument applies to \(L_b\).

By Lemma~\ref{prop:rb-graph} the orthogonal projections along
the common list spanning \(K\) and along any sublist are
uniformly bounded.

\section{The projection argument on a real secant}\label{sec:sgregular}
Suppose \(A^2\ne0\) and the conclusions of
Theorem~\ref{thm:av-tangent} hold. Put \(R=\ker q_A\).
Away from real secants, Lemma~\ref{lem:localsquare} gives
\begin{align}
 \xi\in R_\C,\quad \xi^2=0&\ \Longrightarrow\ \xi=0,
 \label{eq:sgR}\\
 v\in R,\quad v^2\in\R A^2&\ \Longrightarrow\ v=0 .
 \label{eq:sgA}
\end{align}
On a real secant the second implication fails in general.
We record exactly what is needed to reach the equality
formula \eqref{eq:ct-projection}. Assume \eqref{eq:sgR},
assume \eqref{eq:sgA} only for rank-two null directions in
\(R\), and assume that the lines eligible for the second
list are algebraic. These
conditions pass to the remaining rational direct summand,
since all discarded factors annihilate it. In particular
polar rank is preserved for vectors of that summand.

For two listed directions in \(R\), \eqref{eq:sgR} makes
their squares linearly independent by the binary square test.
For a pair involving \(A\), use the restricted \eqref{eq:sgA}.
This is precisely the independence used in
Section~\ref{sec:pair-tests}. The single test \(B_u\)
there suffices for both Lemma~\ref{lem:fx-diverge} and
Lemma~\ref{lem:fx-transverse}. The arithmetic argument uses
only algebraicity of each listed line in \(W/L\).
In Lemmas~\ref{lem:fx-deep} and~\ref{lem:ct-space} the
intersection \(\R A^2\cap\R u_a^2=0\) for \(u_a\ne A\)
again follows from the restricted test. Thus we may choose
a maximal pair as in Section~\ref{sec:maxlists} and use
everything through Lemma~\ref{lem:ct-equality}.
The subsequent use of \eqref{eq:listedtest} requires
care when \(A\) is listed. The next section treats the cases where a complex
square root might produce a real singular point.

\section{The excess radical on a real secant}
\label{sec:lat-iter}

\begin{theorem}[A presentation with minimal radical]\label{thm:lat-excess}
Take an escaping sequence outside the
fibered collection as in Corollary~\ref{cor:allbig}. Suppose
every real projective singular point has polar rank at least
three. Let unit ample classes tend to \(A\) with \(A^2\ne0\).
Then some presentation \(A=a+b\) by independent real
square-zero vectors satisfies
\[
       \ker q_A=\R(a-b)\oplus (R_a\cap R_b).
\]
\end{theorem}

By Proposition~\ref{prop:ac-bounded} the least norm of an
integral movable birational class tends to infinity.
Theorem~\ref{thm:dsreg} supplies a presentation. In any
presentation, \(a-b\) and \(K_{ab}=R_a\cap R_b\) lie in
\(R=\ker q_A\), and \(a-b\notin K_{ab}\) since \(2ab=A^2\ne0\).
Suppose for a contradiction that
\begin{equation}\label{eq:lat-excess}
                 R\supsetneqq\R(a-b)\oplus K_{ab}
\end{equation}
for every presentation. Put \(\lambda=A^2\), \(J=\ker\lambda\)
and \(T=\R A\oplus R\). By Section~\ref{sec:ac-maximum},
\(H\lambda,H^2A>0\), \(q_H|_R<0\) and \(q_A|_J\le0\) on a tail,
where \(H=H_i\). The null vectors \(a,b\) for \(q_H\) pair
positively and have future sum. Both are therefore future and
big by Corollary~\ref{cor:allbig}, so \(A\) is big. There are
only finitely many presentations, since the two lines determine
their summands. Their polars are indefinite since \(ab\ne0\).
As in Section~\ref{sec:rs-higher}, fix the residual prime
classes at all endpoints by one extraction. We do not
assume that the endpoints are rational.

\subsection{Square tests and common primes}

There is no nonzero square-zero vector in \(R_\C\), and every
square-zero line in \(T_\C\) is real. In a nonreal
line choose a representative \(x+\sqrt{-1}y\) with \(y\in R\)
and \(x,y\) independent real vectors. Then
\(xy=0,\ x^2=y^2=\theta\), with \(H\theta<0\).
Surface index on their plane gives \(\theta(E)\le0\) on
every prime. But \(\theta(A)=0\) contradicts bigness of \(A\).
A real square-zero vector in \(R\) is excluded by negativity.

If \(p\in R,\ p^2=-\lambda\), put
\[
 a=(A+p)/2,\quad b=(A-p)/2,\quad K=K_{ab}=R\cap\ker q_p .
\]
Then
\begin{equation}\label{eq:lat-common}
  \{w\in R:pw\in\R\lambda\}=\R p+K,\qquad
        k\in K,\ k^2|_K=0\ \Longrightarrow\ k=0 .
\end{equation}
The first equality follows by subtracting a multiple of \(p\).
For the second assertion use the common primes of
Section~\ref{sec:rs-higher}. In \(R_a=\R a\oplus L_a\),
the inactive primes of \eqref{eq:rs-K} with \(D=A\) span
\(K\). If \(k^2|_K=0\), then \(Fk^2=0\) on these primes,
and \(Fk^2\le0\) on the active ones by index off \(A\), since
\(FA^2=0\), \(FA\ne0\) and \(Ak=0\). A combination with
positive definite polar on \(L_a\) forces \(k=0\).

We use the direct removals of Section~\ref{sec:fx-iterate}.
Each discarded summand is annihilated by \(A\) and is
negative definite for the original ample form. The component
of a real square-zero vector in such a summand has zero
square, so vanishes. Thus all endpoints belong to the
remaining summand \(W\) and all discarded factors lie in
every \(K_{ab}\). Both sides of \eqref{eq:lat-excess} lose
the same factors. Since these factors annihilate \(W\),
the square tests and \eqref{eq:lat-common} persist there.
From now on intersect \(R,J,T,K\) with \(W\) unless we
explicitly work on the original space.

\subsection{The maximal pair and the equality cases}

We apply Sections~\ref{sec:fx-iterate}--\ref{sec:fx-sum}
with the tests of Section~\ref{sec:sgregular}. The complex
square test on \(R\) gives \eqref{eq:sgR}. For the restricted
version of \eqref{eq:sgA}, suppose \(u\in R\) has polar rank
two and \(0\ne u^2\in\R\lambda\). Testing on \(H\) allows a
rescaling to \(p^2=-\lambda\). The nonradical null vector
\(p\) gives \(q_p|_J=0\), whence \(pR\subset\R\lambda\),
contrary to \eqref{eq:lat-common} and \eqref{eq:lat-excess}.

Lemma~\ref{lem:squareimage} supplies finitely many algebraic
square lines for the rank-two null directions with nonzero
square. Take any rank-two null vector \(u\in T\) with
\(u^2\ne0\) and let \([\theta]=[u^2]\). The space
\(P_\theta\) of that lemma lies in \(T\). If it had
dimension at least two, the square map on a complex two-plane
in it would be a scalar binary quadratic times \(\theta\).
Its projective zero would be real by the square test on
\(T_\C\). Its polar vanishes on \(\ker\theta\times\ker\theta\)
and has rank at most two, also in the original space because
all discarded factors annihilate \(W\). This contradicts the
rank hypothesis. Thus every candidate line is algebraic,
independently of the lists. For any admissible pair its
listed lines remain algebraic in the rational quotient \(W/L\),
where they are nonzero by \(L\subset B\) and \(B\cap U=0\).

Here \(L\) is the span of the fixed list, \(C\) the limiting
orthogonal space, \(U=\langle u_j\rangle\) the span of the
listed rank-two directions, \(B=\bigcap_j\ker q_{u_j}\),
and \(\theta_j=u_j^2\). The entries apart from a possible
\(A\) belong to \(R\). Their squares are pairwise independent
by the complex square test in \(R\), and each is independent
of \(\lambda\) by the restricted test above. Thus the tests
on one or two directions in Section~\ref{sec:sgregular}
give norm divergence and the transverse limits for every
admissible pair.

\begin{lemma}[Fixed support at a big limit]\label{lem:lat-support}
The support configuration of Section~\ref{sec:fx-cover}
is impossible on the remaining summand.
\end{lemma}
\begin{proof}
The support is contained in \(R\). Thus \eqref{eq:sgR}
verifies \eqref{eq:support-test}. Since \(v^3=0\) and
\(Hv^2<0\), the rank of \(q_v\) is at least two. Hence
Lemmas~\ref{thm:fx-exclude} and~\ref{thm:fx-fixed-null} give
a nonzero covector \(-v^2\) nonnegative on the effective cone
of each late original model. But \(Av=0\) and \(A\) is big,
a contradiction.
\end{proof}

Choose a maximal pair as in Section~\ref{sec:maxlists}.
Lemma~\ref{lem:fx-diverge} and normalization give a relation
\(\sum b_\nu y_\nu=0\) with
\(b_\nu>0,\ y_\nu\in B\cap C\cap J\) and
\(\|y_\nu\bmod(L+U)\|=1\). Let \(T_0\) be the span of
the ordinary terms and \(S=(T_0+\R A)\cap R\).
Lemma~\ref{lem:fx-total} gives \(T_0\subset Z_*\).
Maximality now excludes the first alternative of
Lemma~\ref{lem:ct-pivot}, so the argument through
Lemma~\ref{lem:ct-equality} applies.
For each term write \(I_\nu,\mathcal J_\nu\) for the large
and finite positive shifts of Section~\ref{sec:fx-sum}, and
\(r_\nu=z_\nu-\sum_{j\in\mathcal J_\nu}c_j f_j\).
For divergent terms \(y_\nu\in R,\ z_\nu=y_\nu\),
\(\psi_\nu=\theta_j\) at the dominant index.
For ordinary terms \(z_\nu=y_\nu+\sum t_j u_j\).
If \(Ay_\nu\ne0\), then \(z_\nu=y_\nu,\ \psi_\nu=Ay_\nu\).
In all cases \(y_\nu S\) has dimension at most one.
Whenever \(\psi_\nu\) kills \(L\),
\begin{equation}\label{eq:lat-equality}
 y_\nu S\subset\R\psi_\nu,\qquad
                   f_j S=0\quad(j\in I_\nu\cup\mathcal J_\nu).
\end{equation}
These are \eqref{eq:ct-S} and Lemma~\ref{lem:ct-equality}.

Fix a presentation and put \(K=K_{ab}\). For a collection
of terms suppose all their shifts belong to \(K\) and their
\(\psi_\nu\) kill \(K\). Let \(D\) be the union of the index
sets \(I_\nu\cup\mathcal J_\nu\) for these terms. For
\(w\in\bigcap_\nu\ker\psi_\nu\) we can use the \emph{same}
projection in \eqref{eq:ct-shift} for all of them, since
\(L_D\subset K\). Thus
\begin{equation}\label{eq:lat-correct}
      w'=\Pi_D w\in w+K,\qquad z_\nu(w')^2\le0
             \quad\text{for every selected term}.
\end{equation}
For a weighted sum \(Z\) of the \(z_\nu\) with \(ZK=0\),
we have \(Zw^2=Z(w')^2\). The space \(K\) here is the
common kernel at the endpoints, whereas the subspace of
\eqref{eq:ct-sub} may vary with \(\nu\).

For an ordinary term with \(Ay=0\), any \(t_j\ne0\) gives
\(\psi\parallel\theta_j\) and \(y^2\parallel\theta_j\).
Indeed, as in the last calculation of
Lemma~\ref{lem:ct-elimination}, \(ru_j=t_j\theta_j\)
kills the subspace of nonpositivity and \(L_I\), so is
proportional to \(\psi\). Then \(\psi(L)=0\) and we use
\eqref{eq:lat-equality} at \(y\in S\). If \(u_j\in R\), this
contradicts the complex square test in \(R\) since \(yu_j=0\).
Thus only \(t_A\) can be nonzero, and only when \(A\) is listed.

\begin{lemma}[Sign of the ordinary terms]\label{lem:lat-sign}
Suppose \(p\in S\), \(p^2=-\lambda\) and \(q_p|_J\le0\) is
nonzero. Every ordinary term \(y\) with \(Ay=0\) lies in
\(K=R\cap\ker q_p\) or on the positive ray of \(p\).
\end{lemma}
\begin{proof}
If \(yp\ne0\), then \(yp=c y^2\) for some \(c\ne0\), since
\(p,y\in S\), \(y^2\ne0\) and \(\dim yS\le1\). Evaluating
at \(p\) gives \(py^2=0\) because \(p^2y=0\). Semidefiniteness
on \(J\) gives \(py\in\R\lambda\), so \(y=\gamma p+k\) with
\(k\in K\) by \eqref{eq:lat-common}. As \(y^2\parallel\lambda\)
we obtain \(k^2|_K=0\), hence \(k=0\).

Suppose \(\gamma<0\). For an unbounded label, \(\psi\)
kills \(L\). The same holds for a fixed label with \(z\ne y\)
by the preceding calculation. Then \eqref{eq:lat-equality}
at \(p\) gives \(\psi\parallel\lambda\) and puts all shifts
in \(K\). For every \(w\in J\), \eqref{eq:lat-correct} gives
\(yw^2=z(w')^2\le0\), since \(yK=0\) and a possible
\(t_A A\) has zero polar on \(J\) when \(A\) is listed.
This contradicts the sign of \(q_p|_J\).
For a fixed label with \(z=y\), the positive lift \(v=Ny\)
has \(v^3=0\), \(v^2(L)=0\) and \(q_v|_{\ker v^2}\ge0\).
Lemma~\ref{lem:ct-pivot} and \(y\in C\) give the row vanishings.
These are precisely the inputs for the support construction in
the proof of Lemma~\ref{lem:ct-fixed}. There the opposite label
supplied the three conditions on \(v\) just verified here.
The resulting support contradicts Lemma~\ref{lem:lat-support}.
\end{proof}

\subsection{Polar rank at least three at the regular limit}

Here \(A\) is unlisted. The first calculation in
Lemma~\ref{lem:ct-elimination} excludes divergent terms.
Their weighted sum lies in \(B\cap R\), its square is in
the span of the listed squares, and the complex square test
takes place entirely in \(R_\C\). Once the sum is zero the
same argument applies to its individual terms.
An ordinary term \(y\)
with \(Ay\ne0\) and bounded quotient norm has \(HAy>0\)
at all sufficiently late indices by Lemma~\ref{lem:outside}.
For unbounded quotient norm the bend argument in
Lemma~\ref{lem:ct-elimination} gives
\(y=\alpha A+p_0,\ p_0\in R,\ \alpha\ne0\).

Suppose \(\alpha<0\) for one such term. Here \(p_0\in S\)
and \(\psi=\alpha\lambda\) kills \(L\).
If \(p_0=0\), correct any \(w\in J\) with \(Aw^2<0\) along
the shifts in \(R\), as in \eqref{eq:lat-correct} with \(R\)
in place of \(K\), contradicting \(\alpha<0\).
By \eqref{eq:lat-equality}, \(p_0^2\in\R\lambda\), and
negativity on \(R\) gives \(p_0=c p,\ c>0,\ p^2=-\lambda\).
Use the presentation defined by this signed \(p\in S\).
All shifts for terms with \(Ay_\nu\ne0\) lie in \(K\) by
\eqref{eq:lat-equality}, since \(Ay_\nu\) kills \(L\).
Thus \eqref{eq:lat-correct} gives
\begin{equation}\label{eq:lat-negative}
                 q_p|_J\le(-\alpha/c)\,q_A|_J\le0.
\end{equation}

This restriction is nonzero since \(q_A|_J\) has a negative
direction. Apply Lemma~\ref{lem:lat-sign}. Let \(k_0\)
be the weighted sum of the terms in \(K\), using the weights
of the positive relation. Thus \(k_0\in S\cap K\).
Multiply the relation by \(k_0\) and restrict to \(K\).
Multiples of \(p\) contribute zero. For \(Ay_\nu\ne0\),
\eqref{eq:lat-equality} gives \(y_\nu k_0\in\R Ay_\nu\),
which kills \(K\). Hence \(k_0^2|_K=0\), so \(k_0=0\)
by \eqref{eq:lat-common}.

Choose \(u\in R\setminus(\R p+K)\) by \eqref{eq:lat-excess}.
Then \(pu^2<0\), since equality in \eqref{eq:lat-negative}
would give \(pu|_J=0\) and thus \(pu\in\R\lambda\),
contrary to \eqref{eq:lat-common}. As \(Au=0\), correct \(u\)
simultaneously for all terms with \(Ay_\nu\ne0\), obtaining
\(u'\in u+K\) as in \eqref{eq:lat-correct}. Their values
\(y_\nu(u')^2\) are nonpositive and the selected term gives
\(cp(u')^2=cpu^2<0\). The positive multiples of \(p\) also
give negative values and the terms in \(K\) sum to zero.
This contradicts the positive relation.

We have excluded \(\alpha<0\). Pairing with \(HA\) at one
late index leaves only terms in \(R\). The observation
before Lemma~\ref{lem:lat-sign} gives \(z=y\), since \(A\)
is unlisted.

\subsection{Rank two at the regular limit}

We now have \(A\) on the list, \(B\subset R\),
\(J=\R A\oplus R,\ q_A|_J=0,\ S=T_0\).
The rank here refers to the polar at the regular point \(A\).

\begin{lemma}\label{lem:lat-list}
For every \(p\in R\) with \(p^2=-\lambda\), no listed
entry other than \(A\) belongs to \(K=R\cap\ker q_p\).
\end{lemma}
\begin{proof}
Work first in the original space. Since \(L_a\subset J\)
and \(q_A|_J=0\), all its rows are inactive in
\eqref{eq:rs-K}. Hence \(L_a=K\) in the original space.
For each common residual prime \(F\), extend its dual
coordinate on \(K\) to the whole space by
\(\delta_F(z)=\sum_t z v_{Ft}^2\), \(v_{Ft}\in K\),
as in \eqref{eq:rb-dual}. For an original prime \(G\) outside
this residual list, \(aG\ne0\), so \(q_G|_K\le0\) by
index off \(a\). Thus \(\delta_F(G)\le0\), and this
inequality also holds for every other residual prime.

Suppose an entry \(u\ne A\) belongs to \(K\).
For each \(F\) with \(uF\ne0\), test the two approximations to
\(u,-u\) in Section~\ref{sec:fx-iterate} by \(\delta_F\).
The underlying original primes have unbounded images in
\(W\), so eventually avoid the fixed residual list. All
corrections are nonnegative sums of original primes annihilated
by \(u\). Indeed a direct removal adds only removed labels,
which are annihilated by the remaining space. A lift along
the fixed list adds projected labels killed by \(u\) since
\(uL=0\), and their original classes differ from them only
in the removed summands. Hence none of the corrections
can use \(F\). Both signs give \(\delta_F(u)=0\).
Consequently \(u\) is a combination of the common primes
it annihilates, contrary to \(u^2\ne0\).
\end{proof}

Set \(D=\sum_{\rm divergent}b_\nu y_\nu\in S\).
Suppose \(D\ne0\). At \(d=D\) formula \eqref{eq:lat-equality}
gives \(y_\nu D=\kappa_\nu\theta_{j(\nu)}\) for each
divergent term, with its dominant index \(j(\nu)\).
Summing, put \(c_j=\sum_{j(\nu)=j}b_\nu\kappa_\nu\), so
\(D^2=\sum c_j\theta_j\). We must have \(c_A\ne0\),
since otherwise \(D+\sum_{j\ne A}\sqrt{-c_j}\,u_j\)
is a nonzero square-zero vector in \(R_\C\). Here
\(D\in B\) and \(B\cap U=0\). The square-zero vector
\[
              D+\sqrt{-c_A}\,A+\sum_{j\ne A}\sqrt{-c_j}\,u_j
\]
lies on a real line by the test on \(T_\C\). Independence and
the coefficient one on \(D\) show that all the square roots
are real. Write \(t=\sqrt{-c_A}>0,\ \zeta_j=\sqrt{-c_j}\)
and put
\[
        p=t^{-1}\Bigl(D+\sum_{j\ne A}\zeta_j u_j\Bigr),
               \qquad p^2=-\lambda.
\]

Suppose \(\zeta_j\ne0\) for some \(j\ne A\). In the original
space let \(\widetilde K\) be the sum of \(K\) and the discarded
summands. Then \(\widetilde K=L_a\) as in the proof of
Lemma~\ref{lem:lat-list}. Since \(pu_j=(\zeta_j/t)\theta_j\)
and \(p\widetilde K=0\), we have \(\theta_j(\widetilde K)=0\).
Thus for each common prime \(F\) we have \(Fu_j^2=0\) and
\(Fu_j\widetilde K=0\) by the two-factor expression for \(q_{u_j}\).
The form \(q_F\) has a positive direction in \(\widetilde K\)
by the proof of Lemma~\ref{lem:rb-open}, so index gives \(Fu_j=0\).
Consequently \(Ku_j=0\). Choose a divergent
term at \(j\) with \(\kappa_\nu\ne0\). Then
\[
 k=y_\nu-(\kappa_\nu/\zeta_j)u_j\in R,\qquad
 pk=0,\qquad u_j k=-(\kappa_\nu/\zeta_j)\theta_j\ne0 ,
\]
contradicting \(k\in K\). We conclude \(D=tp\).
Now \(p\in B\). Each listed entry other than \(A\)
would lie in \(K\), contrary to Lemma~\ref{lem:lat-list}.
Thus \(A\) is the sole listed entry.
Every divergent term has \(\psi=\lambda\). Its shifts
lie in \(K\) by \eqref{eq:lat-equality} at \(p\).
Apply \eqref{eq:lat-correct} simultaneously to all these
terms for any \(w\in J\). Since \(DK=0\) this gives
\(q_p|_J\le0\). This restriction is nonzero, for otherwise
\(q_{A+p}|_J=0\) gives polar rank at most two at the singular
point \([A+p]\), even in the original space since the discarded
summands annihilate \(A+p\). By Lemma~\ref{lem:lat-sign} the ordinary
terms lie in \(K\) or are positive multiples of \(p\).
Their weighted sum cannot be \(-D=-tp\) modulo \(K\).
Thus \(D=0\).

If divergent terms occur, they give a separate
positive relation. As in Lemma~\ref{lem:ct-elimination}
we have equality in \eqref{eq:ct-eq} on \(B\cap C\) for
each such term. Taking \(d=y\) gives
\(y^2\parallel\theta_j\) at the dominant index and \(y f=0\)
for every shift. Only \(j=A\) is possible by the square
test in \(R_\C\) and \(yu_j=0\). Rescale \(y\) positively
to \(p^2=-\lambda\), separately for each term. Its shifts
lie in the corresponding \(K\), so the individual test
\eqref{eq:lat-correct} gives \(q_y|_J\le0\), nonzero by
the polar rank at \([A+p]\). Summing contradicts the
separate relation.

Only ordinary terms remain. If some \(t_j\ne0\), then
\(j=A\) and \(y^2\parallel\psi\parallel\lambda\) by the
calculation before Lemma~\ref{lem:lat-sign}. A positive
rescaling of \(y\) gives \(p\in S\) with \(p^2=-\lambda\).
By \eqref{eq:lat-equality} its shifts lie in \(K\), so
\eqref{eq:lat-correct} gives \(q_p|_J\le0\) as before,
again nonzero. Lemma~\ref{lem:lat-sign} contradicts the
relation modulo \(K\), since \(y\) itself is on the positive
ray of \(p\). Hence \(z=y\) also in rank two.

\begin{proof}[Conclusion of Theorem~\ref{thm:lat-excess}]
In both ranks, maximality excludes the first enlargement.
All retained terms are ordinary, \(T_0\subset R\), and \(z=y\).
The binary test of Lemma~\ref{lem:ct-pairs} takes place in
\(R_\C\), so \eqref{eq:sgR} suffices. It yields opposite
limits \(u,-u\) with \(u^2\ne0\). A fixed member is excluded
by the support construction of Lemma~\ref{lem:ct-fixed}
and Lemma~\ref{lem:lat-support}. For the two unbounded labels
the rest of Lemma~\ref{lem:ct-pairs} gives \(u^3=0\),
\(u^2(L)=0\) and both polar signs. Thus
Lemma~\ref{lem:ct-adjoin} contradicts maximality without
using the stronger square test on \(T_\C\).
Thus \eqref{eq:lat-excess} cannot hold for every presentation.
\end{proof}

\section{A common integral system at an irrational big limit}
\label{sec:lat-orbit}

\begin{proposition}\label{lem:lat-orb-big}
Suppose an escaping sequence has ample classes \(H_i\to a\)
with \(a\) big, \([a]\) irrational, \(a^2=0\) and
\(\operatorname{rank}q_a\ge3\). Take the ample classes rational
up to positive rescaling. After extraction the residual list
is fixed with span \(L\), and a fixed integral class gives
birational complete systems on all remaining models.
\end{proposition}
\begin{proof}
Fix the list by Lemma~\ref{lem:fixedres}. The singular point
is irrational, so this step uses no second real point.
Use the notation in the proof of Lemma~\ref{lem:projtest}
through \eqref{eq:pr-scale}, before any assumption on a prime sum.
Choose \(d\in C\) with \(ad^2>0,\ aBd>0\).
For any nonzero closed movable \(M\), \(Z=\pi_iM=M+P\)
with \(P\ge0\) supported on the list, \(HZ^2\ge HM^2\ge0\)
and \(H^2Z>0\). Moreover \(q_Z|_{C_i}\le q_M|_{C_i}\)
has positive index at most one. For the last fact use
\eqref{eq:av-flop} on big movable classes, then add arbitrarily
small ample classes and pass to the limit. Let \(\mathcal P\) be the compact set of cluster points of
\(Z/\|Z\|\) as the index tends to infinity and \(M\) varies.
Every \(p\in\mathcal P\) lies in \(C\) and satisfies
\(ap^2\ge0\), \(adp\ge0\). For the second sign,
\(Hd^2,H^2d>0\) on the tail, hence \(HdZ\ge0\) by index
for \(q_H\). Since \(d\) is timelike modulo \(R_a\), equality
\(adp=0\) forces \(p\in C\cap R_a=\R a\).
The negative ray is excluded by the projection test's index
argument. Near the positive ray \(d^2p>0\). On the compact
complement of such a neighbourhood in \(\mathcal P\),
\(adp\) has a positive minimum if this complement is nonempty.
It follows that for one sufficiently large \(k\)
\[
       \inf_{p\in\mathcal P}(d+ka)^2p>0 .
\]
Half this lower bound works on all sufficiently late unit
vectors, also after a sufficiently small perturbation of
\(d+ka\). Otherwise take a violating convergent subsequence.

Choose a rational \(D\) in one fixed late \(C_j\) in this
neighbourhood, still with \(aBD>0\). This is possible because
\(C_j\) is rational and \(\pi_j(d+ka)\to d+ka\).
Testing on that one model gives \(F_lD^2\le0\) for every
fixed label. On every sufficiently late model we obtain
\[
           D^2M=D^2Z-D^2P\ge D^2Z>0,\qquad
           H^2D/(2\epsilon)\longrightarrow aBD>0 .
\]
Lemma~\ref{lem:sgbig} gives bigness. Clear the denominator
and apply \cite[Corollary 1.4]{Birkar} to obtain one integral
class with birational complete systems.
\end{proof}

\section{Integral projections for real endpoints}
\label{sec:lat-real}

\begin{theorem}\label{thm:lat-generalpencil}
Take an escaping sequence with fixed
marked data outside the fibered collection, and ample classes
\(H_i\) rational up to rescaling. Suppose there are several
real projective singular points, all of polar rank at least three.
\begin{enumerate}
\item A regular ample limit \(H_i\to A\), \(A^2\ne0\), is impossible.
\item Let \(H_i\to a\) with \(a^2=0\), \(a\ne0\). Suppose
\(R_a=\R a\oplus L\), where \(L\) has a fixed basis of prime
classes \(F_j\) accounting for all primes annihilated by \(a\).
Assume the restricted cubic on \(L\) has no nonzero real critical
vector and a positive combination of the \(F_j\) has positive
definite polar there. Allow \(L=0\). For any common
birational complete systems of a fixed integral class,
the sums of the norms of the images of their prime components
in \(V/L\), counted with multiplicities in general members,
are bounded.
\end{enumerate}
\end{theorem}

\begin{proof}
By Corollary~\ref{cor:allbig} the real singular set is finite
and all its future representatives are big on a tail.
We first reduce both assertions to the same configuration.

\smallskip\noindent
\emph{Choice of endpoints.}
At a regular limit normalize the ample classes to unit length.
Theorem~\ref{thm:lat-excess} gives a presentation \(A=a+b\)
by independent real square-zero vectors with
\[
       R_A=\R(a-b)\oplus K,\qquad K=R_a\cap R_b .
\]
Both endpoints are future for \(q_H\), since
\(2Hab=HA^2>0\) and \(H^2A>0\) eventually by
Theorem~\ref{thm:av-tangent}.
By Section~\ref{sec:rs-higher} the common residual primes
have fixed classes spanning \(K\) after extraction. Use the
common integral big class of Theorem~\ref{thm:av-tangent}
and take a fixed multiple \(D_0\) giving birational systems
by \cite[Corollary 1.4]{Birkar}. For the general movable
member \(M\), \(H^2M\le H^2D_0=O(1)\). Its projection along
\(K\) must diverge in norm by \eqref{eq:rs-div}. Indeed a
bounded projection would bound \(r_0\) by \(HM^2>0\), hence
\(\|HM\|\) by the first two estimates of \eqref{eq:rs-basic}
on this common sublist.

At a singular limit suppose the sums in (2) are unbounded.
Use the prescribed class \(D_0\) and apply
Lemma~\ref{lem:projtest} on a divergent subsequence.
In the notation of its proof, \eqref{eq:pr-scale} holds,
\(BL=0\) and \(B^2=c\,aB\). Take \(b=B-ca/2\), so \(b^2=0\),
\(ab=aB\ne0\) and \(bL=0\). Since \(R_a=\R a\oplus L\), we have
\(K=R_a\cap R_b=L\).

In either case \(K\) is rational. The restricted cubic on \(K\)
has no nonzero real critical vector, by the hypotheses of (2)
at a singular limit and the observation following \eqref{eq:rs-K}
at a regular limit. The orthogonal projections \(\pi=\pi_i\)
along \(K\) for \(q_H\), \(H=H_i\), are uniformly bounded,
as are those along all sublists by Lemma~\ref{prop:rb-graph}.
They fix \(a,b\).
Pass to \(\pi_i\to\pi_\infty\) and put \(C_i=\operatorname{im}\pi_i\).

\smallskip\noindent
\emph{Coordinates and projection.}
Start with \(abd=1\) and replace \(d\) by
\(d-\tfrac12(bd^2)a-\tfrac12(ad^2)b\). Then \(ad^2=bd^2=0\).
Choose a complement \(N\)
of \(K\) in \(\ker(ab)\cap\ker(ad)\cap\ker(bd)\). Thus
\[
 V=\langle a,b,d\rangle\oplus N\oplus K,\qquad
 H=xa+yb+\eta d+X+u,\quad X\in N,\quad u\in K .
\]
The plane \(\langle b,d\rangle\) is hyperbolic for \(q_a\),
orthogonal to \(N\), and \(\R a+K\subset R_a\).
Thus \(N\ne0\) by the rank hypothesis. We have \(x\to1\).
At a regular limit \(y\to1,\ \eta=Hab>0\), and \(q_A|_N<0\)
since the radical of the nonpositive restriction to \(\ker A^2\)
is \(\R A+R_A=\langle a,b\rangle\oplus K\).
At a singular limit \(q_a|_N<0\) by Lemma~\ref{lem:scale} and
\(R_a=\R a\oplus K\). The transverse limit gives
\(y/\epsilon\to1,\ \eta=o(y),\ X=o(y)\).
Then \(H^2a=2y\eta+aX^2>0\) forces \(\eta>0\), so \(b\) is future.

Take a general member of each system of class \(D_0\).
Write each nonzero projected prime as
\[
           Z=\pi E=ta+sb+v\pi d+\pi z=E+P,\qquad z\in N.
\]
Here \(P\) is a nonnegative combination of common primes,
\(v=abE\), and \(0<H^2E\le H^2Z\le H^2\pi D_0=O(1)\).
For \(w\in C_i\),
we have \(Zw^2\le Ew^2\). The coordinates \(t,s,v,z\) are
coordinates modulo the fixed rational \(K\), and their norm
is uniformly comparable with \(\|Z\|\). Bounded classes
modulo \(K\) can be fixed by lattice discreteness, even when
the original primes vary by unbounded elements of \(K\).

\smallskip\noindent
\emph{Discrete curve tests.}
Use the rational subspace
\[
             \Pi=\sum_i C_i,\qquad C_i=K^{\perp_{q_{H_i}}}.
\]
It contains \(a,b\). Choose a rational basis \(w_l\) from
the union. For \(Z=\pi_i E=E+P\) we have \(Ew_l^2\ge Zw_l^2\)
since the correction primes are fixed. Write \(r_0=-HP^2\).
As \(q_H|_K\to0\), bounded projections give
\(\|HP\|=o(1)\sqrt{r_0}\). For \(m=-HE^2>0\) the covering
curve of Lemma~\ref{lem:as-bend} satisfies
\begin{equation}\label{eq:lat-cover}
 m\|\gamma|_\Pi\|
 \le C\bigl(\|HZ\|+o(1)\sqrt{r_0}
                  +\sqrt{H^2E\,\|Z\|}\bigr).
\end{equation}
The restriction is integral on the induced lattice and
is nonzero. Indeed \(\pi_iH\in C_i\subset\Pi\) is \(H\)
plus a nonnegative combination of residual primes, by
the inverse Gram matrix sign. None is \(E\). The curve
moves in a covering family on \(E\), so it pairs nonnegatively
with each correction and positively with \(H\). Thus
\(\gamma(\pi_iH)>0\).
The error coefficient in the middle term is uniform. Indeed
\(HPw=HP(w-\pi_i w)\), and \(q_H|_K\to0\) with bounded
projections, so Cauchy--Schwarz gives the stated little-oh
bound. For the last term use
\(Ew_l^2\ge Zw_l^2\ge-C_l\|Z\|\). Each test was chosen
on a model where it is orthogonal to \(K\). The labels
are fixed, so the resulting signs hold on every model.
Since the nonzero restrictions belong to a fixed lattice,
their norms are bounded below. Using \(m=-HZ^2+r_0\)
and absorbing the square root of \(r_0\) gives
\(-HZ^2\le C(1+\|Z\|)\). If \(m\le0\) the
upper bound is immediate.

\smallskip\noindent
\emph{The first positive relation.}
The sum of projected norms with multiplicities diverges
in both cases. Divide the identity
\(\sum_E m_{iE} Z=\pi_iD_0\) by this sum. The resulting
convex combinations of unit vectors tend to zero.
Apply Carath\'eodory's theorem to this normalized sum on
each model. Extract the selected terms, at most \(1+\dim V\),
and their coefficients simultaneously. Discard terms of
zero limiting weight. All remaining labels occur together
at every retained index.

At the singular limit \(H^2/(2y)\to ab\) by \eqref{eq:pr-scale}
and the choice of \(b\), since \(y/\epsilon\to1\).
At the regular limit \(H^2/2\to ab\).
In either case
\[
 \lim_i H_i^2 Z_i/(2y_i\|Z_i\|)=ab\,Y
           \quad\text{if }Z_i/\|Z_i\|\to Y,
\]
so \(abY\ge0\) by positivity of the individual degrees.
Since the selected limits form a positive relation, \(abY=0\)
for each of them. This argument only gives equality for
terms of positive limiting weight. For such terms the bend
estimate forces every unbounded term into the plane. Indeed
its limiting square against the ample limit is nonnegative,
and the form is strictly negative on the transverse space
once the last coordinate is zero.
For a bounded nonplane term fix \(G\bmod K\) by
discreteness. Taking \(D=a\) or \(D=A\), respectively,
we have \(DG\ne0,\ D^2G=0\). By Lemma~\ref{lem:null-sign},
\(HDG>0\) eventually, since the correction primes have
nonpositive polar on \(C_i\). This test kills \(K\) and
works at one common late index for the finite selected list.

Every plane term \(ta+sb\), bounded or unbounded, satisfies
\[
                  (tq_a+sq_b)|_N\le0 .
\]
Indeed the limiting form on the limiting projected space
has positive index at most one, and one of \(a,b\) is a
nonradical null vector with orthogonal hyperplane \(\ker(ab)\)
there. More explicitly, \(q_Z|_{C_i}\le q_E|_{C_i}\)
gives the index bound after normalization and passage to
the limit. Project \(N\) by \(\pi_\infty\) into that hyperplane
and use \(aK=bK=0\). The same sign holds for an actual
projected class in the plane, using \(\pi_i\) in place of
\(\pi_\infty\).

\smallskip\noindent
\emph{Endpoint order and transverse metric.}
In the regular case use \(-q_A|_N\) first and write
\(-q_a=T,\ -q_b=I-T\) on \(N\). Evaluate the relation at \(HA\)
for one common late index. Each nonplane term contributes
strictly positively, while \(HA(ta+sb)=\eta(t+s)\).
If no plane term has \(t+s<0\), only plane terms with
\(t+s=0\) remain. Both signs of \(a-b\) occur, forcing
\(T=I/2\) by the plane inequality. We call this the equal
case. Otherwise take a negative-sum term with \(t>s\),
interchanging endpoints if needed. All eigenvalues of \(T\)
are at least \(-s/(t-s)>1/2\). This change of coordinates
preserves \(K\), the prime list and the chosen system.

We can now use \(-q_a|_N\) as inner product in both cases.
Write \(q_b|_N=-S\) for a self-adjoint operator. In the regular
case the spectrum lies in \((-1,1)\) except in the equal case
\(S=I\). In the singular case the spectrum is unrestricted.
Every plane term satisfies
\begin{equation}\label{eq:lat-plane}
                t+\mu s\ge0\qquad(\mu\in\operatorname{Spec}S).
\end{equation}
We have \(|X|^2=O(y\eta)\), already clear at a singular limit.
At a regular limit use
\[
 H^3=6xy\eta-3\langle(xI+yS)X,X\rangle+(\eta d+X+u)^3 .
\]
If \(\|u\|/(\eta+|X|)\to\infty\), a unit limit of \(u\)
has nonpositive polar on \(K\) by \(q_H|_K<0\), hence strictly
negative cube by the critical-vector test on \(K\). Otherwise
the last term is \(O((\eta+|X|)^3)\). These alternatives
prove the estimate by extraction.

Outside the equal case there is a plane term with \(s<0\).
Indeed at a singular limit the same test with \(Ha\) gives
\(Ha(ta+sb)=\eta s\) and is strictly positive on every nonplane
term. If all \(s\ge0\) on the plane, only multiples \(ta\)
remain, with \(t>0\) by \eqref{eq:lat-plane}, which is impossible.
Write \(k=t/(-s)\ge\mu_+=\max\operatorname{Spec}S\) for
the chosen term. In the regular case take the negative-sum
term above, so \(k<1\). This term must be unbounded. Indeed
\[
 H^2b-kH^2a
   =2(x-ky)\eta+\langle(kI-S)X,X\rangle\gg\eta .
\]
If this were a bounded term, the quotient class would
be fixed, with exactly \(v=z=0\) and \(t/(-s)=k\). The
display would force \(H^2Z<0\). Here and below the notation
for a plane term refers to its limiting coordinates, except
when the coordinates are explicitly taken before passage
to the limit. The same lower bound persists on replacing \(k\) by \(k+o(1)\),
since \(H^2a=O(y\eta)\).

\smallskip\noindent
\emph{Fixed groups.}
Each nonplane term has a fixed representative modulo \(K\),
say \(f=t_fa+s_fb+z_f\). On its original prime \(G\) the
mutually orthogonal null classes \(a,b\) satisfy
\(bG=\rho aG\), since \(aG\ne0\). Hence \(Sz_f=\rho z_f\)
and \(t_f=\rho s_f\). Zero eigenvalues are allowed. Group by
\(\rho\), absorbing all fixed normalizations in the weights.
The transverse components sum to zero in each group separately.
The group sum is \(s'(\rho a+b)\) with \(s'>0\) by the late
degree test above, using \(1+\rho>0\) in the regular case.
This equality holds also for the projected group on every
late model, by linearity. For \(0\ne w\in N\) with
\(Sw=\mu w,\ \mu\ne\rho\), we have
\(aG(\pi w)=-\langle z_f,w\rangle=0\).
Thus \((\pi G)(\pi w)^2\le G(\pi w)^2\le0\) by surface index.
Summing over the group gives
\[
       -s'(\rho+\mu)|w|^2\le0,\qquad\text{so }\rho+\mu\ge0 .
\]

For a nonplane group member \(G\), \(m\ge c_0+r_0\)
with \(c_0>0\) by the strictly negative limiting projected
square. Thus \(\gamma|_\Pi\) ranges over a finite set.
Since \(aK=0,\ abG=0\), the null test gives
\(m|\gamma(a)|\le16|HaG|\to0\), hence \(\gamma(a)=0\)
exactly. On the resolved prime the covering class is a
positive multiple of the nonzero null restriction of \(a\),
by index and \(HaG>0\). The latter follows at a regular limit
from \(bG=\rho aG,\ 1+\rho>0\). Thus \(aG\) is a positive
multiple of an integral curve functional on the full space,
nonnegative on every other prime. This multiple can be fixed
by using the primitive integral generator of the fixed
oriented line. For one group write
\(\sum_j b_j[G_j]=s'[\rho a+b]\) modulo
\(K\), with its fixed quotient classes and positive limiting
weights, where \(s'>0\). Write \(aG_j=c_j\gamma_j^0\) with
\(c_j>0\) and primitive integral \(\gamma_j^0\) in the covering
orientation. For a selected unbounded term \(E\), distinct
from these bounded classes modulo \(K\),
\[
 s' v(E)=\sum_j b_j c_j\gamma_j^0(E),
                     \qquad \gamma_j^0(E)\in\Z_{\ge0}.
\]
This is exact because \(aK=0\). Thus \(v\ge0\) and
\(0\le aG_jE\le C v\) for every group member. Every nonzero
\(v\) here is at least \(\min_j b_jc_j/s'\).

\smallskip\noindent
\emph{The selected sequence.}
Return to actual coordinates \(s=-n,\ n\to+\infty,\ t/n\to k\),
\(|z|+|v|=o(n)\). If \(v=0\), the null pair gives
\(Sz=-(t/n)z\). Otherwise for every \(w\in\operatorname{im}\pi\)
the hyperbolic plane on the resolved prime gives
\begin{equation}\label{eq:lat-schur}
               Zw^2\le Ew^2\le 2(Eaw)(Ebw)/v .
\end{equation}
At \(w=\pi d\) this yields
\(-O(|z|+|v|)\le-2nt/v\).

If \(S\) is nonscalar, apply \(t+\mu_+s\) to the relation.
Plane terms give nonnegative values by \eqref{eq:lat-plane}.
Each group gives \(s'(\rho+\mu_+)\ge0\) by the preceding test.
For a group at \(\rho=\mu_+\) this is strict, since any lower
eigenvalue \(\nu\) gives \(2\mu_+>\mu_++\nu\ge0\).
Thus all values vanish. A plane term with \(s>0\) would have
\(t+\nu s<0\) for a lower eigenvalue. Since the selected term
has \(s<0\), a group is necessary. Hence \(\rho=-\mu_+<\mu_+\)
for that group and \(k=\mu_+>0\) for the selected term.
The group gives \(v\ge0\). The test at \(\pi d\) excludes
\(v>0\), since then \(2nt/v\gg n^2/v\) while
\(|z|+v=o(n)\). Thus \(v=0\) and \(aGE=0\) for each group
member. Now \(z=0\) or \(Sz=-\mu_+z\) eventually.
Since \(aGZ=aGE=0\), we have \((\pi G) Z^2\le GZ^2\le0\).
Summation gives \(0\ge (b-\mu_+a)Z^2=2\mu_+|z|^2\)
in the latter case. Thus \(z=0\), contradicting positive
degree by the strict estimate above.

\smallskip\noindent
\emph{Scalar estimates.}
Write \(S=\rho I\). The case \(\rho=0\) would give polar
rank two at \(b\). First work outside the equal case.
If \(\rho>0\), the functional \(t+\rho s\) excludes every
group and forces \(k=\rho\).
For \(\rho<0\) the same equality holds if there is no group.
Suppose \(k=\rho\ne0\). Then \(v=0\) implies \(z=0\)
by the null pair. For \(v\ne0\) the test at \(\pi d\)
forces \(\rho v<0\).
Testing \eqref{eq:lat-schur} at \(\pi z\) gives
\[
 -(t-\rho n)|z|^2+O((|z|+|v|)|z|^2)
                        \le 2\rho |z|^4/v ,
\]
so \(|z|^2=o(n|v|)\). If \(\rho<0\) and a group occurs,
put \(w=\pi z+v\pi d\). Then \(aGw=aGE=O(v)\). Subtracting
a projected vector of size \(O(v)\) puts \(w\) in \(\ker(aG)\).
Indeed \(aG\) is fixed, nonzero and annihilates \(K\), so
one can project a fixed vector with \(aG\)-value one. The
polar of \(\pi G\) is bounded and nonpositive on
this intersection with the projected space. Summing gives
\(-2\rho |z|^2=(b+\rho a)w^2\le O(v(|z|+v))\).
Thus \(|z|=O(v)\), and \(v>0\) by the strict degree estimate.

The following expansions hold also for signed \(n=-s\)
in the equal case. Write \(e=\eta+|X|\) and \(l=|z|+|v|\).
\begin{align*}
 H^2 Z={}&2(yt-xn)\eta+2xyv-(t-\rho n)|X|^2\\
          &\quad-2(x+\rho y)\langle X,z\rangle+o(e l),\\
 HZ^2={}&-2nt\eta+2v(yt-xn)-(x+\rho y)|z|^2\\
          &\quad-2(t-\rho n)\langle X,z\rangle+o(l^2).
\end{align*}
Indeed in the first use \(H^2Z=H(\pi H)Z\). All products with
\(a,b\) are unchanged by \(K\)-corrections. The remaining
products are \(O((e+\|u\|)el)\) and \(O((e+\|u\|)l^2)\),
respectively, by boundedness of the projections.
For the selected sequence outside the equal case, \(n>0\).
For nonzero \(v\), \(l=o(\sqrt{n|v|})\) and
\(e=O(\sqrt{y\eta})\), since \(\eta/y\to0\).
Consequently all mixed errors in the first line are
\(o(\sqrt{n\eta\,y|v|})=o(n\eta+y|v|)\).
For zero \(v\) we already have \(z=0\) in the cases
under consideration. Thus for positive
\(\rho\) outside the equal case the first expansion is strictly
negative since \(x-ky\gg1,\ v\le0,\ t-\rho n=o(n)\).

For negative \(\rho\), put \(c=x-ky\), whose limit is positive.
Since \(k\ge\rho\), the term \(-(t-\rho n)|X|^2\) is bounded
above by \(o(n\eta)\). Thus
\[
 0<H^2E\le H^2Z\le -(2c+o(1))n\eta+(2x+o(1))yv .
\]
In particular \(n\eta=O(yv)\),
\(n\eta/v\le xy/c+o(y)\) and \(H^2E=O(yv)\).
In particular \(|X|\,|z|=o(\sqrt{y\eta\,nv})=o(yv)\), even
when \(y\to0\). The second expansion gives
\[
             HZ^2/(nv)=-2k n\eta/v-2c+o(1)\le-c_0<0 .
\]
For negative \(k\) this follows at the regular limit from
\((1-k)^2+k>0\), and at the singular limit from \(y\to0\).
Thus \(m=-HE^2\ge c_0nv+r_0\).
On any subsequence with \(v\) bounded away from zero,
\eqref{eq:lat-cover} bounds \(\gamma|_\Pi\) since
\(\|Z\|+\|HZ\|=O(n)\). We have \(HaE,HbE=o(n)\),
so both null tests give exact vanishing of
\(\gamma(a),\gamma(b)\) by finiteness. This contradicts
surface index. On the resolved prime the restriction of
\(a+b\) has square \(2v>0\), while the covering class is
nonzero of nonnegative square and orthogonal to it.
In particular a group is impossible.
Thus \(k=\rho\), \(v\to0\) and \(|z|^2=o(nv)\).

\smallskip\noindent
\emph{Transport for a possibly irrational plane.}
The remaining cases have either \(\rho<0,\ k=\rho\)
as just proved, or the regular equal case \(\rho=1\).
In the latter consider any sequence approaching either
sign of \(a-b\) in projected direction with \(|n|\to\infty\),
using signed \(n=-s\). For \(v\ne0\) we have in both cases
\[
  t/n\to\rho,\quad \rho v<0,\quad |z|^2=o(|nv|),
       \qquad HZ^2<0,\qquad
       Z^3=(6|\rho|+o(1))n^2|v|.
\]
For the equal case we give the small-error argument
explicitly. The test at \(\pi d\) gives \(v<0\), and
the test at \(\pi z\) gives \(|z|^2=o(|nv|)\).
As \(x,y\to1\), \(t-n=o(|n|)\) and \(|X|^2=O(\eta)\),
the expansion of \(H^2Z\) above gives
\[
 0<H^2Z\le -(2+o(1))|v|+o(|n|\eta)
                       +o(\sqrt{|n|\eta |v|}).
\]
Absorbing the mixed error proves \(|v|=o(|n|\eta)\).
The second expansion now has leading term
\(-2nt\eta=-(2+o(1))n^2\eta\) for either sign of \(n\).
For both scalar cases the cube equals
\[
 -6ntv-3(t-\rho n)|z|^2+O((|z|+|v|)^3).
\]
The last two terms are \(o(n^2|v|)\) since
\(|z|^2=o(|nv|)\) and \(|v|=o(|n|)\).

Apply Lemma~\ref{lem:projcube} to the common list spanning
\(K\), with \(T=ta-nb\). Indeed \(TK=0\), and the projection
bound gives \(U=Z-T=O(|z|+|v|)\). Thus
\[
      (6|\rho|+o(1))n^2|v|=Z^3\le9+O((1+|z|+|v|)^2).
\]
If \(n^2|v|\to\infty\) along a
subsequence, the error is \(o(n^2|v|)\). Consequently
\begin{equation}\label{eq:lat-small}
               |v|=O(|n|^{-2}),\qquad |z|=o(|n|^{-1/2}).
\end{equation}

\smallskip\noindent
\emph{Arithmetic on the quotient.}
The only arithmetic data we need are the lines of
\(ab\) and \(\rho a-b\). Both endpoint lines are algebraic
by finiteness of the real projective singular set, which is
defined over \(\mathbb Q\). Thus \([ab]\) is algebraic.
On \(\ker(ab)=\langle a,b\rangle\oplus N\oplus K\)
the endpoint forms have only the \(N\)-block. Hence
\[
   \R(\rho a-b)=
   \ker\!\left(\langle a,b\rangle\longrightarrow
   \operatorname{Sym}^2((\ker(ab))^*),\quad
                w\longmapsto q_w|_{\ker(ab)}\right).
\]
This is an algebraic line independently of the scalings of
the endpoints and of the chosen complement. Its image in
\(V/K\) is algebraic as \(K\) is rational. In this quotient put
\[
             \kappa=t+\rho s,\qquad
             \mathcal P=(\kappa,z,v).
\]
The kernel of \(\mathcal P\) is the indicated line modulo \(K\).

If \(v\ne0\) in \eqref{eq:lat-small} and \(\kappa\) were
bounded on a subsequence, the lattice points modulo \(K\)
would be within \(O(1)\) of the algebraic line
\(\R(\rho a-b)\), at height comparable to \(|n|\).
The algebraically normalized last coordinate vanishes on
this line and is \(O(|n|^{-2})\). Lemma~\ref{lem:line-arith}
forces \(v=0\) eventually. Thus \(|\kappa|\to\infty\).

For negative \(\rho\) take a new positive relation after
projecting by \(\mathcal P\), since the selected prime alone
has unbounded projected norm and original multiplicity at
least one. In the equal case the movable member still
diverges in this quotient. Its first projected norm diverges
and \(HZ^2>0\) excludes approach to the kernel by the
equal-case calculation. For \(v=0\) and direction approaching
the kernel, \(z=0\) by the null pair, and \(HZ^2=-2nt\eta<0\)
in the equal case.

For precision, omit zero images and set
\[
  S'_i=\sum_E m_{iE}\|\mathcal P([E])\|.
\]
The preceding argument gives \(S'_i\to\infty\), and the
weighted mean of the unit images equals
\(\mathcal P([D_0])/S'_i\to0\). Extract finitely many terms
by the same convex reduction as before, taking limits both
before and after this second normalization. Discreteness is
available before applying \(\mathcal P\), and its image
need not be a lattice. Use Euclidean product norms and put
\(r=\|(t,s,z,v)\|\) and \(r'=\|(\kappa,z,v)\|>0\).
We distinguish bounded and unbounded terms using \(r\).
For directions off the kernel, \(r'\asymp r\), and the degree
limit (divided by \(2y\) in the singular case) gives nonnegative
last coordinate. For a bounded term fix its quotient class
by discreteness. Thus a term approaching the kernel with
nonzero image must have \(r\to\infty\), but \(r'\) could
even tend to zero.

Consider such a term. If \(v=0\) the null pair gives
\(z=0\) eventually, since \(t/n\to\rho\ne0\) whereas
a nonzero \(z\) would require \(t/n=-\rho\).
The exact plane inequality gives \(\kappa\ge0\), so this
nonzero image normalizes to the positive first axis.
For \(v\ne0\) the test at \(\pi d\) forces \(\rho v<0\)
for either sign of \(n\). Testing at \(\pi z\) and dividing
by \(|z|^2\) gives
\[
   \kappa\ge 2|\rho|\,|z|^2/|v|-C(|z|+|v|)
          \ge |\rho|\,|z|^2/|v|-C'|v| .
\]
For \(z=0\) use a unit transverse vector instead.
In the equal case \eqref{eq:lat-small} and the subspace
argument imply \(|\kappa|\to\infty\). This inequality fixes
its positive sign, giving the positive first axis again.
For \(\rho<0\) we have \(v>0\). Thus in every case the
normalized last coordinate has nonnegative limit. It must
vanish for each term retained with positive limiting weight
in the new relation, by pairing that relation with the
last coordinate. In particular for the
remaining negative scalar terms with \(v>0\),
\[
  |\rho|\left(\frac{|z|}{r'}\right)^2
  \le \frac{v}{r'}\left(\frac{\kappa}{r'}+C'\frac{v}{r'}\right)
     \longrightarrow0 .
\]
Hence \(\kappa/r'\to1\) by the sign bound and normalization.
This argument does not require any positive lower bound for
\(r'\).

Off the kernel every unbounded term is now a plane term
by the bend estimate and vanishing last coordinate, hence
projects to the positive first axis. Bounded terms with
nonzero transverse part form groups as before. In the
negative scalar case any such group would force the original
selected \(v>0\) to be bounded below, a contradiction.
Indeed the transverse components still sum to zero.
For a bounded term of the second relation, absorb its
fixed factor \(1/r'\) into the positive weight before grouping.
The original selected prime has unbounded class modulo \(K\),
so is distinct from all these primes. It is still present in
the original divisor on every retained model, whether or not
it has positive weight in the second convex reduction.
In the equal case the bounded nonplane terms have aggregate
\(ta+sb\) modulo \(K\), since their transverse coordinates
sum to zero. If any occur, the late \(HA\) test gives
\((t+s)Hab>0\). Here \(HA\) kills both \(K\) and \(a-b\),
so the test descends through both projections. All bounded
plane terms with nonzero projection give the positive first
axis. This precludes the relation.
This proves both assertions.
\end{proof}

\subsection{A real quadratic singular limit}

\begin{lemma}\label{lem:lat-quadratic}
Consider an escaping sequence as in
Corollary~\ref{cor:allbig} with all real singular points of polar
rank at least three. A nonzero limit \(a\) of ample classes
cannot be square-zero with projective field of definition a
real quadratic field. Other real singular points are allowed.
\end{lemma}
\begin{proof}
Approximate inside each ample cone so that \(H=H_i\to a\)
is integral up to positive rescaling. Let \([b]\) be the
conjugate point. The plane \(W=\langle a,b\rangle\) is rational,
and \(Hab\ne0\) by the index theorem. Fix signs after extraction,
choosing \(b\) so that \(Hab>0\). The future orientations of both
lines are pseudo-effective by Theorem~\ref{thm:sgpseudo}.
Both future representatives are big by Corollary~\ref{cor:allbig}.
Apply Lemma~\ref{lem:fixedres} to the future representative
of the line of \(a\), without yet specifying its sign.
For a rational prime class \(F\) the conditions \(aF=0\)
and \(bF=0\) are equivalent by conjugation. Thus the list of
residual primes is common to both members. Its span \(L\)
satisfies
\[
      R_a=\R a\oplus L,\qquad R_b=\R b\oplus L,\qquad
      L=R_a\cap R_b .
\]
The splitting for \(b\) follows by conjugating that for
\(a\), and \(ab\ne0\). Thus \(L\) and its prime basis are
fixed after extraction. By Theorem~\ref{thm:dsres} and
Lemma~\ref{lem:rb-open}, the cubic on \(L\) has no nonzero
critical vector and there is a positive definite combination
on \(L\) if \(L\ne0\). Lemma~\ref{lem:scale} now gives
\(H^2a>0\), so \(H^2b>0\) by the choice \(Hab>0\).
The form \(q_a\) is Lorentzian modulo \(R_a\).
Write \(\pi=\pi_i\) for the bounded orthogonal projections
along \(L\) given by Lemma~\ref{prop:rb-graph}.

Choose an integral point in the open sector of \(a,b\).
It is big, and a fixed multiple \(D\) gives a birational
complete system on every retained model by
\cite[Corollary 1.4]{Birkar}. Theorem~\ref{thm:lat-generalpencil}
bounds the total quotient norms modulo \(L\) in a general
member of this system. By discreteness in the rational
quotient we may fix the number, multiplicities and quotient
classes of all nonresidual prime terms on a subsequence,
including the movable prime \(M\). For each such prime \(E\)
put \(Z=\pi E=E+P\) with \(P\) a nonnegative combination
of the residual primes. Then
\[
  H^2E\le H^2Z\le H^2D\longrightarrow0,\qquad
  HE^2=HZ^2+HP^2\le HZ^2 .
\]
Both \(aE\) and \(bE\) are fixed nonzero covectors.

We claim \(abE\ge0\). Lemma~\ref{lem:null-sign} with
\(D=a\) gives \(HaE>0\) eventually, using the bounded
projection and the index inequality on the correction primes.
If \(aE^2\ge0\), the assertion \(abE\ge0\)
now follows by Lorentzian index for \(q_a\) modulo \(R_a\),
since \(Hab>0\) and \(aH^2>0\).

If \(aE^2<0\), then \(HZ^2\to aE^2\) and \(-HE^2\gg1\).
On the resolved prime the covering curve of
Lemma~\ref{lem:as-bend} satisfies \(\gamma(a)\to0\) and
\(\gamma(b)=O(1)\), using \(HaE\to0\), boundedness of
\(HbE\), and the two null squares. These restrictions are
bounded in the dual lattice of \(W\cap\Lambda\), so belong
to a finite set. The only rational functional on \(W\)
vanishing at \(a\) is zero. Hence \(\gamma|_W=0\) eventually.
By surface index the covering class is proportional to the
nonzero null restriction of \(a\), giving \(abE=0\).
This proves the claim. Since \(abD=0\) and the residual
terms are annihilated by \(W\), equality holds for every term.

For the movable prime, \(0<HM^2\le H(\pi M)^2\) gives
\(aM^2\ge0\). Together with \(abM=0\) this puts its quotient
class in the plane of the two null vectors, by index off \(b\)
for \(q_a\). Thus \(\pi M=t a+s b\) for fixed \(t,s>0\),
where the signs follow from \(H(\pi M)^2>0\) and
\(H^2\pi M>0\).

Use the coordinates of Section~\ref{sec:lat-real},
\[
 H=xa+yb+\eta d+X+u,\qquad
 x\to1,\quad y\to0,\quad \eta=Hab\to0^+,\quad u\in L .
\]
Here \(abd=1,\ ad^2=bd^2=0\), and \(X\) lies in the fixed
transverse complement on which \(-q_a\) gives the norm.
Hence \(0<H^2a=2y\eta-|X|^2\), so
\(H^2b=2x\eta+bX^2=(2+o(1))\eta\).
In particular \(H^2\pi M=(2s+o(1))\eta\).
The correction in this last degree is small even for
unbounded coefficients. In fact
\[
  0\le-H(H-\pi H)^2\le H(\pi H)^2=o(\eta).
\]
For the last estimate expand with
\(\pi H=xa+yb+\pi(\eta d+X)\).
The terms with an endpoint are \(O(y\eta+|X|^2)\)
since \(WL=0\), and the rest are
\(O((\eta+|X|+\|u\|)(\eta+|X|)^2)=o(\eta)\).
Also \(-H(\pi M-M)^2\le H(\pi M)^2=2ts\eta\).
Cauchy--Schwarz for \(-q_H|_L\) thus gives
\(H^2(\pi M-M)=o(\eta)\) by orthogonality.
Finally \eqref{eq:av-ht} yields
\[
          1\le\vol(M)\le (HM^2)^2/(H^2M)=O(\eta),
\]
a contradiction.
\end{proof}

\section{Lifting a bounded movable class through the residual space}
\label{sec:liftbound}

We restrict all curve functionals to a rational summand
where the polar of the movable divisor is fixed. A trace
bound for their Gram matrix will force a nonzero null covector
orthogonal to the entire list. The estimate needs no bound
on the length of the list or its total weight.

\begin{theorem}\label{thm:liftbound}
Suppose that \(H_i\to a\) are ample on marked threefolds,
\(a^2=0\), and the projective point \([a]\) is real algebraic of
degree at least three. Suppose \(a\) is big on the sequence.
Let \(L=L(a)\), and suppose the residual prime classes
for \(a\) are fixed. If \(M_i\) are big
movable prime divisors whose classes are bounded modulo \(L\),
then their classes are bounded in \(V\).
\end{theorem}

\begin{proof}
By Lemma~\ref{lem:fixedres}, \(R_a=\R a\oplus L\), the residual
primes \(F_j\) are a basis of \(L\) and \(W(a)L=0\).
Suppose the assertion fails and pass to a sequence with
\(n=\|M_i\|\to\infty\). Omit the index \(i\) where possible.
By rationality we may fix an integral representative \(e_0\)
of \(M\) modulo \(L\). Put \(\psi=ae_0=aM\).
This covector is nonzero by \(HM^2>0\) and index off the
null vector \(a\) for \(q_H\). On the resolved movable prime,
index off \(a\) gives \(q_M\le0\) on \(\ker\psi\supset L\).

\smallskip\noindent
\emph{A bounded projection in both orbit cases.}
Let \(Z=\pi_H M\) be the \(q_H\)-orthogonal projection
along \(L\). The positive combination of Lemma~\ref{lem:rb-open}
is available because \(a\) is big. Lemma~\ref{prop:rb-graph}
gives \(\|\pi_H\|=O(1)\) without restrictions on the polar rank.
Hence \(Z=\pi_H e_0\) is bounded. Since \(aL=0\),
\[
             0<HM^2\le HZ^2=ae_0^2+o(1).
\]
This calculation is made on the original model in each
marking.

\smallskip\noindent
\emph{Irrationality of the covector.}
We claim that \([\psi]\) is irrational. Otherwise
\(\psi(W(a))=0\), since \(\psi(a)=0\).
If some conjugate \(z\) is projectively nonreal, rationality
of \(M\) and \(W(a)\) gives \(M W(a) W(a)=0\) by conjugating
\(Ma W(a)=0\). But \(-z\bar z\) is nonnegative on all primes
and strictly positive on \(H\). Indeed the real and imaginary
parts have equal squares and zero mutual product for every
prime polar, and likewise for \(q_H\). Surface index gives
the first sign and the absence of totally isotropic real planes
for \(q_H\) gives strictness. The functional cannot vanish on
the big class \(M\).

If all the conjugates are real, choose two distinct lines
other than \([a]\), represented by \(b_1,b_2\). Their images
in \(V/R_a\) are independent null vectors. In fact \(ab_j\ne0\)
by index for \(q_H\), and a dependence
\(b_1=\lambda b_2+\mu a+l\) with \(l\in L\) gives
\(l^2|_L=0\) on squaring. The smooth restricted cubic gives
\(l=0\), whence \(\mu=0\), a contradiction. The quotient
polar of \(a\) is Lorentzian by taking limits and using
\(ab_1\ne0\). We have already seen that \(ae_0^2\ge0\).
Now \(\psi(W(a))=0\) would place \(e_0\) in the negative
definite orthogonal complement of the hyperbolic plane spanned
by the two images, modulo \(R_a\). This contradicts
\(\psi\ne0\).

\smallskip\noindent
\emph{A fixed rational direct sum.}
Write \(Z=M+\sum s_jF_j\). The coefficients are nonnegative
by the inverse Gram matrix and \(HMF_j\ge0\). After extraction
each coefficient is bounded or tends to infinity. Let \(I\)
be the nonempty set of divergent indices and put
\(T=\langle F_j:j\in I\rangle\). For one rational ample class
\(H_*\) on a retained model let \(D=T^{\perp_{q_{H_*}}}\).
For each fixed \(w\in D\cap\ker\psi\) we have
\[
  0\ge Mw^2=O_w(1)+\sum_{j\in I}s_j(-F_jw^2).
\]
The summands are nonnegative by surface index off \(H_*\).
Consequently \(F_jw^2=0\), hence \(F_jw=0\) on \(V\)
for every \(j\in I\). Since \(\psi\) kills \(T\), its restriction
to the rational complement \(D\) still spans an irrational
line. No proper rational subspace of \(D\) can contain this
kernel. Thus
\[
                   V=D\oplus T,\qquad DT=0 .
\]
In this last step apply rationality to the kernel of
each map \(D\to V^*,\ w\mapsto F_jw\), for \(j\in I\).
The projection of \(M\) onto \(D\) is bounded because
\(Z\) and the coefficients left outside \(I\) are bounded.
This fixed projection is rational, so the image of the
original lattice is discrete. After extraction \(M=e-P\) with \(e\in D\) fixed rational,
\(P\in T\), and \(\|P\|\asymp n\).

Write \(H=h-u\) in this splitting, with \(h\in D\).
Here \(u\) is an effective combination of the primes in \(I\)
by the inverse Gram matrix applied to their principal block.
The class \(h\) is nef and big. Indeed it is \(H+u\), and its
restriction to each prime in \(I\) is numerically trivial
by \(hF_j=0\) and surface index. The same reasoning for every
ample class near \(H\) gives a relatively open neighbourhood
of \(h\) in \(D\) consisting of big nef classes. Also
\[
                q_e(h,h)=Mh^2\ge MH^2>0
\]
since \(Mu^2\le0\).
The fixed rational form \(q=q_e|_D=q_M|_D\) has positive
index one. Pass to a subsequence with \(h\) in the same
positive component of \(q\), and choose a fixed timelike
vector \(v\) there.

\smallskip\noindent
\emph{Initial flops.}
Make \(M\) nef by flops along the segment from \(h\) to \(M\).
One can use general ample starting points tending to \(h\)
and pass to a fixed list for this one threefold, by local
finiteness on a compact neighbourhood of the big movable
segment. Every actual integral contribution has
\(d=-\beta(M)>0\), \(\beta(h)\ge0\). Those with \(\beta(h)=0\)
come first. Indeed, with a general starting point \(h'\)
the crossing occurs at
\[
         t_\beta=\frac{\beta(h')}{\beta(h')+d}
\]
on \((1-t)h'+tM\). Exactly these parameters tend to zero
as \(h'\to h\) in the fixed finite list. An endpoint wall
with \(\beta(M)=0\) need not be crossed. This choice is
made separately on each threefold, without assuming any
uniform bound on the number of chambers.
All initial contributions, those with \(\beta(h)=0\), annihilate
\(D\). Indeed every class in a relatively
open neighbourhood of \(h\) in \(D\) is nef at the start.
A ray vanishing on \(h\) therefore annihilates \(D\), and
that neighbourhood remains nef after the flop, by pullback
from the contraction, or by the common resolution for a
numerically trivial flop. This proves the assertion inductively.

On the model after these initial flops the splitting and
the form \(q\) are unchanged. Indeed the change of the trilinear form is a sum of
cubes of functionals annihilating \(D\), hence vanishes on
any triple with at least one entry in \(D\). In particular
all polars of members of \(W(a)\) are unchanged, because
\(W(a)T=0\) implies \(W(a)\subset D\).
Strict transform preserves bigness of \(a\) and the whole
list of its residual primes. The cubics restricted to \(L\)
on these intermediate models belong to a finite set in the
fixed prime basis. Apply the varying-cubic assertion of
Theorem~\ref{thm:lg-finite}(1). The rational complement
\(L\), its lattice and the list of prime representatives are
unchanged because the full polar of \(a\) is unchanged.
Only the tensor bound in that basis is used here.
Each restricted cubic is smooth by Theorem~\ref{thm:dsres}.
Pass to a fixed one and use products on this model from now on.

We have \(P^3\gg n^3\). Indeed \(q_M|_L\le0\) still holds
by index off the unchanged nonradical null restriction of
\(a\) on the prime \(M\). The form \(q_e|_L\) is unchanged.
Every limit \(p\) of \(P/n\) is nonzero, belongs to \(T\subset L\)
and satisfies \(q_p|_L\ge0\). Hence \(p^3\ge0\), with equality
only if \(p^2|_L=0\), contrary to smoothness.

For the remaining list of contributions, with all actual
multiplicities retained, we consequently have
\begin{equation}\label{eq:lift-cost}
             f=\vol(M)=e^3-P^3+\sum_\nu d_\nu^3>0 .
\end{equation}
In particular \(\sum_\nu d_\nu^3\to\infty\), since \(e^3\)
is fixed and \(P^3\gg n^3\).
Every remaining \(\beta\) satisfies \(\beta(h)>0\).

\smallskip\noindent
\emph{The dual Lorentzian lattice.}
Let \(Q\) be the final nef polar of \(M\) and \(g=Q(M,-)\).
By~\eqref{eq:av-flop},
\[
 Q=q_M+\sum d\beta^{\otimes2}\le g^{\otimes2}/f,\qquad
 g(v)=e^2v-\sum d^2\beta(v)>0 .
\]
For the sign, \(g(h)>0\) by bigness of \(h\) and positivity
of the nef square on big classes on the final model. On the
positive component of \(q\), \(g\) cannot vanish by the
displayed inequality. Every \(\beta|_D\) kills the radical
of \(q\), since otherwise adding \(d\beta^{\otimes2}\) to
\(q\) gives a positive definite plane. Work on
\(D/\ker q\), with dual pairing \((\, ,\, )\) induced by
the inverse of \(q\). Denote restricted functionals by
\(\xi_\nu=\beta_\nu|_D\). Choose a basis of the quotient represented by
integral vectors in \(D\). Each restricted functional has
integer coordinates in the dual basis. The matrix of the
induced form is fixed, rational and nonsingular. A common
denominator \(m\) of its inverse puts all dual pairings
in \(m^{-1}\Z\), independently of the number of flops.
In particular a spacelike vector has square at most \(-1/m\).
Zero restrictions cannot occur because every remaining
\(\beta\) is strictly positive at \(h\in D\).

\smallskip\noindent
\emph{A simultaneous estimate for all contributions.}
Put \(s=\operatorname{rank}q\). On the quotient let \(B\)
have rows \(\sqrt{d_\nu}\xi_\nu\), and set \(G=Bq^{-1}B^{\mathsf t}\).
The inequalities \(q\le q+B^{\mathsf t}B\le g^{\otimes2}/f\)
on a complement to the radical show that the middle form
has positive index one. Computing the inertia of
\[
                \begin{pmatrix}q&B^{\mathsf t}\\ B&-I\end{pmatrix}
\]
by the two Schur complements gives \(I+G\ge0\).
Write \(U_\nu=(\xi_\nu,\xi_\nu)\). The one- and two-row
principal minors yield
\begin{equation}\label{eq:lift-schur}
 U_\nu+1/d_\nu\ge0,\qquad
 |(\xi_\nu,\xi_\mu)|^2\le
 (U_\nu+1/d_\nu)(U_\mu+1/d_\mu)\quad(\nu\ne\mu).
\end{equation}

Let \(S_-\) be the spacelike indices. The principal submatrix
of \(G\) on \(S_-\) has at most \(s-1\) negative eigenvalues,
all at least \(-1\). Taking its trace gives
\[
       \frac1m\sum_{S_-}d_\nu
       \le\sum_{S_-}d_\nu(-U_\nu)\le s-1.
\]
In particular the sums of the squares and cubes of these
weights are bounded. Every other entry is future causal since
\(\xi_\nu(h)>0\).

If timelike entries occur, choose one, \(\xi\), minimizing
\(\lambda=\xi(v)/\sqrt{(\xi,\xi)}\ge\sqrt{q(v,v)}>0\).
For any spacelike \(\eta\), \eqref{eq:lift-schur} and
\((\xi,\xi)\ge1/m\) give
\[
  |(\xi,\eta)|/\sqrt{(\xi,\xi)}\le\sqrt{1+m}.
\]
In an orthonormal Lorentz frame with this time axis the
spatial norm of \(\eta\) is bounded too, since
\((\eta,\eta)\ge-1\). The spatial norm of \(v\) is at most
its time coordinate \(\lambda\), whence
\(|\eta(v)|\le C\lambda\). Using \(g(v)>0\) gives
\[
 \lambda\sum_{U_\nu>0}d_\nu^2\sqrt{U_\nu}
 \le \sum_{U_\nu>0} d_\nu^2\xi_\nu(v)
 \le |e^2v|+C'\lambda .
\]
As \(d_\nu\ge1\), squaring the resulting bound gives
\(\sum_{U_\nu>0} d_\nu U_\nu=O(1)\), also true for an empty sum.

Thus \(\operatorname{tr}G\) is bounded above. Its negative
eigenvalues have total absolute value at most \(s-1\), so
the sum of its positive eigenvalues is bounded as well. Hence
\[
 \operatorname{tr}(G^2)=
   \sum_{\nu,\mu}d_\nu d_\mu(\xi_\nu,\xi_\mu)^2=O(1).
\]
Every row with a nonzero pairing contributes at least
\(d_\nu/m^2\), including the possibility of a nonzero diagonal.
All such rows together therefore have bounded total weight
and bounded sum of cubes. By \eqref{eq:lift-cost} there is,
on each sufficiently late model, a row orthogonal to every
row including itself. Its restriction \(\xi\) is nonzero
and null. Lift \(q^{-1}\xi\) to \(r\in D\).
All entries therefore annihilate \(r\), and every causal entry is
a positive multiple of \(\xi\). On the full space \(Qr\)
equals \(\xi\) extended by zero on \(T\), and \(Q(r,r)=0\).
In particular \(g(r)=\xi(e)>0\). Indeed \(g\) is positive
on the future timelike cone of \(q\), and equality at \(r\)
would give \(Qr=0\) by the index inequality for \(Q\).
Consequently every causal entry has \(\xi_\nu(e)>0\),
uniformly bounded below by rationality of \(e\).
Since \(T\) is orthogonal to this nonradical null vector
for \(Q\), we have \(Q|_T\le0\). Evaluating at \(P\) gives
\[
 \sum_\nu d_\nu(d_\nu+\xi_\nu(e))^2
   =\sum_\nu d_\nu\beta_\nu(P)^2
   \le P^3=\sum_\nu d_\nu^3+e^3-f .
\]
After subtracting the cubes, the spacelike terms contribute
at least \(-\sum_{\rm spacelike} d_\nu^3= -O(1)\).
The causal terms contribute at least a fixed positive
multiple of \(\sum_{\rm causal}d_\nu^2\). This tends to infinity
since the sum of their cubes tends to infinity. The right hand
side after subtraction is at most \(e^3\), a contradiction.
\end{proof}

\section{Descent for the full real singular locus}
\label{sec:general-end}

\begin{proof}[Proof of Theorem~\ref{thm:bounded}]
Corollary~\ref{cor:dsnoreal} proves Cases I and II of
Section~\ref{sec:intro-cases}. If the real singular locus is
infinite, it contains a nonconstant real analytic arc, and
Theorem~\ref{thm:arcfinish} proves Case III. It remains to
treat Case IV. Fix data with \(0<|\Sigma_{\R}|<\infty\) and
suppose that boundedness fails.
By \cite[Corollary~8.3]{EFGMS} we can take an escaping sequence
of nonfibered threefolds.
By Proposition~\ref{prop:ac-bounded}(1), \(\mu(X_i)\to\infty\).
Choose unit ample classes on rational rays with limit \(A\)
after extraction. Theorem~\ref{thm:dsreg} gives
\([A]\in\Sigma_{\R}\cup S_{\R}\). By Corollary~\ref{cor:allbig},
after extraction we can fix a big representative on each real
singular line. Each point is algebraic by real closed field
transfer in a rational isolating box.

If the real singular set consists of one rational point,
apply Theorem~\ref{thm:lg-final}.

\smallskip\noindent
\emph{The rank at a singular limit.}
If there is more than one real point, rank one is impossible
by Proposition~\ref{prop:sgrankone} and rank two is covered by
Theorem~\ref{thm:rs-real}. In all remaining multiple-point
cases Theorem~\ref{thm:lat-generalpencil}(1) excludes a regular
limit. For a singleton \(S_{\R}\) is empty. Thus \(A^2=0\)
in either case. Write \(a=A\).
Temporarily let \(a^+\) denote the big sign of this vector.
The spaces \(R_a\) and the list of primes with \(aE=0\)
are independent of its sign. We use \(a^+\) for statements
requiring bigness until the sign is established. For a rational point
in the multiple-point case and for every irrational point use
Lemma~\ref{lem:fixedres} at \(a^+\). This gives the splitting
\(R_a=\R a\oplus L\) with a fixed prime basis of the rational
complement \(L\). The cubic on \(L\) has no nonzero critical
vector by Theorem~\ref{thm:dsres}.
For \(L\ne0\) use Lemma~\ref{lem:rb-open} for the positive
definite combination. Lemma~\ref{lem:scale} applied to the
vector approached by ample directions gives \(H^2a>0\) and
positive index one for \(q_a\). Thus \(a=a^+\).

It remains to check rank two for a single irrational real
point. Its orbit has a nonreal member \(z\) since the
unique real line is irrational. The nonzero covector
\(-z\bar z\) is nonnegative on all primes, so \(az\bar z<0\)
by bigness. The real and imaginary parts of \(z\) are
orthogonal with equal strictly negative squares for \(q_a\),
since \(z^2=0\). They give a negative plane, incompatible
with rank two and positive index one. Rank one again implies
rationality.

\smallskip\noindent
\emph{Integral systems at the limiting ray.}
If \([a]\) is rational, rescale \(a\) and the converging
ample classes so that \(a\) is primitive integral. The sums
of quotient norms for a fixed birational multiple of \(a\)
diverge by Theorem~\ref{thm:rb-high}. Since the rational
singleton was already treated, this contradicts
Theorem~\ref{thm:lat-generalpencil}(2).

A quadratic irrational point has a second real conjugate,
and Lemma~\ref{lem:lat-quadratic} applies. In degree at least
three, Proposition~\ref{lem:lat-orb-big} gives a fixed integral
birational system. With several real points,
Theorem~\ref{thm:lat-generalpencil}(2) bounds the projected
terms. With a single real point, divergence in \eqref{eq:pr-test}
would give a distinct real point by Lemma~\ref{lem:projtest}.
Thus the integral movable prime, obtained by removing the fixed
divisor from a general member and applying Bertini, is bounded
modulo \(L\). Theorem~\ref{thm:liftbound} bounds
its full norm. This contradicts the divergent least norm
of a movable birational system, since removing the fixed
divisor does not change the rational map of a complete system.
\end{proof}

\end{document}